\documentclass[a4paper,10pt]{amsart}
\usepackage[T1]{fontenc}
\usepackage[utf8]{inputenc}
\usepackage{lmodern}
\usepackage{amsmath,amssymb,amsfonts,amsthm,mathtools,mathrsfs,bm}
\usepackage[a4paper,margin=25mm,headheight=14pt]{geometry}
\usepackage{array,longtable,booktabs,enumitem,needspace}
\usepackage{xcolor}
\usepackage[colorlinks=true,linkcolor=blue!55!black,citecolor=blue!55!black,urlcolor=blue!55!black,breaklinks=true]{hyperref}
\usepackage{xurl,microtype}

\makeatletter
\@ifpackagelater{microtype}{2025/07/08}{}{%
  \ifdefined\pdfadjustspacing
    \@ifundefined{showhyphens }{}{%
      \def\legall@patch@showhyphens#1#2\MT@temp#3#4{%
        \MT@exp@cs\patchcmd{showhyphens }
          {\color@begingroup}{\color@begingroup\pdfadjustspacing\z@}
          {}{\PackageError{legall-compat}{Unable to update showhyphens}
            {Use microtype v3.2b or later.}}%
      }%
      \patchcmd{\MT@setup@expansion}
        {\MT@ifdefined@n@TF{showhyphens }}{\legall@patch@showhyphens}
        {}{\PackageError{legall-compat}{Unsupported microtype version}
          {Use microtype v3.2b or later.}}%
    }%
  \fi
}
\makeatother

\newtheorem{theorem}{Theorem}[section]
\newtheorem{proposition}[theorem]{Proposition}
\newtheorem{lemma}[theorem]{Lemma}

\newtheorem{conjecture}[theorem]{Conjecture}
\theoremstyle{definition}
\newtheorem{definition}[theorem]{Definition}

\newtheorem{notation}[theorem]{Notation}
\newtheorem{construction}[theorem]{Construction}
\newtheorem{setup}[theorem]{Set-up}
\theoremstyle{remark}

\numberwithin{equation}{section}

\DeclareMathOperator{\dist}{dist}

\providecommand{\PP}{\mathbb P} 
\providecommand{\EE}{\mathbb E} 
\providecommand{\CC}{\mathbb C} 
\providecommand{\DD}{\mathbb D} 
\providecommand{\SSph}{\mathbb S^2} 
\providecommand{\SphDist}{d_{\SSph}} 
\providecommand{\Cov}{\Sigma} 
\providecommand{\gam}{\gamma} 
\providecommand{\Qfield}{Q_{\mathrm{LQG}}} 
\providecommand{\Cn}{C_n} 
\providecommand{\Mn}{M_n} 
\providecommand{\Nn}{N_n} 
\providecommand{\Ln}{L_n} 
\providecommand{\Wn}{W_n} 
\providecommand{\En}{E_n} 
\providecommand{\Bary}{\mathsf B} 
\providecommand{\VEL}{\operatorname{VEL}} 
\providecommand{\Fam}{\mathcal F} 
\providecommand{\Qcrit}{\mathcal Q} 
\providecommand{\car}{\operatorname{car}} 
\providecommand{\diam}{\operatorname{diam}} 
\providecommand{\area}{\operatorname{area}} 
\providecommand{\dist}{\operatorname{dist}} 
\providecommand{\intr}{\operatorname{int}} 
\providecommand{\Law}{\operatorname{Law}} 
\providecommand{\Pois}{\operatorname{Pois}} 
\providecommand{\ConeLaw}{\mathsf P_{\mathrm E}} 
\providecommand{\RefLaw}{\mathsf P_{\mathrm Q}} 
\providecommand{\Cells}{\mathcal J} 
\providecommand{\LargeCells}{\overline{\mathcal J}} 
\providecommand{\Krot}{K^{\mathrm{rot}}} 
\providecommand{\Surf}{\mathcal S} 
\providecommand{\Rec}{\mathcal R} 
\providecommand{\Fail}{\bot} 
\providecommand{\Graph}{G} 
\providecommand{\epsmesh}{e} 
\providecommand{\Grid}{\mathcal G_j} 
\providecommand{\Macro}{H_*} 
\providecommand{\phiq}{\phi_q} 
\providecommand{\Psiq}{\Psi_q} 
\providecommand{\TV}{d_{\mathrm{TV}}} 
\providecommand{\FaceMap}{T_f} 
\providecommand{\FaceVertices}{V_f} 
\providecommand{\FaceScale}{a_f} 
\providecommand{\FaceMetric}{d_f} 
\providecommand{\FaceMeasure}{\nu_f} 
\providecommand{\Reflection}{J} 
\providecommand{\ReflectionAction}{\mathfrak j} 
\providecommand{\CoreFan}{\mathsf R} 
\providecommand{\DistanceInterpolant}{P_f} 

\allowdisplaybreaks[2]
\setlist[itemize]{leftmargin=2em,itemsep=3pt,topsep=4pt}
\setlist[enumerate]{leftmargin=2em,itemsep=3pt,topsep=4pt}
\hypersetup{%
  pdftitle={Le Gall's metric conjecture for circle packings of uniform simple triangulations},
  pdfsubject={Complete proof of the full circle-packing metric conjecture for uniform simple sphere triangulations},
  pdfkeywords={uniform simple triangulations, circle packing, Liouville quantum gravity, Brownian sphere, extremal length, packing rigidity}
}

\title[Le Gall's metric conjecture]{Le Gall's metric conjecture for circle packings of uniform simple triangulations}
\author{}
\date{November 9, 2026}

\begin{document}

\begin{abstract}
We establish the full circle-packing metric convergence conjectured by
Le Gall for uniform simple sphere triangulations. For every even face
count $f$, we choose spherical disk centers and couple the entire
sequence so that, in probability, the centers become dense and all graph distances,
rescaled by $(3/2)^{1/4}f^{-1/4}$, converge uniformly to one continuous
genuine metric on the sphere. Its law is the unit-area
$\sqrt{8/3}$-Liouville quantum gravity metric in three volume-marked
coordinates, symmetrized by equatorial reflection. The proof combines
joint disk scaling limits, rigidity of packing maps and local conformal
recovery to identify the coordinate-metric law.
\end{abstract}
\author{Weitao Huang, Renzhen Wang, Yichen Wu, Deyu Meng}

\maketitle
\tableofcontents

\section{Introduction}\label{sec:01-introduction}

Uniform random triangulations give a discrete model of a random surface.
Their graph distances describe its intrinsic geometry, while circle
packing assigns conformal coordinates to its vertices. Le Gall's metric
conjecture asks whether these two descriptions have a common scaling
limit: after normalization, do graph distances converge uniformly in the
coordinates supplied by the packing? We prove convergence along the full
even sequence and identify the resulting random metric on the sphere.

\subsection{Problem setting and Le Gall's conjecture}

Let $\SSph=\{x\in\mathbb R^3:\|x\|=1\}$. For even $f\geq2$, let
$\FaceMap$ be a uniform rooted simple sphere triangulation with $f$ faces;
the root is a directed edge. Simplicity excludes loops and parallel edges,
and Euler's formula gives $|V(\FaceMap)|=v(f)=f/2+2$. At $f=2$ the map
is the triangle with its two complementary faces.

A circle packing consists of positive-radius spherical disks $(D_v)$
with disjoint interiors, realizing the map's edges and cyclic orders by
tangencies. The packing theorem gives existence and uniqueness up to a
holomorphic M\"obius map for a prescribed orientation
\cite{nachmias2020}. Write $c_f(v)$ for the spherical disk centers and
$\mathcal C_f$ for their embedding, with graph distance
$d_{\rm gr}^{f}(c_f(u),c_f(v))=d_{\rm gr}^{\FaceMap}(u,v)$.
Centers are recomputed after normalizing the disks, since M\"obius maps
need not preserve spherical centers.

With $\FaceScale=(3/2)^{1/4}f^{-1/4}$, Le Gall's conjecture
\cite[Section~6]{legall2014} is the following.

\begin{conjecture}[Le Gall]\label{conj:introduction-legall}
One can choose and jointly couple the embeddings $\mathcal C_f$, for
all even $f\geq2$, with a random continuous function
$\Delta:\SSph\times\SSph\to\mathbb R$, almost surely nonzero at every
off-diagonal pair, such that
\[
 \sup_{x\in\SSph}\min_{y\in V(\mathcal C_f)}\|x-y\|_{\mathbb R^3}\to0,
 \qquad
 \sup_{x,y\in V(\mathcal C_f)}
 |\Delta(x,y)-\FaceScale d_{\rm gr}^{f}(x,y)|\to0
\]
in probability along the even integers.
\end{conjecture}

The same $\Delta$ serves the entire sequence, and its nonvanishing holds
simultaneously at all distinct sphere points. The face normalization agrees
asymptotically with the vertex normalization of
Addario-Berry and Albenque \cite{addarioberry2016}, since
\[
 \FaceScale=(1+4/f)^{1/4}\left(\frac{3}{4v(f)}\right)^{1/4}.
\]
Throughout, $f$ counts faces of the original simple map, including when
decorated maps or refinements occur in the proof.

\subsection{Main result}

A continuous genuine metric has a distance function continuous in the
usual sphere topology. Fix
\[
 a_1=(1,0,0),\qquad a_2=(-1/2,\sqrt3/2,0),\qquad
 a_3=(-1/2,-\sqrt3/2,0).
\]
On a standard unit-area $\sqrt{8/3}$-Liouville quantum gravity (LQG)
sphere, take its canonical metric in Brownian metric units and sample
three independent points from its quantum area measure. Transport the
points to the ordered triple $(a_1,a_2,a_3)$ by a holomorphic M\"obius
map, and write $D$ for the transported metric.

We include both orientations by giving equal weight to the law of $D$
and to its reflection across the equator. This defines the
\emph{symmetric three-volume-marked law}
$\tfrac12\Law(D)+\tfrac12\Law(\ReflectionAction D)$.
Here $\ReflectionAction$ denotes the action of reflection on metrics:
$\ReflectionAction D(x,y)=D(\Reflection x,\Reflection y)$, where
$\Reflection(x_1,x_2,x_3)=(x_1,x_2,-x_3)$ fixes each $a_i$.

\begin{theorem}\label{thm:introduction-metric-main}
Conjecture~\ref{conj:introduction-legall} holds with $\Delta$ a continuous
genuine metric of symmetric three-volume-marked LQG law. It holds for
each of the three laws in Setup~\ref{setup:face-model}: uniform rooted,
uniform oriented unrooted, and uniform unoriented unrooted simple sphere
triangulations.
\end{theorem}

For the unrooted laws, equivalence is respectively modulo
orientation-preserving or arbitrary sphere homeomorphisms; the latter
is also uniform over unlabelled simple triangulation graphs. The theorem
is proved as Theorem~\ref{thm:metric-main} in
Section~\ref{sec:13-metric-limit}, with the law identified in
Theorem~\ref{thm:canonical-coordinate-law}.

The finite normalization samples an ordered uniform triple of distinct
vertices, chooses the measurable packing of Theorem~\ref{thm:main} whose
marked disks contain $a_i$, and independently applies either the identity
or $\Reflection$ with equal probability. The three disks prevent
concentration at one coordinate; as their diameters vanish, their centers
approach $a_i$. Reflection fixes these points and symmetrizes orientation.

\subsection{Main contributions}

Theorem~\ref{thm:introduction-metric-main} relates the intrinsic and
conformal descriptions of the same uniform simple triangulation.
Intrinsic convergence determines a random metric space up to isometry;
the conjecture asks how that space sits in the sphere under its actual
circle packing. The theorem gives a continuous distance function in these
coordinates, with positive distance between every two distinct points,
and controls the error simultaneously over all vertex pairs. It thus
identifies both the geometry of the limit and its position in conformal
coordinates. The three area marks fix the M\"obius freedom, and the fair
reflection specifies its remaining orientation symmetry.

The proof establishes three connections needed for this conclusion.
First, it transfers spatial packing estimates to the original simple
core while retaining its edges, tangencies and vertex law. This yields
vanishing mesh in the three-mark normalization. Second, it joins local
packing charts to graph distance and vertex area on the same finite
maps. Uniform moduli in both directions then give a homeomorphism from
the intrinsic limit to the coordinate sphere. Third, local recovery of
conformal structure from metric and area identifies this homeomorphism
with the three-mark LQG normalization. Uniqueness of the coordinate law
and a coupling of continuous distance functions give one limiting metric
for the whole sequence, for each of the three finite map laws.

These connections place circle packing alongside the intrinsic
Brownian-sphere and LQG descriptions of the uniform simple-map model.
In particular, convergence of the center sets and convergence of all
rescaled graph distances hold in a single coordinate system, with the
face-count normalization stated in the conjecture.

\subsection{Relation to prior results}

Addario-Berry and Albenque proved intrinsic scaling convergence of
uniform simple triangulations to the Brownian sphere
\cite{addarioberry2016}. Miller and Sheffield identify this random
metric-measure space with the canonical $\sqrt{8/3}$-LQG sphere
\cite{miller2021}. For circle packings, Gurel-Gurevich, Jerison and
Nachmias bound the largest disk using vertex extremal length and prove
vanishing mesh for a discrete mating-of-trees model \cite{gurel2019}.
These results provide the intrinsic reference and the mesh criterion
used here.

Holden and Sun's Cardy embedding assigns coordinates through critical
percolation probabilities. For uniform disk triangulations, they prove
joint convergence of the embedded graph metric, area and boundary
measures to the conformally embedded Brownian disk \cite{holden2023}.
For the harmonic Tutte embedding, Gwynne, Miller and Sheffield prove
convergence to LQG for mated-CRT maps, constructed from correlated
continuum random trees \cite{gwynne2021}. Holden proves convergence to
the $\sqrt2$-LQG disk for spanning-tree-weighted Boltzmann maps
\cite{holden2026}.

Holden and Yu establish circle-packing and Riemann-uniformization
convergence for mated-CRT maps and for spanning-tree-weighted planar
maps \cite{holden2026b,holden2026a}; the latter have $\sqrt2$-LQG limits.
Their comparison of packings in different domains enters
Section~\ref{sec:06-reference-charts}. To pass to uniform simple
triangulations, we derive the exploration-word law of the simple map
and transfer the spatial estimates while retaining its original edges
and tangencies.

The metric comparison uses Albenque, Holden and Sun's Brownian-disk
limits for Boltzmann polygons and their comparison with simple cores
\cite{albenque2020}. Gwynne, Holden and Sun prove joint convergence of
the graph metric, vertex measure, percolation exploration and its
two-dimensional encoding walk \cite{gwynne2021b}. Keeping these objects
jointly allows Section~\ref{sec:10-native-metric} to compare graph
distances and circle-packing charts on the same finite maps.

\subsection{Proof strategy and organization}

After the conventions in Section~\ref{sec:02-notation},
Sections~\ref{sec:03-extremal-length}--\ref{sec:08-main} establish mesh
control. The fan retains one unsplit edge per endpoint class, preserves
old-vertex distances and restricts to the original core packing.
Own-origin moments and locality verify the reference comparison;
annular extremal length and three marks give the mesh theorem.
Section~\ref{sec:09-face-model} supplies exact face laws and center density.

Section~\ref{sec:10-native-metric} constructs joint metric charts using
buffered absolute continuity and one conditional cone kernel. Reflection
aligns the full field and ordered curve. Spatial mass comparison retains
the factor two between exploration time and Brownian area.
Section~\ref{sec:11-sphere-topology} combines complete incident-edge
visits, guarded charts and metric collars with each disk's own law.
Uniform moduli and packing rigidity yield a homeomorphism everywhere.

Sections~\ref{sec:12-local-recovery}--\ref{sec:13-metric-limit} identify
its law. Area-length isometries transport Poisson nuclei and complete
Voronoi transitions; quenched exit laws recover conformal coordinates.
A sampled distance array attaches one fixed LQG marginal, with area
identified by common old-vertex counts. Three marks leave identity or
reflection; finite reflection symmetry identifies the law jointly with
its orientation sign. Distance interpolation and conditional lifting
then couple the full sequence with its prescribed finite marginals.

\subsection{AI use statement}
\label{sec:ai-use}

We developed a reusable AI-agent workflow for mathematical research and
applied it to Le Gall's metric conjecture. Codex-based agents assisted
with locating and cross-checking sources, proposing proof routes,
examining intermediate claims through proof and counterexample searches,
and revising arguments after mathematical review. Shared records of
statements and dependencies supported the development of the word-law
comparison, the packing and metric charts, and the final identification
of the coordinate law. The workflow kept the finite map, its simple
core and its packing in the same argument, so that changes of model,
normalization and conditional law could be checked at each step.

ChatGPT also assisted with organizing the manuscript, expanding proof
details and editing the exposition. A companion conditional Lean
formalization derives the final coupling theorem from explicit
literature inputs and geometric hypotheses, including mesh control,
orbit coupling and a weak Cauchy--Riemann atlas, with a counting input
for the unrooted models. We selected the problem, designed and supervised
the workflow, checked the mathematical arguments, and take responsibility
for the results and this disclosure.

\section{Problem setting and conventions}\label{sec:02-notation}

\subsection{Maps, packings and extremal length}

\begin{setup}\label{setup:standing}
All maps carry an orientation and their given topological embedding.
A rooted sphere triangulation has a distinguished oriented edge.
Simple maps have no loops or parallel edges. A loopless triangulation
may have parallel edges; their individual occurrences are distinguished,
and every face has three distinct corners. A face subcomplex contains its
closed faces and their edges and vertices. A disk subcomplex has a simple
boundary cycle and is homeomorphic to a closed disk.
For a loopless triangulation $\Graph$, $\Bary(\Graph)$ is its full flag
barycentric triangulation in the same surface: each individual edge has
its own midpoint and each face its own center; its six flags give six
triangles. Original vertices are called old vertices.

The metric on $\SSph$ is spherical geodesic distance. A proper spherical
disk is a closed round disk of radius strictly between $0$ and $\pi$.
Probabilities include all stated randomness. The integer $n$ denotes the number of core vertices; the decorated
parent has the random size specified in Construction~\ref{constr:parent}.
All limits in $n$ are taken under this joint finite-map law.
\end{setup}

\begin{definition}\label{def:vel}
For a finite graph, a nonnegative vertex weight $m$, and a finite walk
$\alpha$, define
\[
 \ell_m(\alpha)=\sum_{u\in V(\alpha)}m(u),\qquad
 \VEL_{\Graph}(\mathcal A)=
 \sup_{\substack{m\geq0\\\sum m^2>0}}
 \frac{\bigl(\inf_{\alpha\in\mathcal A}\ell_m(\alpha)\bigr)^2}{\sum_u m(u)^2}.
\]
Each visited vertex is counted once. For distinct vertex points
$z=(z_1,z_2,z_3)$ of an embedded sphere graph and
$v\notin\{z_i,z_j\}$, let $\Fam_{\Graph}(v;i,j)$ consist of all paths
from $v$ to either puncture, and all closed walks based at $v$ avoiding
these punctures and representing either generator of
$\pi_1(\SSph\setminus\{z_i,z_j\})$. The third mark is allowed. Put
\[
 \Qcrit(\Graph;z)=
 \min_v\max_{\substack{i<j\\v\notin\{z_i,z_j\}}}
 \VEL_{\Graph}(\Fam_{\Graph}(v;i,j)).
\]
\end{definition}

We use Gromov--Hausdorff--Prokhorov (GHP) convergence for compact
metric-measure spaces. Its decorated version, GHPU convergence, also
retains the specified parametrized curves. In a common metric-space
realization these give Hausdorff convergence of the spaces, Prokhorov
convergence of their measures, and uniform convergence of the curves on
the time intervals under consideration. We use such realizations when
comparing vertices, curve visits and disk inclusions.

\subsection{Walk normalization and quantum surfaces}

\begin{notation}\label{not:walk-units}
The original letters are $a=(1,0)$, $b=(0,1)$, $c=(-1,-1)$,
each with reference probability $1/3$, and
\[
 \Cov=\begin{pmatrix}2/3&1/3\\1/3&2/3\end{pmatrix}.
\]
Throughout $\gam=\sqrt{8/3}$, the space-filling SLE parameter is $6$,
and $\Qfield=2/\gam+\gam/2$. A Brownian boundary process called $B$
has covariance $\Cov$ per unit time. In Holden's coordinates
$B=(2/\sqrt3)Z$ and its step vectors are
$(\sqrt3/2)a,(\sqrt3/2)b,(\sqrt3/2)c$.
Original $a,b$ letters label ordinary faces; $c$ is internalization.
\end{notation}

Here SLE denotes Schramm--Loewner evolution, GFF the Gaussian free field,
and GMC Gaussian multiplicative chaos. The exploration clock is the clock
attached to the original discrete letters. Its conversion to the
quantum-area clock, together with the graph-distance and vertex-measure
constants, is computed in Section~\ref{sec:10-native-metric}.

\begin{definition}\label{def:intrinsic-surface}
An intrinsic curve-decorated $\gam$-quantum surface records its open
components, field, quantum-area measure, curve and all time labels, up to
componentwise conformal changes
$h\mapsto h\circ f+\Qfield\log|f'|$. Components and identifications
are retained even if a temporal range is beaded. Time is quantum-area
time. An intrinsic observable is measurable for this quotient data.
A common conditional kernel is one regular conditional law from the
specified joint Brownian/walk/auxiliary law, with all charts sampled
from the same output.
\end{definition}

\subsection{Packing charts}

\begin{definition}\label{def:chart}
A packing chart consists of a disk face subcomplex $H$, a nonempty set
$A$ of interior old vertices, and an oriented Euclidean circle embedding
of $H$. Its disks have positive radii and disjoint interiors; tangencies
realize its edges and additional boundary-to-boundary tangencies are
allowed. Its straight center-edge drawing realizes the given disk
complex. Its carrier $\car(H)$ is the union of its closed center
triangles. Define
\[
 \epsmesh(H)=\max_u\diam(D_u),\quad
 r(H,A)=\min_{v\in A}\dist(o(v),\partial\car(H)),\quad
 k(H,A)=\left\lfloor\log_2\frac{r(H,A)}{4\epsmesh(H)}\right\rfloor.
\]
Each chart has its own Euclidean coordinate system. A canonical
unit-disk chart has boundary disks internally tangent to the unit
circle and two specified interior old vertices fixing center and phase.
\end{definition}

A finite chart search examines a finite word window and finitely many
auxiliary marks. We call its output admissible when the specified
combinatorial tests ensure that it is a disk subcomplex, with the stated
incident stars, for every compatible completion of the unobserved word.
The larger chart distinguished in Section~\ref{sec:07-native-atlas} is
called the macro chart and is denoted by $\Macro$. All chart counts used
to sample the three vertex marks are formed before those marks are drawn.

\subsection{Face scaling and normalized outputs}

\begin{setup}\label{setup:face-model}
The integer $n$ in Sections~\ref{sec:03-extremal-length}--\ref{sec:08-main}
counts vertices of the simple core. We index the metric theorem by its
even number of faces $f\geq2$, and put $v(f)=f/2+2$.
The map $\FaceMap$ has $f$ faces and $v(f)$ vertices. Its rooted law is
the law of $\Cn$ at $n=v(f)$. We also consider uniform oriented unrooted
classes, modulo orientation-preserving homeomorphisms, and uniform
unoriented unrooted classes, modulo all sphere homeomorphisms.
In the latter case these are equivalently unlabelled simple triangulation
graphs. All laws at $f=2$ use the two-face $K_3$.
For its vertex set $\FaceVertices$ define $\FaceScale=(3/2)^{1/4}f^{-1/4},\qquad \FaceMetric=\FaceScale d_{\rm gr}^{f},\qquad \FaceMeasure=\frac{1}{v(f)}\sum_{u\in\FaceVertices}\delta_u.$ The Brownian sphere has its standard metric and its volume probability
measure. Disk area measures are finite, without normalization to
probability unless explicitly stated. Metric rescaling by $c>0$ is
accompanied by canonical area rescaling by $c^4$.
\end{setup}

\begin{definition}\label{def:normalized-output}
Fix the equatorial points $a_1=(1,0,0),\quad a_2=(-1/2,\sqrt3/2,0),\quad a_3=(-1/2,-\sqrt3/2,0).$ A \emph{normalized output} consists of a map $\FaceMap$, an ordered
conditionally uniform triple of distinct vertices, and a measurable
proper disk packing whose corresponding marked disks contain $a_i$ in
their interiors. Its spherical disk centers are $c_f(u)$.
Centers are always recomputed after a M\"obius normalization of the disks.
Write $\SphDist$ for spherical geodesic distance, $m_f$ for the maximum
disk diameter, and $H_f=\sup_{x\in\SSph}\min_{u\in\FaceVertices}\SphDist(x,c_f(u)).$ Let $\Reflection(x_1,x_2,x_3)=(x_1,x_2,-x_3)$.
A \emph{fairly reflected output} applies either the identity or
$\Reflection$ to all its disks, using a fair bit independent of its
entire previous output. For a function $G$ on $(\SSph\times\SSph)$ put
$\ReflectionAction G(x,y)=G(\Reflection x,\Reflection y)$.
\end{definition}

\begin{definition}\label{def:two-moduli}
For a normalized output set $B_f(s)=\max_{\FaceMetric(u,v)\leq s}\SphDist(c_f(u),c_f(v)),\qquad A_f(t)=\max_{\SphDist(c_f(u),c_f(v))\leq t}\FaceMetric(u,v).$ All maxima run over vertices of the map, including the marked
vertices. Convergence of a modulus means that, for every $\epsilon>0$,
the limit superior in even $f$ of its probability of exceeding
$\epsilon$ tends to zero as its argument decreases to zero.
\end{definition}

\section{Extremal length and local packing charts}\label{sec:03-extremal-length}

We use the vertex-set lengths of Definition~\ref{def:vel} and the packing
charts of Definition~\ref{def:chart}. We first bound spherical disk
diameters by three-puncture extremal length. We then transfer lower bounds
through an embedded subgraph and its barycentric refinement, and obtain
them from annuli in local charts.

\subsection{Spherical packing and the three-point estimate}

\begin{theorem}[Circle packing theorem]\label{thm:packing-existence}
Every finite simple planar graph is the tangency graph of positive-radius
round disks with disjoint interiors. In particular a simple sphere
triangulation has a spherical packing realizing its specified embedding,
up to reflection.
\end{theorem}

We use the finite circle packing theorem in the form
\cite[Theorem~3.5]{nachmias2020}. For a sphere triangulation, the packing
can be viewed on the sphere with the prescribed embedding, allowing a
reflection.

\begin{theorem}\label{thm:spherical-vel}
Let $T$ be a finite simple sphere triangulation with three distinct
marked vertices $z$. For any packing and any interior points of the
marked disks, send these ordered points by a Möbius transformation to
the equatorial triple of mutual distance $2\pi/3$. Then $\max_v\diam_{\SSph}(D_v)\leq4\pi/\sqrt{\Qcrit(T;z)}.$ \end{theorem}

\begin{proof}

\noindent\emph{A separating family of circles.}
Three-transitivity gives the M\"obius normalization, preserving disks,
tangencies and disjoint interiors. Realize marked points $\xi_1,\xi_2,\xi_3$ at $\xi_i$
and other vertices inside their disks. Disjoint spokes through contacts
give the prescribed embedding up to reflection, which preserves the
family containing both generators. Fix a vertex $v$ and a valid pair $i,j$. Let $c_v$ and $r_v$ be the
spherical center and radius of $D_v$. The points $\xi_i,\xi_j$ lie
strictly outside $D_v$. At least one is at distance at most $2\pi/3$
from $c_v$: as unit vectors in $\mathbb R^3$ they satisfy
$|\xi_i+\xi_j|=1$, whereas two larger distances would give
$c_v\cdot(\xi_i+\xi_j)<-1$. Relabel the pair so that $d=d_{\SSph}(\xi_i,c_v)\leq2\pi/3,\qquad d>r_v.$ For $t\in I=(d-r_v,d)$, the circle
$C_t=\{x:d_{\SSph}(\xi_i,x)=t\}$ meets $\intr D_v$. Indeed, its point
on a shortest geodesic from $\xi_i$ to $c_v$ has distance $d-t<r_v$
from $c_v$. Also $0<t<d_{\SSph}(\xi_i,\xi_j)=2\pi/3$, so $C_t$ separates
$\xi_i$ and $\xi_j$. The interval $I$ has length $r_v$.

\noindent\emph{The contact walk.}
Outside finitely many parameters, $C_t$ meets circles transversely and
avoids contacts. Its visited disks $U_t$ form a cyclic walk around $C_t$:
successive distinct disks border a triangular gap and are tangent.
Discard repeats; two circles meet at most twice, so visits are finite.
Containment in one disk would force that disk to be $D_v$, but a loop
in $D_v$ cannot separate the exterior points $\xi_i,\xi_j$. If $U_t$ meets $z_i$ or $z_j$, take the resulting path from $v$ to
that mark using only $U_t$. Otherwise replace visited-disk arcs by
spokes and gap arcs by contact edges. The deformation avoids $\xi_i,\xi_j$.
Starting in $D_v$ gives a walk based at $v$ homotopic to $C_t$,
hence a generator. Thus $\alpha_t\in\Fam_T(v;i,j)$ with $V(\alpha_t)\subseteq U_t$ in both cases. \noindent\emph{Averaging.}
For $m$ set $L(m)=\inf_{\alpha\in\Fam_T(v;i,j)}\ell_m(\alpha)$. The contact walk gives $L(m)\leq\sum_{u\in U_t}m(u)$ for almost every $t\in I$.
A disk of radius $r_u$, namely $D_u$, has distance range to $\xi_i$ at
most $2r_u$ on $D_u$. Integration and Cauchy--Schwarz give
\[
 r_v L(m)\leq2\sum_u m(u)r_u
 \leq2\Bigl(\sum_u m(u)^2\Bigr)^{1/2}
          \Bigl(\sum_u r_u^2\Bigr)^{1/2}.
\]
Cap area at radius $s\in[0,\pi]$ is $4\pi\sin^2(s/2)\geq4s^2/\pi$, so disjointness implies $\sum_u r_u^2\leq\pi^2$.
Take the supremum over $m$ to get $\VEL_T(\Fam_T(v;i,j))\leq\frac{4\pi^2}{r_v^2}.$, for every valid pair,
also when $v$ is marked. Since $\diam_{\SSph}(D_v)\leq2r_v$ and the maximum at $v$
is at least $\Qcrit(T;z)$, we get $\diam_{\SSph}(D_v)\leq4\pi/\sqrt{\Qcrit(T;z)}$ for every $v$.
\end{proof}

\subsection{Transfer to the simple core}

\begin{proposition}\label{prop:pointwise-transfer}
Let $C$ be a simple sphere triangulation embedded as an orientation-preserving subgraph of a finite loopless sphere
triangulation $M$, with no edge subdivisions. Let $z$ be three
distinct vertices of $C$. Then $\Bary(M)$ is simple, and for every
$v\in V(C)$ and valid pair, $\VEL_C(\Fam_C(v;i,j)) \geq\VEL_M(\Fam_M(v;i,j)) \geq\tfrac25\VEL_{\Bary(M)}(\Fam_{\Bary(M)}(v;i,j)).$ \end{proposition}

\begin{proof}

\noindent\emph{Subgraph restriction.}
Every $\Fam_C(v;i,j)$ walk belongs to $\Fam_M(v;i,j)$ with the same vertices and punctured
homotopy class. Restricting a metric from $M$ to $C$ preserves these
lengths and reduces area; the smaller-family infimum cannot decrease.
If restricted area is zero, a $C$ path to a mark has zero length,
so the $M$ infimum is zero. Otherwise the ratio increases. Take suprema. \noindent\emph{Refinement and reduced traces.}
In $\Bary(M)$ give each edge $e$ its own midpoint $x_e$ and face $f$ its
own center $y_f$. The three edge types of $\Bary(M)$ join old vertices,
midpoints and centers. Distinct endpoints and unrepeated face corners
in $M$, together with distinct midpoint and center labels, exclude
loops and parallel flag edges. The six flags per face triangulate
the same sphere in $\Bary(M)$, fixing old vertices. Loop-erase paths in $\Fam_M(v;i,j)$. For a generator, split at repeated vertices;
additivity of winding gives a nonzero-winding simple cycle, including
possible two-edge cycles. Single-edge reversals have zero winding.
The chosen cycle separates the punctures, with winding $+1$ or $-1$;
call it $\Lambda$. Take a shortest trace path $P$ from $v$ to $\Lambda$, stopping
at its first point in $\Lambda$. Follow $P$, traverse $\Lambda$ and return along
$P$. This generator uses a subset of the original vertices and a
distinct-edge graph of degree at most three, as does the loop-erased path.

\noindent\emph{Metric transfer.}
For a metric $m$ on $\Bary(M)$ with area $A_{\mathrm{bar}}$, define $\rho$ by $\rho(u)^2=m(u)^2+\frac12\sum_{e\ni u}m(x_e)^2.$
Each individual midpoint contributes once, so $A_\rho:=\sum_{u\in V(M)}\rho(u)^2 =\sum_{u\in V(M)}m(u)^2+\sum_{e\in E(M)}m(x_e)^2\leq A_{\mathrm{bar}}.$. Reduce $\alpha\in\Fam_M(v;i,j)$ as
above, with vertex set $S$ and distinct-edge graph $J$. Subdivision
gives $\widetilde\alpha\in\Fam_{\Bary(M)}(v;i,j)$ with identical trace and winding. Since $\deg_J(u)\leq3$,
\begin{align*}
 \ell_m(\widetilde\alpha)
 &=\sum_{u\in S}\left(m(u)+\frac12
               \sum_{\substack{e\in E(J)\\e\ni u}}m(x_e)\right)\\
 &\leq\sum_{u\in S}\left(m(u)+\frac{\sqrt3}{2}
                     \Bigl(\sum_{e\ni u}m(x_e)^2\Bigr)^{1/2}\right)\\
 &\leq\sqrt{5/2}\sum_{u\in S}\rho(u)
 \leq\sqrt{5/2}\,\ell_\rho(\alpha).
\end{align*}
Vertices and midpoints count once even along the doubled stem.
Thus the $\Bary(M)$ infimum is at most $\sqrt{5/2}$ times the $M$ infimum.
For $A_\rho>0$,
\[
 \frac{\bigl(\inf_{\Fam_{\Bary(M)}(v;i,j)}\ell_m\bigr)^2}{A_{\mathrm{bar}}}
 \leq\frac52\,
 \frac{\bigl(\inf_{\Fam_M(v;i,j)}\ell_\rho\bigr)^2}{A_\rho}
 \leq\frac52\VEL_M(\Fam_M(v;i,j)).
\]
For $A_\rho=0$ all old and midpoint weights vanish; a subdivided path
has zero $m$ length. Taking the supremum over $m$ proves the claim.
\end{proof}

\subsection{Annular metrics}

\begin{lemma}\label{lem:extremal-length-annular-metric}
Let $G$ be a finite graph, and let $U\subseteq V(G)$ index finitely many
positive-radius Euclidean disks $D_u$ with disjoint interiors and maximum
diameter $e$. Let $p\in\CC$, $R>0$, and an integer $J\geq1$ satisfy
$e\leq R2^{-J}/4$. Let $\mathcal A$ be a nonempty family of finite
walks in $G$ such that, for each $\alpha\in\mathcal A$, the set $\left\{|x-p|:x\in\bigcup_{u\in V(\alpha)\cap U}D_u\right\}$ contains $[R2^{-J},R]$. Then
$\VEL_G(\mathcal A)\geq2J/81$.
\end{lemma}

\begin{proof}

\noindent\emph{One crossing.}
For $1\leq h\leq J$ put $s_h=R2^{-h}$, let $U_h\subseteq U$ index disks meeting $\{s_h\leq|x-p|\leq2s_h\}$, and on $V(G)$ define
\[
 w_h(u)=
 \begin{cases}
 \diam(D_u)/s_h,&u\in U_h,\\
 0,&u\notin U_h.
 \end{cases}
\]
For $\alpha\in\mathcal A$ its visited disks in $U_h$ cover the radial interval $[s_h,2s_h]$.
Each contributes at most its diameter, so $\ell_{w_h}(\alpha)\geq1$ with distinct vertices
counted once. The disks in $U_h$ lie in $B(p,2s_h+e)$; disjoint-area comparison
gives $E_h:=\sum_u w_h(u)^2 \leq4(2+e/s_h)^2\leq81/4.$. Crossing ensures $E_h>0$. \noindent\emph{Combining scales.}
For either parity of $h$, supports of $w_h$ are disjoint: for smaller
radius $s$ the annular gap is at least $2s$, exceeding disk diameter
$e\leq s/4$. Choose parity $P$ with $S_P:=\sum_{h\in P}E_h^{-1} \geq\frac12\sum_{h=1}^J E_h^{-1}\geq\frac{2J}{81}.$ The metric $w=\sum_{h\in P}w_h/E_h$ has area $S_P$
and length at least $S_P$ on $\mathcal A$, hence ratio at least $S_P$.
\end{proof}

\subsection{Local exits and an exterior shield}

\begin{definition}\label{def:extremal-length-exit}
For a disk face subcomplex $H$ and an interior vertex $v$, let
$\mathcal X_H(v)$ be the family of graph paths in $H$ from $v$ to a
boundary vertex. The \emph{exit extremal length} at $v$ is
$\VEL_H(\mathcal X_H(v))$.
\end{definition}

For the next lemma, $C\subset M$ and the three marked vertices in $C$
are as in Proposition~\ref{prop:pointwise-transfer}.

\begin{lemma}\label{lem:local-exit}
Let $H,A$ be a chart in $\Bary(M)$ with
$\epsmesh(H)<r(H,A)/100$. Every $v\in A$ has exit extremal length
at least $2k(H,A)/81$ in $H$. If $\intr H$ contains at most one
of three distinct marks in $C$, then each $v\in A\cap V(C)$ satisfies $\max_{\text{valid }i,j}\VEL_C(\Fam_C(v;i,j)) \geq(4/405)k(H,A).$ \end{lemma}

\begin{proof}

\noindent\emph{Exits and transfer.}
For $v\in A$ write $R=r(H,A)$, $e=\epsmesh(H)$ and $k=k(H,A)$. Boundary centers are at least
$R$ from $o(v)$. Contact segments lie in their endpoint disks, so
distinct disks along an exit cover $[0,R]$ about $o(v)$. By $k$,
$R2^{-k}\geq4e$; also $e<R/100$ gives $k\geq1$. Apply
Lemma~\ref{lem:extremal-length-annular-metric} in $H$ with $p=o(v)$,
$J=k$ to get $\VEL_H(\mathcal X_H(v))\geq2k/81.$
If $\intr H$ contains at most one mark, choose two outside $\intr H$.
This pair is valid for interior $v$, including when $v$ is the
third mark. Interior vertices have complete stars, since any missing
face sector would make them boundary vertices. Thus paths from $v$
to the chosen marks first exit through a boundary vertex of $H$.
Generators must also exit: loops inside $\intr H$ are nullhomotopic. Extend any metric on $H$ by zero to $\Bary(M)$. Every member of the
selected family contains an initial exit segment; erasing loops in that
segment gives an exit path on a subset of its vertices. Its full
vertex-set length is therefore at least the infimal exit length, with
no change in squared area. Hence $\VEL_{\Bary(M)}(\Fam_{\Bary(M)}(v;i,j))\geq2k/81.$ For $v\in V(C)$, Proposition~\ref{prop:pointwise-transfer} at this
same base and pair gives $\VEL_C(\Fam_C(v;i,j))\geq4k/405$.
Taking the maximum over valid pairs proves the conclusion.
\end{proof}

\begin{lemma}\label{lem:external-shield}
Let $H$ be a disk chart in a simple sphere triangulation $G$.
Fix $K\geq1$ and $r=2^{-K-5}$. Suppose
$\epsmesh(H)<2^{-K-4}$, its carrier contains $B(0,3/4)$, and all
boundary centers have modulus greater than $3/4$. Let three distinct
marked vertex centers lie in $B(0,r/2)$. For every $v$ outside
the closed $H$ and every valid pair,
$\VEL_G(\Fam_G(v;i,j))\geq2K/81$.
\end{lemma}

\begin{proof}

\noindent\emph{Entry near the punctures.}
Extend the carrier drawing across its complementary disk to all of
$G$, preserving vertices and embedding. The ball $B(0,r)$ is interior
because $r\leq1/64$ and the carrier contains $B(0,3/4)$. Realize marks at their
centers. From an exterior $v$ and valid pair $i,j$, paths to marks
enter $B(0,r)$; generators do too, since the complementary closed disk
avoids both punctures and contains only nullhomotopic loops. Stop a walk at its first radius-$r$ meeting and start its final
chart portion at the last boundary vertex of $H$. This portion stays
in $H$, since leaving forces another boundary visit. Its initial
modulus exceeds $3/4$ and its final modulus is $r$. Endpoint disks
contain every center segment, so distinct visited disks in $H$ cover
all radial values in $[r,3/4]$. \noindent\emph{The annular metric.}
Put $J=\lceil K\rceil$, $R=1/2$ and $e=\epsmesh(H)$. Then $R2^{-J}=2^{-J-1}>r,\qquad \frac{e}{R2^{-J}}<2^{J-K-3}\leq\frac14.$ The required intervals lie in $[r,3/4]$.
Apply Lemma~\ref{lem:extremal-length-annular-metric} to $G$, disks
$V(H)$ and family $\mathcal A=\Fam_G(v;i,j)$. The preceding distinct-disk crossing verifies
its hypothesis even with retracing, giving $\VEL_G(\Fam_G(v;i,j))\geq2J/81\geq2K/81.$
\end{proof}

\section{The simple-core word law}\label{sec:04-native-law}

In the units of Notation~\ref{not:walk-units}, we identify the decorated
core's word law, prove its excursion limit, and compare centered interior
observations with independent letters at the same random size.

We use the Bernardi--Holden--Sun (BHS) encoding, retaining the core
letters and independent digon slots in a single word.

\subsection{Decorated triangulations and their encodings}

\begin{construction}\label{constr:parent}
Sample $\Cn$ uniformly among rooted simple $n$-vertex spheres.
Excise its designated right root face, use the oriented decomposition
of \cite{albenque2020}, Section7.1, and attach independent critical
type-II Boltzmann digons to all $3n-6$ edges in the prescribed order;
restore the face. Write $\Mn$ for this parent and $\Nn$
for its size. Keep $\Cn$ as the oriented subgraph.
Color the root tail white, root head black, and all other vertices
independently fairly. Let $\Wn$ be the BHS sphere word, of length
$\Ln=3(\Nn-2)$. Independently put its letters in order at the
order statistics of $\Ln$ uniform $[0,1]$ clocks.
\end{construction}

Represent each core edge by one boundary copy of its digon, choosing
the copy incident to the designated face on its three sides. These arcs
preserve all old-vertex cyclic orders and embed the core without subdivision.

\begin{theorem}\label{thm:combinatorial-encoding}
The BHS sphere bijection identifies colored rooted loopless
triangulations with the corresponding nonempty three-step quadrant
excursions. The designated-face
decomposition in Construction~\ref{constr:parent} preserves the
oriented embedding and uses independent critical digon insertions;
one insertion adds a mean $1/3$ vertices.
\end{theorem}

We use the sphere bijection of \cite[Corollary~2.6 and Sections~2,7]{bernardi2023}
and the designated-face decomposition of
\cite[Section~7.1, Lemma~7.2 and (7.3)--(7.4)]{albenque2020}.

\begin{theorem}\label{thm:simple-enumeration}
Let $p\geq3$ and $s\geq0$, and let $t_{s,p}$ count rooted simple
triangulations of a $p$-gon with $s$ inner vertices, rooted at an
oriented boundary edge with the disk on its prescribed side. Then $t_{s,p}=\frac{2(2p-3)!(4s+2p-5)!} {(p-3)!(p-1)!s!(3s+2p-3)!}.$ For fixed $p$, as $s\to\infty$, $t_{s,p}\sim \frac{(2p-3)!}{3\sqrt{6\pi}(p-3)!(p-1)!} (16/9)^{p-2}s^{-5/2}(256/27)^s.$ In particular the number of rooted simple sphere triangulations with
$s+3$ vertices is $2(4s+1)!/((s+1)!(3s+2)!)$.
\end{theorem}

This is the boundary-rooted enumeration in
\cite[Section~4.1, (4.1)--(4.4)]{stufler2022}.

\begin{theorem}\label{thm:cone-walk-inputs}
Let $K\subset\mathbb R^2$ be an open wedge of angle
$\theta\in(0,\pi)$ and let $S_m$ be a walk with iid bounded
increments of mean zero and identity covariance. Set
$p=\pi/\theta$, write
$u(\rho e^{i\varphi})=\rho^p\sin(p\varphi)$ in wedge coordinates,
and put $\tau_x=\inf\{m\geq1:x+S_m\notin K\}$.
Let $K_+$ be the set of starting points from which the killed walk
can reach arbitrarily large radii at an angle bounded away from
both wedge sides with positive probability. Then there is a positive
killed-walk harmonic function $V$ on $K_+$ such that, for each
$x\in K_+$, $\PP(\tau_x>m)\sim\kappa V(x)m^{-p/2},$ and the conditional law of $(x+S_m)/\sqrt m$ given $\tau_x>m$
converges to the probability density proportional to
$u(y)e^{-|y|^2/2}$ on $K$.

For standard Brownian motion killed on leaving $K$, let $p_t^K(x,y)$
be its transition density. For fixed $t>0$, as $x\to0$ in $K$, $p_t^K(x,y)\sim c_K t^{-p-1}u(x)u(y)e^{-|y|^2/(2t)},$ uniformly for $y$ in compact subsets of $K$.
For an increment covariance with coordinate correlation
$\rho_0\in(-1,1)$, whitening the positive quadrant gives angle
$\arccos(-\rho_0)$.
\end{theorem}

These are the bounded-increment wedge specializations of
\cite[Theorems~1,3, Example~2 and Lemma~18, (32)]{denisov2015}.
Both the forward alphabet and its negative satisfy the hypotheses:
their covariance is $\Cov$, whitening gives angle $2\pi/3$, and their
increments are bounded. Translating by $(1,1)$ converts closed-quadrant
lattice survival to open-quadrant survival. From this point either
alphabet can reach arbitrarily distant diagonal points while staying
positive. Thus the cone exponent in both directions is $3/2$.

\subsection{The decomposition into core letters and digons}

\begin{proposition}\label{prop:core-word-slots}
Call a consecutive word factor an excursion if its partial sums,
relative to its first point, stay in the nonnegative quadrant and
its sum is zero. Every nonempty quadrant-return word has a unique
factorization $w=u_1v_1u_2v_2\cdots u_dv_d,$ where each $u_s$ is an excursion word or empty, and
$v=v_1\cdots v_d$ is a nonempty quadrant-return word with no
nonempty excursion factor ending before its last letter.
Under the sphere bijection, $v$ is the word of the designated
right-root-face simple core. Its retained $c$ letters correspond
exactly to core vertices other than the two root endpoints.

Under Construction~\ref{constr:parent}, $d=3(n-2)$, $v$ is uniform
over the colored simple-core words, and conditionally on $v$ the
slots are independent with $\PP(u_s=u)=\tfrac89\,3^{-|u|}$ for every excursion word $u$, including the empty word. The number
of $c$ letters in one slot has mean $1/3$.
\end{proposition}

\begin{proof}

\emph{The protected-letter parser.}
Protect and retain the first increment of a closed quadrant path. After
a retained increment ending at $h$, remove the longest nonnegative
return based there, ending at $j\geq h$; if nonterminal, retain $j+1$
and iterate. The removed returns are slots, and retained positions are
unchanged. An excursion among later retained increments would lift to a
longer admissible return, contradicting the choice of $j$. Conversely, insert excursions after an irreducible retained path.
A return into a later slot forces that slot's base to equal its starting
position: the base is both above the starting point and below the return
point. This would give a forbidden retained excursion. Thus the inserted
slots are precisely the parser's maximal returns, proving uniqueness.
Reversing and negating the input and output places slots before retained
letters and protects the last letter.

\emph{Excursion slots are digons.}
Insert an excursion before an increment in the sewing of
Theorem~\ref{thm:combinatorial-encoding}. Nonnegative relative boundary
lengths force both matches at each $c$ move to belong to the insertion;
only new side edges are used, with unchanged creation-time comparisons.
The two boundary lengths return to zero, leaving a triangulated digon
between the old and new top edges. The first inserted increment makes
the old edge internal, and the next retained increment makes the new
one internal. Later moves never identify internal edges, so these remain
distinct parallel edges. Its interior vertices are exactly the inserted
$c$ letters. Collapsing the digon restores the active boundary, endpoint colors and
remaining face-label order, and commutes with later sewing. Its boundary
edges become internal before the final top-edge deletion, so the
designated right root face remains outside it. This is why the parser
protects the final letter.

Every simple sphere word is therefore irreducible. For the converse,
let $F(z)$ count excursions, including the empty word, by $c$ letters,
and let $i_k$ count irreducible words with $k$ such letters. Parsing gives
$F(z)=1+\sum_{k\geq1}i_k z^k F(z)^{3k}.$
If $s_m$ counts rooted simple $m$-vertex spheres, removing one boundary
edge identifies a nondegenerate digon with a loopless sphere. Its $h$
interior vertices admit $2^h$ colorings for fixed boundary colors, so its
colored series is $F$ by Theorem~\ref{thm:combinatorial-encoding}.
Designated-face decomposition independently gives
$F(z)=1+\sum_{k\geq1}s_{k+2}2^k z^k F(z)^{3k}.$
The series $zF(z)^3$ has a compositional inverse, since its linear
coefficient is one. Hence $i_k=s_{k+2}2^k$; inclusion of simple words
among irreducible words and equality of their finite counts prove the converse. Deleting all slots preserves the designated face and colors and leaves
a simple sphere with disjoint digon interiors. Its prescribed boundary
representatives give the unique designated-face decomposition, hence
the designated core. Sliding a representative across its digon changes
neither core vertices nor rotations. Retained $c$ letters are exactly
the core vertices other than the root endpoints.

\emph{The independent critical law.}
Put $k=n-2$. Write $D(z)$ for the uncolored digon series weighted by
new vertices, including the degenerate digon. The same unique
decomposition, without colors, gives $D(z)=1+\sum_{j\geq1}s_{j+2}z^jD(z)^{3j}.$ Theorem~\ref{thm:simple-enumeration} determines these coefficients.
Its unique formal solution has the parametrization $z=t(1-2t)^2,\qquad D(z)=\frac{1-3t}{(1-2t)^2},\qquad t(0)=0.$ One verifies the substitution by Lagrange inversion: for
$x=t(1-3t)^3/(1-2t)^4$, the coefficient of $x^j$ in
$(1-3t)/(1-2t)^2-1$ is $\frac1j[t^{j-1}] \frac{(1-6t)(1-2t)^{4j-3}}{(1-3t)^{3j}} =\frac{2(4j-3)!}{j!(3j-1)!}=s_{j+2}.$ This proves the displayed formal solution. Its positive critical
point is $t=1/6$, so the critical parameter is $\rho=2/27$ and $D(\rho)=9/8,\qquad \rho D'(\rho)/D(\rho)=1/3.$ The derivative evaluation follows from
$D'(z)=(1-2t)^{-4}$ on the subcritical branch.
For a particular complete colored parent word $w$ with $m$ vertices,
the inverse decomposition and the independent colors give probability $\frac{\rho^{m-n}}{s_nD(\rho)^{3k}}2^{-(m-2)} =\frac{(256/27)^k}{s_n}\,3^{-|w|}.$ The colored digon normalization is
$\sum_u3^{-|u|}=9/8$. Hence, for the unique parsed tuple, this mass is $\frac1{s_n2^k}\prod_{s=1}^{3k}\left(\frac89\,3^{-|u_s|}\right).$ This proves uniformity of $v$ and independence of its slots. Their $c$
counts have the digon new-vertex law and therefore mean $1/3$.
\end{proof}

\subsection{Buffered word comparisons}

\begin{definition}\label{def:native-law-free-words}
A word is \emph{free} if it has no nonempty excursion factor. Let
$\mathcal A_l$ be the free words of length $l$, and let $\mathcal I_l$
be the excursions of length $l$ with no proper nonempty excursion
factor. Put
\[
 \lambda=8/3,\quad \alpha=16/9,\quad
 q_l=\lambda^{-l}|\mathcal I_l|,\quad
 q(s)=\sum_{l\geq1}q_ls^l,\quad
 \kappa=\sum_{l\geq1}(l-1)q_l=7/16.
\]
For $\sigma\in\{+1,-1\}$, let $A_l^\sigma(x,y)$ be
$\lambda^{-l}$ times the number of free paths with alphabet
$\sigma\{a,b,c\}$, from $x$ to $y$ in the nonnegative integer
quadrant. Set $b_l^\sigma(y)=A_l^\sigma(0,y)$ and
$f_l^\sigma=\sum_y b_l^\sigma(y)$. We use the analogous meaning of
free and excursion for the negative alphabet.
\end{definition}

An excursion factor ending at the last letter starts at height zero;
its preceding prefix is then an excursion ending earlier. Thus the
irreducible words of Proposition~\ref{prop:core-word-slots} are exactly
$\mathcal I_l$. The constants are evaluated below.

\begin{lemma}\label{lem:native-law-reference}
Erase all finite excursion intervals from a two-sided independent
uniform word on $\{a,b,c\}$. Almost surely each erased letter lies in
a unique finite maximal interval. The retained indices form a
stationary point process of intensity $1/2$. Conditional on retaining
index zero, its successive intervening words, in both directions,
are independent with law $\nu(u)=\tfrac89\,3^{-|u|},$ and are independent of the entire sequence of retained letters.
Write $\rho_l$ for the law of $l$ successive retained letters under
this conditioning. There are constants $\mathfrak c,C>0$ such that $\mathfrak c\lambda^{-l}\leq\rho_l(v)\leq C\lambda^{-l} \quad(v\in\mathcal A_l),\qquad \rho_l(v)=0\quad(v\notin\mathcal A_l).$ The retained partial-sum paths, divided by $\sqrt l$ on unit time,
converge to Brownian motion of covariance $2\Cov$.
For either alphabet, uniformly in $l,y,h>0$,
\begin{align}
 \lambda^{-l}\#\{v\in\mathcal A_l:\textstyle\sum v=y\}
   &\leq C/(l+1),\label{eq:native-law-eac}\\
 f_l^\sigma&\leq C(l+1)^{-3/4},\qquad
 \sup_y b_l^\sigma(y)\leq C(l+1)^{-7/4},
 \label{eq:native-law-cone-bounds}\\
 \lambda^{-l}\#\{v\text{ free in the quadrant}:\max|S_v|>h\}
   &\leq C(l+1)^{-3/4}e^{-\mathfrak c h^2/l}\quad(l\geq1).
 \label{eq:native-law-prefix-max}
\end{align}
Here $S_v$ is the partial-sum path of $v$. For each
$\delta\in(0,1/2)$, each $d$ divisible by three, and $i+k+j=d$ with
$i,j\geq\delta d$, the middle $k$ letters of a uniform word in
$\mathcal I_d$ have point probabilities at most $C_\delta\rho_k$.
\end{lemma}

\begin{proof}

\emph{Erasure and independent slots.}
The critical digon calculation in the preceding proof, by coefficient
extraction, gives
\begin{equation}\label{eq:native-law-digon-law}
 \PP(A=r)=\frac89\left(\frac4{27}\right)^r
 \frac{\binom{3r}{r}}{(r+1)(2r+1)},\qquad r\geq0.
\end{equation}
For example, Lagrange inversion in
$D(z)=(1-3t)/(1-2t)^2$, $z=t(1-2t)^2$, gives
$[z^r]D(z)=2^r\binom{3r}{r}/((r+1)(2r+1))$.
Stirling's formula gives $\PP(A=r)\sim\frac{2\sqrt3}{9\sqrt\pi}r^{-5/2}.$ Consequently a specified length-$l$ independent word is an excursion
with probability at most $C(l+1)^{-5/2}$. The probability of an
excursion of length at least $H$ crossing a specified cut is at most
$\sum_{l\geq H}(l+1)C(l+1)^{-5/2}\leq CH^{-1/2}$.
Thus all intervals containing a given letter have bounded length
almost surely. Crossing or adjacent excursions merge into an
excursion: in the crossing case their two bases must be equal by
coordinatewise comparison. Maximal intervals are therefore finite,
unique, disjoint, and separated by retained letters. There are retained
letters in both directions, since a tail cannot be tiled by separated
finite intervals.

Root at a retained letter and prescribe finitely many adjacent retained
letters and slots. Inserting or deleting a slot preserves all retained
data: any excursion crossing a retained letter would collapse to one
before insertion; an endpoint inside a slot forces equality of bases
and extends to its boundary, giving the same contradiction. On independent
cylinders insertion multiplies mass by $3^{-|u|}$. Finite-cylinder
approximation and monotone limits of excursion tests extend this identity
to exterior events. Normalization by $9/8$ gives $\nu$; applying it to
arbitrary finite slot sets proves joint independence, also from the
entire retained sequence. Gaps have length $1+3A$ and mean two.
The stationary process is nonempty, hence has positive intensity.
Counting the unique gap covering zero makes intensity times mean gap
equal one, so the intensity is $1/2$.

\emph{A uniform cylinder bound.}
For either independent alphabet let $p_l(x,y)$ be its killed
quadrant transition probabilities. Theorem~\ref{thm:cone-walk-inputs}
and the hypothesis checks following it give survival at most
$C(l+1)^{-3/4}$. Unrestricted endpoint probabilities are at most
$C/(l+1)$, by the multinomial formula and Stirling's bounds. Splitting
a killed path in half gives $\sup_y p_l(0,y)\leq C(l+1)^{-7/4}$.
Reversing paths gives $p_l(x,0)=p_l^{\mathrm{rev}}(0,x)$.
Combining this bound with
$p_l^{\mathrm{rev}}(0,x)\leq4e^{-\mathfrak c|x|_\infty^2/l}$, and splitting
the sum over $l$ at $|x|_\infty^2/(B\log(2+|x|_\infty))$, gives $\sum_{l\geq0}p_l(x,0) \leq C(1+|x|_\infty)^{-3/2} [\log(2+|x|_\infty)]^{3/4}.$ For any fixed past ending at zero, its possible excursion starting
bases form a coordinatewise ordered chain below zero. Such a chain
has at most $2R+1$ distinct lattice points in a square of side $R$.
Force a positive prefix to $(M,M)$ in the future. Summing the last
Green bound over the chain in dyadic shells shows that the probability
of subsequently closing an excursion from any of its bases is at most
$CM^{-1/2}[\log(2+M)]^{3/4}$. Choose $M$ so this is below $1/2$.
The forced prefix has probability at least $3^{-2M}$, for both
alphabets. Thus there is a uniform positive probability of protecting
an arbitrary past against all future closing excursions.

Protect the left side of a free word $v$ by reversal and negation, then
its right side. The conditional retention probability $H(v)$ satisfies
$h_0\leq H(v)\leq1$ for a uniform $h_0>0$. Independence of slots gives
$3^{-l}H(v)=\tfrac12\rho_l(v)(8/9)^{l-1}$, whence
$\rho_l(v)=(16/9)\lambda^{-l}H(v)$.
This proves the cylinder bounds and bounded total critical free-word masses.

\emph{Free endpoint estimates.}
Minimal excursion occurrences cannot overlap. Containment contradicts
minimality; for a crossing pair the two bases are equal, which gives
a proper return in the first occurrence. Inclusion-exclusion over
these disjoint occurrences gives the formal resolvent
\begin{equation}\label{eq:native-law-resolvent}
 \sum_{l\geq0}A_l^\sigma s^l
  =[I+q(s)I-(3/8)s\mathsf T_\sigma]^{-1},
\end{equation}
where $\mathsf T_\sigma$ counts one-step quadrant moves.
Theorem~\ref{thm:simple-enumeration} and
Proposition~\ref{prop:core-word-slots} give, for $r\geq1$, $|\mathcal I_{3r}|= \frac{2^{r+1}(4r-3)!}{r!(3r-1)!},\qquad q_l\asymp l^{-5/2}\quad(3\mid l),\qquad q_l\sim c_*l^{-5/2}\quad(3\mid l).$ All other $q_l$ vanish. Let $E(z)$ count all excursions by letters,
including the empty word. The parser gives $E(z)=1+J(zE(z))$, with
$J(t)=\sum_l|\mathcal I_l|t^l$. The slot mean yields
$E(1/3)=9/8$, $E'(1/3)=27/8$. Differentiating from below gives $q(1)=1/8,\qquad q'(1)=9/16,\qquad \kappa=q'(1)-q(1)=7/16.$ 
For completeness, the Fourier estimate needed for endpoint bounds is
given explicitly. For the positive alphabet set $P(\theta)=e^{i\theta_1}+e^{i\theta_2}+e^{-i(\theta_1+\theta_2)}, \qquad D(s,\theta)=1-(3/8)sP(\theta)+q(s).$ Its reciprocal counts unrestricted free endpoints. Its only zeros
on $|s|=1$ are $(s,\theta)=\bigl(e^{-2\pi it/3},(2\pi t/3,2\pi t/3)\bigr),\qquad t=0,1,2.$ To check this, at a zero let $\zeta_1,\zeta_2,\zeta_3\in[-\pi,\pi]$
be the arguments of the three terms of $sP$. The real equation gives
$\sum(1-\cos\zeta_i)\leq2/3$, so $|\zeta_i|<5/4$ and
$|\zeta_i-\sin\zeta_i|\leq(1-\cos\zeta_i)/2$.
The imaginary equation implies $|\sum\zeta_i|\leq2/3$.
Write $\psi$ for the argument of $s$ modulo $2\pi/3$ in
$[-\pi/3,\pi/3]$. Then $\sum\zeta_i=3\psi$, and $3|\psi|\leq\tfrac83q'(1)|\psi| +\tfrac43q'(1)|\psi|=\tfrac94|\psi|.$ Here we used $|\sin(l\psi)|\leq l|\psi|$ and
$1-\cos(l\psi)\leq l|\psi|$. Thus $\psi=0$, and the real equation
forces all three arguments to vanish. There are no interior zeros
because the absolutely convergent free counting series is $D^{-1}$.

The bound on $q_l$ gives
$q(s)=1/8+(9/16)(s-1)+O(|1-s|^{3/2})$ in the closed unit disk.
Near $(1,0)$ this implies
\begin{equation}\label{eq:native-law-denominator}
 D(s,\theta)=\tfrac9{16}
       (1-s+\theta^{\mathsf T}\Cov\theta)
 +O(|1-s|^{3/2}+|1-s||\theta|^2+|\theta|^3).
\end{equation}
Consequently $|D(re^{i\varphi},\theta)|\geq
\mathfrak c(1-r+|\varphi|+|\theta|^2)$ locally. The same bound holds after
translation to the other two zeros, and $D$ is bounded away from zero
elsewhere. Also $|\partial_\varphi D|\leq C$ and
$|\partial_\varphi^2D|\leq C(1-r)^{-1/2}$.
Extract the coefficient at $r=1-1/l$ and integrate twice by parts
in $\varphi$. The absolute endpoint coefficient is at most $Cl^{-2}\int\bigl(|D|^{-3}+l^{1/2}|D|^{-2}\bigr) \,d\varphi\,d\theta \leq Cl^{-2}\{l+l^{1/2}\log(2l)\}\leq C/l.$ This proves \eqref{eq:native-law-eac}; negation gives the other alphabet. \emph{Cone estimates and the buffered comparison.}
Under the retained-origin conditioning, slots are independent of the
retained word. Its first $l$ letters span at least $l$ independent-word
indices, and a retained cone path, with its slots restored, stays in
the quadrant. The conditioning costs at most a factor two, and the
cylinder bound therefore gives $f_l^\sigma\leq C(l+1)^{-3/4}$.
Splitting in half and applying \eqref{eq:native-law-eac} gives the
supremum bound in \eqref{eq:native-law-cone-bounds}.

An independent bounded-increment path satisfies
$\PP(\max_{j\leq l}|S(j)|>h)\leq Ce^{-\mathfrak c h^2/l}$, by stopping its
coordinate exponential martingales. Combining this with survival
gives $\PP(\text{survival through }l,\max_{j\leq4l}|S(j)|>h) \leq Cl^{-3/4}e^{-\mathfrak c h^2/l}.$ Indeed split $[0,l]$ at $\lfloor l2^{-r}\rfloor$, allocate maximum
thresholds $(1-2^{-1/4})2^{-r/4}h$, and use independence of each block
from survival before it. The resulting sum is bounded by
$Cl^{-3/4}\sum_r2^{3r/4}e^{-\mathfrak c(h^2/l)2^{r/2}}$ when $h^2\geq l$;
otherwise survival alone suffices. The increments after $l$ are
independent of survival. The retained span has mean $2l-1$, and hence
is at most $4l$ with probability at least $1/2$, independently of the
retained letters. This proves \eqref{eq:native-law-prefix-max}. For a prescribed middle free word $v$ of length $k$ and displacement
$\Delta$, disregard all crossing restrictions in its completions to
a minimal excursion. Their critical mass is at most $\lambda^{-k}\sum_x b_i^+(x)b_j^-(x+\Delta) \leq C\lambda^{-k}(i+1)^{-5/4}(j+1)^{-5/4}.$ The last inequality follows from Cauchy--Schwarz and
$\sum_x b_l^\sigma(x)^2\leq C(l+1)^{-5/2}$.
Divide by $q_d\geq\mathfrak c d^{-5/2}$ and use the lower cylinder bound.
This proves the buffered conclusion, including $k=0$.

\emph{The unconditioned retained limit.}
The independent walk obeys its bounded-increment functional central
limit theorem. Conditioning on retention at the origin preserves
this limit: approximate that positive-probability event by events
depending on a fixed finite number of letters. Conditioning those
letters changes only finitely many increments, while the remaining
increments retain their independent law; the approximation error is
uniform for bounded path functionals. The independent mean-two gaps
give uniformly $r_j/l-2j/l\to0$ in probability for $0\leq j\leq l$.
The retained position at each retained index is exactly the original
position there, since every intervening slot has zero displacement.
Sampling the tight independent path at these indices therefore gives
Brownian motion with time multiplied by two, and covariance $2\Cov$.
\end{proof}

\subsection{The conditioned excursion limit}

\begin{lemma}\label{lem:native-law-excursion-limit}
Let $d$ tend to infinity through multiples of three, and let $V$ be
uniform on $\mathcal I_d$. Then $d^{-1/2}S_V(d\,\cdot)$, with
polygonal interpolation, converges in the uniform topology to the
duration-one quadrant Brownian excursion of covariance $2\Cov$.
\end{lemma}

\begin{proof}

\emph{Interior free kernels.}
Let $g_t$ and $k_t$ be the unrestricted and quadrant-killed heat
kernels of covariance-$2\Cov$ Brownian motion. The Fourier calculation
in Lemma~\ref{lem:native-law-reference} gives the stronger local limit
\begin{equation}\label{eq:native-law-free-llt}
 \sup_z\left|l\lambda^{-l}
    \#\{v\in\mathcal A_l:\textstyle\sum v=z\}
 -3\alpha\,\mathbf1_{z_1+z_2\equiv l\ (3)}g_1(z/\sqrt l)
       \right|\longrightarrow0.
\end{equation}
Here are the additional extraction details. If
$a_l(\theta)$ is the critical free endpoint Fourier transform,
\eqref{eq:native-law-denominator} and coefficient extraction at
$1-1/l$ give
$a_l(\xi/\sqrt l)\to\alpha e^{-\xi^{\mathsf T}\Cov\xi}$,
uniformly on compact $\xi$ sets. Set $u=l\varphi$ in
$|\varphi|\leq M/l$; the limiting integrand is
$(16/9)e^{-iu}/(1-iu+\xi^{\mathsf T}\Cov\xi)$ with the coefficient
prefactor tending to $e$. Its integral is
$(16/9)e^{-\xi^{\mathsf T}\Cov\xi}$. One integration by parts
bounds the omitted temporal interval by $C/M$.
The twice integrated estimate also gives
\[
 |a_l(\theta)|\leq Cl^{-2}\sum_{t=0}^2
 \left\{(l^{-1}+|\theta-\theta_t|^2)^{-2}
 +l^{1/2}(l^{-1}+|\theta-\theta_t|^2)^{-1}+l^{1/2}\right\},
 \qquad\theta_t=(2\pi t/3,2\pi t/3).
\]
Outside the three disks of radius $M/\sqrt l$, its integral times $l$
is at most $C/(1+M^2)+Cl^{-1/2}\log(2l)$.
Fourier inversion on the disks proves
\eqref{eq:native-law-free-llt}; their phases sum to three on the
compatible lattice and zero otherwise.

The free endpoint bridge has the corresponding Brownian bridge
limit. To verify its finite-dimensional laws, concatenate free
pieces at a fixed finite set of macroscopic cuts. A forbidden minimal
factor must cross a cut, and at most one can cross each cut.
Inclusion-exclusion for crossing factors of length at most $M$
changes the product-kernel limit by a factor
$(1-\kappa_M)$ at each cut, where
$\kappa_M=\sum_{l\leq M}(l-1)q_l$. Each prescribed factor shifts
durations and positions by at most $O(M)$. The lattice covolume is
three. Thus the factors $\alpha$ from successive kernels cancel the
crossing corrections, since $\alpha(1-\kappa)=1$.
Long crossings have critical endpoint mass at most
\begin{equation}\label{eq:native-law-long-bulk}
 C\sum_{l>M}q_l
    \frac{\min(l-1,n-l+1)}{n-l+1}
 \leq \frac{C}{n\sqrt{M+1}}+Cn^{-3/2}.
\end{equation}
Indeed, after removal, a largest remaining free chunk has endpoint
supremum $C/(n-l+1)$ by \eqref{eq:native-law-eac}; every other chunk
has bounded total critical mass. The numerator counts possible
internal cut marks. Splitting at $l=n/2$ proves the displayed bound.
It is negligible relative to the endpoint mass of order $n^{-1}$
as $n$ and then $M$ tend to infinity.

The bridge is tight as well. A specified free prefix of length at most
$n/2$ has probability at most $C\lambda^{-l}$, by
\eqref{eq:native-law-eac} and \eqref{eq:native-law-free-llt}.
The same holds for a reversed suffix. Their laws have bounded
densities relative to the retained laws of
Lemma~\ref{lem:native-law-reference}, which are tight. The two half
moduli bound the whole modulus, including intervals crossing their
join. This proves the full free bridge limit. If the two scaled endpoints $x,y$ lie strictly inside the quadrant,
conditioning this bridge to stay there is a continuity-set operation.
For each coordinate the bridge minimum has no atom at zero, by the
one-dimensional reflection formula; survival has positive probability
because the line segment between the endpoints lies in the interior.
Consequently, uniformly on compact interior sets and compatible
lattice phases,
\begin{equation}\label{eq:native-law-killed-kernel}
 A_{\lfloor nt\rfloor}^\sigma(x_n,y_n)
 \sim(3\alpha/n)k_t(x_n/\sqrt n,y_n/\sqrt n),
 \qquad t>0.
\end{equation}
For the negative alphabet reverse the path and use symmetry of $k_t$.

\emph{The entrance law from the vertex.}
In addition to \eqref{eq:native-law-cone-bounds}, we need
$f_l^\sigma\geq\mathfrak c(l+1)^{-3/4}$. Choose a multiple $d$ of three in
$[2l,2l+2]$. Splitting a minimal excursion into its two free halves
gives $q_d\leq f_l^\sigma\sup_y b_{d-l}^{-\sigma}(y)$, which proves
this lower bound. Also
\begin{equation}\label{eq:native-law-strip}
 \lim_{\zeta_0\downarrow0}\limsup_{l\to\infty}
 l^{3/4}\sum_{\min(y_1,y_2)\leq\zeta_0\sqrt l}b_l^\sigma(y)=0.
\end{equation}
To prove it, the original span of $l$ retained letters is independent
of those letters and lies in $[(2-\zeta)l,(2+\zeta)l]$ with
probability tending to one. A retained cone path ending in this strip
therefore implies independent-word survival to $(2-\zeta)l$ and a
visit to the strip by $(2+\zeta)l$. At the earlier time either the
coordinate is below $(\zeta_0+h)\sqrt l$ or the subsequent independent
increments have a negative fluctuation larger than $h\sqrt l$.
Theorem~\ref{thm:cone-walk-inputs} bounds the first probability by
$Cl^{-3/4}$ times a meander endpoint strip probability; the second
is at most $Cl^{-3/4}e^{-\mathfrak c h^2/\zeta}$. Send $\zeta_0$ to zero, then
$\zeta$ to zero, then $h$ to zero. The cylinder bound and the factor
two for retained-origin conditioning give
\eqref{eq:native-law-strip}. The Gaussian tail bound in
\eqref{eq:native-law-prefix-max} controls infinity.

We give the time-regularity argument because free words do not have
a discrete Markov property. Put $r_j=\sum_{l\geq j+1}q_l\quad(j\geq1),\qquad U(s)=1-\sum_{j\geq1}r_js^j,\qquad \chi(s)=U(s)^{-1}.$ Then $\sum r_j=\kappa<1$ and the coefficients $\chi_j$ are nonnegative,
have sum $\alpha$, and satisfy $\chi_j\leq C(j+1)^{-3/2}$ for $j\geq1$.
For the last assertion expand $\chi$ as a geometric series: in an
$h$-fold convolution choose a largest index, bound its coefficient
by $Ch^{3/2}(j+1)^{-3/2}$, and sum the others with mass
$\kappa^{h-1}$. The resulting $\sum_h Ch^{5/2}\kappa^{h-1}$ is finite.
Since $1+q(s)-(9/8)s=(1-s)U(s)$, the resolvent gives $(1-s)\sum_l A_l^\sigma s^l =\chi(s)I-(3/8)s\chi(s)\left(\sum_l A_l^\sigma s^l\right) (3I-\mathsf T_\sigma).$ For a smooth test $F$ compactly supported in the open quadrant,
$\|(3I-\mathsf T_\sigma)F(\cdot/\sqrt N)\|_\infty\leq C_F/N$.
Taking coefficients and using the cone mass bound yields $|b_l^\sigma(F(\cdot/\sqrt N))- b_{l-1}^\sigma(F(\cdot/\sqrt N))| \leq C_FN^{-1}(l+1)^{-3/4}.$ Thus along any subsequence the endpoint measures
$N^{3/4}\sum_y b_{\lfloor Nt\rfloor}^\sigma(y)\delta_{y/\sqrt N}$
have a further subsequence converging, for every $t>0$, to a weakly
continuous finite family $\mu_t$. Its masses are positive, bounded
by $Ct^{-3/4}$; its tails are at most
$Ct^{-3/4}e^{-\mathfrak c R^2/t}$ outside radius $R$; and it charges only the
open quadrant by \eqref{eq:native-law-strip}.

Let
$R_{i,j}(y)=\sum_x A_i^\sigma(0,x)A_j^\sigma(x,y)$.
Deleting the unique minimal excursion crossing a cut gives exactly
\begin{equation}\label{eq:native-law-cut-equation}
 b_{i+j}^\sigma(y)=R_{i,j}(y)
  -\sum_{\ell_-=1}^i\sum_{\ell_+=1}^j q_{\ell_-+\ell_+}R_{i-\ell_-,j-\ell_+}(y).
\end{equation}
For all $r_1,r_2,y$, $R_{r_1,r_2}(y)\leq C\min\{(r_1+1)^{-3/4}/(r_2+1),(r_1+1)^{-7/4}\}.$ The two bounds use respectively the endpoint supremum of the second
piece and the column mass of that piece. If $i,j$ are macroscopic,
the terms of \eqref{eq:native-law-cut-equation} with $\ell_-+\ell_+>M$ total
at most
\begin{equation}\label{eq:native-law-long-cone}
 C N^{-7/4}(M+1)^{-1/2}+CN^{-9/4}.
\end{equation}
For $\ell_-+\ell_+\leq\mathfrak c N$ both residual pieces are macroscopic and the first
term follows from $\sum_{l>M}lq_l\leq C(M+1)^{-1/2}$.
For $\ell_-+\ell_+>\mathfrak c N$, bound $q_{\ell_-+\ell_+}\leq CN^{-5/2}$ and sum the preceding
minimum over residual durations $r_1,r_2\leq CN$. Its sum is
$O(N^{1/4})$: split at $r_2=r_1$ and use
$\sum_{p\leq CN}(p+1)^{-3/4}\log((CN+2)/(p+1))=O(N^{1/4})$.

Apply \eqref{eq:native-law-killed-kernel} in the short terms of
\eqref{eq:native-law-cut-equation}. The strip and tail bounds justify
discarding noncompact intermediate positions. The factor is
$\alpha(1-\kappa)=1$. We obtain $\mu_{s+t}=\mu_s k_t,\qquad N^{7/4}b_{\lfloor Nt\rfloor}^\sigma(y_N) \longrightarrow3\frac{d\mu_t}{dy}(y) \quad(y_N/\sqrt N\to y\text{ in the interior}).$ The error \eqref{eq:native-law-long-cone} is already on the required
point-mass scale. Whiten by $(2\Cov)^{-1/2}$ and let $u$ be the positive homogeneous
harmonic function of degree $3/2$ vanishing on the wedge sides.
The Brownian vertex estimate in
Theorem~\ref{thm:cone-walk-inputs} and Brownian scaling give $k_t(x,y)/u(x)\longrightarrow c_0t^{-5/2}u(y)e^{-y^{\mathsf T}(2\Cov)^{-1}y/(2t)}.$ This is uniform in the direction of $x\to0$. For example separation
of variables in the wedge has angular functions
$\sin(3r\varphi/2)$, and radial Bessel series whose first powers
are $|x|^{3r/2}$. The bound
$|\sin(r\vartheta)|\leq r\sin\vartheta$ controls the higher angular
terms after division by the first one. Also $k_tu=u$: stop the
harmonic function before the boundary and a large circle, and let
the circle increase using Gaussian tails and polynomial growth.
Therefore $\int u\,d\mu_t$ is one finite positive constant for all
$t>0$. In $\mu_t=\mu_s k_{t-s}$ let $s\downarrow0$. The Gaussian
tail bound removes points bounded away from zero, including their
$u$ moment. The vertex estimate then gives $\mu_t(dy)=c_1t^{-5/2}u(y) e^{-y^{\mathsf T}(2\Cov)^{-1}y/(2t)}\,dy.$ Its mass is $c_2t^{-3/4}$. The possible scalar $c_2$ cancels in
ratios, so the subsequence criterion proves
\begin{equation}\label{eq:native-law-entrance}
 \frac{f_{\lfloor nt\rfloor}^\sigma}{f_n^\sigma}\to t^{-3/4},
 \qquad
 \frac{n b_n^\sigma(y_n)}{f_n^\sigma}\to3m(y),
\end{equation}
where $m$ is the probability density proportional to
$u(y)e^{-y^{\mathsf T}(2\Cov)^{-1}y/2}$.
Both convergences are locally uniform in interior endpoints and
positive times, with the compatible phase understood.

\emph{A pair of free half-paths.}
Set $e_t(x)=t^{-7/4}m(x/\sqrt t)$.
The entrance identity is $e_s k_t=e_{s+t}$. The constant
$Z=\int e_t(x)e_{1-t}(x)\,dx$ is positive and independent of
$t\in(0,1)$, by the homogeneity of $u$. The Brownian excursion has
finite-dimensional density
\begin{equation}\label{eq:native-law-excursion-density}
 Z^{-1}e_{t_1}(x_1)
   \prod_{r=1}^{h-1}k_{t_{r+1}-t_r}(x_r,x_{r+1})
   e_{1-t_h}(x_h).
\end{equation}
This follows either from the entrance identity or by sending both
endpoints of a killed Brownian bridge to the vertex. A free cone path from zero to an interior endpoint has the analogous
one-ended bridge densities, with first factor $e_{t_1}$ and final
normalization $m(y)$. To see this, repeat the cut inclusion-exclusion
used for the interior bridge, now applying
\eqref{eq:native-law-entrance} to the first piece. The long-crossing
error is \eqref{eq:native-law-long-cone}. With finitely many cuts the
same proof applies: for short crossings the first remaining chunk is
macroscopic; for long ones the exterior prefix has cone mass
$C(p+1)^{-3/4}$ and endpoint supremum $C(p+1)^{-7/4}$, and the
suffix has endpoint supremum $C/(q+1)$ and bounded column mass.
Thus the same minimum and the same summation prove the error.
After division by $f_n^\sigma/n\asymp n^{-7/4}$ it vanishes as
$n$ and then $M$ increase. The resulting density has total mass one
by $e_sk_t=e_{s+t}$, so compact interior tests suffice.

Consider a uniformly chosen pair of free quadrant half-paths from
zero to their join and back to zero, of lengths $i,j$ with
$i+j=d$, $i/d\to t\in(0,1)$. Its total critical mass is
$h_{i,j}=\sum_x b_i^+(x)b_j^-(x)$.
Its join density tends to $Z^{-1}e_t e_{1-t}$ by
\eqref{eq:native-law-entrance}; the strip and Gaussian bounds remove
the other positions. Conditional on the join the halves are
independent. Their one-ended bridge densities therefore give
\eqref{eq:native-law-excursion-density} for the full pair. We next justify tightness and its normalizer by exact counts.
Any such nonempty pair has exactly one minimal excursion crossing
its join. Remove it and move the join to the removal seam; iterate
to the empty pair. Conversely a list of minimal excursions, each
marked at a strictly internal time, reconstructs a unique pair by
insertion in reverse order. Non-overlap of minimal occurrences
proves that both halves stay free at every insertion. The two time
coordinates add. A concrete marked word of length $l$ has critical
weight $\lambda^{-l}$, so the total mass of the generator class is
$\kappa$. The mass of all pairs, including the empty one, is
$(1-\kappa)^{-1}=\alpha$.

For lists with $r$ generators and prescribed total coordinates
$(i,j)$, choose a largest length, at least $d/r$. After the other
concrete marked words are fixed, its length and mark are forced.
The bound $q_{l}\leq Cr^{5/2}q_d$ gives total mass at most
\begin{equation}\label{eq:native-law-list-bound}
 Cr^{7/2}\kappa^{r-1}q_d.
\end{equation}
If the total length of the other words is constrained to exceed $M$,
the same bound gains the probability that $r-1$ independent lengths
with distribution $(l-1)q_l/\kappa$ have sum greater than $M$.
For each fixed residual list of total length $L$, its contribution
divided by $q_d$ tends to its product critical weight, since
$q_{d-L}/q_d\to1$. Summing first over bounded residual lists, and
then using \eqref{eq:native-law-list-bound}, proves $h_{i,j}/q_d\to\sum_{r\geq1}r\kappa^{r-1} =(1-\kappa)^{-2}=256/81.$ It also shows that the residual length after removing a largest
generator is tight. Given that residual list, the largest word is
uniform in $\mathcal I_{d-L}$. Deleting the $L$ residual letters
changes the unit-time normalized paths by at most
$C(L+1)/\sqrt d$ on $L<d/2$.

The minimal excursion paths themselves are tight, without using an
identification of their limits. Completing a prefix of length
$k\leq2d/3$ by a reverse free suffix and using
\eqref{eq:native-law-prefix-max} gives
\begin{equation}\label{eq:native-law-endpoints}
 \PP\bigl(\max_{r\leq k}|S_V(r)|>h\bigr)
 +\PP\bigl(\max_{r\geq d-k}|S_V(r)|>h\bigr)
 \leq C(d/k)^{3/4}e^{-\mathfrak c h^2/k}.
\end{equation}
The denominator is $q_d\asymp d^{-5/2}$ and the suffix supremum
is $C(d-k+1)^{-7/4}$. The reversed alphabet proves the second term.
Buffered interior segments are dominated by retained laws from
Lemma~\ref{lem:native-law-reference}, so their centered moduli are
tight. Taking $k=\lceil\delta d\rceil$ and $h=\varepsilon\sqrt d$
in \eqref{eq:native-law-endpoints} controls both endpoint moduli by
$C\delta^{-3/4}e^{-\mathfrak c\varepsilon^2/\delta}$.
Together these prove tightness on the whole time interval. They
also prove tightness of the pair paths by the largest-generator
comparison. Its already identified finite-dimensional laws thus
give the Brownian excursion limit for the pair.

\emph{Recovery at fixed length.}
Let $\mathcal H$ be the class of pairs just counted, including the
empty pair, $\mathcal U$ its nonempty part, and $\mathcal K$ the
class of internally marked minimal excursions. The list bijection
says $\mathcal H=\sum_{r\geq0}\mathcal K^r$, where multiplication
inserts a marked pair at a join. It follows coefficientwise that $\mathcal K=\mathcal U-\mathcal U^2+\mathcal U^3-\cdots.$ A list of $r$ minimal generators occurs in $\mathcal U^s$ in
$\binom{r-1}{s-1}$ ways; its alternating multiplicity is one for
$r=1$ and zero otherwise. This verifies the identity on concrete
marked words.
The total mass of $\mathcal U$ is $\beta=\alpha-1=7/9<1$.
The preceding list bound gives
$h_{\ell_-,\ell_+}\leq Cq_{\ell_-+\ell_+}$ for all
$\ell_-,\ell_+\geq1$. Applying the largest-factor argument to $s$ nonempty
pairs therefore bounds the mass at $(i,j)$ of $\mathcal U^s$ by
$Cs^{7/2}\beta^{s-1}q_d$. The version with residual length greater
than $M$ has the corresponding tail probability, as before.

For fixed residual pairs, the largest pair has macroscopic time
coordinates and converges to the Brownian excursion already proved.
Inserting the fixed residual letters changes its normalized path by
$O((L+1)/\sqrt d)$. Thus for every bounded Lipschitz path functional
$F$, its critically weighted integral over $\mathcal U^s$ at
$(i,j)$, divided by $q_d$, tends to $(256/81)s\beta^{s-1}\EE[F(Y)],$ where $Y$ is that Brownian excursion. The summable bound permits
termwise summation of the signed identity. Its scalar multiplier is $(256/81)\sum_{s\geq1}(-1)^{s-1}s\beta^{s-1} =\frac{256/81}{(1+\beta)^2}=1.$ At a prescribed internal cut, $\mathcal K$ has exactly one marked
copy of each word in $\mathcal I_d$, and total mass $q_d$.
Its normalized integral is therefore the desired fixed-length
expectation. This proves the asserted uniform-topology convergence.
\end{proof}

For a clocked word, write $Z(t)$ for the sum of letters with clock at
most $t$. Its \emph{centered marked path} on $[\epsilon,1-\epsilon]$
records $(Z(\epsilon+t)-Z(\epsilon))_{0\leq t\leq1-2\epsilon}$,
including its jump times and increments. It does not record the absolute
height at $\epsilon$ or either exterior word.

\subsection{The finite simple-core law}

\begin{theorem}\label{thm:finite-law}
Under Construction~\ref{constr:parent}, $\Nn/n\to2$ and $\Ln/n\to6$
in probability. The parent partial-sum path, scaled by $\Ln^{-1/2}$
and run on the independent clocks, converges uniformly in
distribution to a duration-one quadrant Brownian excursion of
covariance $\Cov$. The undecorated core word, divided by the square
root of its own length and run over unit time, instead has covariance $2\Cov$.

Fix $\epsilon\in(0,1/2)$. Let $P_n^\epsilon$ be the law of $\Nn$
and the centered marked parent path on $[\epsilon,1-\epsilon]$.
Let $R_n^\epsilon$ retain the same marginal of $\Nn$, use
$3(\Nn-2)$ independent uniform three-step letters and independent
uniform clocks, and retain the same observation. Then
$P_n^\epsilon\ll R_n^\epsilon$. For every $\eta>0$ there are
$C_{\eta,\epsilon}<\infty$ and deterministic $u_n\to0$ such that
every observation event satisfies $P_n^\epsilon(A)\leq\eta+u_n+C_{\eta,\epsilon}R_n^\epsilon(A).$ The inequality survives any identical observation-only kernel.
\end{theorem}

\begin{proof}

\emph{Sizes and the global excursion limit.}
Put $d=3(n-2)$, and use the slots in
Proposition~\ref{prop:core-word-slots}. Let $A_s$ be the number of $c$
letters in $u_s$, set $B_s=1+3A_s$, and put
$T_j=\sum_{s\leq j}B_s$, $T_0=0$. Then $\Nn=n+\sum_{s=1}^d A_s,\qquad \Ln=T_d, \qquad \EE A_s=1/3,\quad\EE B_s=2.$ The weak law gives $\Nn/n\to2$ and $\Ln/n\to6$. Its maximal version
also gives
\begin{equation}\label{eq:native-law-ranks}
 \max_{0\leq j\leq d}|T_j-2j|/d\longrightarrow0
 \quad\text{in probability}.
\end{equation}
To justify this with only a first moment, truncate the gaps at a fixed
bound, apply the second-moment maximal inequality to their centered
partial sums, and bound the discarded total divided by $d$ using
its expectation. Send $d$ to infinity and then the truncation bound
to infinity. The maximum height inside all slots is $o_{\PP}(\sqrt d)$.
Indeed, with $H$ the maximum norm of a slot partial sum, $\PP(H>h)\leq CdK^{-3/2}+CdK e^{-\mathfrak c h^2/K}.$ The first term bounds the chance that any $A_s>K$ by
\eqref{eq:native-law-digon-law}. For the second, a slot with $3r$
letters has mass $8/9$ times the independent mass of that word, so
sum the independent maximum estimate over $r\leq K$ and over slots.
Take $K=\lfloor d^{5/6}\rfloor$ and $h=\varepsilon\sqrt d$.

At the retained indices $T_j$ the parent and core positions agree
exactly. The increasing piecewise linear time change sending $j/d$
to $T_j/\Ln$ tends uniformly to the identity by
\eqref{eq:native-law-ranks}. Between two such indices the parent
differs from the corresponding interpolated core segment by at most
$H+\sqrt2$. Thus the parent path, divided by $\sqrt{\Ln}$, after this
time change differs uniformly from $\sqrt{d/\Ln}$ times the normalized
core path by $o_{\PP}(1)$. Lemma~\ref{lem:native-law-excursion-limit}
and $\Ln/d\to2$ show that its limit has covariance $\Cov$. The independent order statistics $t_1<\cdots<t_{\Ln}$ satisfy
$\max_i|t_i-i/\Ln|\to0$ in probability. A finite grid, the variance
bound $1/(4\Ln)$ for empirical counts at its points, and monotonicity
prove this uniformly for every $\Ln\geq d$. This gives a second
time change tending uniformly to the identity. The final clocked
segment and the right-continuous version differ from their
interpolations by at most $\sqrt2/\sqrt{\Ln}$. Tightness of the
continuous limiting paths removes both time changes. This proves
the two asserted excursion limits under the law.
In particular the retained clocks obey
\begin{equation}\label{eq:native-law-retained-clocks}
 \max_{1\leq j\leq d}|t_{T_j}-j/d|\longrightarrow0
 \quad\text{in probability}.
\end{equation}

\emph{A size band with a lower point-mass bound.}
The renewal comparison needs a lower bound for the mass
$\pi_n(m)=\PP(\Nn=m)$ on a set of high probability.
We supply its Fourier proof. Let $\varphi(t)=\EE e^{itA_1}$.
The mass asymptotic following
\eqref{eq:native-law-digon-law}, by a dominated Riemann sum, gives $\log\bigl(e^{-it/3}\varphi(t)\bigr) =\frac{8\sqrt3}{27}(-it)^{3/2}+o(|t|^{3/2}).$ Here $(-it)^{3/2}=|t|^{3/2}e^{-3\pi i\operatorname{sgn}(t)/4}$.
To evaluate the coefficient, subtract $1+itA_1$ inside the defining
sum and scale its index by $|t|$. The integral is
$\Gamma(-3/2)(-it)^{3/2}$ times
$2\sqrt3/(9\sqrt\pi)$, and
$\Gamma(-3/2)=4\sqrt\pi/3$. Its integrand is dominated at zero by
$Cx^{-1/2}$ and at infinity by $C(x^{-5/2}+x^{-3/2})$.
Thus $|\varphi(t)|\leq e^{-\mathfrak c|t|^{3/2}}$ near zero. Since both zero
and one have positive mass, it is bounded strictly below one away
from zero in $[-\pi,\pi]$. For any integer $j\to\infty$, Fourier inversion and the substitution
$t\mapsto t/j^{2/3}$ now give
\begin{equation}\label{eq:native-law-size-llt}
 \sup_{r\in\mathbb Z}\left|
 j^{2/3}\PP\left(\sum_{s=1}^j A_s=r\right)
 -g\left(\frac{r-j/3}{j^{2/3}}\right)\right|\longrightarrow0,
 \qquad
 \sup_r\PP\left(\sum_{s=1}^j A_s=r\right)\leq Cj^{-2/3}.
\end{equation}
The bounded continuous probability density $g$ has Fourier transform
$\exp((8\sqrt3/27)(-it)^{3/2})$.
The integrands converge in $L^1$: the central part is dominated by
$e^{-\mathfrak c|t|^{3/2}}$, and the remaining integral is bounded by
$Cj^{2/3}b^j$, $b<1$. The characteristic-function limit also proves
weak convergence to $g(x)\,dx$; its integrable Fourier transform
gives this density by inversion.

Taking $j=d$, we obtain for every $\eta>0$ a size-only set $I_n$
with
\begin{equation}\label{eq:native-law-size-band}
 \pi_n(I_n)\geq1-\eta-o(1),\qquad
 \pi_n(m)\geq c_\eta d^{-2/3}\quad(m\in I_n).
\end{equation}
For precision, restrict
$x=(m-(2n-2))/d^{2/3}$ to $[-R,R]$ and $g(x)\geq\delta$.
The weak limit controls the outside tail. On the remaining excluded
lattice points the uniform local limit bounds their total mass by
$2R\delta+o(1)$. Choose $R$ and then $\delta$ to make these two
errors less than $\eta$. The lower density bound is used on this chosen band. \emph{The marked renewal comparison.}
Fix $\delta_0=\epsilon/2$. In the reference, extend the independent finite
word to an independent two-sided word, solely to define its erasure.
Its size still has law $\pi_n$, and its original finite word and
clocks have the law required for $R_n^\epsilon$.
Under both experiments, consider auxiliary data consisting of $m$,
all unlettered clocks, the retained mask in $[\delta_0,1-\delta_0]$, and the full
slot words between consecutive retained indices in this window.
Write $\mu_n,\nu_n$ for the finite-map and reference laws of these data.
Retained letters and the two crossing slot words are not included.

We prove that their density is bounded on sets of high probability, keeping the crossing-gap constraints in the calculation.
Let $p(\ell)=\PP(B_1=\ell)$ and
$p_j(s)=\PP(T_j=s)$, with $p_0(0)=1$.
By \eqref{eq:native-law-size-llt}, $\sup_s p_j(s)\leq Cj^{-2/3}\quad(j\geq1),\qquad \sum_{j\geq0}p_j(s)\leq1.$ The second inequality holds because the positive-gap partial sums
are strictly increasing. Given $m$, put $L=3(m-2)$.
The gaps are $d$ independent gaps conditioned on $T_d=L$,
whose probability is exactly $p_d(L)=\pi_n(m)$. Fix the clock vector and let $[l,r]$ be its index interval for
$[\delta_0,1-\delta_0]$. Suppose $1\leq l\leq r<L$, and prescribe its nonempty
retained mask $x_1<\cdots<x_k$. Set $t_-=\PP(B_1\geq x_1-l+1),\quad t_+=\PP(B_1>r-x_k),\quad \omega=\prod_{s=1}^{k-1}p(x_{s+1}-x_s).$ By Lemma~\ref{lem:native-law-reference}, the reference mask mass is
$\tfrac12t_-t_+\omega$. For the mask define $a_j=\sum_{s=0}^{l-1}p_{j-1}(s)p(x_1-s),\qquad b_h'=\sum_{t>r-x_k}p(t)p_{h-1}(L-x_k-t),\qquad j,h\geq1.$ Its mass conditional on $T_d=L$ is exactly $\frac{\omega}{p_d(L)}\sum_{j+h=d-k+1}a_j b_h'.$ The index relation counts $j$ gaps to $x_1$, $k-1$ internal gaps,
and $h$ gaps from $x_k$ to the retained endpoint $L$.

The renewal mass and supremum bounds give
\[
 \sum_j a_j\leq t_-,\quad \sum_h b_h'\leq t_+,
 \quad a_j\leq C(j-1)^{-2/3}t_-\ (j\geq2),\quad
 b_h'\leq C(h-1)^{-2/3}t_+\ (h\geq2).
\]
If $d-k\geq\mathfrak c d$, at least one index in every summand is at least
$(\mathfrak c d+1)/2$. Bound that factor by its supremum and sum the other.
It follows that the mask likelihood is at most
\begin{equation}\label{eq:native-law-mask-likelihood}
 \frac{2C_{\mathfrak c} d^{-2/3}}{\pi_n(m)}.
\end{equation}
Conditional on the mask, the displayed full slot words have the
same kernel under the two laws: for a gap $\ell$ its word has law
$\nu$ conditioned on length $\ell-1$, independently of the other
displayed gaps. Conditioning the total length affects only
gap lengths. Thus \eqref{eq:native-law-mask-likelihood} holds for
the entire auxiliary observation.

By \eqref{eq:native-law-retained-clocks}, the number $k$ of retained
clocks in $[\delta_0,1-\delta_0]$ satisfies $k/d\to1-2\delta_0$. In particular the mask
is nonempty and $d-k\geq\delta_0 d$ with probability tending to one.
Also $r<L$ with probability tending to one, since its failure
probability is at most $(1-\delta_0)^L\leq e^{-\delta_0 d}$.
Combining these observable events with $m\in I_n$, and using
\eqref{eq:native-law-size-band}, gives observable sets $G_n$ such that
\begin{equation}\label{eq:native-law-base-domination}
 \mu_n(G_n^c)\leq\eta+o(1),\qquad
 \mathbf1_{G_n}\,d\mu_n\leq C_{\eta,\delta_0}\,d\nu_n.
\end{equation}
Reference masks with empty interiors or endpoint indices still have
positive mass whenever a mask does: the stationary gap law
has unbounded support and all internal gaps have positive
reference mass. This also establishes absolute continuity for these
auxiliary data, including exceptional clock configurations.

\emph{Restoring retained letters and projecting to the smaller window.}
Enlarge the auxiliary data by their $k$ retained letters. Conditional
on the reference base data, their joint law is $\rho_k$. To see
this, condition first on retention at $x_1$. The requirement that
$x_1$ is the first retained point of $[l,r]$, all internal gap
constraints and marks, and the requirement that no further retained
point occurs before $r$ depend only on the slot field, which is
independent of the entire retained sequence. The independent size
and clocks do not change this law. Under the law, if $J$ is the core-letter index of $x_1$,
the conditional retained law is a mixture of
$(v_J,\ldots,v_{J+k-1})$ from the uniform word of length $d$.
All base data and $J$ depend only on slots and clocks, independently
of that core word. Restrict this mixture to the latent event $J-1\geq\delta_0 d/2,\qquad d-(J+k-1)\geq\delta_0 d/2.$ Lemma~\ref{lem:native-law-reference} bounds its unnormalized kernel
by $C_{\delta_0}\rho_k$. There is no division by the conditional probability
of this event. By \eqref{eq:native-law-retained-clocks} it has
 probability tending to one.

The same clock estimate shows, with probability tending to one,
that there is a retained clock in $(\delta_0,\epsilon)$ and one in
$(1-\epsilon,1-\delta_0)$. On this observable bracketing event, the enlarged
data recover every letter and its original clock in
$(\epsilon,1-\epsilon]$: between the brackets each letter is either
a displayed retained letter or lies in a full displayed slot.
In particular slots crossing the smaller window endpoints are
recovered in full. Summing these recovered increments gives exactly
the centered observation in the theorem. This is one deterministic
reconstruction under both laws; neither absolute starting height nor
the two crossing gaps of the larger window is needed. Apply \eqref{eq:native-law-base-domination} and the buffered retained
kernel bound to an event $A$ of the reconstructed observation.
Their excluded probabilities are $\eta+o(1)$; the reference
reconstruction on the bracketing event is the specified finite
independent observation. Therefore $P_n^\epsilon(A)\leq\eta+u_n+ C_{\delta_0}C_{\eta,\delta_0}R_n^\epsilon(A),\qquad u_n\longrightarrow0,$ with nonnegative deterministic $u_n$ chosen to bound the vanishing
errors. Enlarging $u_n$ at finitely many indices covers every $n$.

Finally $P_n^\epsilon\ll R_n^\epsilon$ for every $n$ directly:
condition on $m$ and all clocks, which have the same marginal laws.
Each possible finite observed letter sequence has strictly positive
reference probability. Integrating this conditional support
inclusion proves the assertion. If a common observation-only kernel
is applied, its output-event probabilities are functions taking
values in $[0,1]$. Integrating the preceding event inequality over
their level sets preserves the same constants and additive error.
This proves the kernel assertion.
\end{proof}

\section{Spatial packing comparison for the three-step reference}
\label{sec:05-spatial-reference}

We use Notation~\ref{not:walk-units}, sampling spatial and temporal
dyadic systems independently. After recording the source inputs, we
verify the joint invariance, mesh and refinement estimates for the
three-step reference.

We distinguish spatial dyadic squares from time-dyadic intervals. The spatial convention is that of \cite[Section~2.1]{gwynne2022} and \cite[Appendix~A]{gwynne2021}.

\subsection{Dyadic geometry and quantum fields}

\begin{setup}\label{setup:src05-spatial-dyadic}
A spatial uniform dyadic system $\mathcal D$ is sampled as follows.
Choose $s$ uniformly in $[0,1]$, then $w$ uniformly in $[0,2^s]^2$,
put $S_0=[0,2^s]^2-w$, and successively choose each $S_k$, $k\geq1$,
uniformly among the four dyadic parents of $S_{k-1}$.
The system consists of all dyadic descendants of these squares.
Its origin-containing squares are indexed in increasing side length;
$|S|$ denotes side length, so $\area(S)=|S|^2$.
All independence from a field or cell configuration is specified separately.
\end{setup}

We use the mesh assertion extracted from \cite[Lemma~2.9 and its proof]{gwynne2022}.

\begin{lemma}[Dyadic-square cell mesh]\label{lem:src05-dyadic-cell-mesh}
Let $\mathcal H$ be a random locally finite covering of $\CC$ by compact
connected sets with nonempty interiors and pairwise zero-area intersections.
Let $\sim$ be a symmetric adjacency relation with distinct adjacent cells
intersecting, and let $\mathfrak c(H,H')>0$ be symmetric conductances.
For a cell $H$, define $\pi(H)=\sum_{H'\sim H}\mathfrak c(H,H'),\qquad \pi^*(H)=\sum_{H'\sim H}\mathfrak c(H,H')^{-1}.$ Assume translation invariance modulo positive scaling in the following
spatial-average sense: there are random origin-containing squares or disks
$U_j$ exhausting $\CC$ such that, conditionally on $(\mathcal H,U_j)$,
a Lebesgue-uniform $z_j\in U_j$ admits a positive random $C_j$ for which
$C_j(\mathcal H-z_j)$ converges in law to $\mathcal H$ in the local
cell-configuration topology, with adjacency and conductances retained.
Assume also that every Borel event invariant under
$\mathcal H\mapsto C(\mathcal H-z)$, $C>0$, $z\in\CC$, has probability
zero or one. Assume every cell has at least one neighbor.
Let $H_0$ be an origin-containing cell, and assume $\EE\!\left[\frac{\diam(H_0)^2}{\area(H_0)}\pi(H_0)\right]<\infty, \qquad \EE\!\left[\frac{\diam(H_0)^2}{\area(H_0)}\pi^*(H_0)\right]<\infty.$ Sample $\mathcal D$ as in Setup~\ref{setup:src05-spatial-dyadic},
independently of $\mathcal H$, and let $S_k$ be its origin-containing
squares. Then, almost surely, for every $\epsilon\in(0,1)$ and all
sufficiently large integers $k$, $\diam(H)\leq\epsilon |S_k| \quad\text{for every }H\in\mathcal H\text{ with }H\cap S_k\ne\varnothing.$ \end{lemma}

The field-only rerooting and tail inputs are \cite[Lemmas~A.3--A.4]{gwynne2021}.

\begin{lemma}[Zero-cone tail and square rerooting]
\label{lem:src05-zero-cone-reroot-tail}
Let $\beta\in(0,2)$, put $q_\beta=2/\beta+\beta/2$, and let $h$ be
the circle-average embedding of a $0$-quantum cone for $\beta$-LQG.
Write $\mu_h$ for its $\beta$-LQG area measure.
Let $\mathcal D$ be an independent spatial uniform dyadic system and,
for each real $m>0$, let $\widehat S_m$ be its largest origin-containing
square with $\mu_h(\widehat S_m)\leq m$.
Conditionally on $(h,\mathcal D)$, sample $z_m$ from normalized Lebesgue
measure on $\widehat S_m$. Then the following hold:
\begin{enumerate}
\item The exterior field tail
$\bigcap_{r>0}\sigma(h|_{\CC\setminus B(0,r)})$ is trivial.
\item The marked quantum surfaces $(\CC,h,z_m,\infty)$ and
$(\CC,h,0,\infty)$ agree in law. Equivalently, there is a positive
random $C_m$ such that $h(C_m\,\cdot+z_m)+q_\beta\log C_m\overset{d}=h.$ \end{enumerate}
\end{lemma}

We retain the translation convention in the displayed averaging assertion of \cite[Lemma~A.5]{gwynne2021}.

\begin{lemma}[Field averaging limit]\label{lem:src05-cone-average}
Let $\beta,q_\beta,h,\mathcal D,\widehat S_m$ have the laws in
Lemma~\ref{lem:src05-zero-cone-reroot-tail}. Let $G=G(h)$ be a bounded
measurable field functional satisfying, almost surely,
$G(h(C\,\cdot)+q_\beta\log C)=G(h)$ for every $C>0$.
Then the following limit exists almost surely: $\lim_{m\to\infty}\frac{1}{|\widehat S_m|^2} \int_{\widehat S_m}G(h(\,\cdot-z))\,dz.$ \end{lemma}

The following field estimate is used in \cite[proof of Lemma~A.1, Step~4]{gwynne2021}.

\begin{lemma}[Finite-area exceptional centers]
\label{lem:src05-finite-area-exception}
Let $\beta\in(0,2)$ and let $h$ be an embedding of the
$0$-quantum cone for $\beta$-LQG chosen so that $\mu_h(B(0,1))=1$.
For $b>0$ and $z\in\CC$, define $T_b(z)=\inf\{u>0:\mu_h(B(z,u))=b\}.$ Then, for each fixed $b,r>0$, almost surely $\area\{z\in\CC:B(z,T_b(z))\cap B(0,r)\ne\varnothing\}<\infty.$ \end{lemma}

The independent imaginary-geometry field has the quotient-field law of \cite[Lemma~2.2]{holden2018}.

\begin{lemma}[Imaginary-geometry field tails]\label{lem:src05-ig-tail}
Let $\chi>0$. Let $\widehat h$ be a whole-plane GFF with unit-circle
average zero, let $V$ be independent and uniform in $[0,2\pi\chi]$,
and let $h^{\mathrm{IG}}$ be $\widehat h+V$ viewed modulo a global
additive integer multiple of $2\pi\chi$.
Define $\mathcal F_\delta=\sigma(h^{\mathrm{IG}}|_{B(0,\delta)}),\qquad \mathcal G_R=\sigma(h^{\mathrm{IG}}|_{\CC\setminus B(0,R)}).$ Then $\bigcap_{\delta>0}\mathcal F_\delta$ and
$\bigcap_{R>0}\mathcal G_R$ are trivial.
\end{lemma}

The finite-step construction uses the parameter-general setup of \cite[Sections~3.2--3.3 and Definition~4.1]{holden2026}.

\subsection{The finite-step coupling}

\begin{setup}\label{setup:src05-general-walk}
Fix $\beta\in(0,2)$ and put $q_\beta=2/\beta+\beta/2$ and
$\chi_\beta=2/\beta-\beta/2$.
Let $v_1,\ldots,v_d\in\mathbb R^2\setminus\{0\}$ be distinct, with
$p_\ell\in(0,1]$, $\sum_\ell p_\ell=1$, $\sum_\ell p_\ell v_\ell=0$,
and
\[
 \sum_\ell p_\ell v_\ell v_\ell^{\mathsf T}
 =\frac12\begin{pmatrix}1&-\cos(\pi\beta^2/4)\\
                         -\cos(\pi\beta^2/4)&1\end{pmatrix}.
\]
Let $\mathcal D_t$ be the uniform time-dyadic system whose unit interval
containing zero is $I(0)=[\theta-1,\theta)$ for a uniform
$\theta\in[0,1)$, and whose successive containing intervals $I(k)$
are chosen uniformly from the two dyadic parents.
Include dyadic descendants at every smaller dyadic length.
The marked auxiliary input $U$ records this system and, conditionally
on it, independent standard $d$-dimensional normal marks $U_J$ for
$J\in\mathcal D_t$. The input $U-s$ has intervals $J-s$ with the
same marks $U_J$; denote its measurable state space by $\Omega_U$.

Under the laws $\mathsf P^{(\beta)}_{\mathrm E}$ and
$\mathsf P^{(\beta)}_{\mathrm Q}$, sample respectively an embedded
$0$-quantum cone and an embedded $\beta$-quantum cone with field $h$,
an independent whole-plane GFF $h^{\mathrm{IG}}$ modulo
$2\pi\chi_\beta$, and the independent input $U$.
The whole-plane space-filling SLE$_{16/\beta^2}$ generated by
$h^{\mathrm{IG}}$ is denoted by $\eta$, rooted at $\eta(0)=0$ and
parameterized by $\mu_h$. Write $Z=(L,R)$ for its continuous
boundary-length process, in the above covariance units under
$\mathsf P^{(\beta)}_{\mathrm Q}$.
Write $Z^{\mathrm w}$ for the candidate walk obtained from $(Z,U)$
by the exact marked-dyadic transform of \cite[Remark~3.20,
(4.1)]{holden2026}, whenever its defining local limits exist.
For $z\in\CC$, let $\tau_z=\inf\{t\in\mathbb R:\eta(t)=z\}$.
\end{setup}

We use the existence, local comparison and coordinate-covariance clauses of \cite[Theorem~4.2, (4.2) and (4.4)]{holden2026}.

\begin{theorem}[General finite-step zero-cone transform]
\label{thm:src05-zero-cone-walk}
Assume Setup~\ref{setup:src05-general-walk}, and let
$D(\mathbb R,\mathbb R^2)$ denote the space of right-continuous paths
with left limits. Let
$G:D(\mathbb R,\mathbb R^2)\times\Omega_U\to\{0,1\}$ be measurable,
and for an integer $k\geq1$ define $A=\{\exists s\in I(0): G(Z^{\mathrm w}(\,\cdot+s)-Z^{\mathrm w}(s),U-s)=1\}.$ Assume $A\in\sigma(Z^{\mathrm w}|_{I(k)},I(k))$.
Then $Z^{\mathrm w}$ is well defined almost surely under
$\mathsf P^{(\beta)}_{\mathrm E}$, and there is $C_0>1$, independent
of $k$ and $G$, such that $\mathsf P^{(\beta)}_{\mathrm E}[A] \leq 2^{C_0k}\mathsf P^{(\beta)}_{\mathrm Q}[A]^{1/4} +2^{-k/C_0}.$ There is a measurable function $g$ with
$Z^{\mathrm w}=g(h,h^{\mathrm{IG}},U)$ satisfying almost surely $(Z^{\mathrm w}_{t+\tau_z}-Z^{\mathrm w}_{\tau_z})_{t\in\mathbb R} =g(h(C\,\cdot+z)+q_\beta\log C, h^{\mathrm{IG}}(C\,\cdot+z),U-\tau_z) \quad(C>0,\ z\in\CC).$ \end{theorem}

\begin{lemma}[Zero-cone joint approximation]
\label{lem:src05-zero-cone-joint-error}
Assume Setup~\ref{setup:src05-general-walk} under
$\mathsf P^{(\beta)}_{\mathrm E}$. Let $Y^\ell$ and $Y_\ell$,
$1\leq\ell\leq d$, be the continuous scalar streams and their
coupled discrete streams in the marked-dyadic construction, so that
$Z=\sum_\ell Y^\ell v_\ell$ and
$Z^{\mathrm w}=\sum_\ell Y_\ell v_\ell$.
For every $A>1$ there is $C_A<\infty$ such that for every integer
$k\geq1$ and every $\ell$, $\mathsf P^{(\beta)}_{\mathrm E}\!\left[ \sup_{|t|\leq2^k}|Y^\ell_t-Y_\ell(t)|>C_Ak\right] \leq2^{-Ak}.$ \end{lemma}

\begin{lemma}[Whole-plane curve symmetries]
\label{lem:src05-sle-symmetries}
For every $\kappa'>4$, the whole-plane space-filling
SLE$_{\kappa'}$ from infinity to infinity, rooted at zero, is the
local uniform limit at a deterministic interior point of a
space-filling SLE$_{\kappa'}$ loop, with space scaled by $n$
and Lebesgue-area time by $n^2$. This limit does not depend on
the orientation of the approximating loop. Its law modulo time
parameterization is invariant under translations, rotations and
positive scalings of space. In its Lebesgue-area parameterization,
$\eta(-\,\cdot)\overset d=\eta$ and
$\eta(t)\to\infty$ as $t\to\pm\infty$.
\end{lemma}

\begin{notation}[Boundary increments on touching frontiers]
\label{not:src05-frontier-increments}
Let an independent whole-plane space-filling
SLE$_{16/\beta^2}$ be parameterized by the area of an embedded
$\beta$-quantum cone or zero-quantum cone with field $h$,
and root it at $\eta(0)=0$.
For $t_1<t_2$, let $\Lambda_{t_1,t_2}^{\mathrm L,+}$ and
$\Lambda_{t_1,t_2}^{\mathrm L,-}$ denote the portions of the
left boundary of $\eta([t_1,t_2])$ shared respectively with
$\eta([t_2,\infty))$ and $\eta((-\infty,t_1])$.
Writing $\nu_h$ for quantum boundary length, the left process is
defined by $L_0=0$ and $L_{t_2}-L_{t_1} =\nu_h(\Lambda_{t_1,t_2}^{\mathrm L,+}) -\nu_h(\Lambda_{t_1,t_2}^{\mathrm L,-}).$ The right process uses right boundaries with the same signs.
These definitions apply also when the left and right frontiers
touch; a temporal range need not be a Jordan domain.
\end{notation}

The scalar approximation is \cite[Theorem~4.2, (4.3)]{holden2026}.
The curve symmetry and frontier conventions are
\cite[Lemma~3.29, Sections~3.6.4 and~4.2.1, (4.3)]{gwynne2023a}.

The same auxiliary input is transported at a spatial rerooting by \cite[Lemma~4.7]{holden2026}.

\begin{lemma}[Shifted marked auxiliary input]\label{lem:src05-shifted-marks}
Assume Setup~\ref{setup:src05-general-walk}, under either
$\mathsf P^{(\beta)}_{\mathrm E}$ or $\mathsf P^{(\beta)}_{\mathrm Q}$.
Let $z_0\in\CC$ be sampled in any manner such that $(h,\eta,z_0)$
is independent of $U$. Then $U-\tau_{z_0}\overset{d}=U$, and
$U-\tau_{z_0}$ is independent of $(h,\eta,z_0)$.
\end{lemma}

The discrete and continuous estimates below have different roles; their source is \cite[Lemmas~4.17--4.20]{holden2026}.

\begin{lemma}[Zero-cone walk and boundary-process estimates]
\label{lem:src05-zero-cone-path-estimates}
Assume Setup~\ref{setup:src05-general-walk} under
$\mathsf P^{(\beta)}_{\mathrm E}$, and for $x\in\mathbb R$ put
$\sigma_x=\inf\{t\geq0:L_t=x\}$.
Then the following hold:
\begin{enumerate}
\item The discrete walk $Z^{\mathrm w}$ has finitely many jumps
in every compact time interval almost surely.
\item For every deterministic $a>0$, the continuous process satisfies
$Z\overset{d}=(a^{-1/2}Z_{at})_{t\in\mathbb R}$.
\item There is $c>0$ such that, for every sufficiently large $x>1$, $\mathsf P^{(\beta)}_{\mathrm E} [\sup_{t\in I(0)}|L_t|>x]\leq2^{-cx^2}.$ \item There is $c>0$ such that, for every $k>0$, $\mathsf P^{(\beta)}_{\mathrm E}[\sigma_{-1}>2^k]\leq2^{-ck}.$ \end{enumerate}
\end{lemma}

The coordinate and area conventions are those of \cite[Section~2.1.1, (2.1)--(2.3)]{holden2026}.

\begin{lemma}[Cone coordinate and area scaling]\label{lem:src05-cone-scales}
Let $\beta\in(0,2)$, $q_\beta=2/\beta+\beta/2$, $\alpha<q_\beta$,
and let $h$ be the circle-average embedding of an $\alpha$-quantum
cone for $\beta$-LQG. Write $h_r(0)$ for its radius-$r$ circle average.
For $b>0$ define
\[
 R(b)=\sup\{r>0:h_r(0)+q_\beta\log r=\beta^{-1}\log b\},
 \qquad
 h_b=h(R(b)\,\cdot)+q_\beta\log R(b)-\beta^{-1}\log b.
\]
For each fixed $b>0$, $h_b\overset{d}=h$, and almost surely $\mu_{h_b}(A)=b^{-1}\mu_h(R(b)A) \quad\text{for every Borel }A\subset\CC.$ For $r>0$ define $\varphi_r(z)=zR(r^{\beta q_\beta})/r$ and
$h^{[r]}=h\circ\varphi_r+q_\beta\log|\varphi_r'|$.
Then $h^{[r]}|_{B(0,r)}$ has the law of the restriction of a
whole-plane GFF with circle average zero on $\partial B(0,r)$,
plus the function $-\alpha\log|r^{-1}\,\cdot|$.
\end{lemma}

The quantitative radius estimate is \cite[Lemma~A.8]{holden2026}.

\begin{lemma}[Cone radius ratios]\label{lem:src05-cone-radius}
Let $\beta,q_\beta,\alpha,h,R$ be as in
Lemma~\ref{lem:src05-cone-scales}. Then there is
$a=a(\alpha,\beta)>0$ such that for every $b_2>b_1>0$ and $C>1$,
\[
 \PP\!\left[
 C^{-1}(b_2/b_1)^{1/[\beta(q_\beta-\alpha)]}
 \leq\frac{R(b_2)}{R(b_1)}
 \leq C(b_2/b_1)^{1/[\beta(q_\beta-\alpha)]}
 \right]
 \geq1-3\exp\!\left(
 -\frac{a(\log C)^2}{\log(b_2/b_1)+\log C}\right).
\]
\end{lemma}

We keep the original embedded sewing of \cite[Sections~3.1.2 and 3.2.1--3.2.2]{gwynne2020}.

\subsection{Sewing and local contact estimates}

\begin{setup}\label{setup:src05-sewing}
Use the letters $a,b,c$ of Notation~\ref{not:walk-units}.
For an axial walk $\widehat w=(\widehat l,\widehat r)$ on $\mathbb Z$
with increments in $\{a,b,-a,-b\}$, the bilateral inverse sewing
has the hypothesis $\liminf_{j\to-\infty}\widehat l_j =\liminf_{j\to\infty}\widehat l_j =\liminf_{j\to-\infty}\widehat r_j =\liminf_{j\to\infty}\widehat r_j=-\infty.$ At each step it attaches a triangle to the head. An $a$-step
(respectively $b$-step) leaves its right (respectively left) exposed
side as new head; a $-a$-step (respectively $-b$-step) glues the new
triangle's right (respectively left) side to the neighboring frontier
edge and leaves the remaining exposed side as new head.

For the original three-letter sewing, $a,b$ attach a triangle with
the same head rule. At a $c$-step, let $e_{\mathrm L},e_{\mathrm R}$
be the frontier edges immediately left and right of the old head,
and let $f_{\mathrm L},f_{\mathrm R}$ be their incident older faces,
with birth times $t_{\mathrm L},t_{\mathrm R}$.
If $t_{\mathrm L}<t_{\mathrm R}$, glue the old head to
$e_{\mathrm L}$ and take $e_{\mathrm R}$ as new head;
if $t_{\mathrm L}>t_{\mathrm R}$, interchange left and right.
All edges are individual edge occurrences with their embedding.

Expand each original $c$ into $-a,-b$, in that order.
For a finite original index interval $[-n,n]\cap\mathbb Z$, retain
all of each expanded block. Denote the resulting expanded triangle
submap by $\widehat M_n$ and the original sewn map by $M_n$:
$M_n$ contains the original faces born in the interval, all their
boundary edges and vertices, and the head edges glued at its
$c$-steps, with their endpoints. These are maps at the terminal
sewing stage of the interval, before any later identifications.
Let $\rho$ map expanded indices to original blocks, and let
$\widehat\rho$ select the first index of each block.

The two expanded triangles for a $c$-block form a quadrilateral
$D_k$. Label its boundary $e_1,e_2,e_3,e_4$ counterclockwise so
$e_1$ is the old head and $e_3$ the new head after the block.
Let $f_{\mathrm L}$ (respectively $f_{\mathrm R}$) be the external
neighbor across $e_4$ (respectively $e_2$), with original birth time
$t_{\mathrm L}$ (respectively $t_{\mathrm R}$).
Contracting $D_k$ deletes its two faces and common diagonal and,
if $t_{\mathrm L}<t_{\mathrm R}$, identifies
$(e_1,e_4)$ and $(e_2,e_3)$; if $t_{\mathrm L}>t_{\mathrm R}$,
it identifies $(e_1,e_2)$ and $(e_3,e_4)$.
Common endpoints are identified with common endpoints.
\end{setup}

The deterministic identities are given in \cite[Section~3.1.2 and Lemma~3.5]{gwynne2020}.

\begin{lemma}[Deterministic expansion and contraction]
\label{lem:src05-sewing-contraction}
For an axial bilateral walk satisfying
Setup~\ref{setup:src05-sewing}, the inverse triangle sewing is
defined pathwise, without an iid hypothesis.
For finite original and expanded sewing data as in that setup,
contracting every $D_k$ gives a map isomorphic to $M_n$.
In particular the single-block replacement of $c$ by $-a,-b$
followed by the prescribed contraction leaves the original sewn map
unchanged, including its embedding and individual edge occurrences.

For an integer-indexed two-coordinate walk $x=(x^1,x^2)$, define
its simple adjacency graph on the retained indices by joining $i<j$
when $j=i+1$ or, for at least one $q\in\{1,2\}$, $x^q_{i-1}\vee x^q_j<\min_{u\in[i,j-1]\cap\mathbb Z}x^q_u.$ Let $\widehat H_n$ be this graph for the expanded walk on its full
retained index interval. Then the map sending an expanded index to
its triangle is an isomorphism modulo multiplicity from
$\widehat H_n$ to the dual of $\widehat M_n$: it preserves existence
of an adjacency, with no assertion about its edge multiplicity.
\end{lemma}

The following local bounds are the deterministic bounds in \cite[proof of Theorem~1.9, case~2]{gwynne2020}.

\begin{lemma}[Local sewing distances and congestion]
\label{lem:src05-sewing-local-bounds}
For the finite maps in Setup~\ref{setup:src05-sewing}, let
$\beta_n:V(\widehat M_n)\to V(M_n)$ be the contraction map, and let
$s_n:V(M_n)\to V(\widehat M_n)$ be a right inverse sending boundary
vertices to boundary vertices, as in the source construction.
Let $H_n$ be the simple adjacency graph of the original walk,
defined by the rule in Lemma~\ref{lem:src05-sewing-contraction}.
Then the following hold:
\begin{enumerate}
\item Adjacent vertices $u,v$ of $M_n$ have a path in
$\widehat M_n$ from $s_n(u)$ to $s_n(v)$ of length at most $3$;
the paths can be chosen so that each expanded edge belongs to
at most $10$ paths.
\item Adjacent vertices $\widehat u,\widehat v$ of $\widehat M_n$
have a path in $M_n$ from $\beta_n(\widehat u)$ to
$\beta_n(\widehat v)$ of length at most $3$; the paths can be
chosen so that each original edge belongs to at most $10$ paths.
\item For every $\widehat v\in V(\widehat M_n)$,
$\dist_{\widehat M_n}(\widehat v,s_n(\beta_n(\widehat v)))\leq2$.
\item Each adjacency $i\sim j$ in $\widehat H_n$ has a path in
$H_n$ from $\rho(i)$ to $\rho(j)$ of length at most $2$;
each vertex of $H_n$ belongs to at most $10$ such paths.
\end{enumerate}
\end{lemma}

For the quantum-time grid we use \cite[Section~4.1.1 and (1.2)]{holden2026b}.

\begin{lemma}[Quantum-time-grid contacts]\label{lem:src05-grid-contacts}
Let $\beta\in(0,2)$, let $h$ be the circle-average $0$-quantum
cone for $\beta$-LQG, and let $\eta$ be an independent whole-plane
space-filling SLE$_{16/\beta^2}$, rooted at $0$ and parameterized by
$\mu_h$. Let $Z=(L,R)$ be its boundary-length process and
$\theta\in[0,1)$ an independent uniform phase.
Fix an integer $n\geq1$, put $\delta=1/n$, and, for
$x\in\delta(\mathbb Z+\theta)$, set $H_x=\eta([x-\delta,x])$.
For $x<y$ in this grid, and $X\in\{L,R\}$, denote by $E_X(x,y)$
the inequality $\max\!\left\{\inf_{t\in[x-\delta,x]}X_t, \inf_{t\in[y-\delta,y]}X_t\right\} \leq\inf_{t\in[x,y-\delta]}X_t.$ Then, almost surely, the graph of cells sharing nontrivial boundary
arcs is exactly the mated-CRT map given by these inequalities.
Consecutive grid cells have their prescribed single edge.
For nonconsecutive cells, there is an edge precisely when
$E_L(x,y)$ or $E_R(x,y)$ holds, and there are two individual edges
precisely when both hold, corresponding to left and right contacts.
This is an infinite plane triangulation with unit conductance on
each individual edge.
\end{lemma}

The simultaneous point-star assertion for a sampled unit grid is from \cite[proof of Proposition~3.1, Connectivity along lines]{gwynne2021}.

\begin{lemma}[Point stars of quantum-time-grid cells]
\label{lem:src05-grid-point-stars}
Let $\beta\in(0,2)$, let $h$ be a circle-average $0$-quantum
cone for $\beta$-LQG, and independently sample a whole-plane
space-filling SLE$_{16/\beta^2}$ curve $\eta$ and a uniform
$\theta\in[0,1]$. Parameterize $\eta$ by $\mu_h$, with $\eta(0)=0$,
and put $\mathcal H=\{\eta([x-1,x]):x\in\mathbb Z+\theta\}$.
Declare two distinct cells adjacent when they share a nontrivial
boundary arc. Then, almost surely, whenever $z\in H\cap H'$ for
$H,H'\in\mathcal H$, there is a finite sequence
$H=H_0,H_1,\ldots,H_N=H'$ such that every $H_j$ contains $z$
and successive distinct cells share a nontrivial boundary arc.
\end{lemma}

The uniform rate is stated in \cite[Proposition~2.16]{gwynne2023}, using \cite[Proposition~3.4 and Remark~3.9]{gwynne2019}.

\begin{lemma}[Uniform SLE ball absorption]
\label{lem:src05-sle-ball-absorption}
Fix $\kappa'>4$, and let $\eta$ be a whole-plane space-filling
SLE$_{\kappa'}$ from $\infty$ to $\infty$.
For fixed $r\in(0,1)$, $R>0$, and $\epsilon>0$, let $E_\epsilon$
be the event that for every $\delta\in(0,\epsilon]$ and every
$a<b$ with $\eta([a,b])\subset B(0,R)$ and
$\diam(\eta([a,b]))\geq\delta^{1-r}$, the set $\eta([a,b])$
contains a Euclidean ball of radius at least $\delta$.
Then, for every $N>0$, there is $C_N<\infty$ such that $\PP[E_\epsilon^c]\leq C_N\epsilon^N \quad\text{for all sufficiently small }\epsilon>0.$ \end{lemma}

We use the normalization and moments in \cite[Corollary~6.5]{aru2020}.

\begin{lemma}[Positive and negative GMC ball moments]
\label{lem:src05-gmc-ball-moments}
Let $\beta\in(0,2)$ and let $\Phi$ be a centered Gaussian field on
a planar domain $D$ with covariance $\EE[\Phi(z)\Phi(w)]=-\log|z-w|+g(z,w),$ interpreted distributionally, with $g$ continuous and bounded.
Let $M_\beta$ be its subcritical GMC measure, with normalization $M_\beta(dz)=\lim_{\epsilon\to0} \exp\!\left(\beta\Phi_\epsilon(z) -\frac{\beta^2}{2}\EE[\Phi_\epsilon(z)^2]\right)dz,$ for a standard regularization $\Phi_\epsilon$.
For real $s<4/\beta^2$, define
$\zeta_\beta(s)=(2+\beta^2/2)s-\beta^2s^2/2$.
Then, for balls staying in a fixed compact subset of $D$, $\EE[M_\beta(B(z,r))^s]\asymp_s r^{\zeta_\beta(s)} \quad\text{as }r\to0.$ The comparison constants may depend on $\beta$, $s$, the compact
set and the covariance correction, but are uniform in the indicated
centers and sufficiently small radii.
\end{lemma}

At $\beta=\gam$, the orders $-1$ and $5/4$ are below $4/\gam^2=3/2$.

\subsection{The two reference laws}

\begin{construction}\label{constr:reference-laws}
Use Holden's marked uniform time-dyadic transform for the three
vectors of Notation~\ref{not:walk-units}. Under $\RefLaw$ this is
coupled to a $\gam$-quantum cone and independent whole-plane
space-filling SLE$_6$ on the quantum-area clock. Under $\ConeLaw$
use the same transform with a zero-quantum cone and the same
independent curve. Its walk is defined by the marked transform of
this zero-cone input.
For every $m\geq1$, transport the whole marked dyadic system by
$t\mapsto2^m t$ and apply the transform to the scaled Brownian input.
Write $W^m$ for its physical-time three-step walk. Under $\RefLaw$
it is an iid marked Poisson walk of rate $2^m$.
\end{construction}

We check the step normalization with $\beta=\gam$. The three vectors
$v_1=(\sqrt3/2)a$, $v_2=(\sqrt3/2)b$, $v_3=(\sqrt3/2)c$ have mean zero and
\[
 \frac13\sum_{\ell=1}^3v_\ell v_\ell^{\mathsf T}
 =\begin{pmatrix}1/2&1/4\\1/4&1/2\end{pmatrix},\qquad
 -\frac12\cos(\pi\gam^2/4)=\frac14.
\]
Thus Setup~\ref{setup:src05-general-walk} applies. We write $g$ for
its marked-dyadic transform in boundary-process coordinates. With
$Z=(\sqrt3/2)B$, put $Z_m(t)=2^{m/2}Z(2^{-m}t),\qquad U_m=2^mU,\qquad W^m(t)=\frac2{\sqrt3}\,g(Z_m,U_m)(2^m t).$ Every interval and its mark are transported together in $U_m$.
Under $\RefLaw$, Brownian scaling and dyadic reindexing preserve the
joint input law. Hence $W^m$ has rate $2^m$ and iid uniform jumps
$a,b,c$. The formula uses the same input at every resolution.
Under $\ConeLaw$, the same formula defines $W^m$ from the continuous
zero-cone boundary process.

The Brownian-input estimate is \cite[Theorem~3.17(i),(iii), Lemma~3.18 and Remark~3.20]{holden2026}.

\begin{theorem}\label{thm:dyadic-coupling}
For the finite-step law and Brownian input under
$\mathsf P^{(\beta)}_{\mathrm Q}$ in
Setup~\ref{setup:src05-general-walk}, Holden's marked
uniform-dyadic construction is translation invariant.
For every $C_1>1$ there is $C<\infty$ such that its unit-rate walk
and Brownian motion satisfy $\PP\!\left[\sup_{t\in I(k)}|Z(t)-Z^{\mathrm w}(t)|>Ck\right] \leq2^{-C_1k}.$ Here $I(k)$ is the length-$2^k$ dyadic interval containing zero.
The walk is a Borel function of the Brownian path and the whole
marked auxiliary system.
\end{theorem}

The spatial packing input is \cite[Definitions~2.1--2.3 and Theorem~2.4]{holden2026a}.

\begin{theorem}\label{thm:cell-packing-comparison}
Let $\mathcal H,\mathcal H^{\rm large}$ be locally finite coverings
of $\CC$ by compact connected positive-interior cells with zero-area
pairwise intersections. Suppose their associated map is the same
simple infinite plane triangulation with unit conductances and
adjacent cells meet. Suppose the pair is translation invariant and
ergodic modulo positive scaling, rotation invariant in law, and
corresponding convex hulls are nested. Assume the following paired
line condition: almost surely, for every $\varepsilon>0$, all
sufficiently long horizontal or vertical segments in $B(0,R)$
have any two small incident cells joined by a map path whose
enlarged cells meet the segment, uniformly for lengths at least
$\varepsilon R$ as $R\to\infty$. At each family's own
origin-containing cell suppose $\EE[\diam(H_0)^2\deg(H_0)^4/\area(H_0)]<\infty.$ Then its map has a plane circle packing, up to reflection, with $\max_{D_v\cap B(0,R)\ne\varnothing}\diam(D_v)/R\to0,\qquad \max_{H_v\cap B(0,R)\ne\varnothing}|o(v)-c(H_v)|/R\to0$ almost surely, where $c(H)$ is the area centroid.
\end{theorem}

\subsection{Joint invariance and local geometry}

\begin{lemma}\label{lem:spatial-reference-scalar-inputs}
In Construction~\ref{constr:reference-laws} under $\ConeLaw$, put
$Y=(2/\sqrt3)Z^{\mathrm w}$ and $B=(2/\sqrt3)Z$.
Then $Y$ has locally finitely many jumps, all in $\{a,b,c\}$,
and has $c$ jumps arbitrarily far in both time directions.
There are constants $C,c,\xi>0$ such that, for $q=1,2$,
$T,x\geq1$, $1\leq z\leq\sqrt T$, and $\epsilon\in\{-1,1\}$, $\ConeLaw\left[\sup_{|t|\leq T}|B^q_t|>x\sqrt T\right] \leq C e^{-cx^2},\qquad \ConeLaw\left[\inf_{0\leq t\leq T}B^q_{\epsilon t}>-z\right] \leq C(z/\sqrt T)^\xi.$ For every $A>0$ there is $C_A$ such that, for integers $k\geq1$, $\ConeLaw\left[\sup_{|t|\leq2^k}\|Y_t-B_t\|_\infty>C_Ak\right] \leq C_A2^{-Ak}.$ Moreover the joint law of $(\eta,Z,U)$ is invariant under rotating
$\eta$ while retaining $Z,U$ and all physical-time labels.
\end{lemma}

\begin{proof}

\emph{Clock and boundary symmetries.}
The quantum clock of $\zeta$ assigns $\mu_h(\zeta([s,t]))$ to $[s,t]$; reversing the curve
transports it to $\zeta$ and gives $[-t,-s]$, hence $\eta(-\,\cdot)$. Independence from $h$
allows Lemma~\ref{lem:src05-sle-symmetries} before this time change.
Reflection reverses each approximating loop and exchanges its boundary
explorations, so their orientation-independent local limit is reflection
invariant. The radial circle-average part and the Gaussian covariance
make the zero-cone field reflection invariant as well. Transporting area
and the touching-frontier lengths in
Notation~\ref{not:src05-frontier-increments} therefore exchanges $L$ and $R$. For $t_1<t_2$ set $s_1=-t_2$ and $s_2=-t_1$. The reversed left frontier is the old right
frontier with past and future exchanged, giving increment $\nu_h(\Lambda_{s_1,s_2}^{\mathrm R,-}) -\nu_h(\Lambda_{s_1,s_2}^{\mathrm R,+}) =R_{s_1}-R_{s_2}.$; the right
increment is $L_{s_1}-L_{s_2}$. Both processes start at zero, so $(L_t,R_t)_{t\in\mathbb R} \overset d=(R_{-t},L_{-t})_{t\in\mathbb R}.$. These are the
touching-frontier identities of the notation, valid for every temporal
range. For a rotation $\mathcal O$, condition on $h$, rotate the independent
unparameterized curve and replace $h$ by $h\circ\mathcal O^{-1}$. Rotational invariance
and transport of area and boundary length give $(\eta,Z)\overset d=(\mathcal O\eta,Z)$. Adjoin the
independent $U$ to obtain the joint identity.

\emph{Scalar estimates.}
Independently of $Z$, $I(0)$ contains $[-1/4,1/4]$ with probability $1/2$.
Lemma~\ref{lem:src05-zero-cone-path-estimates}, reflection and scaling give
$\ConeLaw\left[\sup_{|t|\leq T}|Z^q_t|>x\sqrt T\right] \leq 2\ConeLaw\left[\sup_{t\in I(0)}|Z^q_t|>x/2\right].$, hence the upper bound after changing units from $Z$ to $B$.
Scale the same lemma's hitting estimate from $-1$ to $-z\sqrt3/2$ for the positive-time
lower bound; reflection and reversal give the other coordinate and
negative times. A finite union bound combines them. For the stream errors
$E_\ell$, Lemma~\ref{lem:src05-zero-cone-joint-error} and $\|Z-Z^{\mathrm w}\|_\infty \leq\sum_{\ell=1}^3\|v_\ell\|_\infty |E_\ell|$ give the joint
approximation: choose the scalar exponent above $A$ and adjust constants
for the finitely many small $k$.

\emph{Jumps and two-sided clocks.}
Local jump finiteness follows from Lemma~\ref{lem:src05-zero-cone-path-estimates}.
Test for a forbidden jump in a fixed bounded interval contained in $I(k)$
using Theorem~\ref{thm:src05-zero-cone-walk}. Its $\RefLaw$ probability is zero.
The shifted existential test, with $s\in I(0)$, is measurable from $I(k)$ and its
endpoints, so its probability is at most $2^{-k/C_0}$, plus containment error $O(2^{-k})$.
Let $k$ increase and exhaust by bounded integer windows. The same comparison bounds the probability that a length-$2^k$ interval
in $[-2^{dk},2^{dk}]$, for fixed $d$, contains fewer than two $c$ jumps by $C_d2^{-c_dk}$.
Test containment in $I(\lceil(d+2)k\rceil)$ and the $c$ count, then take the shifted
existential event. Under $\RefLaw$ each interval contains its deterministic
inner interval with one unit deleted at either end. Its $c$ count is
Poisson with mean $(2^k-2)/3$, giving bad probability at most $(1+2^k)e^{-(2^k-2)/3}$.
The comparison's exponential factor and fourth root, and the dyadic
containment error, are exponentially small in $k$. Summing over distant
buffers proves the $c$ assertion; thinning with $a$ or $b$ instead of
$c$ gives their two-sided occurrence too.
\end{proof}

\begin{lemma}\label{lem:spatial-reference-source-stars}
Use the curve $\eta$ and continuous boundary process
$B=(2/\sqrt3)Z$ of Construction~\ref{constr:reference-laws} under
$\ConeLaw$. Let $\mathcal I^1,\mathcal I^2$ be two countable locally
finite partitions of $\mathbb R$ into nondegenerate closed bounded
intervals, with common endpoints retained. They may depend on the
full input. Give intervals their partition type, and set
$S_I=\eta(I)$ for each labeled interval $I$.
Join two distinct labeled intervals in a graph $\mathfrak G$ if
they overlap in time, or if they have the same type $q$ and contain
times $r<t$ satisfying $B^q(r)=B^q(t)=\min_{u\in[r,t]}B^q(u).$ Then almost surely every graph edge gives a contact of the two
source ranges. Simultaneously for every $z\in\CC$, the finite set
$\{I:z\in S_I\}$ induces a connected subgraph. In particular, the
source labels whose ranges meet any given compact line segment are
connected in $\mathfrak G$.
\end{lemma}

\begin{proof}
Adjoin one independent uniform phase $\theta$ for this proof.
Intersect the events in Lemma~\ref{lem:src05-grid-contacts} for all
positive integers $n$ and all grid pairs. The point-star assertion
in Lemma~\ref{lem:src05-grid-point-stars} also holds for each grid
of time mesh $1/n$: apply Lemma~\ref{lem:src05-cone-scales} with
area factor $1/n$. Its normalized field has the same zero-cone law,
and its rescaled independent curve has time parameter $nt$.
The unit-grid assertion in those coordinates is precisely the
mesh-$1/n$ assertion in the original coordinates. Intersect these
countably many probability-one events as well.

\emph{Arbitrary running-minimum contacts.}
Suppose $r<t$ and the displayed minimum identity holds at level $a$.
For large $n$, let $J_n,K_n$ be the separate grid intervals containing
$r,t$. Their coordinate infima are at most $a$, while the coordinate
infimum between the two intervals is at least $a$. Thus the grid
contact inequality holds and $\eta(J_n)\cap\eta(K_n)\ne\varnothing$.
Uniform continuity near $r,t$ and the shrinking interval lengths give
$\eta(r)=\eta(t)$. This deterministic argument on the single
countable-grid event works for every pair $r,t$ at once.
Time overlap gives a contact directly. Hence every edge of
$\mathfrak G$ is a source contact.

\emph{Complete source stars.}
Fix $z$. Properness makes the preimage of $z$ compact, with only finitely
many partition intervals meeting a bounded neighborhood. Each interval
without a visit to $z$ has positive distance from this preimage. Thus,
for all sufficiently large $n$, every partition interval meeting a grid
interval whose image contains $z$ contains a visit: a grid interval of
length $1/n$ cannot bridge those finitely many positive distances. Decorate each grid cell containing $z$ by the partition intervals meeting
its time interval. Their restrictions form a finite closed interval cover,
so the decorations are overlap-connected. Adjacent grid cells have joined
decorations in $\mathfrak G$: consecutive intervals share an endpoint; for a
nonconsecutive $q$-side adjacency, let $a$ be the larger coordinate
infimum. The last level-$a$ time in the first interval and the first
level-$a$ time in the second exist by continuity and the gap inequality.
Between them the path stays above $a$, so their type-$q$ partition
intervals are equal or adjacent in $\mathfrak G$.

Lemma~\ref{lem:src05-grid-point-stars} connects the sampled grid star,
hence its source decorations, all containing $z$. Every source containing
$z$ occurs by choosing a visit time. \emph{Segments.} Properness of $\eta$
and local finiteness of the partitions give spatial local finiteness.
For a compact segment the finitely many $S_I\cap\ell$ cover it by closed sets.
Their contact graph is connected, since two disjoint finite closed unions
cannot partition $\ell$. At each contact, the complete source star supplies
a $\mathfrak G$ path through sources containing that point. Concatenate these paths.
This event concerns the original input and all points and segments, so
the auxiliary phase can be discarded.
\end{proof}

\begin{lemma}\label{lem:spatial-reference-full-input}
Take the full input $(h,h^{\mathrm{IG}},U)$ of
Setup~\ref{setup:src05-general-walk} at $\beta=\gam$ under $\ConeLaw$.
Let $\mathcal E$ be a standard Borel space with a Borel action of
positive spatial similarities. Suppose that a Borel map $\Phi$ from
the full input to $\mathcal E$ satisfies $\Phi\bigl(h(C\,\cdot+z)+\Qfield\log C, h^{\mathrm{IG}}(C\,\cdot+z),U-\tau_z\bigr) =C^{-1}\bigl(\Phi(h,h^{\mathrm{IG}},U)-z\bigr).$ Assume this identity on admissible embeddings for Lebesgue-almost
every $z$ and at the stationary roots in
Lemma~\ref{lem:src05-zero-cone-reroot-tail}. Then the law of $\Phi$
is translation invariant modulo positive scaling in the spatial-average
sense of Lemma~\ref{lem:src05-dyadic-cell-mesh}. Every bounded Borel
function of $\Phi$ invariant under these similarities is almost surely
constant. These conclusions apply to a finite tuple of such maps with
all correspondences retained.
\end{lemma}

\begin{proof}
Write $\mathcal X=(h,h^{\mathrm{IG}})$.

\emph{Stationary rerooting.}
Sample the independent spatial dyadic system $\mathcal D$ and its mass-at-most-$t>0$
square $\widehat S_t$ from Lemma~\ref{lem:src05-zero-cone-reroot-tail}. Choose $z_t$
uniformly there and normalize at the last circle-average crossing, giving
$C_t$ measurable in $(h,z_t)$. Set $\mathcal X_t= \bigl(h(C_t\,\cdot+z_t)+\Qfield\log C_t, h^{\mathrm{IG}}(C_t\,\cdot+z_t)\bigr),\qquad U_t=U-\tau_{z_t}.$. Positive similarities preserve the
whole-plane GFF modulo $2\pi\chi_\gam$: they preserve its covariance on mean-zero
tests, while the uniform additive phase absorbs the representative.
Thus, conditional on $(h,\mathcal D,z_t)$, the transported imaginary-geometry field has
its original law. Lemma~\ref{lem:src05-shifted-marks} gives \begin{equation}\label{eq:spatial-reference-stationary-input}
 (\mathcal X_t,U_t)\overset d=(\mathcal X,U).
\end{equation}
The square masses tend to zero down the chain and to infinity up it,
so the chain exhausts the plane. Covariance of $\Phi$ gives spatial-average
invariance.

\emph{Removing the normal marks.}
Let $Y=F(\Phi(\mathcal X,U))$, $|Y|\leq M$, and write $D$ for the unmarked time-dyadic system and $N$
for its normal marks, indexed by position and level. Set $\overline Y(\mathcal X,D)=\EE[Y\mid\mathcal X,D],\qquad r=Y-\overline Y(\mathcal X,D).$.
Time translation permutes labels independently of their values;
integrating the invariant identity over the mark law makes $\overline Y$ and $r$
stationary-reroot invariant. Let $r_n$ be the conditional expectation of $r$
given the fields, $D$ and marks with position and level in $[-n,n]\cap\mathbb Z$.
Then $\|r-r_n\|_2=\epsilon_n\to0$ and $r_n$ is centered given $(\mathcal X,D)$. On $|\tau_{z_t}|>(2n+3)2^n$ the two finite mark
blocks are disjoint, so their centered functions are conditionally
independent given the fields, dyadic systems and $z_t$. Also \[
 \PP\bigl[|\tau_{z_t}|\leq L\mid\mathcal X,\mathcal D\bigr]
 \leq\min\left\{1,
       \frac{\area(\eta([-L,L]))}{\area(\widehat S_t)}\right\}
 \longrightarrow0.
\]
Stationarity~\eqref{eq:spatial-reference-stationary-input} bounds both $L^2$
errors and gives $\EE[r^2]\leq4M\epsilon_n+ 4M^2\PP\bigl[|\tau_{z_t}|\leq(2n+3)2^n\bigr].$. Let $t\to\infty$ and then $n\to\infty$ to obtain $r=0$.

\emph{Removing the time-dyadic phase.}
Write the length-$2^k$ interval containing zero as $[-A_k,2^k-A_k)$, with $A_k$ uniform in
$[0,2^k)$. For $q\in\mathbb Z[1/2]$ define $\chi_q(D)=\exp(2\pi i q A_k) \quad\text{whenever }q2^k\in\mathbb Z.$, independently of sufficiently large $k$.
These characters form an orthonormal basis: they are the Fourier basis
at each level, whose increasing sigma-fields generate $D$. Since $\chi_q(D-s)=e^{2\pi iqs}\chi_q(D)$,
expansion of $\overline Y$ and integration against $\overline{\chi_q}$ give $\overline Y(\mathcal X,D) =\sum_{q\in\mathbb Z[1/2]}a_q(\mathcal X)\chi_q(D), \qquad a_q(\mathcal X_t)=e^{-2\pi iq\tau_{z_t}}a_q(\mathcal X).$; here $D$ is
independent of $(\mathcal X,\mathcal D,z_t)$. To eliminate a nonzero real frequency $\lambda$, set
$V_t(\omega)=\frac1{\area(\widehat S_t)} \int_{\widehat S_t}e^{-2\pi i\omega\tau_z}\,dz.$. For $b>0$ use $r_b=R(b)$, $h_b$ from Lemma~\ref{lem:src05-cone-scales}
with $\alpha=0$, and put $T_b\mathcal X=(h_b,h^{\mathrm{IG}}(r_b\,\cdot)).$. Conditional similarity invariance gives $(T_b\mathcal X,r_b^{-1}\mathcal D)\overset d=(\mathcal X,\mathcal D)$.
The area identity gives $\eta_b(s)=r_b^{-1}\eta(bs),\qquad \widehat S_{t/b}(T_b\mathcal X,r_b^{-1}\mathcal D) =r_b^{-1}\widehat S_t(\mathcal X,\mathcal D).$, hence, by change of variables, $V_t(\omega)\overset d=V_1(t\omega)$. The pushforward of normalized Euclidean area on $\widehat S_1$ by $z\mapsto\tau_z$ is atomless,
since the inverse image of a single time lies in $\{\eta(s)\}$. For $\omega\ne0$, expand
the Fourier square to obtain \begin{equation}\label{eq:spatial-reference-fourier-decay}
 \frac1T\int_T^{2T}\EE|V_t(\omega)|^2\,dt\longrightarrow0.
\end{equation}
Indeed, for distinct $u,v$, the kernel $T^{-1}\int_T^{2T}e^{-2\pi i\omega t(u-v)}\,dt$ tends to zero and has modulus
at most one; the product of the atomless measure charges no diagonal $u=v$.
Bounded convergence applies.

Bounded field functions with distinct stationary-root frequencies $\lambda_1\ne\lambda_2$
are orthogonal: stationarity writes their inner product as $\EE\bigl[f_1(\mathcal X)\overline{f_2(\mathcal X)} V_t(\lambda_1-\lambda_2)\bigr],$, whose
average in $t$ tends to zero by
\eqref{eq:spatial-reference-fourier-decay} and Cauchy--Schwarz.
If $A_\lambda$ has nonzero frequency $\lambda$, then $A_\lambda(T_b\mathcal X)$, $b>0$, have frequencies $\lambda/b$
and equal $L^2$ norms. Indeed, area rescaling divides $\tau_{z_t}$ by $b$ and
changes the threshold to $t/b$. It commutes with rerooting after the last
circle-average normalization, since both normalize $h(L\,\cdot+z_t)+\Qfield\log L-\gam^{-1}\log b.$. Distinct $b$
would therefore give uncountably many nonzero orthogonal vectors in
the separable space $L^2(\mathcal X)$. All nonzero coefficients vanish, leaving $Y$
measurable in $\mathcal X$.

\emph{The field invariant is constant.}
Use the root convention $h(\,\cdot+z)$ of Lemma~\ref{lem:src05-zero-cone-reroot-tail}.
For a bounded positive-scale-invariant function $G$, let $\mathcal A_t$ record the
field pair and spatial dyadic system modulo dilation and rerooting
within its selected mass-threshold square. Uniform rerooting preserves
that square. Testing stationarity against bounded $\mathcal A_t$-measurable
functions gives \begin{equation}\label{eq:spatial-reference-joint-average}
 \EE[G(\mathcal X)\mid\mathcal A_t]
 =\frac1{\area(\widehat S_t)}
       \int_{\widehat S_t}G(\mathcal X\text{ rooted at }z)\,dz.
\end{equation}
These sigma-fields decrease with $t$, so reverse martingale convergence
gives the joint averaging limit; Lemma~\ref{lem:src05-cone-average} is
the field-only case. For bounded similarity-invariant $f(\mathcal X)$ and $b\geq1$, let
$s_b(\mathcal X,z)$ record the fields on the mass-$b$ ball about $z$, modulo translation
and positive dilation. These tuples increase to the full pair, since
they contain the mass-one normalization and have diverging radii.
Choose bounded $g_b$ with $\epsilon_b=\EE|f(\mathcal X)-g_b(s_b(\mathcal X,0))|\longrightarrow0.$. By stationarity and
\eqref{eq:spatial-reference-joint-average}, the averages of $g_b(s_b(\mathcal X,z))$ converge
to bounded $A_b$ satisfying $\EE|f-A_b|\leq\epsilon_b$. Fix deterministic $r>0$. Centers whose mass-$b$ ball meets $B(0,r)$ have finite
area by Lemma~\ref{lem:src05-finite-area-exception}, applied in mass-one
normalization by covariance and simultaneous validity at rational radii.
Their contribution vanishes along the exhausting square chain of $\mathcal D$;
each square occupies a nonempty threshold interval. The remaining average
is measurable in $\mathcal D$ and the fields on $\CC\setminus B(0,r)$: test whether the exterior
ball of radius $\dist(z,B(0,r))$ has mass above $b$, then compute the tuple outside $B(0,r)$.

The exterior tails of both fields are trivial by
Lemmas~\ref{lem:src05-zero-cone-reroot-tail} and \ref{lem:src05-ig-tail}.
Independence factors exterior conditional expectations of products $u(h)v(h^{\mathrm{IG}})$;
reverse martingale convergence gives their expectations in $L^2$. Density
of finite sums of products proves joint tail triviality. Keeping the
independent $\mathcal D$ shows that $A_b$ is measurable in $\mathcal D$ alone.
Two independent copies $Y^{(1)},Y^{(2)}$ of $f(\mathcal X)$, independent of the same $A_b$, satisfy
$\EE|Y^{(1)}-Y^{(2)}|\leq2\epsilon_b\longrightarrow0.$, so $f$ is constant. Define the zero Fourier coefficient on admissible
embeddings by integrating $F(\Phi(\mathcal X,U))$ over the auxiliary law. Covariance and
stationarity of $U-s$ make this version similarity invariant, so the
preceding argument applies to $Y$. Applying it in the product output
space proves the finite-tuple claim.
\end{proof}

\begin{lemma}\label{lem:spatial-reference-centered-mesh}
Let $\mathcal H$ satisfy all the hypotheses of
Lemma~\ref{lem:src05-dyadic-cell-mesh}, and assume that its law,
with adjacency and conductances, is rotation invariant. Then almost surely $\max_{H\cap B(0,R)\ne\varnothing}\diam(H)=o(R),\qquad \max_{\operatorname{conv}(H)\cap B(0,R)\ne\varnothing}\diam(H)=o(R).$ Here $\operatorname{conv}(H)$ is the closed convex hull of $H$.
If compact sets $A_v$ satisfy
$\operatorname{conv}(A_v)\subset\operatorname{conv}(H_v)$ under a
fixed correspondence, their whole-cell mesh in centered balls is
sublinear as well.
\end{lemma}

\begin{proof}

\emph{Centered balls.}
Use one independent spatial dyadic system. Apply
Lemma~\ref{lem:src05-dyadic-cell-mesh} to each of the four quarter-turn
rotations of $\mathcal H$, keeping this same independent system.
After rotating back, it controls the original cells meeting any of
the four quarter-turn rotations of its square $S_k$.
A square of side $\ell$ containing zero contains a quadrant rectangle
whose two side lengths are at least $\ell/2$. The four rotations
therefore cover $[-\ell/2,\ell/2]^2$. Choose $k$ with
$2R\leq|S_k|<4R$. All original cells meeting $B(0,R)$ have
diameter $o(|S_k|)=o(R)$, simultaneously as $R\to\infty$. \emph{Convex hulls.}
Put $u_H=\min_{x\in H}|x|$. Given $\delta\in(0,1)$, outside the
finite family meeting a sufficiently large fixed ball the first
conclusion gives $\diam(H)\leq\delta u_H$. If
$\operatorname{conv}(H)$ meets $B(0,R)$, then
$u_H\leq R+\diam(H)$, since each point of the convex hull is at
distance at most $\diam(H)$ from every point of $H$. Thus $\diam(H)\leq\frac{\delta R}{1-\delta}.$ The excluded finite family has bounded diameters. Letting
$\delta\downarrow0$ proves the second conclusion. If $A_v$ meets
the ball, the corresponding convex hull of $H_v$ meets it and
$\diam(A_v)\leq\diam(H_v)$. This proves the last assertion.
\end{proof}

\subsection{Anchors, contacts and fine resolution}

\begin{lemma}\label{lem:spatial-reference-flag-anchors}
Let $M$ be a locally finite loopless plane triangulation whose face
boundaries have three distinct corners and whose edges have two distinct
incident faces. Give its old vertices distinct real labels. In
$\Bary(M)$, anchor an old vertex at itself, an edge midpoint at the
endpoint of least label, and a face center at the corner of least label.
Write $\alpha$ for this anchor map, $d_s$ for the degree of an old vertex
$s$ in $M$, counting edge occurrences, and $m_s$ for the number of flag
vertices anchored at $s$. For an individual edge $e$ and a face $f$, let
$x_e$ and $x_f$ be their midpoint and center. Then $\Bary(M)$ is simple and locally finite,
and $\deg_{\Bary(M)}(s)=2d_s,\qquad \deg_{\Bary(M)}(x_e)=4,\qquad \deg_{\Bary(M)}(x_f)=6,\qquad m_s\leq1+2d_s.$ Moreover, for every flag vertex $b$ and integer
$R\geq0$, $\alpha\bigl(B_{\Bary(M)}(b,R)\bigr) \subset B_M(\alpha(b),R),$ where both graph balls use graph distance.
\end{lemma}

\begin{proof}
Every flag triangle has one vertex of each of the three types: old
vertex, midpoint and face center. Every flag edge joins different types,
so there is no loop. A corner occurs once in a face boundary, as does an
individual edge. Each corner--midpoint, corner--center or midpoint--center
incidence therefore gives a single edge. Parallel edges of $M$ have
different midpoints, so they do not give parallel flag edges.

At $s$ there are $d_s$ midpoint neighbors and $d_s$ face-center neighbors.
An edge midpoint has two endpoint neighbors and two incident face-center
neighbors. A face center has three corner neighbors and three midpoint
neighbors. These counts prove the degree formulas and local finiteness.
Only $s$ itself, the $d_s$ incident midpoints and the $d_s$ incident
face centers can anchor at $s$. This proves the bound on $m_s$. The anchors of a corner--midpoint edge are endpoints of the same
original edge. The anchors of either of the other two types are corners
of the same triangular face. They are therefore equal or adjacent in
$M$. Project a path of at most $R$ flag edges and remove consecutive
repeated anchors. The resulting $M$ walk has at most $R$ edges, proving
the ball inclusion.
\end{proof}

\begin{lemma}\label{lem:spatial-reference-contact-refinement}
Let $M$ satisfy the hypotheses of
Lemma~\ref{lem:spatial-reference-flag-anchors}, with its anchor map
$\alpha$ and multiplicities $m_s$.
Let $(A_s)$ and $(L_s)$ be locally finite coverings of $\CC$ by compact
connected sets with positive area, nonempty interiors and pairwise
zero-area intersections within each covering. Assume adjacent vertices
of $M$ have intersecting cells in both coverings and
$\operatorname{conv}(A_s)\subset\operatorname{conv}(L_s)$.
Suppose each parent cell has an assigned oriented frame and that the
frames and ordered labels are Borel functions of the input, transported
by orientation-preserving similarities.
Then there are Borel paired coverings $(A'_b),(L'_b)$ with associated
map $\Bary(M)$ such that, for $s=\alpha(b)$, $A'_b\subset A_s,\quad \partial A_s\subset A'_b,\quad \area(A'_b)=\frac{\area(A_s)}{m_s},\quad \operatorname{conv}(A'_b)=\operatorname{conv}(A_s),$ and the same identities hold for $L'_b,L_s$.
The fragments are compact, connected, have nonempty interiors and
retain all chosen individual-edge contacts. They are covariant under
the stated similarities.

For either parent covering, write $S_R(s)=\max_{t\in B_M(s,R)}\frac{\diam(A_t)^2}{\area(A_t)},\qquad V_R(s)=\sum_{t\in B_M(s,R)}(1+d_t),$ using $L_t$ in place of $A_t$ for the second covering. The corresponding
quantities $S'_R,V'_R$ for the refined graph and cells satisfy, for
$s=\alpha(b)$, $S'_R(b)\leq2S_R(s)V_R(s),\qquad V'_R(b)\leq14V_R(s)^2.$ If the enlarged parent cells have sublinear whole-cell mesh and the
pair $(A,L)$ has the paired long-segment path property on $M$, then
$(A',L')$ has that property on $\Bary(M)$.
\end{lemma}

\begin{proof}

\emph{A common null spine.}
For $x\in\partial A_s$, approximate $x$ from outside $A_s$. Local finiteness and
closedness yield another cell containing $x$, so $\partial A_s\subset\bigcup_{t\ne s}(A_s\cap A_t),$ a null set.
Normalize the assigned frame by diameter and its minimal boundary point.
For the normalized cell $C$, remove interiors of all aligned closed
dyadic squares contained in $C$. The residual $N(C)$ contains $\partial C$ and
is connected: maximal squares in each finite removal have disjoint
interiors, and each retained square boundary connects its attachments.
The finite residual continua decrease. Their intersection $N(C)$ is null,
since only the null parent boundary and dyadic grid lines remain. For $m$ fragments, cut at vertical area quantiles $q_i$ of $C$ at
fractions $i/m$ and adjoin $N(C)$ to each closed strip. Vertical lines are
null, so areas are equal and intersections are null. Every interior
point reaches its first vertical exit from $C$, hence $\partial C$ and the
spine, within its strip; this proves connectedness. Positive strip area
and the null parent boundary give nonempty interior.

Closed-square inclusion is a closed test; finite removals are Borel,
and their decreasing compact residuals converge in Hausdorff distance.
Integration makes area distributions and their quantiles Borel, hence
also the strip intersections. Undoing the frame normalization gives
similarity covariance. \emph{All edge contacts survive.}
For each individual edge $e=st$ choose the lexicographic minimum of $A_s\cap A_t$
in the earlier endpoint's frame. If interior to $A_s$, connect it to
$\partial A_s$ by its maximal positive vertical segment. Adjoin the spine and
these finitely many null segments to all $m_s$ equal-area pieces, ordered
by anchored old, midpoint and face labels. This gives $A'_b$; repeat for
$L$. Fragments at one anchor share the spine. By
Lemma~\ref{lem:spatial-reference-flag-anchors}, adjacent anchors in $\Bary(M)$
are equal or adjacent in $M$, so their fragments share the chosen
contact. Finite refinement preserves local finiteness, covering and
null overlap. Boundary retention gives the claimed hull and diameter,
using $\operatorname{conv}(\partial C)=\operatorname{conv}(C)$. Compact intersections, first-exit tests and ordered labels
make all choices Borel in the transported frames.

\emph{Neighborhood estimates.}
The anchor projection sends a radius-$R$ flag ball into the
corresponding $M$ ball. The ratio of a fragment's squared diameter
to area is $m_t$ times the parent ratio at its anchor $t$. Since
$m_t\leq1+2d_t\leq2V_R(s)$, this proves the bound for $S'_R$.
The sum of $1+\deg$ over all fragments anchored at $t$ is at most $(1+2d_t)+5d_t+7d_t=1+14d_t.$ Summing over the projected ball bounds $V'_R$ by $14V_R(s)$,
and therefore by $14V_R(s)^2$.

\emph{The barycentric line lift.}
Lemma~\ref{lem:spatial-reference-centered-mesh} gives sublinear small
parent mesh. For fixed $\varepsilon>0$ and sufficiently large $R$, no parent meeting
$B(0,R)$ contains a segment of length $\varepsilon R$. Thus each incident small parent
has another incident parent, and the parent path property makes its
enlarged cell meet the segment. For two incident fragments, join equal
anchors through their old vertex; otherwise use the parent path.
Every enlarged cell on that path meets its boundary on the segment,
so every fragment at its anchor meets the segment. Replace each parent
edge by the two flag edges through its midpoint and connect endpoint
fragments to their old anchors. Loop erasure gives the required path,
uniformly over segments of the specified length.
\end{proof}

\begin{lemma}\label{lem:spatial-reference-cone-resolution}
In Construction~\ref{constr:reference-laws} under $\ConeLaw$, suppose
a Borel similarity-covariant unit-rate cell rule returns a map $M$
with a vertex-to-old-vertex anchor map $\alpha$, locally finite parent
coverings $(A_s),(L_s)$ by nonempty compact cells, and positive-area
compact refinements $(A'_b),(L'_b)$. Suppose also that an oriented
plane packing with centers $o(b)$ is chosen as a Borel function of
this input. Assume:
\begin{enumerate}[label=(\roman*)]
\item The parents have sublinear whole-cell mesh, the curve anchor
$\eta(s)$ belongs to $A_s$, and
$\operatorname{conv}(A_s)\subset\operatorname{conv}(L_s)$ for every $s$.
\item Each refined cell is contained in the parent at its old-vertex
anchor. The packing satisfies the two almost sure comparisons in
Theorem~\ref{thm:cell-packing-comparison}, using $A'_b$ as its
small reference cell.
\end{enumerate}
At rate $2^m$, apply this rule to the input with quantum-area unit
$2^{-m}$ and transport the packing back to the original coordinates.
Then, uniformly over flag vertices whose curve anchors lie in a fixed
compact set, both refined-cell diameters, packing disk diameters and
distances from packing centers to curve anchors tend to zero in
probability. The same conclusion holds for a fixed random compact set
and after a fixed absolutely continuous change of the full input law.
\end{lemma}

\begin{proof}

\emph{The rescaled input has the unit-rate law.}
Set $b_m=2^{-m}$ and $r_m=R(b_m)$ in Lemma~\ref{lem:src05-cone-scales}, with $\alpha=0$ and
$\beta=\gam$. The rescaled tuple is $h_{b_m},\qquad h^{\mathrm{IG}}(r_m\,\cdot),\qquad \eta_{b_m}(t)=r_m^{-1}\eta(b_mt),\qquad b_m^{-1}U.$ Its law is unchanged: conditional on
$h$, similarity invariance preserves the independent imaginary field,
and dyadic reindexing preserves the marked auxiliary law. Joint area
and boundary-length scaling gives boundary process $b_m^{-1/2}Z(b_m\,\cdot)$. Returning to
physical time and original jump units therefore gives exactly $W^m$ of
Construction~\ref{constr:reference-laws}. All physical times and least-time anchor choices are transported
by this same positive time dilation. The cell rule and packing
are transported back by multiplication by $r_m$.
Lemma~\ref{lem:src05-cone-radius}, applied between $b_m$ and $1$,
gives, for each $\delta\in(0,1/(\gam\Qfield))$, $\PP\left[ b_m^{1/(\gam\Qfield)+\delta}\leq r_m \leq b_m^{1/(\gam\Qfield)-\delta}\right]\longrightarrow1.$ Here $R(1)=1$ in the circle-average embedding. In particular
$r_m\to0$ in probability.

\emph{Compact estimates.}
For a unit-rate output set  $a(R)=\max_{A_s\cap B(0,R)\ne\varnothing}\diam(A_s)$ and $\ell(R)=\max_{L_s\cap B(0,R)\ne\varnothing}\diam(L_s).$  Both errors are $o(R)$. If $\eta(\alpha(b))\in B(0,R)$, the small
parent meets the ball, and both parent diameters are $o(R)$ by convex-hull
containment and Lemma~\ref{lem:spatial-reference-centered-mesh}.
Fragments and centroids lie within $o(R)$ of the anchor and in $B(0,2R)$
eventually. Hypothesis (ii) gives $\max_{\eta(\alpha(b))\in B(0,R)} |o(b)-\eta(\alpha(b))|=o(R).$ Centers eventually lie in $B(0,3R)$;
the disk-mesh bound for disks meeting $B(0,3R)$ bounds their diameters by $o(R)$. Enclose the compact set in $B(0,L)$ with deterministic $L\geq1$. Evaluate
unit-rate errors at $L/r_m$ and multiply by $r_m$. Dependence of $r_m$ on
the output is harmless: for each $e(R)=o(R)$ define $q(T)=\sup_{R\geq T}\frac{e(R)}R.$ Every rescaled output
has the same marginal law of $q(T)$. For $\epsilon>0$ the chance of physical
error exceeding $\epsilon$ is at most $\PP[L/r_m<T]+\PP[q(T)>\epsilon/L].$ Send $m\to\infty$, then $T\to\infty$.
A fixed random compact set is enclosed in $B(0,L)$ outside arbitrarily
small probability, reducing it to this deterministic-ball bound.

\emph{Fixed weighting.}
Let $D$ be a nonnegative density of mean one on the full input.
For any failure event $E_m$ and $A>0$, $\EE[D\mathbf1_{E_m}] \leq A\PP(E_m)+\EE[D\mathbf1_{\{D>A\}}].$ First let $m\to\infty$, then $A\to\infty$. The unweighted
convergence in probability therefore holds under the weighted
law as well. The same ball enclosure treats its random compact set.
\end{proof}

\subsection{Moment estimates for geometric source sets}

\begin{definition}\label{def:spatial-reference-sources}
List the jump times of $Y$ from
Lemma~\ref{lem:spatial-reference-scalar-inputs} as $(t_i)_{i\in\mathbb Z}$.
Replace a $c$ jump at $t_i$ by $-e_1$ at $t_i$ and $-e_2$ at
$(t_i+t_{i+1})/2$, and retain $a,b$ jumps at their original times.
Recenter this expanded path $X$ at zero. Write $J$ for its jump set,
$J_q^\pm$ for its $\pm e_q$ times, and $J^-=J_1^-\cup J_2^-$.
For $j\in J_q^-$ let $p_q(j)$ be its preceding $q$-downstep and set $I_j=[p_q(j),j],\qquad S_j=\eta(I_j),\qquad a_j=\area(S_j),\qquad \rho_j=\diam(S_j)^2/a_j.$ For $u\leq t$, let $N_q[u,t]$ be the maximum number of $q$-upsteps
in an interval contained in $[u,t]$ having no $q$-downstep, and put $\Delta_q[u,t]=\sup_{v\in[u,t]} |(B^q-X^q)(v)-(B^q-X^q)(u)|+N_q[u,t]+2.$ For an integer $d\geq1$ and $u\in J$, define
\begin{align*}
 \tau_{d,q}(u)&=\inf\{t\in J_q^-:t>u,
    \inf_{v\in[u,t]}(B^q_v-B^q_u)<-d\Delta_q[u,t]\},\\
 \delta_{d,q}(u)&=d\Delta_q[u,\tau_{d,q}(u)],\\
 V_{d,q}(u)&=\{j\in J_q^-\cap[u,\tau_{d,q}(u)]:
 B^q(I_j)\cap[B^q_u-\delta_{d,q}(u),B^q_u+\delta_{d,q}(u)]
                      \ne\varnothing\},\\
 V_d(u)&=V_{d,1}(u)\cup V_{d,2}(u),\qquad
 F_d(j)=\bigcup_{u:j\in V_d(u)}V_d(u).
\end{align*}
An empty exit set has infimum $\infty$; the following lemma gives
finite exits. Define $C_d^0(j)=\{j\}$,
$C_d^{r+1}(j)=\bigcup_{x\in C_d^r(j)}F_d(x)$, and $Z_0=\{j\in J^-:0\in I_j\},\qquad Q_r^d=\bigcup_{j\in Z_0}C_d^r(j).$ All coordinate images of $X$ use its right-continuous values, including
at left endpoints; no incoming segment is adjoined there.
\end{definition}

\begin{lemma}\label{lem:spatial-reference-source-moments}
Under $\ConeLaw$, all the exits, incidence sets and finite iterates
in Definition~\ref{def:spatial-reference-sources} are finite almost surely.
The two coordinate families of sources form locally finite coverings
of the plane,
and $0<a_j<\infty$ for every $j$. For every fixed pair of integers
$d\geq1$, $r\geq0$, and every $p>0$, $\EE_{\ConeLaw}\left[ \left((1+|Q_r^d|)\max\{1,\max_{j\in Q_r^d}\rho_j\}\right)^p \right]<\infty.$ Both coordinates of $X$ reach arbitrarily low levels in both time
directions. The relations $F_d$ are reflexive and symmetric, increase
with $d$, and each $F_d(j)$ is connected in the source graph of
Lemma~\ref{lem:spatial-reference-source-stars}.
\end{lemma}

\begin{proof}

\emph{Finite word bounds.}
Theorem~\ref{thm:src05-zero-cone-walk} applies to every test below
only after complete original blocks are retained in its dyadic window.
For all sufficiently large integers $k$, outside probability
$C2^{-ck}$, simultaneously in $q$,
\begin{equation}
 N_q[-2^k,2^k]\leq Ck,
 \quad
 J_q^-\cap[x-4\cdot2^{k/4},x)\ne\varnothing
 \quad (|x|\leq2^{k-1}). \label{eq:spatial-reference-run-clock}
\end{equation}
Here is the local comparison explicitly. In $I(2k+6)$ test for a
$c$-free run with more than $Lk$ letters or a $c$-free time interval
of length $g=2^{k/4}$. The test is unchanged by shifting the input and
its root interval together by any $s\in I(0)$, so its existential
version is the same local event. Under $\RefLaw$, enclosing the root
interval in $[-2^{2k+6},2^{2k+6}]$ bounds its probability by $C2^{2k+6}(2/3)^{Lk-3} +C(1+2^{2k+6}/g)e^{-g/12}.$ The second term uses a mesh of spacing $g/4$: every empty interval
contains a mesh interval of length $g/4$.
Choose $L$ large enough to absorb the exponential window factor and
fourth-root loss. The uniform position in $I(2k+6)$ gives containment
failure $O(2^{-k})$. Removing the at most two incomplete endpoint
$c$ blocks from an expanded run leaves at most three original
$c$-free runs, proving the first assertion of \eqref{eq:spatial-reference-run-clock}.
Two successive $c$-containing buffers before $x$ put both the original
first decrement and its second midpoint decrement before $x$, proving
the second assertion.

We shall also use the following clock bound. For any fixed $u,A>0$
there are $b,C>0$ such that, except with probability $CM^{-A}$,
every $j\in J^-\cap[-M^u,M^u]$ has
\begin{equation}
 M^{-b}\leq |I_j|\leq C\log M,
       \qquad I_j\subset[j-C\log M,j]. \label{eq:spatial-reference-physical-intervals}
\end{equation}
To obtain any prescribed polynomial error, take a dyadic window of
length $M^v$, with $v$ sufficiently large in terms of $A,C_0,u$.
Under $\RefLaw$, a union bound for Poisson pairs at distance less than
$M^{-b}$ is $O(M^{2v-b})$, while $c$-free intervals of length
$C\log M$ have probability $O(M^v e^{-C\log M/12})$.
Choose first $v$, then $b,C$. The same local comparison and its
containment error prove these tests under $\ConeLaw$.
Expanded spacings are at least half a neighboring original spacing,
and two $c$ buffers bound the previous same-coordinate downstep.
This proves \eqref{eq:spatial-reference-physical-intervals} with complete midpoint blocks included.

\emph{A fixed-band count bound.}
For clarity we give the combinatorial estimate which pays for the
inverse union in $F_d$. At bandwidth $h\in\mathbb N$, let
$A^h_q(u)$ select downsteps $j\geq u$ before the first $X^q$ value
strictly below $X^q(u)-h$, with
$X^q(I_j)\cap[X^q(u)-h,X^q(u)+h]\ne\varnothing$.
Set $A^h(u)=A^h_1(u)\cup A^h_2(u)$ and
$W^h(j)=\bigcup_{u:j\in A^h(u)}A^h(u)$.
Then for $h=k^2$,
\begin{equation}
 \ConeLaw\big[\exists j\in J^-\cap[-2^k,2^k]:
 |W^{k^2}(j)|>k^{19}\text{ or }
 W^{k^2}(j)\not\subset[-2^{33k},2^{33k}]\big]
                      \leq C2^{-ck}. \label{eq:spatial-reference-fixed-witnesses}
\end{equation} Under iid original letters, a block-boundary coordinate has steps
$-1,0,1$ with probabilities $1/3$. Killed at $-H$, its expected visits to
$y>-H$ from $y$ equal $3(y+H)$, since gambler's ruin gives escape probability
$1/[3(y+H)]$. Occupation of $[-H,H]$ has uniform mean at most $9H^2$ and tail $2\exp(-cv/H^2)$
at $v$ visits, by Markov's inequality in blocks of $18H^2+1$ visits.
The killing-time tail is at most $CH/\sqrt{n+1}+Ce^{-cn}$: deleting zero increments leaves
at least $n/3$ steps except with exponential error, and reflection with
$\binom{2m}{m}4^{-m}\leq C/\sqrt{m+1}$ bounds the remaining simple-walk tail.

Each block has at most two expanded jumps, within one of its
block-boundary coordinate. With $H=10h+10$, forward strip occupation $V^+$
bounds $|A_q^h(u)|$ by $1+2V^+$: assign each selected downstep to its predecessor;
apart from the first, these predecessors lie in the strip, with at
most two assignments per block. If the preceding $q$-downstep of $j$
is within $2h$ expanded steps, anchors satisfying $j\in A^h(u)$ number at most
$2V^-$. Here $V^-$ is reverse occupation from the block of $j$, killed
at $-H$: band intersection places anchors within $3h+2$ of the target,
and no exit keeps intermediate blocks above the target minus $4h+3$. For targets in $[-2^k,2^k]$, the preceding $c$ lies within $h$ original
letters with failure $C2^k(2/3)^{h-1}$, and reverse killing occurs within $e^{k^2}$
blocks with failure $C2^kH e^{-k^2/2}$. All forward and reverse occupations in that
window are at most $k^8$ with failure $C(2^k+e^{k^2})e^{-ck^4}$. The resulting $2k^8$ anchors
each contribute at most $2+4k^8$ labels, giving $|W^{k^2}(j)|\leq k^{17}$ with failure $Ce^{-ck^2}$.
These scalar bounds require no coordinate independence.

To transfer the count, retain just complete original blocks in
$I(40k)$ and use the finite no-exit and band tests for memberships
$j\in A^h(u)$. A predecessor before $u$ need not be known: its
interval contains $u$, so the band test is automatic.
The resulting inner sets are subsets of $W^h$ and increase with the
window. The bad inner count is a local shifted-existential event.
Under $\RefLaw$, the number of original Poisson jumps in
$[-2^k-1,2^k+1]$ exceeds $2^{2k}$ with superexponentially small
probability. Otherwise its target indices have absolute value at
most $2^{2k+3}$. Apply the preceding iid bound at $2k+3$; monotonicity
in bandwidth and $k^{19}\geq(2k+3)^{17}$ give a bad probability
$Ce^{-ck^2}$. The local comparison gives $2^{40C_0k}(Ce^{-ck^2})^{1/4}+2^{-40k/C_0} \leq C'2^{-c'k}.$ 
Here is why the inner sets equal the full sets at these targets.
Lemma~\ref{lem:spatial-reference-scalar-inputs} and the clock buffers
give, with failure $C2^{-ck}$, all target intervals in
$[-2^{2k},2^{2k}]$, with $|X|\leq2^{2k}$ there;
$|X|\leq2^{9k}$ on $[-2^{16k},2^{16k}]$; and, in each coordinate,
a negative-time value below $-2^{4k}$ before $-2^{2k}$ and a
positive-time value below $-2^{10k}$ after $2^{16k}$ but before
$2^{32k}$. Band intersection forces an anchor height within
$2^{2k}+k^2$ of zero. The negative-time low value excludes every
anchor before $-2^{16k}$, since its exit would precede the target.
The positive-time low value forces every remaining exit before
$2^{32k}$. Two outer original-jump buffers put all these blocks
strictly inside $[-2^{33k},2^{33k}]$.
This interval is contained in $I(40k)$ except with probability
$O(2^{-7k})$. The finite inner tests therefore recover every
contributing anchor and output, proving \eqref{eq:spatial-reference-fixed-witnesses}.

\emph{Adaptive exits and inverse anchors.}
Combining the scalar estimates, \eqref{eq:spatial-reference-run-clock} and $\|X-Y\|_\infty\leq1$,
and summing over scales $m\geq k$, gives an event of probability
at least $1-C2^{-ck}$ on which, for every such $m$ and both coordinates,
\begin{gather}
 \sup_{|t|\leq2^m}\|B_t\|_\infty\leq m2^{m/2},\qquad
 \sup_{|t|\leq2^m}\|X_t-B_t\|_\infty\leq Cm,\qquad
 N_q[-2^m,2^m]\leq Cm,\\
 \inf_{[0,2^m]}B^q\leq-2^{m/4},\qquad
 \inf_{[-2^m,0]}B^q\leq-2^{m/4},
 \quad\text{and \eqref{eq:spatial-reference-run-clock} holds at scale }m. \label{eq:spatial-reference-all-scales}
\end{gather}
In particular $X$ has the required bilateral low levels.
For $|u|\leq2^l$, the low value at scale $8l$ and the upper bound
at scale $l$ force an intervening $q$-downstep satisfying the strict
adaptive exit. The error oscillation and run count up to that time
are $O(l)$, whereas the decrease is at least
$2^{2l}-2^l-O(l)$. Thus, for $l$ sufficiently large depending on $d$,
\begin{equation}
 \tau_{d,q}(u)\leq2^{8l},\qquad \delta_{d,q}(u)\leq C_dl.
                                                                    \label{eq:spatial-reference-exits}
\end{equation}
Local jump finiteness makes the first successful discrete exit a
minimum. Almost surely \eqref{eq:spatial-reference-all-scales} holds eventually, proving all exits
finite simultaneously.

Fix $|j|\leq2^k$. Its full interval lies in
$[-2^{2k},2^{2k}]$, where $|B|\leq2^{2k}$.
Suppose $j\in V_d(u)$ and $2^{l-1}\leq|u|\leq2^l$ with
$u<-2^{16k}$. Band intersection and \eqref{eq:spatial-reference-exits} imply
$|B^q_u|\leq2^{2k}+C_dl$ in the coordinate of $j$.
The negative-time low value at scale $l-1$ occurs strictly between
$u$ and $-2^{2k}$ and is at most $-2^{(l-1)/4}$.
At a downstep attaining the corresponding $X^q$ level, the decrease
from $B^q_u$ exceeds $d\Delta_q$ in absolute value, since $2^{(l-1)/4}>2^{2k}+C'_dl\qquad(l\geq16k)$ for all sufficiently large $k$.
This would make the exit precede $j$, a contradiction.
Hence every inverse anchor is in $[-2^{16k},2^k]$.
Equation \eqref{eq:spatial-reference-exits} bounds all its exits by $2^{128k}$ and its
bands by $C_dk$. The predecessor bound \eqref{eq:spatial-reference-run-clock} at scale $256k$ puts
every selected full interval in $[-2^{256k},2^{256k}]$.

On that last window let $E$ bound the error oscillation and $R$
the positive-run count; both are $O(k)$.
Before an adaptive exit each downstep satisfies
$X^q(t)-X^q(u)\geq-\delta_{d,q}(u)-E$.
Between downsteps the coordinate is nondecreasing, and the terminal
downstep costs at most one. Thus all selected times precede the
fixed $X$ exit below $-h$ if
$h\geq d(E+R+2)+E+1$.
The full predecessor intervals give the corresponding fixed-band
intersection. For large $k$ this $h$ is at most $k^2$, so
\begin{equation}
 F_d(j)\subset W^{k^2}(j),\qquad |F_d(j)|\leq k^{19},\qquad
 F_d(j)\subset[-2^{33k},2^{33k}] \label{eq:spatial-reference-adaptive-envelope}
\end{equation}
simultaneously for $|j|\leq2^k$, except with probability $C_d2^{-c_dk}$.
This proves finiteness of every inverse union, by summability.
The at most four seeds in $Z_0$ lie in $[-2^k,2^k]$ on the same
event, using \eqref{eq:spatial-reference-run-clock} just before and after zero, including a possible
downstep at zero. Iterating \eqref{eq:spatial-reference-adaptive-envelope} at scales $k,33k,\ldots,33^{r-1}k$
gives $|Q_r^d|\leq C_r k^{19r},\qquad Q_r^d\subset[-2^{33^rk},2^{33^rk}],$ with failure $C_{d,r}2^{-c_{d,r}k}$.

\emph{Uniform geometric shapes.}
For any fixed $u,b,A>0$, we claim
\begin{equation}
 \ConeLaw[\exists I\subset[-M^u,M^u],\ |I|\geq M^{-b}:
  \diam(\eta(I))^2/\area(\eta(I))>M]\leq C M^{-A}. \label{eq:spatial-reference-all-shapes}
\end{equation}
Use the $r$-embedding of Lemma~\ref{lem:src05-cone-scales} with
$r=M^D$ and normalize space by $r$.
On the unit disk the resulting field $H$ has covariance
$-\log|z-w|$ and the quantum measure is $M^{\gam\Qfield D}\mu_H$.
The independent curve retains its unparameterized law, conditional
on this field-dependent scale.
Lemma~\ref{lem:src05-gmc-ball-moments} at exponents $-1$ and $5/4$
gives respectively $\zeta_{\gam}(-1)=-14/3$ and
$\zeta_{\gam}(5/4)=25/12$.
The circle-average and Wick normalizations agree on the interior
of this disk, since the covariance correction there is zero. There are $O(M^2)$ lattice balls of radius $(8M)^{-1}$ covering
all possible balls of radius $M^{-1}$ in $B(0,1/2)$ from inside.
Their masses are all at least $M^{-a}$ except with probability
$CM^{-a+20/3}$, by the negative moment and Markov's inequality.
Choose $a>A+10$, then $D$ with $\gam\Qfield D-a>u+1$.
Ball absorption, Lemma~\ref{lem:src05-sle-ball-absorption}, with
parameter $1/2$ and $\epsilon=M^{-1}$, shows that any segment from
zero reaching radius $1/2$ absorbs one such ball. Its quantum
duration would exceed $M^u$.
Thus the entire normalized range in $[-M^u,M^u]$ lies in
$B(0,1/2)$, except with the prescribed polynomial error.

Put $v=b+\gam\Qfield D$. A lattice of mesh $\rho=M^{-B_*}$
has $O(\rho^{-2})$ balls of radius $3\rho$ covering every set of
diameter at most $\rho$ in this half disk.
The positive $5/4$ moment bounds the probability that one of these
balls has mass at least $M^{-v}$ by $C M^{5v/4}\rho^{25/12-2}=C M^{5v/4-B_*/12}.$ Choose $B_*$ so large that this is at most $CM^{-A-3}$.
Every interval in \eqref{eq:spatial-reference-all-shapes} then has normalized diameter
$l\in(M^{-B_*},1]$.
Use ball absorption again with parameter
$\vartheta=1/(8B_*+1)$ and $\epsilon=M^{-1/8}$.
If $l\geq\epsilon^{1-\vartheta}$ it contains an $\epsilon$ ball;
otherwise use the ball radius $l^{1/(1-\vartheta)}$.
In both cases its shape ratio is at most $\pi^{-1}\max\{M^{1/4},M^{2B_*\vartheta/(1-\vartheta)}\} =\pi^{-1}M^{1/4}<M.$ All curve events have arbitrarily high polynomial probability.
This proves \eqref{eq:spatial-reference-all-shapes}. Taking $M=2^n$ and summing also proves positive
finite area simultaneously for every nondegenerate bounded interval.
Such an interval contains an absorbed ball, so its range has nonempty
interior.

Choose $k=\lceil\alpha\log_2M\rceil$ with $\alpha$ large enough for the desired tail power.
The incidence bound, \eqref{eq:spatial-reference-physical-intervals}
and \eqref{eq:spatial-reference-all-shapes} apply simultaneously to
$Q_r^d$ in its polynomial window, with polynomially bounded interval
lengths. Thus for every $A>0$, $\ConeLaw\left[ (1+|Q_r^d|)\max\{1,\max_{j\in Q_r^d}\rho_j\}>M^2\right] \leq C_A M^{-A}$ for large $M$, since cardinality
grows only polynomially in $\log M$. Tail integration gives all moments. \emph{Source geometry and connected incidence.}
Properness in both time directions follows from
Lemma~\ref{lem:src05-sle-symmetries} and is preserved by the area
clock. It gives local finiteness of the two interval-range covers.
Within each coordinate, disjoint-time ranges overlap in zero area:
in the Lebesgue-area clock this follows by additivity of duration,
first for rational intervals, then for all intervals by containment.
It also implies null boundaries. Indeed, a boundary point of one
closed range belongs to a different range by local finiteness of
the covering; those intersections are null.

For fixed $u,q$, put $a=B^q_u-\delta_{d,q}(u)$,
$b=B^q_u+\delta_{d,q}(u)$. Before the terminal exit all downstep
intervals strictly after the first stay above $a$.
Between consecutive selected intervals, any omitted intervals must
therefore lie entirely above $b$. The last crossing of $b$ in the
first selected interval and the first crossing in the next witness
an equal-running-minimum edge. Consecutive downsteps instead have
overlapping intervals. Thus $V_{d,q}(u)$ is source-graph connected.
The first selected interval of each coordinate contains $u$,
joining the two lists. Every list used in $F_d(j)$ contains $j$,
so their union is connected. Reflexivity uses the anchor $u=j$;
symmetry uses the shared-anchor definition. Increasing $d$ delays
exits and enlarges their bands, proving monotonicity.
\end{proof}

\subsection{The original-map cell construction}

\begin{lemma}\label{lem:spatial-reference-original-sewing}
Under $\ConeLaw$, the expanded walk of
Definition~\ref{def:spatial-reference-sources} has a locally finite
plane triangle sewing $H$ with vertex labels $J^-$.
Its original-block contractions give the original older-face sewing
as a locally finite loopless plane triangulation $M$.
Writing $\beta:V(H)\to V(M)$ for the vertex quotient, each fiber
is finite and has $H$-diameter at most two.
The least-physical-time representatives form a set
$\mathcal V_{\mathrm{rep}}\subset J^-$, and every $M$ edge has its two
representatives at $H$-distance at most three.
The construction is Borel and retains individual parallel edges,
cyclic orders, and the head after every complete original block.
All these data commute with the coupled physical-time shift under
spatial rerooting in Theorem~\ref{thm:src05-zero-cone-walk}.
\end{lemma}

\begin{proof}

\emph{Expanded triangles and finite stars.}
Lemma~\ref{lem:spatial-reference-source-moments} supplies the bilateral
low-level hypothesis of Setup~\ref{setup:src05-sewing}.
Apply Lemma~\ref{lem:src05-sewing-contraction} to its deterministic
axial inverse. For $u\in J$ and $q=1,2$, let $f_q^l(u)=\min\{t\in J:t>u,\ X^q(t)=X^q(u)-l\}, \qquad l=1,2.$ Following the two frontier endpoints until they close labels the
triangle born at $u$ by
\begin{equation}
 \begin{cases}
 \{u,f_1^1(u),f_2^1(u)\},&u\text{ is a downstep},\\
 \{f_q^1(u),f_q^2(u),f_{3-q}^1(u)\},&u\text{ is a }q\text{-upstep}.
 \end{cases} \label{eq:spatial-reference-triangles}
\end{equation}
For an upstep, the old endpoint opposite the new head is one tree
edge below the new endpoint, explaining the second closing level.
For a downstep, that opposite endpoint closes at $u$ itself.
This proves \eqref{eq:spatial-reference-triangles} directly from the inverse rule, including the rotations. Every corner in \eqref{eq:spatial-reference-triangles} belongs to
$V_d(u)$ for $d\geq1$: before a decrease of $l\leq2$, the $X^q$ decrease is at most
$l$, and the $B^q$ decrease at most $l$ plus error oscillation bounded
by $d\Delta_q$. The strict exit has not occurred and the endpoint remains
in-band. The downstep $u$ is in its own band. Hence every $H$ edge
is an $F_d$ incidence.

There is also a finite certificate for the full star at each $j$.
An incident triangle has birth $u\leq j$; if $u<j$, \eqref{eq:spatial-reference-triangles} gives
$j=f_q^l(u)$ for some $l\leq2$, so $X^q(u)=X^q(j)+l$ and the
path has not yet hit $X^q(j)$ between $u$ and $j$.
Choose separately $a_q<j$ with $X^q(a_q)<X^q(j)$.
No triangle with $u<\min(a_1,a_2)$ can be incident to $j$.
Inspect the finitely many intervening births and their finite closing
times. This certifies the complete star, not just present edges.
Iteration certifies every finite-radius $H$ ball.
It proves finite degrees counting multiplicity and finite determination
of the rotations. The contour trees also give a proper plane realization.
Their future ancestor rays coalesce: for finitely many contour vertices,
a future scalar minimum below all their levels supplies a common
ancestor. Each tree is therefore one-ended. Removing finitely many
vertices leaves only finitely many vertices in its finite components,
by finite degrees. The radial edges join the two infinite tree
components outside any such finite set, since the two coordinate
downstep sets are unbounded. Hence $H$ is one-ended.
Exhaust finite pieces, fill their finite complementary components,
and draw successive boundary annuli outside the preceding disk,
retaining the inverse-sewing rotations. This gives a plane drawing
with no finite accumulation points. We use this topological drawing
for the contractions; it need not follow the curve ranges.

\emph{Matching decisions and sealed components.}
For an original $c$ at $t$, let $s$ be its midpoint, $v=f_1^1(s)$ and $w=f_2^1(s)$.
Its triangles $\{t,s,v\}$ and $\{s,v,w\}$ form the quadrilateral $(t,s,w,v)$ with diagonal
$sv$. The matching pushes $A$ and $D$ of types $a$ and $b$ for
this $c$ exist by past low levels. In the frontier stacks, $a$
pushes first, $b$ second, and $c$ pops both; exposed edges retain
their creating faces. Thus the older face times are $A,D$, and
Lemma~\ref{lem:src05-sewing-contraction} merges $s$ with $v$ for
$A<D$, or $t$ with $w$ for $D<A$, with its prescribed side pairings.
Finite matching and closing times certify every decision. Insert these merge arcs in their quadrilateral interiors, and orient
each from its earlier endpoint to its later endpoint.
Each vertex has at most one outgoing arc, at its own original $c$
block. An undirected cycle would have an earliest vertex with two
outgoing arcs. Thus the merge graph is a forest. Complete any finite consecutive word to a quadrant excursion by
prepending enough $a$ and $b$ letters, raising the smaller endpoint
coordinate to the larger, and appending $c$ letters to zero.
Arbitrarily large buffers preserve all internal matching, closing-time
and full-star certificates. Theorem~\ref{thm:combinatorial-encoding}
and Lemmas~\ref{lem:src05-sewing-contraction},
\ref{lem:src05-sewing-local-bounds} then apply to the retained interval;
every fully certified star is internal.

If two vertices in a merge component had $H$-distance greater than
four, certify a finite merge path between them and the full radius-four
ball at the first vertex. Complete this certificate to a finite
excursion. The two vertices lie in one finite contraction fiber;
each is within two of its section point by
Lemma~\ref{lem:src05-sewing-local-bounds}(iii), a contradiction.
Every component thus lies in a finite radius-four ball.
Its complete incident stars certify all possible merge arcs touching
that ball, so the entire component can now be sealed in finite time.
Copy this sealed certificate into a finite completion.
Every preimage in this fiber is internal, so the boundary-compatible
section can be chosen at any specified member of the fiber.
The same distance-two bound then proves its diameter is at most two.
For two different sealed fibers joined by a retained edge, the
length-three section bound in
Lemma~\ref{lem:src05-sewing-local-bounds}(i) applies with their chosen
representatives. Certifying a radius-three ball excludes any failure
of that bound after transplantation. This proves the asserted lift. Impose the prescribed side pairings on nondeleted edges at each
$c$ block. An edge class has endpoints in two fixed finite vertex
fibers and is finite, since these meet finitely many $H$ edge ends.
Complete stars and sealed neighboring fibers certify the class.

\emph{The original plane sewing.}
The finite merge trees are disjoint and locally finite in the proper
drawing of $H$. Give each a disjoint disk neighborhood and shrink
it to a vertex, retaining the circular order of its incident stubs.
Each contracted quadrilateral leaves two designated digons.
A nondeleted edge cannot become a loop: its two endpoint fibers
and its own star would provide a finite certificate for a loop in
a completed finite loopless sewing.
Every designated digon consequently has two distinct sides.
Its adjacency component among designated digons has degree at most
two and is finite by finiteness of the edge classes.
A cycle component would be an entire component of the full dual,
whereas that dual is connected and has retained $a,b$ triangles.
Thus these components are finite paths. Suppress their digons,
retaining one edge in each prescribed side class.
These locally finite disk operations give a proper plane map $M$.
Its remaining faces are exactly the original $a,b$ triangles, with
distinct corners by looplessness. Parallel edges in different classes
remain different edges, and all corner orders are preserved.

The same construction in the expanded past through the end of any
original block gives its past map and head.
Passing to the next $a$ or $b$ attaches its triangle.
Passing to a $c$ performs exactly its older-side pairing, by the
stack decision above and the one-block identity in
Lemma~\ref{lem:src05-sewing-contraction}.
This identifies $M$ with the original older-face sewing on this word.
Every finite collection of its incidences stabilizes once its finitely
many sealed fibers, edge classes and stars have been read.
The head at a physical time is the expanded head after the complete
original block whose jump is last at or before that time.
If time zero lies in the first half of a split $c$, this uses the
head after its second decrement; the intermediate diagonal is deleted. Encode the output by finite edge-end and corner permutations,
choosing representatives by least time and side number. Finite
certificates, minima and permutation operations are Borel and use only
marks, scalar differences and time order. The shift in
Theorem~\ref{thm:src05-zero-cone-walk} therefore transports the entire
construction and block-head field; least fiber times give $\mathcal V_{\mathrm{rep}}$.
\end{proof}

\begin{construction}\label{constr:spatial-reference-parent-cells}
Use $H,M,\mathcal V_{\mathrm{rep}}$ from
Lemma~\ref{lem:spatial-reference-original-sewing}, and define
\[
 U_s=\bigcup_{x\in B_H(s,2)}F_1(x),\qquad
 T_s=C_3^7(s)\quad(s\in\mathcal V_{\mathrm{rep}}),\qquad
 n_j=|\{s:j\in U_s\}|,\quad \nu_j=|\{s:j\in T_s\}|.
\]
The \emph{intrinsic frame} of a directed nonconstant curve segment
has origin its initial point, scale its range diameter, and first
unit vector toward its first point at one quarter of that diameter
from the initial point. Its second unit vector is the counterclockwise
quarter turn of the first. The first point exists because the maximum
distance from the initial point is at least half the diameter.

Atoms are ranges between consecutive $J^-$ times, each with one
source of each coordinate. For either receiver system $(U_s,n_j)$ or $(T_s,\nu_j)$,
write $m_j$ for inverse counts. For an atom with sources $j,l$, the
null-spine construction of Lemma~\ref{lem:spatial-reference-contact-refinement}
gives $2m_jm_l$ ordered equal-area connected compact pieces, with null
overlaps and full boundary retention. Of the first $m_jm_l$ pieces, assign
$m_l$ consecutively to each receiver of $j$ in time order; assign
$m_j$ of the remaining pieces to each receiver of $l$.

In each source frame construct a null connected scaffold containing
its full boundary, the initial point of every constituent atom, and
a common contact point with every touching source.
Choose a contact point lexicographically in the frame of the earlier
source; use the same point in both source scaffolds.
Join these finitely many points to the source spine by maximal initial
segments in its second frame direction staying in the source.
Every such segment terminates on its boundary.
Add the scaffold of $j$ to every receiver of $j$.
Let $\Krot_s$ be the cell obtained from $(U_s,n_j)$, and let $L_s$
be the cell obtained from $(T_s,\nu_j)$.
Both parent cells at $s$ inherit the frame of the source $S_s$.
\end{construction}

This allocates the two coordinate covers together. A receiver may get
pieces through both parents of an atom, but every piece is assigned once.

\begin{lemma}\label{lem:spatial-reference-paired-parents}
Under $\ConeLaw$, Construction~\ref{constr:spatial-reference-parent-cells}
gives Borel similarity-covariant paired locally finite coverings
$(\Krot_s),(L_s)$ by compact connected positive-interior cells with
pairwise null overlaps within each covering and associated map $M$.
Every individual $M$ edge has contact in both coverings. Moreover,
\begin{gather*}
 \Krot_s\subset\bigcup_{j\in U_s}S_j,\qquad
 L_s\subset\bigcup_{j\in T_s}S_j,\qquad
 \partial S_j\subset\Krot_s\ (j\in U_s),\quad
 \partial S_j\subset L_s\ (j\in T_s),\\
 \area(\Krot_s)=\sum_{j\in U_s}\frac{a_j}{2n_j},\qquad
 \area(L_s)=\sum_{j\in T_s}\frac{a_j}{2\nu_j},\qquad
 \eta(s)\in\Krot_s,\qquad
 \operatorname{conv}(\Krot_s)\subset\operatorname{conv}(L_s).
\end{gather*}
The joint pair, retaining $M$, its cyclic orders, individual edges,
unit conductances and vertex correspondence, is translation invariant
and ergodic modulo positive scaling and rotation invariant in law.
At each covering's own origin-containing cell $o$, for every fixed
integer $R\geq0$ and finite $p_1,p_2\geq0$,
\[
 \EE_{\ConeLaw}\left[
 \left(\max_{t\in B_M(o,R)}\frac{\diam(A_t)^2}{\area(A_t)}\right)^{p_1}
 \left(\sum_{t\in B_M(o,R)}(1+\deg_M(t))\right)^{p_2}\right]<\infty,
 \quad A=\Krot\text{ or }L.
\]
Both coverings have sublinear whole-cell and convex-hull mesh.
They satisfy the paired long-segment path condition on $M$.
\end{lemma}

\begin{proof}

\emph{Finite lists and legal cells.}
Every $H$ edge is an $F_d$ incidence, by \eqref{eq:spatial-reference-triangles} in the preceding proof.
Thus $U_s\subset C_1^3(s)\subset C_3^3(s)\subset T_s$.
All lists are finite, and symmetry gives $\{s\in\mathcal V_{\mathrm{rep}}:j\in U_s\}\subset C_1^3(j),\qquad \{s\in\mathcal V_{\mathrm{rep}}:j\in T_s\}=\mathcal V_{\mathrm{rep}}\cap C_3^7(j).$ Every source is within $H$-distance two of its fiber representative.
Hence both inverse counts are positive and finite.
Each list is source-graph connected: $F_d(x)$ is connected and
contains $x$, and successive such unions preserve connectedness.
For $U_s$, the connected radius-two $H$ ball supplies the initial
connected set. For an $M$ edge $st$, its representative lift of
length at most three has a vertex within two of each endpoint.
That vertex belongs to $U_s\cap U_t$ and $T_s\cap T_t$.

The atoms have positive area and null boundaries, by the source
geometry in Lemma~\ref{lem:spatial-reference-source-moments}.
Each source is a finite concatenation of atoms.
An atom piece meets the source scaffold at the initial point of
that atom, since this is on its boundary.
The allocated pieces through one source are consequently connected
to its scaffold; the contact points join scaffolds along the connected
source list. The resulting cells are compact and connected.
They have nonempty interiors because every positive-area strip piece
has an interior point outside the null spine and boundaries.
Every atom is covered, and only null scaffolds and partition boundaries
can belong to different receivers. Their overlaps have zero area.
Local finiteness follows by first selecting the finitely many sources
meeting a compact set and then their finitely many inverse receivers.
Each shared source scaffold supplies contact for the corresponding
$M$ edge, including every individual occurrence of parallel edges.

An atom contributes its area divided by $2m_j$ through parent $j$
to each receiver. Summing atoms and sources gives both area formulas
and the literal support and boundary inclusions. A temporal range's
endpoints lie on its boundary: an interior endpoint would force a
positive-duration neighboring range into it by continuity, contradicting
null time-range overlap. Hence $\eta(s)\in\partial S_s\subset\Krot_s$. For compact $S$ with nonempty
interior, maximal contained line segments give $S\subset\operatorname{conv}(\partial S)$. Now $U_s\subset T_s$ and
the source boundaries retained by $L_s$ give convex-hull containment. All geometric operations are Borel: compact ranges and intersections,
first exit in a continuous segment, lexicographic minima of compact
sets, area quantiles and the countable dyadic null-spine construction
in a fixed frame. Every source has only finitely many contacts and
atoms. Counts and lists are Borel finite sets by the preceding lemmas.
Normalized intrinsic frames are identical after any orientation-preserving
similarity. Together with the common physical-time shift of the
walk and source labels, this proves covariance of the cells and frames.

\emph{The geometric root moments.}
The independent unparameterized curve visits a deterministic Euclidean
point only once almost surely. To see this, its multiply visited set
is the countable union of intersections of disjoint rational-time
compact ranges in its Lebesgue-area clock, so is a measurable null set.
Translation invariance of that curve law makes the probability that
a point belongs to this set constant; Fubini makes the constant zero.
The increasing quantum-area clock preserves visit multiplicities.
In particular $\eta^{-1}(\{0\})=\{0\}$, so
\begin{equation}
 0\in S_j\quad\Longrightarrow\quad j\in Z_0. \label{eq:spatial-reference-origin-sources}
\end{equation}
This retains both closed intervals if zero is a downstep.

Suppose $0\in\Krot_o$ and fix $R$.
The support inclusion, \eqref{eq:spatial-reference-origin-sources}, and symmetry of $C_1^3$ give $o\in Q_3^1,\qquad B_M(o,R)\subset Q_{3+3R}^1,\qquad U_t\subset Q_{6+3R}^1\quad(t\in B_M(o,R)).$ Every inverse receiver of a source in these lists lies in
$Q_{9+3R}^1$. Write $N=|Q_{9+3R}^1|$ and
$\rho=\max_{j\in Q_{9+3R}^1}\rho_j$.
Connected source support and Cauchy--Schwarz give, for each such $t$,
\begin{equation}
 \diam(\Krot_t)^2\leq N\rho\sum_{j\in U_t}a_j,
 \qquad \area(\Krot_t)\geq\frac1{2N}\sum_{j\in U_t}a_j,
 \qquad \frac{\diam(\Krot_t)^2}{\area(\Krot_t)}\leq2N^2\rho.
                                                                  \label{eq:spatial-reference-parent-energy}
\end{equation}

For a loopless triangulation vertex $v$ with $d_*(v)$ distinct neighbors,
\begin{equation}
 \deg(v)\leq d_*(v)(d_*(v)-1),\qquad
 \sum_{t\in B_M(o,R)}(1+\deg(t))\leq |B_M(o,R+1)|^3. \label{eq:spatial-reference-multiplicity}
\end{equation}
Indeed parallel arcs between $v,w$ bound distinct regions, each containing
a third triangular-face vertex different from $v,w$. These give distinct
neighbors of $v$, bounding multiplicity by $d_*(v)-1$; single edges use $d_*(v)\geq2$.
Sum over $w$ for the first inequality. For $t\in B_M(o,R)$, all neighbors lie
in $B_M(o,R+1)$ and $1+\deg(t)\leq(1+d_*(t))^2$, proving the second. Compactifying the finite parallel
arc subgraph gives the same argument in the plane. Equations
\eqref{eq:spatial-reference-parent-energy}--\eqref{eq:spatial-reference-multiplicity}
bound the moment quantities by $2N^2\rho$ and $N^3$; apply
Lemma~\ref{lem:spatial-reference-source-moments}. For $0\in L_o$, the identical argument starts with $o\in Q_7^3$.
Its radius-$R$ sources lie in $Q_{14+3R}^3$, their inverse
receivers lie in $Q_{21+3R}^3$, and
$B_M(o,R+1)\subset Q_{10+3R}^3$.
Use $N=|Q_{21+3R}^3|$ in \eqref{eq:spatial-reference-parent-energy}--\eqref{eq:spatial-reference-multiplicity}.
These bounds hold for every cell containing zero, before choosing
any rule on overlaps, so apply to each family's own geometric root.

\emph{Joint invariance, ergodicity and centered mesh.}
Apply Lemma~\ref{lem:spatial-reference-full-input} to the entire pair
with its associated $M$, rotations, edge occurrences and correspondence.
The original word is read from $(Z,U)$ before expansion; its tags,
matching decisions and complete-block heads are those retained in
Lemma~\ref{lem:spatial-reference-original-sewing}.
The transform covariance transports them by the same physical-time
shift as every source and receiver label. All least-time choices
and normalized frame operations are preserved.
This checks the full-input covariance hypothesis and gives joint
translation invariance and ergodicity modulo positive scaling.
The joint rotation identity in
Lemma~\ref{lem:spatial-reference-scalar-inputs} leaves $(Z,U)$ fixed,
so fixes the word, tags and map while rotating every intrinsic frame
and geometric piece. It proves rotation invariance of this pair. Uniform reroots avoid the countable null overlaps. The full-input
reroot law thus makes each origin cell unique almost surely. Retain the
unrooted map and cell correspondence; every cell has a neighbor.
Combining parallel edges into their multiplicity conductance makes
$\pi$ the multiplicity degree and bounds $\pi^*$ by it. The proved moments
therefore give the two hypotheses of
Lemma~\ref{lem:src05-dyadic-cell-mesh};
Lemma~\ref{lem:spatial-reference-centered-mesh} gives whole-cell and
convex-hull mesh before the flag line lift.

We need source mesh as well. Apply the same allocation with all
expanded vertices as receivers and lists $F_1(x)$, producing cells
$E_x$. The inverse counts are $|F_1(j)|$.
The preceding finite-list and covariance arguments apply without
contraction. Give $E$ the simple graph underlying $H$, with unit
conductances. Its neighbors lie in $F_1(x)$, and every vertex has
a neighbor by \eqref{eq:spatial-reference-triangles}. At a containing root $x$, \eqref{eq:spatial-reference-origin-sources} puts
$x\in Q_1^1$, its sources in $Q_2^1$, and all inverse counts and
neighbor counts in $Q_3^1$. Equation \eqref{eq:spatial-reference-parent-energy} supplies the needed mesh
moments. The full-input and rotation arguments give the other mesh
hypotheses. Thus the centered-mesh lemma gives sublinear mesh for $E$.
Since $\partial S_j\subset E_j$ and
$\diam(S_j)=\diam(\partial S_j)$, this implies
\begin{equation}
 \max_{j:S_j\cap B(0,R)\ne\varnothing}\diam(S_j)=o(R). \label{eq:spatial-reference-source-mesh}
\end{equation}
Indeed, if $\partial S_j$ meets $B(0,2R)$, use the mesh of $E_j$
there. Otherwise the connected ball $B(0,2R)$, avoiding that boundary
and meeting $S_j$, is contained in $S_j$.
Only finitely many sources contain zero; their diameters are bounded,
so this latter case is impossible for large $R$.

\emph{Repair of source paths.}
We give the deterministic repair on this dependent clock.
For $u\in J$ and $q=1,2$, let $T_q(u)$ be the first later
$q$-downstep with
$X^q(t)-X^q(u)<-2\Delta_q[u,t]$ and put
$h_q(u)=2\Delta_q[u,T_q(u)]$.
It is finite: a continuous parameter-three exit supplies an earlier
downstep where $X^q$ has decreased by more than $2\Delta_q$.
The error supremum term is at most $\Delta_q-2$.
Before $\tau_{1,q}(u)$, the continuous no-exit inequality excludes
such a discrete exit, so $T_q(u)\geq\tau_{1,q}(u)$.
Before $T_q(u)$, the discrete no-exit inequality gives the
continuous no-exit inequality with parameter three, so
$\tau_{3,q}(u)\geq T_q(u)$.

Select the $q$-downsteps up to $T_q(u)$ whose full $X^q(I_j)$
meets the band $[X^q(u)-h_q(u),X^q(u)+h_q(u)]$.
Pad these labels by descending chains
$j,f_q^1(j),f_q^1(f_q^1(j)),\ldots$ until another selected label
or $T_q(u)$ is reached. Denote the padded union by $P_q(u)$ and
put $P(u)=P_1(u)\cup P_2(u)$.
Then
\begin{equation}
 V_1(u)\subset P(u)\subset V_3(u),\qquad
                         P(u)\text{ is }H\text{-connected}. \label{eq:spatial-reference-padded-paths}
\end{equation}
For the first inclusion, change $B$ to $X$ in its selected band;
$2\Delta_q[u,T_q(u)]$ bounds the parameter-one band plus the error.
If the first interval starts before $u$, use $u$ itself as its band
witness. For the second, omitted intervals before the discrete exit
must lie above its band. A selected endpoint is at most
$h_q(u)+N_q[u,T_q(u)]$ above the anchor; all padded levels lie
between this height and $h_q(u)$.
Changing back to $B$ costs its error supremum, and $3\Delta_q[u,T_q(u)] =h_q(u)+\sup_{[u,T_q(u)]}|(B^q-X^q)-(B^q-X^q)(u)| +N_q[u,T_q(u)]+2$ absorbs it. The selected intervals themselves have the same bound.
The terminal downstep is selected: its pre-jump value is at least
the lower edge of the terminal band and less than one above it.
Thus padding reaches another selected point no later than the exit.
Every padded link is an $H$ edge by \eqref{eq:spatial-reference-triangles}.
For consecutive padded labels $j_1<j_2$, the successor $f_q^1(j_1)$
is no earlier than $j_2$ and is reached by the descending chain from
$j_2$, joining their components. Finally the triangle \eqref{eq:spatial-reference-triangles} at $u$
joins the two coordinate lists. This proves \eqref{eq:spatial-reference-padded-paths}.

Every edge of the source graph $\mathfrak G$ of
Lemma~\ref{lem:spatial-reference-source-stars} has its endpoints
in some $P(u)$. For overlapping intervals take their earlier
right endpoint as anchor; the later interval contains that time
and no exit can precede its first downstep.
For an equal-minimum edge witnessed at $r<t$, take $u$ to be the
last expanded jump at or before $r$. There is no jump in $(u,r)$.
The minimum inequality gives, up to $t$, $X^q(v)-X^q(u)\geq -2\sup_{[u,v]}|(B^q-X^q)-(B^q-X^q)(u)|.$ Until the right endpoint of the source interval containing $t$,
the only further $q$-downstep is that endpoint, costing one.
The $+2$ in $\Delta_q$ excludes a premature discrete exit.
The two witness values put both source labels in the selected band.
This proves the assertion, including closed-endpoint cases.
Taking unions of $P(u)$ containing a fixed $j$, \eqref{eq:spatial-reference-padded-paths} yields
\begin{equation}
 \text{every }F_1\text{ edge and every }\mathfrak G\text{ edge
 has an }H\text{ path inside }F_3(j). \label{eq:spatial-reference-path-repair}
\end{equation} Project an $H$ path to $M$ by edge classes: nondeleted edges give
$M$ edges or equalities. For a deleted diagonal $sv$ of $(t,s,w,v)$, either
$s,v$ merge or use the detour $s,t,v$. This costs one extra $H$ neighbor;
least-time representatives cost at most two. Thus labels in $C_3^l(j)$ give
an $M$ walk with representatives in $C_3^{l+3}(j)$.

Now let a segment $\ell\subset B(0,R)$ meet $\Krot_s,\Krot_t$.
Choose $j\in U_s$ and $j'\in U_t$ whose sources meet $\ell$.
The source-star lemma joins $j$ to $j'$ using only sources meeting
$\ell$. Repair each edge using \eqref{eq:spatial-reference-path-repair}, then project using this representative bound.
For the endpoints, the definition of $U_s$ gives an $F_1$ chain
of length at most three from $j$ to $s$.
Repairing it gives an $H$ path in $C_3^4(j)$, whose projection
has representatives in $C_3^7(j)$; do the same at $t$.
The concatenated $M$ walk has every representative $v$ in
$C_3^7(a)$ for some source $S_a$ meeting $\ell$.
Symmetry gives $a\in T_v$, hence $\partial S_a\subset L_v$.
If $|\ell|\geq\varepsilon R$, \eqref{eq:spatial-reference-source-mesh} excludes $\ell\subset S_a$
uniformly for all these sources once $R$ is large.
A connected segment meeting a closed set but not contained in it
meets its boundary. Thus every $L_v$ meets $\ell$.
Erase loops from the walk to obtain the required path, including
its endpoint cells. The threshold depends only on $\varepsilon$
and the simultaneous mesh event, so works for all the quantified
horizontal and vertical segments.
\end{proof}

\subsection{Convergence of the reference packings}

\begin{theorem}\label{thm:actual-reference-packing}
In the $\ConeLaw$ three-step coupling, the original older-face
sewing is a locally finite loopless plane triangulation $M$, with
its original parallel edges and rotations. There are Borel
similarity-covariant paired reference cells
$(\Cells,\LargeCells)$ whose associated map is precisely $\Bary(M)$.
They satisfy every hypothesis of
Theorem~\ref{thm:cell-packing-comparison}. Their construction keeps
physical-time old-vertex anchors and least-time corner anchors of
edge and face vertices. The whole cells have sublinear mesh and
retain the required original support boundaries.

Apply the same construction at rate $2^m$ and quantum-area mesh
$2^{-m}$. It admits an oriented plane packing with centers $o_m$.
For every fixed compact spatial set $K$, uniformly over vertices
whose curve anchors lie in $K$, cell diameters, packing disk
diameters and distances from centers to curve anchors tend to zero
in probability. This also holds under any fixed absolutely
continuous weighting of the full $\ConeLaw$ input and for a fixed
random compact set.
\end{theorem}

\begin{proof}

\emph{The paired flag environment.}
Lemma~\ref{lem:spatial-reference-original-sewing} gives the original
$M$ with rotations and separate parallel edges. Apply
Lemma~\ref{lem:spatial-reference-flag-anchors} to $M$: $\Bary(M)$ is simple
and locally finite. Old vertices keep their times; every individual
edge has a separate midpoint anchored at its earlier endpoint, and
face centers use their least-time corners. Apply Lemma~\ref{lem:spatial-reference-contact-refinement} to the
parents of Construction~\ref{constr:spatial-reference-parent-cells},
using their inherited source frames. Denote the resulting small
cells by $\Cells_b$ and the enlarged cells by $\LargeCells_b$.
For $s=\alpha(b)$ and $m_s$ as in the flag-anchor lemma,
\begin{gather*}
 \Cells_b\subset\Krot_s,\quad
 \partial\Krot_s\subset\Cells_b,\quad
 \area(\Cells_b)=\area(\Krot_s)/m_s,\\
 \operatorname{conv}(\Cells_b)=\operatorname{conv}(\Krot_s)
 \subset\operatorname{conv}(L_s)
 =\operatorname{conv}(\LargeCells_b),\quad
 \LargeCells_b\subset L_s,\quad
 \area(\LargeCells_b)=\area(L_s)/m_s.
\end{gather*}
Both families are legal coverings with associated map exactly
$\Bary(M)$, unit conductances and contact for every flag edge.
Their full parent boundaries and the chosen contacts for individual
original edges are retained in every fragment at that anchor.
The parent whole-cell mesh from
Lemma~\ref{lem:spatial-reference-paired-parents} gives sublinear
mesh of both refined families by containment.
That lemma's long-segment condition and the contact-refinement lemma
give the required paired line condition on $\Bary(M)$.

The refined output, including its two coverings, graph, cyclic orders
and correspondence, is a Borel factor of the same full input.
The least-time anchors shift together, and the frame-based pieces
transform by the same similarity. Apply
Lemma~\ref{lem:spatial-reference-full-input} to this whole output
to obtain joint translation invariance and ergodicity modulo scaling.
Apply the joint rotation identity of
Lemma~\ref{lem:spatial-reference-scalar-inputs} to obtain rotation
invariance. These symmetries therefore hold jointly for the paired output. The origin belongs to a unique refined cell in each family by its
null overlaps and exact uniform-square reroot law.
Its anchor is an origin-containing parent cell in that same family.
The deterministic estimates of the contact-refinement lemma, $S'_R\leq2S_RV_R,\qquad V'_R\leq14V_R^2,$ and the parent mixed moments give all refined neighborhood mixed
moments at each literal geometric root. In particular, for both
families, $\EE\left[\frac{\diam(H_0)^2}{\area(H_0)}\deg(H_0)^4\right] <\infty.$ The common simple infinite triangulation, contacts, nested hulls,
joint symmetries, line condition and each family's own root moment
now verify every hypothesis of
Theorem~\ref{thm:cell-packing-comparison}.

\emph{The oriented packing and fine resolution.}
Select the packing orientation matching the retained rotations.
Encode centers and positive radii by physical-time order and flag type.
Tangencies, disjoint interiors, rotations, plane carrier and both
asymptotic comparisons are measurable conditions; integer-radius tests
suffice for the comparisons by neighboring-ball containment.
The comparison theorem makes the admissible fibers nonempty almost
surely. Measurable selection on the completed input space, followed by
a Borel version and arbitrary modification on its null exceptional set,
gives the required Borel packing. Normalize it after selection. Use this choice on the normalized input at each quantum-area unit
$b_m=2^{-m}$ and transport it back to the original coordinates.
The cell rule is similarity covariant; its parents have whole-cell
and convex-hull sublinear mesh, contain their curve anchors, and
have nested hulls, by
Lemma~\ref{lem:spatial-reference-paired-parents}.
The two packing comparisons are exactly those just obtained.
Hence Lemma~\ref{lem:spatial-reference-cone-resolution} applies.
Its normalized boundary process is $b_m^{-1/2}Z(b_m\,\cdot)$
and its marked time system is $b_m^{-1}U$, so its transported walk
is precisely $W^m$ in Construction~\ref{constr:reference-laws}.
It gives the three uniform limits over compactly anchored vertices,
as well as their versions for a fixed random compact set and any
fixed absolutely continuous weighting of the full input.
The dependent growing radius in that lemma is controlled by the
almost sure tail envelope of the unit-rate error; it requires no
independence between the cone scale and that error.
\end{proof}

\section{Intrinsic windows and finite packing charts}
\label{sec:06-reference-charts}

With the intrinsic conventions of Section~\ref{sec:02-notation},
we construct coherent sphere-window reconstructions, compare full marked
reference inputs, and obtain a finite family of charts from one
conditional surface law.

\subsection{Intrinsic reconstruction on time windows}

\begin{theorem}\label{thm:mating-inputs}
A unit-area $\gam$-quantum sphere with independent whole-plane
space-filling SLE$_6$, rooted at its initial/final point and
parameterized by quantum area, is encoded and determined as an
intrinsic decorated surface by its quadrant Brownian excursion.
For a quantum cone, centered boundary increments on a fixed
interval determine its intrinsic explored surface, retaining
all time labels and open components.
\end{theorem}

The sphere assertion is \cite[Theorem~1.1 and Section~5.4]{miller2019}.
The cone assertion is the cone reconstruction in the proof of
\cite[Lemma~2.17; see also Theorems~2.15--2.16]{ang2021}.
The conversion $B=(2/\sqrt3)Z$ gives the covariance $\Cov$ used here;
it changes neither the information in a window nor its reconstruction.

\begin{lemma}\label{lem:sphere-cone-local-ac}
Let $h_{\rm sph}$ represent a unit-area $\gam$-quantum sphere
with its original area-sampled mark at infinity and a second,
conditionally independent quantum-area-sampled mark at zero.
Choose its scale so that $\mu_{h_{\rm sph}}(\DD)=1/2$.
Let $h_{\rm cone}$ represent a $\gam$-quantum cone with its marked
points at zero and infinity, scaled so that
$\mu_{h_{\rm cone}}(\DD)=1/2$.
Use rotation-invariant representatives in both embeddings.
For every $R>1$, put $A_R=\{z:1/R<|z|<R\}$. Then the laws of
$h_{\rm sph}|_{A_R}$ and $h_{\rm cone}|_{A_R}$ are mutually
absolutely continuous.
\end{lemma}

The annular comparison is
\cite[Section~4.3, proof of Theorem~1.8]{gwynne2019a}; we use it for
the restricted fields and independent unparameterized curve.

\begin{theorem}\label{thm:same-window-reconstruction}
There are jointly Borel maps $\Rec_\ell$ from centered
covariance-$\Cov$ Brownian windows of duration $\ell$ to intrinsic
surfaces. For the excursion of the one unit-area sphere and each
fixed $0<a<b<1$, the same $\Rec_{b-a}$ gives its intrinsic
restriction to $[a,b]$. These restrictions are coherent simultaneously
on rational windows. For an intrinsically selected component $V$,
Riemann map $f:V\to\DD$, and continuous spatial function compactly
supported in $V$, composition with the curve, extended by zero
outside $V$, is a continuous path on the full time interval and the same Borel
observable of the centered Brownian window.
\end{theorem}

\begin{proof}

\noindent\emph{Scaling and consistency.}
Choose Borel $\Rec_1$ by Theorem~\ref{thm:mating-inputs}. For $\ell>0$ and $x\in C([0,\ell],\mathbb R^2)$,
apply $\Rec_1$ to $u\longmapsto\ell^{-1/2}x(\ell u),\qquad 0\leq u\leq1,$, scale area and time by $\ell$, add $\gam^{-1}\log\ell$ to the field
and scale boundary lengths by $\sqrt\ell$. This defines $\Rec_\ell$ jointly Borel in
$(\ell,x)$. Brownian scaling reconstructs $(B(s+u)-B(s))_{0\leq u\leq t-s}$ with relative labels for each
deterministic $s<t$. For fixed $I=[a,b]$ and an independent inner interval $[A_-,A_+]$
with endpoint density, Fubini gives consistency, measurably in the centered
path on $I$ and $(A_-,A_+)$. An interior sphere window is absolutely continuous
with respect to covariance-$\Cov$ Brownian increments: given the value at
$a$, its density is the survival indicator times the remaining entrance
density at $b$. Integrating out the value at $a$ transfers consistency.

\noindent\emph{Reconstruction on almost every interval.}
Integrate the failure indicator over bounded rational rectangles in $\{(s,t):s<t\}$.
Fixed-pair reconstruction makes each expectation zero; a countable cover
gives almost-everywhere validity. In an annulus $A_R$ of
Lemma~\ref{lem:sphere-cone-local-ac}, retain the entire unparameterized
curve. Each connected visit to $A_R$ has a clock determined by the field
in $A_R$. On compact subsegments in $A_R$ it differs from the global clock
by a constant, preserving durations and endpoint-pair measure.
Common old frontier arcs cancel in centered increments; the remaining
arcs lie in the segment's range, with lengths determined locally by the
field and sides by the curve. Thus increments and decorated segments
are local annular data. Pair integrals and compact subannular exhaustion
make reconstruction measurable there. Independence and the local
absolute continuity transfer it to the doubly marked sphere for all
integer $R\geq2$. Fix $0<a<b<1$, add independent uniform quantum time $T_0$, and condition
on $T_0<a/2$. Its image $\eta(T_0)$ is area-sampled and uniquely visited almost
surely; positive-probability conditioning preserves this and the
transferred event. Send this point to zero and the original mark to
infinity. The compact range $\eta([a,b])$ avoids both, hence lies in some $A_R$.
Reconstruction holds for almost every $(s,t)$ with $a<s<t<b$. Discarding the
auxiliary mark gives the singly marked sphere assertion.

\noindent\emph{Fixed endpoints and coherence.}
Choose independent nested intervals $I_k=[A_k^-,A_k^+]\subset(a,b)$ with endpoint densities and $A_k^-\downarrow a,\qquad A_k^+\uparrow b.$:
start $A_1^-$ in the first quarter of $(a,b)$, $A_1^+$ in its last quarter, and use
$A_{k+1}^-=a+U_k^-(A_k^--a)/2,\qquad A_{k+1}^+=b-U_k^+(b-A_k^+)/2$ with independent uniform $U_k^-,U_k^+\in(0,1)$. Conditional Fubini reconstructs every
$I_k$; excursion-window consistency identifies it with the restriction
of $\Rec_{b-a}$ to $I_k$. These windows exhaust the open surface on $[a,b]$.
Indeed, neither endpoint lies in the interior of $\eta([a,b])$: if $\eta(b)$ did,
continuity would put a positive-duration segment after $b$ inside,
contradicting null overlap; use the past at $a$. Every interior compact
neighborhood therefore avoids the omitted endpoint segments for large
$k$ and is explored in $I_k$. Cone reconstruction and excursion absolute
continuity give the same exhaustion for the reconstructed surface.
Identifications agree on overlaps because area has full support and
time-labeled curve points are dense. They assemble the open surfaces,
fields and labels; a countable intersection gives rational-window
coherence on one sphere. The excursion in Theorem~\ref{thm:finite-law} has these same covariance
units. Theorem~\ref{thm:mating-inputs} therefore identifies its encoded
sphere with the sphere used here.

\noindent\emph{Continuous intrinsic observables.}
Let $\zeta$ be continuous and compactly supported in $V$, retaining the
selection of $V$ and its Riemann map among the marks. Its zero extension
is continuous: sequences leaving compact subsets of $V$ avoid its
support, including at the boundary of $V$. Composition with the curve
is therefore continuous through component changes and repeated visits.
Rational-time evaluations are Borel; continuity gives a Borel path-valued
observable, identical under the two reconstructions.
\end{proof}

\subsection{Comparison of finite disk packings}

\begin{theorem}\label{thm:finite-packing-comparison}
Let $D,\widetilde D$ be bounded Jordan domains and
$\mathcal P_m,\widetilde{\mathcal P}_m$ oriented circle embeddings
of the same simple disk triangulation. Let $g_m$ be carrier
homeomorphisms matching each disk intersected with its carrier.
Assume the source maximum spherical disk diameter tends to zero.
For each pair $(\mathcal A_m,\Omega)$ equal to
$(\mathcal P_m,D)$ or $(\widetilde{\mathcal P}_m,\widetilde D)$,
let $\partial\mathcal A_m$ denote its boundary disks and assume $\max_{D'\in\partial\mathcal A_m}\inf_{z\in D'} \dist(z,\partial\Omega)\longrightarrow0.$ Assume target disks meeting $\CC\setminus\overline{\widetilde D}$ have
maximum spherical diameter tending to zero, and some fixed
$p_0\in D$ lies in the source carriers eventually with $g_m(p_0)$
in a compact subset of $\widetilde D$. Then the target maximum
spherical disk diameter tends to zero and a subsequence of $g_m$
converges on compact subsets to a conformal map
$D\to\widetilde D$.
\end{theorem}

We use only the interior comparison of
\cite[Theorem~4.2, Conditions~I--III]{holden2026a}.
Its conclusion concerns the whole target mesh and compact convergence;
no convergence of boundary parametrizations is assumed.

\subsection{Scalar quantiles and auxiliary variables}

\begin{setup}\label{setup:src06-scalar-recipe}
Retain the marked time-dyadic system of
Setup~\ref{setup:src05-general-walk}. Let $p>0$ and let
$J=[u_J,v_J)$ be a dyadic interval of length $2^q$, $q\in\mathbb Z$.
For a continuous real path $y$ on its closure and each dyadic
subinterval $K=[u,v)\subseteq J$, define $x_K(y)=|K|^{-1/2} \bigl(2y((u+v)/2)-y(u)-y(v)\bigr).$ Write $\tau$ for the binomial-quantile function in
\cite[Lemma~3.2]{holden2026}. For $n\in\mathbb Z_{\geq0}$,
the finite point-set recipe starts with total $n$ on $J$.
At a node $K$ with total $N$, its left child receives
$\tau(N,p^{-1/2}x_K(y))$ points and its right child receives
$N-\tau(N,p^{-1/2}x_K(y))$ points.
Call $y$ good if, for every integer $n\geq1$, these counts are
realized by a set $A_p(y,n;J)\subset J$ of $n$ points.
Put $A_p(y,0;J)=\varnothing$; off the good set use the empty-set
convention of the source.

For $0\in J$ and $r\in\mathbb R$, put $n(r)=\max(0,\lceil r\rceil)$.
The source map $F_p(y,r)$ is the process on $J$ given by $F_p(y,r)(t)= \#\bigl(A_p(y,n(r);J)\cap(-\infty,t]\bigr)-pt -\#\bigl(A_p(y,n(r);J)\cap(-\infty,0]\bigr).$ For any continuous path $y$ and bounded interval $K$, let
$\operatorname{br}(y,K)$ be its restriction minus its affine
endpoint interpolation. Half-open restrictions are extended
continuously to their closures before applying these definitions.
\end{setup}

This is the scalar recipe of \cite[Section~3.1, (3.7)--(3.11), and (3.18)--(3.20)]{holden2026}.

\begin{lemma}[Holden]\label{lem:src06-quantile-bridges}
Let $p,J,y,\tau$ and $A_p$ have the meaning of
Setup~\ref{setup:src06-scalar-recipe}. Then the following hold.
\begin{enumerate}
\item For every $n\in\mathbb Z_{\geq0}$, $x\mapsto\tau(n,x)$ is
nondecreasing. If $X$ is standard normal and $\xi=\tau(n,X)$,
then $\xi$ has distribution $\operatorname{Binomial}(n,1/2)$ and,
almost surely, $\left|\xi-\frac n2-\frac{\sqrt n}{2}X\right| \leq1+X^2/8, \qquad |\xi-n/2|\leq1+\tfrac12\sqrt n\,|X|.$ For every $x\in\mathbb R$ and every $n\in\mathbb Z_{\geq0}$, $\tau(n+1,x)\geq\tau(n,x),\qquad n+1-\tau(n+1,x)\geq n-\tau(n,x).$ \item If $y$ is a variance-$p$ Brownian bridge on $J$, then it is
good almost surely, and, for each deterministic $n\geq1$,
$A_p(y,n;J)$ has the law of $n$ independent uniform points of $J$.
For every good $y$ these sets are nested in $n$.
Adding an affine function to $y$ leaves its point sets unchanged.
\item If $K\subseteq J$ is a dyadic descendant and $y$ is good,
the recipe on $K$ with total $\#(A_p(y,n;J)\cap K)$ gives exactly
$A_p(y,n;J)\cap K$.
\end{enumerate}
\end{lemma}

These are \cite[Lemmas~3.2--3.4]{holden2026}. We use the point-set assertions and the displayed quantile bounds.

\begin{setup}\label{setup:src06-lift-ancestors}
Assume Setup~\ref{setup:src05-general-walk}, with its general finite
step distribution $(v_\ell,p_\ell)_{\ell=1}^d$, its continuous
boundary path $Z$, and its entire auxiliary input $U$.
Let $A_v$ be the matrix with columns $v_1,\ldots,v_d$,
let $D_p=\operatorname{diag}(p_1,\ldots,p_d)$, and put
$C_v=A_vD_pA_v^{\mathsf T}$.
Write $C_v^+$ for its Moore--Penrose inverse and
$\operatorname{Id}_d$ for the $d$-dimensional identity matrix.
Let $w$ be the continuous $\mathbb R^d$-valued process, anchored
at $w(0)=0$, reconstructed from the entire marked dyadic system by $|J|^{-1/2}\bigl(2w((u_J+v_J)/2)-w(u_J)-w(v_J)\bigr)=U_J, \qquad J=[u_J,v_J)\in\mathcal D_t,$ using the ancestor reconstruction of \cite[(3.20)--(3.21)]{holden2026}.
The source scalar lift $Y=(Y^1,\ldots,Y^d)^{\mathsf T}$ is $Y(t)=D_pA_v^{\mathsf T}C_v^+ Z(t) +D_p^{1/2}\bigl(\operatorname{Id}_d -D_p^{1/2}A_v^{\mathsf T}C_v^+A_vD_p^{1/2}\bigr)w(t).$ In particular $w$ uses the whole $U$, including its grid.
For each $J=[u_J,v_J)\in\mathcal D_t$ define $X_J=|J|^{-1/2}\bigl(2Z((u_J+v_J)/2)-Z(u_J)-Z(v_J)\bigr),\qquad X_J^\ell=x_J(Y^\ell).$ For $n\geq0$, let $V_{n+j}=1$ if $I(n+j-1)$ is the left half
of $I(n+j)$, and $V_{n+j}=-1$ otherwise. Define the real seed
and the finite scalar approximant by $S_\ell(n)=2^np_\ell+ \sum_{j=1}^{2n}2^{(n-j)/2}V_{n+j}X^\ell_{I(n+j)}, \qquad \mathcal Y^{\ell,n}=F_{p_\ell}(Y^\ell|_{I(n)},S_\ell(n)).$ The upper limit is $2n$, not $2^n$; the integer total is
$\max(0,\lceil S_\ell(n)\rceil)$ on good paths.
For $k\geq1$, the source limiting process is specified by $\mathcal Y^\ell|_{I(k)} =\lim_{n\to\infty}\mathcal Y^{\ell,n}|_{I(k)}, \qquad Z^{\mathrm w}=\sum_{\ell=1}^dv_\ell\mathcal Y^\ell.$ For measurability statements involving paths on $\mathbb R$,
encode a finite approximant by its interval and its restriction;
equivalently extend it constantly beyond the interval endpoints.
This is only a convention for encoding its random domain.
\end{setup}

The lift and real seeds are those of \cite[(3.19)--(3.23), (3.38)--(3.40), and (3.43)--(3.44)]{holden2026}.

\begin{lemma}[Holden]\label{lem:src06-ancestor-identities}
Assume Setup~\ref{setup:src06-lift-ancestors}. Then the following hold.
\begin{enumerate}
\item Under $\mathsf P^{(\beta)}_{\mathrm Q}$, conditionally on the
dyadic grid, $w$ is a standard $d$-dimensional two-sided Brownian
motion and the $Y^\ell$ are independent two-sided Brownian motions
with variances $p_\ell$ per unit time. The lift is the specified
joint lift with $Z=\sum_\ell v_\ell Y^\ell$, rather than an
independent replacement of $Z$.
\item For $J=[u_J,v_J)\in\mathcal D_t$ let $J_0=J,J_1,J_2,\ldots$
be its successive ancestors and let $\varepsilon_j=1$ when
$J_{j-1}$ is the left half of $J_j$ and $-1$ otherwise.
Write $\Delta_JY^\ell=Y^\ell(v_J)-Y^\ell(u_J)$.
Under either source law, almost surely, $\Delta_JY^\ell=\sum_{j=1}^\infty |J|^{1/2}2^{-j/2}\varepsilon_jX^\ell_{J_j}.$ The analogous vector identity holds with $Y^\ell,X^\ell$ replaced
by $Z,X$. Under the zero-cone law these are identities, with no
Brownian-distribution assertion for $Y^\ell$.
\item For every $n\geq1$, both $S_\ell(n)$ and
$\mathcal Y^{\ell,n}$ are measurable with respect to
$\sigma(Z|_{I(3n)},U)$.
\item Under $\mathsf P^{(\beta)}_{\mathrm Q}$, there is $c>0$ such
that, for $k\geq0$ and every integer
$b\geq\max(1,2\log_2(k\vee1))$, $\mathsf P^{(\beta)}_{\mathrm Q} [\mathcal Y^\ell|_{I(k)}\ne\mathcal Y^{\ell,k+b}|_{I(k)}] <\exp(-cb).$ For each $C_1>1$ there is $C'>1$ such that, for every pair of
integers $n,k\geq1$, $\mathsf P^{(\beta)}_{\mathrm Q} \left[\sup_{t\in I(n)} |Y^\ell(t)-\mathcal Y^{\ell,n+k}(t)|>C'n\right] \leq2^{-C_1n}.$ \item Under $\mathsf P^{(\beta)}_{\mathrm E}$, for every $c>0$
there is $C_1>1$ such that, for all integers $q_0,d_0\geq1$ with
$d_0\geq cq_0$, $\mathsf P^{(\beta)}_{\mathrm E} \left[\exists n\geq q_0+d_0,\ \exists\ell\in\{1,\ldots,d\}: \mathcal Y^\ell|_{I(q_0)}\ne \mathcal Y^{\ell,n}|_{I(q_0)}\right]\leq2^{-d_0/C_1}.$ \end{enumerate}
\end{lemma}

These are \cite[Lemma~3.5, Theorem~3.17(ii)--(iii), Lemmas~3.18, 3.21--3.22, Lemma~4.6, and the stabilization clause of Theorem~4.2]{holden2026}.

\begin{lemma}[Holden]\label{lem:src06-finite-recentering}
Assume Setup~\ref{setup:src06-lift-ancestors} under either source law.
For $t_0\in\mathbb R$, put
$\widetilde Z(t)=Z(t+t_0)-Z(t_0)$ and
$\widetilde U=U-t_0$.
Let $\widetilde Y$ be the same scalar lift applied to
$(\widetilde Z,\widetilde U)$, let $\widetilde I(j)$ be the cell of
length $2^j$ containing zero in its shifted grid, and let
$\widetilde{\mathcal Y}^{\ell,m}$ be its finite approximant with
the same seed prescription.
Then, almost surely simultaneously in $t_0$, $\widetilde Y^\ell(t)=Y^\ell(t+t_0)-Y^\ell(t_0).$ For each $m\geq1$, almost surely simultaneously for
$t_0\in I(m)$, $\widetilde I(m)=I(m)-t_0$ and $\widetilde{\mathcal Y}^{\ell,m}(t)= \mathcal Y^{\ell,m}(t+t_0)-\mathcal Y^{\ell,m}(t_0), \qquad t\in I(m)-t_0.$ \end{lemma}

This is the pathwise recentering in \cite[(3.44), Lemma~4.8 and its proof, (4.13)]{holden2026}.

\begin{lemma}[Holden]\label{lem:src06-root-bias-moments}
Let $\beta\in(0,2)$ and $R,k>1$. Let $h$ be the $2^R$-embedding
of a $0$-quantum cone for $\beta$-LQG, with the embedding defined
in Lemma~\ref{lem:src05-cone-scales}. Put $V=B(0,2^{-k})$,
$M=\mu_h(V)$, and sample $z_0$, conditionally on $h$, from
$\mu_h|_V/M$.
Weight this joint law by $M/\EE[M]$.
Let $h_{\mathrm Q}$ denote a $\beta$-quantum cone in its
$2^R$-embedding.
Then, conditionally on $z_0$ under the weighted joint law, $\Law\bigl(h(\,\cdot+z_0)|_{B(0,2^R-2^{-k})}\mid z_0\bigr) =\Law\bigl(h_{\mathrm Q}|_{B(0,2^R-2^{-k})}\bigr),$ For each $s>0$ there is $C_s>1$, independent of $R,k$, such that $\EE[M^{-s}]\leq\exp(C_s(R+k)).$ For each $s\in(0,4/\beta^2)$ there is $C>1$, independent of
$R,k$, such that $\EE[M^s]\leq C\exp(CR).$ The expectations in the moment bounds are for the unweighted
zero-cone law.
\end{lemma}

This is \cite[Lemma~4.5, including (4.7)]{holden2026}. The identity is local in space; it does not identify the full fields.

\begin{lemma}[Gwynne--Holden--Sun]\label{lem:src06-sle-root-properties}
Let $\kappa'>4$ and let $\eta$ be a whole-plane space-filling
SLE$_{\kappa'}$ from infinity to infinity, rooted at the deterministic
spatial point $0$ with $\eta(0)=0$.
Then, almost surely, $\eta$ is continuous and onto $\CC$,
$\lim_{t\to\pm\infty}|\eta(t)|=\infty$, and $\eta$ visits $0$
only at time zero. Its law modulo time parameterization is
invariant under translations, rotations and positive spatial scalings.
\end{lemma}

These are the whole-plane properties in \cite[Lemma~3.29, Definition~3.30, and Section~3.6.4]{gwynne2023a}.

\begin{lemma}[Holden]\label{lem:src06-continuous-aux-comparison}
Assume Setup~\ref{setup:src06-lift-ancestors}, let $H\geq1$ be an
integer, and use the $2^{6H}$-embedding under each source law.
Put $\widetilde Z_{2H}=\sum_{\ell=1}^dv_\ell\mathcal Y^{\ell,2H}$,
using its random-domain encoding from that setup.
Let $D(\mathbb R,\mathbb R^2)$ be the space of right-continuous
paths with left limits, and let
$\widetilde G:D(\mathbb R,\mathbb R^2)^2\times\Omega_U\to\{0,1\}$
be measurable. Define $E=\left\{\exists s\in I(0): \widetilde G\bigl( \widetilde Z_{2H}(\,\cdot+s)-\widetilde Z_{2H}(s), Z(\,\cdot+s)-Z(s),U-s\bigr)=1\right\}.$ Assume that $E$ is measurable with respect to
$\sigma(\widetilde Z_{2H},Z|_{I(6H)},U)$.
Define $B_0=\{\eta(I(6H))\not\subset B(0,2^{6H}-2^{1-H})\} \cup\{B(0,2^{-H})\not\subset\eta(I(0))\}.$ Then there is $C_0>1$, depending only on $\beta$, such that $\mathsf P^{(\beta)}_{\mathrm E}[E] \leq2^{C_0H}\mathsf P^{(\beta)}_{\mathrm Q}[E]^{1/2} +\mathsf P^{(\beta)}_{\mathrm E}[B_0], \qquad \mathsf P^{(\beta)}_{\mathrm E}[B_0]\leq2^{-H/C_0}.$ \end{lemma}

This is \cite[Lemma~4.9, (4.14)]{holden2026}. Its observation retains the continuous boundary path and the entire auxiliary input.

We now specialize the scalar construction to the three steps. Throughout
the next two lemmas, $p=1/3$, $Y^1,Y^2,Y^3$ are the lift in
Setup~\ref{setup:src06-lift-ancestors}, and $I(d)$ is the physical-time
origin interval of length $2^d$. Define $A_{m,d,\ell}=p2^{m+d}+2^{m/2}\Delta_{I(d)}Y^\ell, \qquad n_{m,d,\ell}=\max(0,\lceil A_{m,d,\ell}\rceil).$ Here and below a count of type $\ell$ means a count of the corresponding
original letter, with its physical jump time retained.

\subsection{Stabilization and count-weighted laws}

\begin{lemma}\label{lem:reference-charts-count-stabilization}
In the three-step coupling of
Construction~\ref{constr:reference-laws}, let $N_{m,d,\ell}$ count
type-$\ell$ jumps of $W^m$ in $I(d)$. Under $\RefLaw$ there are
almost surely finite $C,d_0$, independent of $m$, such that $|N_{m,d,\ell}-A_{m,d,\ell}|\leq C(1+d)^2 \quad(m\geq1,\ d\geq d_0,\ 1\leq\ell\leq3).$ Under either $\RefLaw$ or $\ConeLaw$, the type-$\ell$ point
set on $I(d)$ is the finite scalar recipe with its integer
total $N_{m,d,\ell}$ and the rescaled physical scalar path. For
integers $0\leq u\leq v$, the two finite recipes of totals $u,v$ are
nested. Under $\RefLaw$, conditionally on the grid, their probability
of differing on a descendant $I(e)\subset I(d)$ is at most
$(v-u)2^{e-d}$. This bound also holds when $u,v$ depend only on the
lifted scalar endpoint increments on $I(d)$.
\end{lemma}

\begin{proof}

\noindent\emph{Versions and units.}
The columns of $A_v$ are $(\sqrt3/2)a,(\sqrt3/2)b,
(\sqrt3/2)c$. Source covariance $3\Cov/4$ makes $B=(2/\sqrt3)Z$ have
covariance $\Cov$ under $\RefLaw$. At resolution $m$, the scalar path is $2^{m/2}Y^\ell(2^{-m}\,\cdot)$
on grid $2^m\mathcal D_t$ with transported marks; its standardized Haar coefficients
are those of $Y^\ell$, and its physical point intensity is $p2^m$.
Since $a+b+c=0$, the scalar drifts cancel and the point sets are exactly
the letters and times of $W^m$. Use a common version of
Lemma~\ref{lem:src06-quantile-bridges}: each integer total has a Gaussian-null
exceptional set. One-sided limits from a common dense full-measure set
extend the bounds to every real input, since their right sides are
continuous and both child counts remain monotone. The extension agrees
with the original recipe almost surely.

Fix $d$. Under $\RefLaw$, the goodness and exceptional-coefficient failures
in $I(d)$ are null by Lemmas~\ref{lem:src06-quantile-bridges} and
\ref{lem:src06-ancestor-identities}. Recentring by $s\in I(0)$ transports intervals
and preserves the affine-invariant recipes. The test lies in $\sigma(Z|_{I(d)},U)$ with
the whole $U$. Lemma~\ref{lem:src06-continuous-aux-comparison}, ignoring
the walk and taking $6H\geq d$, bounds its cone probability by $2^{-H/C_0}$; intrinsic
invariance and $H\to\infty$ make it null. Intersect over $d$ and types, also
under fixed absolutely continuous weightings of $\ConeLaw$. The ancestor
stabilization bounds are summable after rescaling, giving eventual
exact agreement on every fixed physical interval, simultaneously for
$m,d,\ell$. Descendant consistency makes each finite approximation the recipe
on $I(d)$ with its actual integer total. Exact stabilization preserves
this identity in the limit.

\noindent\emph{Ancestor contraction.}
For a fixed type set $\xi_d=p^{-1/2}X^\ell_{I(d+1)},\qquad \zeta_d=2^{-d/2}\Delta_{I(d)}Y^\ell.$. Under $\RefLaw$, given the grid, their centered
Gaussian marginals have variances $1$ and $p$. Summable Gaussian union
bounds give a finite random $C_0'$ with $|\xi_d|+|\zeta_d|\leq C_0'(1+d)$ for all $d\geq0$ and types.
Start the finite approximation at $I(D)$ and let $\delta_d$ be its count on $I(d)$
minus $A_{m,d,\ell}$. The quantile bound and scalar increment split, with $\mu=p2^{m+d+1}$,
give \begin{align*}
 |\delta_d|
 &\leq\frac12|\delta_{d+1}|
 +\frac{|\xi_d|}{2}
       |\sqrt{N_{d+1}}-\sqrt\mu|+1+\xi_d^2/8\\
 &\leq\left(\frac12+
       \frac{|\xi_d|}{2\sqrt{p2^{m+d+1}}}\right)|\delta_{d+1}|
 +\frac{|\xi_d\zeta_{d+1}|}{2\sqrt p}+1+\xi_d^2/8.
\end{align*}
The right child has the opposite Gaussian sign and the same bound.
Here $|\sqrt N-\sqrt\mu|\leq|N-\mu|/\sqrt\mu$ for $N\geq0$. For large $d$, uniformly in $m\geq1$, the coefficient
of $|\delta_{d+1}|$ is at most $3/4$ and the remainder is bounded by a finite random
constant times $(1+d)^2$. At $I(D)$ the seed keeps $2(m+D)$ ancestors. The full ancestor identity and
coefficient bound give omitted tail $C_1'(1+m+D)2^{-(m+D)/2}.$, tending to zero as $D\to\infty$ uniformly
in $m\geq1$. Also $A_{m,D,\ell}>0$ eventually uniformly in $m$, since the relative
fluctuation is at most $C_2'(1+D)2^{-(m+D)/2}$. Thus rounding and clipping cost at most $2$
for large $D$. Iteration gives $|\delta_d|\leq2(3/4)^{D-d} +C_3'\sum_{v=0}^{D-d-1}(3/4)^v(1+d+v)^2 \leq2(3/4)^{D-d}+C_4'(1+d)^2.$. Let $D\to\infty$ and use exact stabilization
to obtain the bound for every resolution and type.

\noindent\emph{Inserted points.}
Child-count monotonicity in Lemma~\ref{lem:src06-quantile-bridges} nests
the good-path point sets through the recursion. For consecutive
deterministic totals $u,u+1$, their difference is one point; subtracting
the expected counting measures makes it uniform on $I(d)$. For $v-u$
insertions the probability of a change in $I(e)$ is therefore at most $(v-u)|I(e)|/|I(d)|$.
Under $\RefLaw$, given the grid, lifted endpoint increments are independent of
the scalar bridges on $I(d)$. Conditioning on them proves the random-total
case under $\RefLaw$.
\end{proof}

\begin{lemma}\label{lem:reference-charts-weighted-counts}
Let $1<R\leq k$, $k>1$, and weight the full $2^R$-embedded
zero-cone input by $D=M/\EE[M]$, where
$M=\mu_h(B(0,2^{-k}))$. Use the same scalar lift, physical
resolution walks, and counts as above. There are deterministic
$C_5,C_6>1$, independent of $R,k$, such that, for
$d_*(k)=\lceil C_6\log_2(k+2)\rceil$,
\[
 \PP^{\mathrm{wt}}_{R,k}\left[
 \exists m\geq1,\ d\geq d_*(k),\ \ell\in\{1,2,3\}:
 |N_{m,d,\ell}-A_{m,d,\ell}|>C_5(k+d+1)
 \right]\leq C_5e^{-k/C_5}.
\]
In particular, at $d=\lfloor\sqrt k\rfloor$, the probability that
$|N_{m,d,\ell}-n_{m,d,\ell}|>k^2$ for some $m,\ell$ tends to
zero, uniformly over $1<R\leq k$.
\end{lemma}

The embedding range includes $R=\lfloor k/100\rfloor$ used below.
The scalar streams under this weighted law are not assumed Brownian.

\begin{proof}

\noindent\emph{Continuous-input comparison.}
Let $E_{d,t}$ be the event that some $|\xi_d|,|\zeta_d|$ exceeds $t$. Its $\RefLaw$ probability
is at most $C_7e^{-c_7t^2}$ uniformly in $d$. For $s\in I(0)$, $I(d),I(d+1)$ translate in $U-s$;
Lemma~\ref{lem:src06-finite-recentering} preserves increments and Haar
coefficients, hence $E_{d,t}$. This test lies in $\sigma(Z|_{I(d+1)},U)$ with the whole $U$.
Lemma~\ref{lem:src06-continuous-aux-comparison}, with $6H\geq d+1$ and the walk
ignored, gives $\ConeLaw(E_{d,t})\leq C_8e^{C_8H-c_8t^2}+e^{-H/C_8}.$. The same bound holds in the $2^R$-embedding:
dilation with $\Qfield\log|f'|$ preserves intrinsic times, boundary increments and
the marked grid, allowing a change from the $2^{6H}$-embedding.

\noindent\emph{Mass weighting and uniform counts.}
Since $5/4<4/\gam^2=3/2$, Lemma~\ref{lem:src06-root-bias-moments} and $\EE[M]\EE[M^{-1}]\geq1$ give $\EE[D^{5/4}]\leq C_9e^{C_9k} \qquad(1<R\leq k).$;
H\"older yields $\PP^{\mathrm{wt}}_{R,k}(E) \leq C_{10}e^{C_{10}k}\ConeLaw(E)^{1/5}.$. Choose $H=\lceil L(k+d+1)\rceil$ with $L$ large, then $t=A\sqrt{k+d+1}$ with $A$ large
relative to $L$. The preceding two exponential terms give $\PP^{\mathrm{wt}}_{R,k}(E_{d,A\sqrt{k+d+1}}) \leq C_{11}e^{-c_{11}(k+d+1)}.$:
the second exponent $C_{10}k-H/(5C_8)$ is negative uniformly after choosing $L$,
and $-c_8A^2(k+d+1)/5$ controls the first. Sum in $d$. Outside probability $C_{12}e^{-c_{12}k}$,
$|\xi_d|+|\zeta_d|\leq2A\sqrt{k+d+1} \quad(d\geq0,\ 1\leq\ell\leq3).$. For sufficiently large $C_6$, the previous contraction coefficient
is at most $3/4$ for all $m\geq1$, $d\geq d_*(k)$, with remainder at most $C_{13}(k+d+1)$.
The omitted seed tail $C_{14}\sqrt{k+m+D+1}\,2^{-(m+D)/2}$ vanishes as $D\to\infty$, uniformly in $m$ for
fixed $k$; the seed is eventually positive too. Iteration with $\sum_{v\geq0}(3/4)^v(k+d+v+1)$
bounds the limiting error by $C_{15}(k+d+1)$. Absolute continuity preserves
consistency and stabilization, proving the first claim after enlarging
$C_5$. At $d=\lfloor\sqrt k\rfloor$ the fluctuation relative to $p2^{m+d}$ tends to zero uniformly
in $m$. Clipping and rounding $A$ cost at most one, and $C_5(k+d+1)+1<k^2$ for
large $k$, proving the last claim under the specified weighted law.
\end{proof}

\subsection{Joint transfer from cone to sphere}

\begin{lemma}\label{lem:joint-reference-transfer}
Use the laws and resolution-$m$ walks of
Construction~\ref{constr:reference-laws}.
For integers $k\geq200$, put $R_k=\lfloor k/100\rfloor$ and
$r_k=2^{R_k}$. Take the zero-cone full input in its $r_k$-embedding
from Lemma~\ref{lem:src05-cone-scales}, with field $h$, and denote
by $\mathsf P^{\mathrm{wt}}_k$ its law weighted by $\frac{\mu_h(B(0,2^{-k}))}{\EE[\mu_h(B(0,2^{-k}))]}.$ The expectation in the denominator is for this unweighted input.
Let $s_k=\lfloor k^{1/4}\rfloor$, and, conditionally on the full
input, choose $T_k$ uniformly in its length-$2^{s_k}$ origin
dyadic interval $I(s_k)$, using an independent uniform variable.
For $t\in\mathbb R$ and $m\geq1$, define
\[
 \mathcal T_m(t)=\left(
   (B_{t+s}-B_{t-2})_{s\in[-2,2]},\quad
   (W^m(t+s)-W^m(t-2))_{s\in[-2,2]},\quad
   U-t,\quad \Surf_{[t-2,t+2]}
   \right).
\]
The walk entry keeps its exact letters and jump times. The last
entry is the intrinsic explored surface with relative time
labels and gluing data of Definition~\ref{def:intrinsic-surface};
its open components need not form a single domain.
Then $\lim_{k\to\infty}\sup_{m\geq1} \TV\!\left( \Law_{\mathsf P^{\mathrm{wt}}_k}(\mathcal T_m(T_k)), \Law_{\RefLaw}(\mathcal T_m(0)) \right)=0.$ The right side uses the original joint reference coupling.
Independent selection variables and common measurable observables
may be appended. The supremum tests one resolution in each
distance; no simultaneous matching of all resolution walks is asserted.
\end{lemma}

\begin{proof}

\noindent\emph{A local field coupling with the full reference marginal.}
Put $d_k=\lfloor\sqrt k\rfloor$ and retain $s_k$ from the statement.
Under $\mathsf P^{\mathrm{wt}}_k$ choose $z_0$ by normalized
quantum area on $B(0,2^{-k})$. By
Lemma~\ref{lem:src06-root-bias-moments}, the field
$h(\,\cdot+z_0)$ on $B(0,r_k-2^{-k})$, conditionally on $z_0$,
has the quantum-cone restriction law in the $r_k$-embedding.
Complete it to a full field $h_{\mathrm Q}$ by the regular
conditional law of that quantum cone given the restriction.
The completion uses only the coupled fields, not the imaginary-geometry
field. Thus $h_{\mathrm Q}$ has its correct full marginal. Use the whole reference imaginary-geometry field $h^{\mathrm{IG}}(\,\cdot+z_0)$ with its quotient
constant. Conditional on the fields and $z_0$, translation preserves its
law and independence from $h_{\mathrm Q}$. Thus the entire unparameterized curves
agree after translation by $z_0$, with the same orientation. Let $\tau$ be
the zero-cone visit time of $z_0$ and set $U_{\mathrm Q}=U_{\mathrm E}-\tau$.
Lemma~\ref{lem:src05-shifted-marks}, conditional on the fields and $z_0$,
preserves the independent marked-grid law. In the common field ball,
the clocks agree after shift $\tau$. Centered touching-frontier increments
agree because common old arcs cancel and changed arcs lie in the
segment's range, where fields and curve agree. Hence every contained
subinterval has the same intrinsic surface and relative labels.

\noindent\emph{Spatial containment.}
Under the quantum-cone marginal we claim, with probability tending to one,
\begin{equation}\label{eq:reference-charts-containments}
 B(0,2^{-k})\subset\eta_{\mathrm Q}(I_{\mathrm Q}(0)),\qquad
 \eta_{\mathrm Q}(I_{\mathrm Q}(d_k))\subset B(0,r_k/2).
\end{equation}
Here $I_{\mathrm Q}(d)$ is the origin interval in $U_{\mathrm Q}$. For a circle-average cone and
curve $h_c,\eta_c$, use $R(b)$ from Lemma~\ref{lem:src05-cone-scales}. Applying it
with $b=r^{\gam\Qfield}$ gives the $r$-embedding law $h_c(\,\cdot/r)$ and curve law $\eta^{[r]}(t)=r\eta_c(r^{-\gam\Qfield}t).$.
At deterministic $b>0$, normalize space by $R(b)$ and time by $b$ to
recover the circle-average law. With $b=2^d r_k^{-\gam\Qfield}$,
Lemma~\ref{lem:src05-cone-radius} gives \begin{equation}\label{eq:reference-charts-spatial-scale}
 \log_2\bigl(r_k R(2^d r_k^{-\gam\Qfield})\bigr)
       =-4R_k+\tfrac32d+o_{\PP}(k),\qquad d=0,d_k.
\end{equation}
Indeed $\gam\Qfield=10/3$, $\gam(\Qfield-\gam)=2/3$ and $R(1)=1$. In the radius bound take $C=2^{\varepsilon k}$:
the denominator is $O(k)$ and numerator has order $k^2$, so each fixed
$\varepsilon>0$ bounds the normalized logarithmic error with probability tending
to one.

The outer radius of $\eta_c([-1,1])$ is finite, and the inner radius of $\eta_c([-\theta,1-\theta])$ is
positive for independent uniform $\theta\in(0,1)$. Otherwise properness supplies
preimages of exterior points approaching zero, outside that interval,
converging to a second visit to zero, contrary to
Lemma~\ref{lem:src06-sle-root-properties}. These radii and reciprocal
inner radii have fixed tight laws. Use $I_{\mathrm Q}(d)\subset[-2^d,2^d]$ with its independent phase
and \eqref{eq:reference-charts-spatial-scale}. For $d=0,d_k$ the scale $2^{-k/25+o_{\PP}(k)}$
dominates $2^{-k}$ and is negligible relative to $r_k$. A union bound proves
\eqref{eq:reference-charts-containments}, regardless of dependence on $R(b)$. \noindent\emph{Matching ancestors.}
On \eqref{eq:reference-charts-containments}, clocks agree on the containing
segment, so $-z_0$ is visited in $I_{\mathrm Q}(0)$ at new time $-\tau$. Unique visitation
and the continuous independent phase identify the cell containing $-\tau$
with the reference origin cell, hence $I_{\mathrm E}(d)-\tau=I_{\mathrm Q}(d), \qquad 0\leq d\leq d_k.$. The centered $Z$ paths
coincide there. The lift and Lemma~\ref{lem:src06-finite-recentering}
identify scalar increments and bridges using the same transported $U$.
Thus the three $n_{m,d_k,\ell}$ agree at each $m$.

\noindent\emph{Removing exterior totals.}
Lemma~\ref{lem:reference-charts-count-stabilization} gives $\RefLaw\left[\exists m,\ell: |N_{m,d_k,\ell}-n_{m,d_k,\ell}|>k^2\right]\longrightarrow0.$, since
$C(1+d_k)^2/k^2\to0$ almost surely and rounding eventually costs at most one.
Lemma~\ref{lem:reference-charts-weighted-counts} gives the corresponding
bound under $\mathsf P^{\mathrm{wt}}_k$ with $R=R_k$. For fixed $m$, use extreme totals $n_- =\max(0,n_{m,d_k,\ell}-k^2),\qquad n_+ =n_{m,d_k,\ell}+k^2.$.
Given grid and endpoints they are fixed, while the bridges remain
independent Brownian bridges. The extreme point sets differ on $I_{\mathrm Q}(s_k)$
with reference probability at most $6k^2 2^{s_k-d_k}.$ by the stabilization lemma.
Outside this event and both count failures, the actual totals lie
between the extremes. Monotonicity and consistency therefore identify
the marked words, including physical times, on $I(s_k)$, uniformly in $m$. \noindent\emph{The recentered reference law.}
With fresh uniform $V_0\in(0,1)$ choose $T_{\mathrm E}=\inf I_{\mathrm E}(s_k)+2^{s_k}V_0,\qquad T_{\mathrm Q}=\inf I_{\mathrm Q}(s_k)+2^{s_k}V_0.$. The first has the required conditional
law of $T_k$, and on the common-ancestor event $T_{\mathrm E}-\tau=T_{\mathrm Q}$. Either four-unit
window leaves the ancestor with probability at most $4\,2^{-s_k}$. On the good
events both tuples agree in paths, words, transported $U$ and intrinsic
surfaces. To identify the law at the grid-dependent $T_{\mathrm Q}$, write the
length-$2^{s_k}$ origin cell as $[-\theta_k,2^{s_k}-\theta_k)$, with $\theta_k$ uniform on $[0,2^{s_k})$ and independent
of higher ancestor bits. Shifting by $T_{\mathrm Q}$ makes its phase $2^{s_k}V_0$;
higher bits remain independent fair bits and finer cells are deterministic
subdivisions. The time depends on the grid and $V_0$, independently of
the Gaussian marks, which are merely transported. Hence $U_{\mathrm Q}-T_{\mathrm Q}$ has its
original marked-grid law.

The two-sided Brownian reference process is independent of $(U_{\mathrm Q},V_0)$.
Conditioning on these data makes the selected time deterministic, so
centered increments retain their Brownian law and independence from
the shifted grid. Lemma~\ref{lem:src06-finite-recentering}, through the
stabilized ancestor limits, makes the shifted word the original transform
of these inputs. Conditional on the grid and $V_0$,
Theorem~\ref{thm:mating-inputs} reconstructs the shifted surface from
the same window. Thus the full tuple at $T_{\mathrm Q}$ has law $\mathcal T_m(0)$. The coupling inequality for total variation now bounds the distance
by the geometric failure probability, the two uniform count failure
probabilities, $6k^2 2^{s_k-d_k}$, and $4\,2^{-s_k}$.
All tend to zero independently of the tested resolution. Multiplying
the matched $Z$ increments by $2/\sqrt3$ gives the $B$ entry in
the statement. This proves the asserted supremum of one-resolution
distances. Appending independent marks and applying common measurable
functions cannot increase total variation.
\end{proof}

We record the local sewing argument needed to make the finite search
independent of exterior letters. An original face anchor is its creating
$a$- or $b$-time. An old vertex is anchored at its least-time expanded
representative; edge and face vertices of the flag subdivision use the
least old endpoint or corner anchor. All statements about coordinates
of labels below refer to their images under the time-labeled curve.

\subsection{Finite local reconstruction}

\begin{lemma}\label{lem:reference-charts-local-sewing}
Use the three-step quantum-cone coupling and its original
older-face sewing at resolution $m$. Almost surely, for every bounded
interval $J=[a_0,b_0]$ and compact set $K$ in an open component of
its explored interior, the following hold at all sufficiently large
resolutions.
Every original face anchored in $K$, together with the complete stars
of its corners, has a finite certificate using only the observed word
on $J$. The certificate determines individual edges, all flags and
rotations, and is valid in every finite sphere completion of that word.
Uniformly over these faces and any fixed number of incident-star
extensions, all corner and incident face labels approach $K$, their
label diameters tend to zero, and all their witnesses lie in $(a_0,b_0)$.

For an analytic Jordan disk with closure in that component and any
fixed sufficiently small collar, there is a simple original-map cycle
in the collar whose label polygon has nonzero winding about an interior
point. All sufficiently inner face anchors and their corner stars
lie on its bounded side; sufficiently outer vertex labels lie on its
unbounded side. The disk it bounds and the surrounding full boundary
stars admit the same finite certificates inside $J$.
\end{lemma}

\begin{proof}

\noindent\emph{Frontier margins and stars.}
Set $e_1=(1,0),e_2=(0,1)$, expand each $c$ into $-e_1,-e_2$ with the second step halfway to the
next jump, and write $X_m$, $\lambda_m=2^{-m/2}$, $z=(2/\sqrt3)Z=B$.
Theorem~\ref{thm:dyadic-coupling} on the rescaled length-$2^{3m}$ origin
cell has summable exceptions. This cell contains any fixed compact
time interval except with probability $O(2^{-2m})$, so $\lambda_mX_m\to z$ locally uniformly
almost surely. Original and coordinate-downstep gaps vanish on compacts,
since each fixed rational interval has empty probability at most $C\exp(-c2^m)$.
Expanding $c$ adds at most two lattice units of error. In Theorem~\ref{thm:mating-inputs}, a coordinate excursion leaves the
old frontier below its level attached at the same boundary-length
point until the return closes there. This also implies $z_q(s)=z_q(t)=\min_{[s,t]}z_q\quad\Longrightarrow\quad \eta(s)=\eta(t),\qquad q=1,2.$.
Indeed, distinct Brownian local minima have distinct heights almost
surely: choose disjoint rational neighborhoods and condition on the
earlier minimum; the later minimum has a continuous distribution.
A countable union excludes equality. Between equal-minimum endpoints
there is thus at most one interior visit to that height, giving one
or two strict excursions; transitivity identifies their images.

The area clock gives null overlap for disjoint time intervals. An
interior point of $\eta(J)$ has no visit outside $(a_0,b_0)$, since continuity there
would put a positive-duration exterior segment inside, contradicting
null overlap. Properness makes $\eta^{-1}(K)$ compact in $(a_0,b_0)$. Each coordinate
has positive margin there above its past minimum on $[a_0,t]$ and future
minimum on $[t,b_0]$. Equality, for example with the past minimum, and
recurrence give a last earlier visit at that height before $a_0$,
identifying the point with a visit outside $J$. Continuity of running
minima makes the margins uniform. For an expanded anchor $u$ define $f_q^v(u)=\min\{t>u:X_m^q(t)=X_m^q(u)-v\}, \qquad q,v\in\{1,2\}.$. The contour stacks of
Setup~\ref{setup:src05-sewing} give downstep corners \[
 \{u,f_1^1(u),f_2^1(u)\}\quad\hbox{for a downstep},\qquad
 \{f_q^1(u),f_q^2(u),f_{3-q}^1(u)\}
       \quad\hbox{for an upstep }+e_q.
\]
with oriented sides and parallel occurrences retained. An earlier
triangle incident to $x$ satisfies $X_m^q(u)-X_m^q(x)\in\{1,2\}$ and stays above that height
until $x$. A sequence with $u\leq a_0$ contradicts the past frontier margin
by uniform convergence; a corner $\geq b_0$ contradicts the future margin.
First-passage inequalities make subsequential anchor and corner limits
equal-minimum pairs, hence give equal curve images. Compactness makes
localization uniform. Apply this also to both matching pushes in each
incident $c$-block and iterate any fixed number of times, including
seeds approaching $K$.

\noindent\emph{Certificates and completions.}
For a downstep $x$ exhibit, in each coordinate, a past $a_q$ with $X_m^q(a_q)<X_m^q(x)$.
An anchor before $\min(a_1,a_2)$ cannot close at $x$, having crossed its target
height before $a_q$. For each remaining $u\leq x$, equality of heights and
absence of an earlier crossing through $x$ determine whether $x$
is a closing slot. Discard nonincident anchors; for incident ones
require every closing slot. Uniform localization supplies these slots
and low witnesses within $J$. For each $c$ witness both matching pushes and their order, fixing the
older-face contraction of Lemma~\ref{lem:src05-sewing-contraction}.
Seal each corner's merge component by listing its expanded vertices,
full stars and merge decisions, requiring both endpoints of every
touching merge. An incoming merge's quadrilateral lies in a listed
star, so none is omitted. Seal neighboring components too.
Lemma~\ref{lem:src05-sewing-local-bounds} gives fiber diameter four;
an infinite violation would have a finite certificate contradicting
that bound. Sealing the radius-four ball therefore realizes the
component in finite sewing. A section representative is within two,
so vertices are within four of their least-time representatives and
adjacent representatives have lifts of length seven. Radius forty
around seed corners contains the required components, neighbors, stars
and quadrilaterals, and compact localization applies.

List incident expanded edge occurrences and their side pairings.
Edge-equivalence chains preserve endpoint components, hence remain
in this list, determining complete edge classes and cyclic stub order.
Delete diagonals, contract the merge trees and identify paired sides
to recover the original rotations. The merges are trees: orient each
from its $c$-block downstep to its later closing corner. Labels
strictly increase and each downstep starts at most one merge, so
an undirected cycle would force an impossible directed cycle.
Thus the certified patch retains its original vertices. Embed any sphere-word completion in a bilateral iid history, a
positive-probability cylinder. Recurrent contours and finite stars give
this sewing. Quadrant nonnegativity matches every $c$ internally,
so the word gives its exact two-boundary-edge patch without popping
old frontier edges. Incoming endpoints close outside, since the
excursion stays above their incoming level; sealed components exclude
their labels. Replacing the terminal digon by the sphere edge
therefore preserves every certified flag and star for all completions
with these tests and offsets.

\noindent\emph{Narrow-tube paths.}
We give the path construction used to separate the analytic disk.
For a coordinate downstep $x$, let $p_q(x)$ be the preceding
downstep of that coordinate and set
$S_m(x)=\eta([p_q(x),x])$. These interval sources cover the plane.
Join sources if their time intervals overlap or if they have
same-coordinate equal-minimum witness times in their intervals.
Call this auxiliary adjacency the source relation. Its related
sources meet by the tree identification above. An independent zero-cone area clock on the same curve gives connected
grid point stars at all resolutions by area scaling and
Lemma~\ref{lem:src05-grid-point-stars}. Decorate fine cells by the
present two-coordinate source intervals meeting them. Compact preimages
and local finiteness ensure that every decoration at a point eventually
contains a visit. Time overlaps connect decorations within a cell;
shared boundary arcs give equal-minimum witnesses in the present clock
by Notation~\ref{not:src05-frontier-increments}, joining adjacent cells.
Every source appears, so its point star is connected independently
of the auxiliary clock. For a compact connected curve, its intersections
with sources form a finite closed cover; connect contacts by these
point stars.

Here are explicit supports for repairing these source paths into
map paths. For an expanded anchor $u$ and $t\geq u$, let
$N_q[u,t]$ be the maximum number of coordinate-$q$ upsteps in
an interval in $[u,t]$ with no coordinate-$q$ downstep. Put $E_q[u,t]=\sup_{v\in[u,t]} |(z_q-\lambda_mX_m^q)(v)-(z_q-\lambda_mX_m^q)(u)| +\lambda_m(N_q[u,t]+2).$ For a positive integer $d$ let $\tau_q^{(d)}(u)$ be the first
later $q$-downstep at which
$\min_{[u,t]}(z_q-z_q(u))<-dE_q[u,t]$.
Let $V_d(u,q)$ consist of the $q$-sources between $u$ and this
exit whose coordinate ranges meet
$[z_q(u)-dE_q[u,\tau_q^{(d)}(u)],
z_q(u)+dE_q[u,\tau_q^{(d)}(u)]]$; put
$V_d(u)=V_d(u,1)\cup V_d(u,2)$.
Write $F_d(x)=\bigcup_{u:x\in V_d(u)}V_d(u)$ and let
$C_d^r(x)$ be its $r$-fold iterate, including $x$.

These lists and their inverse incidences are finite and uniformly
local on compacts. Gaussian tails, dyadic approximation and the
geometric tail of $q$-upstep runs before a $q$-downstep give, with
one finite random constant, for all $m,T\geq1$, $\sup_{|t|\leq T}|z(t)-\lambda_mX_m(t)| +\lambda_m\max_qN_q[-T,T] \leq C\lambda_m(m+\log(2+T)).$.
Indeed a length-$v$ run has probability at most $2^{-v}$ in the $a,c$ or $b,c$
subsequence, with expected $O(2^{m+d})$ starts on $[-2^d,2^d]$. Choose $v$ a large
multiple of $m+d+1$ and sum over $m,d$. For the approximation term apply
Theorem~\ref{thm:dyadic-coupling} at levels $3(m+d+1)$ and sum coupling and
containment errors. Brownian bounds give, for large $T$, $\sup_{|t|\leq T}|z_q(t)|\leq CT^{3/4},\qquad \min_{[0,T]}z_q,\ \min_{[-T,0]}z_q\leq-cT^{1/4}.$;
the minimum failure bound $O(T^{-1/4})$ is summable at dyadic $T$.
Consequently $|\tau_q^{(d)}(u)|\leq C_d(2+|u|)^4$ and $dE_q[u,\tau_q^{(d)}(u)] \leq C_d\lambda_m(m+\log(2+|u|)).$. Before exit the drop below $z_q(u)$ is
bounded by a constant times this error, using the failed test at the
preceding downstep and the intervening lattice drop of at most one.
A bounded-time source in $V_d(u)$ for $u\to-\infty$ would force $\min_{[u,0]}z_q\geq-C_d(1+\log(2+|u|))$, contradicting
the negative-time minimum bound. Hence contributing anchors and exits
remain in a common bounded interval. Their bands vanish as $m\to\infty$;
subsequential anchor, source and exit limits are equal-minimum pairs
with identical curve images. The compact frontier margins then put
all sources in fixed iterates $C_d^r$ about $K$ inside $J$, uniformly
approaching $K$.

For the deterministic repair take the first lattice downstep $t$ with
$X_m^q(t)-X_m^q(u)<-2E_q[u,t]/\lambda_m$. Select intervening $q$-sources meeting the band of half-width $2E_q[u,t]/\lambda_m$
and join consecutive ones by first-descending-neighbor chains.
The terminal downstep is selected since its preceding height remains
in the band; the triangle at $u$ joins both coordinate chains.
This connected set $P_u$ satisfies $V_1(u)\subset P_u\subset V_3(u).$: converting a continuous drop
$3E_q/\lambda_m$ loses at most the error supremum and terminal unit, leaving $2E_q/\lambda_m$;
the lattice band and descending chains cost at most $2E_q/\lambda_m$ plus error
and upstep run, bounded by $3E_q/\lambda_m$. For an overlap edge use its earlier
anchor, and for an equal-minimum edge the last expanded anchor before
the first witness. Both endpoints are selected, giving a repair in
$P_u$. For representative $s$ take small support $\bigcup_{x\in C_1^4(s)}S_m(x)$. Its four
incidences follow from the representative bound and the fact that
expanded edges are $F_1$ incidences. Their $F_3$ repairs and the
seven-step representative lifts fit within exponent twenty. Projection to the least-time original representatives costs at most
seven extra expanded adjacencies, by Lemma~\ref{lem:src05-sewing-local-bounds}; a
deleted diagonal can alternatively be replaced by two quadrilateral
sides. If representatives $s,t$ have small supports meeting a
compact curve, these repairs give an original-map walk between them
such that every vertex $v$ on the walk has a source $x$ meeting
the curve with $v\in C_3^{20}(x)$.

Give representative $v$ the large support $\bigcup_{x\in C_3^{20}(v)}S_m(x)$. Compact locality makes
these supports shrink into any tube about a fixed curve segment.
For avoidance with a varying endpoint, a source meeting but not
containing the whole curve has a boundary contact retained in its
large support. A source containing the whole curve contains the fixed
endpoint and is uniformly small there. Thus a repaired path avoiding
a wider annulus misses a map cycle supported in a narrower annulus,
uniformly in its other endpoint. Only locality near the annulus and
fixed endpoint is used. \noindent\emph{A winding cycle.}
Follow the analytic boundary by a polygon in its collar. Representatives
with small supports at its vertices exist by the source covering and
distance-four representative bound. Repair its segments and concatenate.
The label walk is homotopic to the polygon within the collar and has
winding one about the interior point. Cutting at repeated vertices
decomposes it into simple cycles and reversed edges. Additivity gives
a simple cycle of nonzero winding. A parallel two-edge cycle has
winding zero, so this cycle has at least three vertices, with labels
and large supports in the collar.

Connect all outer-label representatives to one fixed point outside
a wider collar by curves avoiding the collar. The avoidance argument
puts them on one map side. There are infinitely many, since finitely
many finite source supports cannot cover the unbounded plane.
The proper locally finite sewing has only finitely many vertices
inside a simple cycle, so this side is unbounded. Likewise all
sufficiently inner-label representatives connect to a fixed interior
point on a common side. If the inner side were unbounded, every bounded-side label would
lie in the collar. Extend labels affinely over the bounded triangular
disk. Star localization and bounded fiber lifts give vanishing face
diameters, so its image avoids the interior point, contradicting
the boundary's nonzero winding. Thus the inner population lies inside.
A fixed collar enlargement contains all inner corner stars and their
certificates. Estimates hold simultaneously for rational time horizons;
the deterministic compactness arguments then apply to all stated
compact sets and selected analytic disks.
\end{proof}

\subsection{A finite family of packing charts}

\begin{theorem}\label{thm:reference-chart-family}
Fix a deterministic interval $J\subset[-2,2]$ of positive length
in the $\RefLaw$ coupling. Retain exactly its centered
marked rate-$2^m$ word and the regular conditional Brownian/surface
kernel from that joint coupling. Independently choose $T$ uniformly
in its central tenth. Let $V$ be its curve point's open component
and normalize $f:V\to\DD$ by $f(\eta(T))=0$ and the first future
exit from $|f|<1/2$ having image $1/2$.

For fixed $j\geq8$ put $h=2^{-j}$ and
$\Grid=\{q\in h\mathbb Z^2:|q|+16h<1\}$. Independently choose
uniform $R_q\in(12h,12.1h)$ and uniform $R_*\in(2/5,1/2)$.
Consider $f^{-1}(B(q,R_q))$ and $f^{-1}(B(0,R_*))$.
A joint measurable finite search, using only the observed word,
one proposed surface and these marks, succeeds with probability
tending to one. It returns original-face disks $F_m^q,F_m^*$
with outside witnesses and full original-star/flag/rotation
certificates, valid in every finite sphere completion.
Their barycentric unit-disk charts have joint whole mesh tending
to zero and compact center comparison to $(f(z)-q)/R_q$ and
$f(z)/R_*$. Boundary center polygons approach the unit circle
and have winding one.

There is deterministic $a_m\downarrow0$ such that every observed
original face anchored within $R_q-5a_m$ of $q$ is retained with
all corner stars; every selected face anchor is within $R_q+5a_m$,
and every corner is within $a_m$ of its anchor. The same holds
for the macro domain. The nonempty grid base set consists of
all corners of faces anchored in $\overline{B(q,2h)}$, and has
joint packing depth at least $1/2$ with probability tending to
one. Appending the macro search leaves the grid marginal unchanged.
\end{theorem}

\begin{proof}
We specify a finite search, compare successful chart packings under
fixed weighted zero-cone laws, transfer those estimates to the original
reference kernel, and append the macro search.

\noindent\emph{Intrinsic domains.}
Theorem~\ref{thm:mating-inputs} reconstructs the surface on $J$ from
its centered window. Null overlap on disjoint rational intervals gives
unique visits to area-typical points. Properness then puts each such
point inside $\eta(J)$ by Lemma~\ref{lem:joint-reference-transfer}.
The open components of the tree-glued explored surface are simply
connected, giving $V$. The first future exit from $|f|<1/2$ precedes the
right endpoint of $J$, whose image is not interior to the range.
Its modulus $1/2$ fixes the phase of $f$. Marked Riemann maps and
first exits are Borel intrinsic operations. Set
\[
 D_q=f^{-1}(B(q,R_q)),\qquad D_*=f^{-1}(B(0,R_*)).
\]
Their closures and slightly larger analytic collars are compact in
$V$ because $R_q<12.1h$ and $|q|+16h<1$. Their boundaries have zero area: conditional
on the surface, disjoint level circles have positive mass at only
countably many radii, whereas each chosen radius has a density.
The grid has at most $(2/h+1)^2\leq9h^{-2}$ points.

\noindent\emph{Finite search.}
Fix the grid and $0<a<h/100$ small enough for the compact collars. Enumerate
original-face subsets $F\subset P$ on observed $a/b$ labels, an outside witness
$g\in P\setminus F$ and the sealing witnesses of Lemma~\ref{lem:reference-charts-local-sewing}.
Require nonempty dual-connected $F,P$. For the component $O_P$ of $g$
in the face-dual graph of $P\setminus F$, require $F=P\setminus O_P,\qquad \text{every boundary edge of }P\text{ has its }P \text{-side face in }O_P.$. Check that $F$ has simple
boundary and Euler characteristic one in its certified rotations.
These tests give a disk and its filled side in every completion.
For each $q$ require:
\begin{enumerate}[label=(\roman*)]
\item Every face anchored at $u$ with $|f(\eta(u))-q|\leq R_q-5a$, and the full stars of
its corners, belong to $F$.
\item Face anchors of $P$ lie in $V$ within $R_q+5a$ of $q$ in
coordinate $f$; old corner labels lie in $V$ within $a$ of their
face anchor.
\item Boundary labels lie in $R_q-2a<|f(\eta(s))-q|<R_q+2a$; their closed polygon avoids $q$
and has nonzero winding about it.
\item Distinct certified interior old vertices $b_m^0,b_m^1$ have labels
within $a$ of $q,q+R_q/2$, respectively; some face is anchored in $\overline{B(q,2h)}$.
\end{enumerate}
Labels outside $V$ fail their coordinate test. Return the first
passing candidate in a fixed ordering, or $\Fail$. The observed expanded
labels and witness subsets are finite, giving a finite Borel search
from relative increments. Discard candidates using incomplete endpoint
blocks; compact localization eventually keeps witnesses away from
both endpoints.

For fixed admissible $a$, Lemma~\ref{lem:reference-charts-local-sewing}
eventually supplies a passing cycle in the analytic collar about $q$.
Its bounded disk contains the $R_q-5a$ anchors and corner stars; labels
lie within $R_q+5a$ with vanishing corner errors. Let $P$ be the disk
together with the full stars of its boundary vertices. Exterior
faces form one dual component: each boundary vertex has a contiguous
exterior fan, and consecutive fans share the exterior face across
their common boundary edge. Use the first such face as $g$.
Each disk-face edge has both adjacent faces in $P$, verifying the
fill tests, and all star certificates lie in $J$. Original $a/b$ anchors are spatially dense: their empty probability $\exp(-(2/3)2^m|I|)$
on each positive rational time interval is summable in $m$.
Continuity supplies such intervals in every open ball; finite nets
and corner localization give (iv), including distinct normalizing
vertices and base faces. For the finitely many grid disks choose
deterministic $a_m\downarrow0$ slowly enough that all label, star and base tests
succeed jointly with probability tending to one. Universal certification
in Lemma~\ref{lem:reference-charts-local-sewing} makes each flag disk
a genuine subdisk of the same full flag sphere in every completion,
retaining individual edges, flags, rotations and complete interior stars.

\noindent\emph{Packing comparison.}
Normalize each certified flag disk to a unit-disk packing, with boundary
disks internally tangent to the circle, the $b_m^0$ disk concentric and
the $b_m^1$ center positive real. For existence, add an exterior vertex,
apply Theorem~\ref{thm:packing-existence}, send its disk to the complement
of $\DD$, and fix the two remaining normalizations by a disk automorphism
and rotation. Choosing a packing for each of the countably many
oriented two-marked finite disk types is measurable. Fix a weighted
zero-cone law and recentering from Lemma~\ref{lem:joint-reference-transfer},
keeping surface and selection marks fixed across $m$. Apply the same
searches. Their sealing and exclusion tests hold for every bilateral
sewing where the rule is defined, hence for the map in
Theorem~\ref{thm:actual-reference-packing}. All selected labels lie in a fixed random compact subset of the
component. Under this fixed absolutely continuous weighting,
Theorem~\ref{thm:actual-reference-packing} gives source plane
packings with whole selected disk mesh and center-to-anchor errors
tending to zero in probability. Extract a subsequence on which these
uniform errors vanish almost surely. On its successful outputs we
verify Theorem~\ref{thm:finite-packing-comparison} with source domain
$D_q$ and target domain $\DD$.

Tests (ii)--(iii) put source boundary centers in a shrinking collar
of $\partial D_q$. Successive labels are original-face corners with vanishing
differences; flag midpoints use least endpoint anchors. Passing through
$f^{-1}$ to packing centers gives a small homotopy, so the source center
polygon winds nontrivially about $p_q=f^{-1}(q)$. It is Jordan because the packing
realizes the certified disk. Its carrier therefore exhausts $D_q$ and
lies in arbitrarily small enlargements of $D_q$, with vanishing disk
mesh. Boundary centers lie at uniform distance $o(1)$ from $\partial D_q$,
verifying the source boundary-disk condition. Target boundary disks touch $\partial\DD$, and all target disks lie in $\overline\DD$
and avoid $\CC\setminus\overline\DD$. Translate the source by $p_q-o_m(b_m^0)$ to put its base center
at the fixed point $p_q$. Matching corresponding disk sectors and
interstices, with their boundary arcs in the common orientation,
gives a carrier homeomorphism sending $p_q$ to zero. Thus the fixed-point,
both boundary, source-mesh and target-exterior hypotheses hold.

Comparison gives vanishing target mesh and a conformal compact limit.
Reverse comparison applies with the same boundary conditions, vanishing
disks and zero mapping to $p_q$. Forward and inverse subsequential limits
compose to the identity. The two bases uniquely identify the bijection
as $z\longmapsto(f(z)-q)/R_q.$: the first maps to zero and the second approaches $f^{-1}(q+R_q/2)$ with
positive real image. Thus all subsequences agree. Compact convergence
and source comparison give uniform center comparison; both target
mesh conventions agree on $\overline\DD$. Boundary centers have modulus one minus radius. Vanishing mesh and
edge lengths put their simple positive polygon in a shrinking annulus
about the unit circle. It encloses zero and meets every ray, hence
has winding one and approaches the whole circle. By (i), corners of
faces anchored in $\overline{B(q,2h)}$ are interior with full stars, and their centers
have modulus at most $(2h+a_m)/R_q+o(1)\leq1/6+o(1).$. Their carrier-boundary distance is eventually
at least $1/2$. These conclusions hold for every successful sequence
with vanishing source errors. \noindent\emph{Transfer of the joint kernel.}
Let $\delta_k\to0$ be the uniform one-resolution bound in
Lemma~\ref{lem:joint-reference-transfer}. Restrict to $J$ and append
the same independent chart marks. All searches, packings and errors
are common measurable functions; compact comparison is tested on
rational relative-radius disks. Under $\RefLaw$ the searches succeed with
probability tending to one, so their limiting failure probability
under the fixed weighted cone law is at most $\delta_k$.

Under this fixed weighted law, any positive packing error on successful
outputs has probability tending to zero. Otherwise extract a subsequence
where source errors vanish almost surely. With surface, domains and
marks fixed, deterministic comparison excludes that error on every
successful further subsequence, contradicting bounded convergence.
Including unsuccessful outputs gives upper limit $\delta_k$. Transfer back
to $\RefLaw$ to obtain $2\delta_k$, then let $k\to\infty$. This proves the joint mesh, center,
boundary, winding and grid-depth conclusions. Disintegrate this original joint law given the exact centered marked
word on $J$. One draw from its regular conditional Brownian/surface
law supplies the proposed intrinsic surface for all searches. The intrinsic surface is reconstructed from this Brownian window,
so every chart belongs to the same joint Brownian/word coupling. Reweighting the word
law by any observation-only density leaves this conditional kernel
unchanged, by conditional expectation. Every successful certificate
retains its universal finite-sphere interpretation.

\noindent\emph{The macro search.}
Sample $R_*$ independently after the grid search and repeat at center
zero with radius $R_*$ and a deterministic vanishing collar. Compactness
in $V$ gives the same certificates, stars, universal disk, mesh,
winding and comparison to $f/R_*$, with normalizing labels tending to
zero and $R_*/2$. Taking the maximum tolerance gives a common deterministic
$a_m\downarrow0$ and weakens only retention, outer-anchor and corner tests.
A finite union bounds all failures. The added search preserves the
grid marginal and uses the same observed word and surface.
\end{proof}

\section{A sparse atlas in the finite sphere}
\label{sec:07-native-atlas}

We retain the parent, original word and independent clocks of
Construction~\ref{constr:parent}. We transfer the certified reference
charts using one conditional kernel. The resulting grid covers all
nonexceptional core vertices and has a small pair-count estimate before sampling the marks.
A further chart contains the middle of the sphere in an arbitrarily
small neighborhood of its packing center.

\subsection{The sparse grid and macro chart}

\begin{theorem}\label{thm:actual-atlas}
Fix $\delta\in(0,1/4)$. Let $\En(\delta)$ consist of core vertices
incident to an original parent $a/b$ face indexed in the first or
last $\delta\Ln$ letters, the root endpoints and the corners of
the restored designated face. Then $|\En(\delta)|\leq6\delta\Ln+11$.

For $\epsilon\in(0,\delta/100)$ and fixed $j\geq8$, before the core
marks are sampled, one can measurably construct at most $9\,2^{2j}$
grid charts in the same $\Bary(\Mn)$, with failure value $\Fail$.
Each is an original-face disk as in
Theorem~\ref{thm:reference-chart-family}. At fixed $\epsilon,j$,
joint success and base depths at least $1/2$ have probability
tending to one, and the minimum
$k_{\min}(n;\epsilon,j)$ tends to infinity in probability.

Let $c_q$ count core vertices in the open chart interior,
with sums zero on failure. Then 
\[
\lim_{\epsilon\downarrow0}\limsup_{j\to\infty}\limsup_{n\to\infty} \PP[\text{some core outside }\En(\delta)\text{ is not a grid base}]=0,
\]

\[
\lim_{j\to\infty}\limsup_{n\to\infty} \EE\min\left(1,3\sum_q\frac{(c_q)_2}{(n)_2}\right)=0 \quad\text{for each fixed }\epsilon .
\]
 On success $\sum_qc_q\leq3\cdot961\,\Ln$.
\end{theorem}

\begin{proof}

\noindent\emph{A finite family of physical windows.}
Set $\lambda_n=2^{\lfloor\log_2(6n)\rfloor},\qquad s_n=\Ln/\lambda_n,\qquad s_n^*=6n/\lambda_n,\qquad m_n=\log_2\lambda_n.$ Theorem~\ref{thm:finite-law} gives $s_n-s_n^*\to0$ in probability,
while $s_n^*\in[1,2)$ and $3<\lambda_n/n\leq6$.
Write $t_{n,k}$ for the original ordered uniform clocks and
$u_{n,k}=s_nt_{n,k}$ for their physical times.
Fix $\epsilon$ and put $\tau=\epsilon^2/100$.
Choose finitely many deterministic $s_i\in[1,2]$ whose
$\tau/2$-neighborhoods cover $[1,2]$. Choose $i(n)$ using only
$s_n^*$, with $|s_n^*-s_{i(n)}|\leq\tau/2$, and set $J_i=[a_i,b_i] =[\epsilon(s_i+\tau),(1-\epsilon)(s_i-\tau)],\qquad d_i=b_i-a_i.$ All these are fixed intervals inside $(0,2)$.
On the event $G_n=\{|s_n-s_{i(n)}|<\tau\}$, whose probability
tends to one, $J_{i(n)}\subset[\epsilon s_n,(1-\epsilon)s_n].$ Thus $\Nn$ and exactly the permitted centered marked word on
$[\epsilon,1-\epsilon]$ determine its centered word on $J_{i(n)}$.
Return $\Fail$ on $G_n^c$. For each $i$ disintegrate the original $\RefLaw$ rate-$2^{m_n}$ joint law
over its centered marked word on $J_i$ and attach that kernel to the
observation. It returns a Brownian window $B_n$, its intrinsic surface
and auxiliary data. Independent chart uniforms act on this single
surface draw.

\noindent\emph{The unused buffer bounds the likelihood.}
Condition on $\Ln=L$ in the iid reference of
Theorem~\ref{thm:finite-law}, and write $s=L/\lambda_n$.
Its letters and clocks on $[0,s]$ are a rate-$\lambda_n$ marked
Poisson process conditioned to have total count $L$.
If its restriction to $J_i$ has $\nu$ jumps, its density relative
to the unconditioned restriction is exactly
\begin{equation}\label{eq:native-atlas-clock-density}
 \frac{\PP[\Pois(\lambda_n(s-d_i))=L-\nu]}
      {\PP[\Pois(L)=L]}.
\end{equation}
The exterior Poisson count is independent of the entire internal
marked process, which proves the formula, including the clocks and
letters. If $|s-s_i|<\tau$, then $s-d_i\geq c\epsilon s$ for
an absolute $c>0$. Stirling's factorial bounds give $\sup_{\ell\geq0}\PP[\Pois(x)=\ell]\leq Cx^{-1/2} \quad(x\geq1),\qquad \PP[\Pois(L)=L]\geq c'L^{-1/2}.$ Consequently \eqref{eq:native-atlas-clock-density} is bounded by a
constant depending only on $\epsilon$, uniformly in $n,L,\nu$ and
our finite family of windows. Attaching the identical conditional
kernel preserves this bound.

Let $\PP_{i,m}^{\rm ref}$ be the reference law on $J_i$ with independent selection
uniforms. The density bound and Theorem~\ref{thm:finite-law} give,
for $\alpha>0$, a finite $C_{\alpha,\epsilon}$ such that every tuple event $D$ satisfies
\begin{equation}\label{eq:native-atlas-domination}
 \PP[D,G_n]\leq\alpha+o(1)+C_{\alpha,\epsilon}
       \max_i\PP_{i,m_n}^{\rm ref}[D].
\end{equation}
The recipe for $D$ is identical under both laws. Equal size marginals
and deterministic $i(n)$ make $o(1)$ uniform over events; constants are
independent of $j$ and appended measurable observables. Thus proxy
Brownian windows and uniforms are asymptotically uniformly absolutely
continuous against the finite fixed reference family.

Apply Theorem~\ref{thm:dyadic-coupling} at $k=2m_n$. Its length-$2^{2m_n}$
interval contains $2^{m_n}J_i$ with failure $O(2^{-m_n})$. Brownian scaling and
Notation~\ref{not:walk-units} give centered error $O(m_n2^{-m_n/2})$ with high
probability. For the observed physical path $X_n$ scaled by $\lambda_n^{-1/2}$
and centered at $a_{i(n)}$,
\begin{equation}\label{eq:native-atlas-proxy}
 \|B_n-X_n\|_{\infty,J_{i(n)}}\longrightarrow0
 \quad\hbox{in probability}.
\end{equation}
First prove this under the reference law, then use
\eqref{eq:native-atlas-domination}. Centered three-letter covariance
$\Cov$ verifies the hypothesis at rates $\lambda_n$ on our finite window family.

\noindent\emph{The admissible grid in the parent.}
Run the grid recipe of Theorem~\ref{thm:reference-chart-family}
on this tuple. It selects $T$ in the central tenth of $J_{i(n)}$,
the component $V$, its normalized map $f$, and the independent radii
$R_q$. Put $h=2^{-j}$ and retain the theorem's set $\Grid$.
There are at most $(2h^{-1}+1)^2\leq9h^{-2}$ grid points.
Write $F_n^q$ for the selected original-face disks and $A_n^q$
for their base sets. The certificates hold in every finite sphere
completion of the observed word. Thus every successful output is
a disk in the same $\Bary(\Mn)$, with its original edges,
flags, rotations and stars. Each chart is measurable with respect to the observed word and the
attached conditional data. For fixed $\epsilon,j$ all reference search, depth and positive mesh errors
vanish. Transfer by \eqref{eq:native-atlas-domination}, sending $n\to\infty$
then $\alpha\downarrow0$, and declare failure if any search fails. There are finitely
many charts, depths are at least $1/2$, and mesh vanishes. Thus $k(H,A)$
gives $k_{\min}(n;\epsilon,j)\to\infty$ in probability. Keep the supplied collar tolerance below $h/100$.

\noindent\emph{Continuous-path-valued observables of the same tuple.}
Choose continuous nonincreasing functions $u,v:[0,\infty)\to[0,1]$
with $u=1$ on $[0,1]$, $u=0$ on $[2,\infty)$,
$v=1$ on $[0,13]$ and $v=0$ on $[14,\infty)$.
If $\zeta$ denotes the physical-time curve of the proposed surface,
define $\phiq(t)=u(|f(\zeta(t))-q|/h),\qquad \Psiq(t)=v(|f(\zeta(t))-q|/h) \quad(t\in J_{i(n)}),$ with value zero when $\zeta(t)\notin V$.
Their spatial supports are compact in $V$ because $|q|+16h<1$.
Theorem~\ref{thm:same-window-reconstruction} makes them continuous
whole-time paths and Borel functions of the centered Brownian
window and selection uniforms. Their supports avoid the endpoints
of $J_i$, so extension by zero to $[0,3]$ is continuous.
At each time, at most $31^2=961$ grid points can lie within $14h$
of $f(\zeta(t))$. Hence, pointwise,
\begin{equation}\label{eq:native-atlas-overlap}
 \sum_q\Psiq(t)\leq961.
\end{equation}
If $\phiq(t)>1/2$ at an original face anchor, that anchor is
within $2h$ of $q$. Its face and all its corners are therefore
in the grid base record, with the full incident stars.

On any subsequence extract $i(n)=i$ and $s_n^*\to s_0$. Theorem~\ref{thm:finite-law}
gives uniform convergence in law of $X_n$ on $J_i$ to the centered
restriction of $\mathcal E_{s_0}(t)=\sqrt{s_0}\mathcal E(t/s_0), \qquad 0\leq t\leq s_0,$, with $\mathcal E$ the covariance-$\Cov$ unit excursion.
Interpolation changes $X_n$ by $O(\lambda_n^{-1/2})$; \eqref{eq:native-atlas-proxy}
gives the same limit for $B_n$, retaining independent selection uniforms.
The limit is absolutely continuous against the reference input law:
apply Portmanteau and \eqref{eq:native-atlas-domination} to open
neighborhoods of null sets, then let $\alpha\downarrow0$. For any finite tuple $F$ of these Borel path maps, Lusin gives a
compact set of arbitrarily high reference probability where $F$ is
continuous. Extend it continuously into the Banach path space using
a locally finite partition of unity and nearby compact-set values.
Uniform absolute continuity controls the complement for the inputs
and limit, so weak convergence of the extension gives
\begin{equation}\label{eq:native-atlas-lusin}
 (F(B_n,\xi),s_n)\ \Longrightarrow\
 (F(\mathcal E_{s_0}|_{J_i},\xi),s_0),
\end{equation}
Here $\xi$ are the selection uniforms and the excursion is centered
at $a_i$. Shrinking the excluded reference probability removes the
extension error. This applies to the search-driving $B_n$;
Theorem~\ref{thm:same-window-reconstruction} identifies the limit
with one area-$s_0$ sphere restriction, including all time labels.

\noindent\emph{All middle faces are grid bases.}
In the unit-area limit write $\eta$ for the curve and $\rho$ for its root,
visited only at the two endpoints. The compact connected set $K_\delta=\eta([\delta/3,1-\delta/3])$
avoids $\rho$, and the early and late ranges shrink to $\rho$, namely $\rho$.
As $\epsilon\downarrow0$, $K_\delta$ thus has a connected neighborhood in one component
$V_0$ of $\eta([2\epsilon,1-2\epsilon])$: choose the neighborhood of $K_\delta$ off the endpoint
ranges and use surjectivity. Denote this event by $\mathcal C_\epsilon$. For allowed $s_0$, $J_i/s_0$ contains $[2\epsilon,1-2\epsilon]$ and its central tenth lies
in $[1/3,2/3]$. The selected component contains $V_0$, with normalization
point in $K_\delta$. On $\mathcal C_\epsilon$ let $M$ be the finite hyperbolic diameter of
$K_\delta$ in $V_0$. Inclusion contracts hyperbolic distance, giving $|f(z)|\leq\vartheta:=\tanh(M/2)<1\qquad(z\in K_\delta).$
Identify physical and unit-area components by time scaling in $f$.
The bound $\vartheta$ depends only on the unit-area sphere and $\epsilon,\delta$,
uniformly in bin, duration, selection time and phase.

If $18h<1-\vartheta$, the nearest $h$-grid point to $f(z)$
is within $h/\sqrt2$, belongs to $\Grid$, and has cutoff one.
In the limiting path tuple, $\max_q\phiq(t)=1 \quad\text{for every }t\in[(\delta/3)s_0,(1-\delta/3)s_0].$ The minimum of this maximum over
$[(\delta/2)s_n,(1-\delta/2)s_n]$ is a continuous functional of
the finite continuous-path tuple and $s_n$ near $s_0$.
Equation~\eqref{eq:native-atlas-lusin} bounds the limiting probability
that it is at most $3/4$ by $\PP[\mathcal C_\epsilon^c] +\PP[\mathcal C_\epsilon,\ 1-\vartheta\leq18h].$ The bound is uniform over all the subsequential choices above.
For fixed $\epsilon$ its second term tends to zero as $j\to\infty$;
its first term tends to zero as $\epsilon\downarrow0$. Uniform clocks give $\max_k|t_{n,k}-k/\Ln|\to0$ in probability. Thus every middle-index
$a/b$ face simultaneously has its anchor in the smaller middle interval
and $\phiq>1/2$ for some $q$, retaining all corners as grid bases. Every
core vertex outside $\En(\delta)$ is such a corner by the definition of $\En(\delta)$,
which also excludes root endpoints and the restored face. This proves coverage. \noindent\emph{Face incidences bound the counts before sampling the marks.}
On grid success, every interior old core vertex is a corner of
some selected original face. With sums set to zero on failure,
\begin{equation}\label{eq:native-atlas-face-count}
 c_q\leq3|F_n^q|
 \leq3\sum_{k=1}^{\Ln}\Psiq(u_{n,k}),\qquad
 \sum_qc_q\leq3\cdot961\,\Ln.
\end{equation}
For the second inequality in the first bound, the outer-anchor
certificate and $R_q<12.1h$, $a_{m_n}<h/100$ put every selected
face anchor inside $13h$. Summing over all letters increases the
bound; only the original $a/b$ letters are being used as faces.
The last bound follows from \eqref{eq:native-atlas-overlap}.

For fixed $\epsilon,j$, \eqref{eq:native-atlas-domination} makes $(\Psiq)_q$ tight
in continuous-path space, and
\begin{equation}\label{eq:native-atlas-clock-integral}
 \max_q\left|
 \lambda_n^{-1}\sum_{k=1}^{\Ln}\Psiq(u_{n,k})
       -\int_{J_{i(n)}}\Psiq(t)\,dt\right|\longrightarrow0
 \quad\hbox{in probability}.
\end{equation}
Indeed restrict to a high-probability compact family in $C([0,3])$, uniformly
bounded and equicontinuous. Approximate every member on one finite
time partition. Empirical-clock convergence handles all partition
intervals uniformly for $s_n$ near $[1,2]$; the residual is its common
modulus times tight total mass $s_n$. Under each reference window law, $M_j:=\max_q\int_{J_i}\Psiq(t)\,dt\longrightarrow0 \quad\hbox{almost surely as }j\to\infty.$ The area clock turns the
integrals into cutoffs of a finite nonatomic measure on $\DD$, extended
by zero to $\overline\DD$. Maximum radius-$14h$ mass vanishes; otherwise a
convergent sequence of centers would yield an atom, also at the unit
circle. The $j$-uniform domination transfers this to proxies with
$\alpha$ fixed and then $\alpha\downarrow0$; there are finitely many $i$ for fixed $\epsilon$.
Together with \eqref{eq:native-atlas-face-count},
\eqref{eq:native-atlas-clock-integral}, $\lambda_n/n\leq6$ and $\Ln/n\to6$ this gives $\lim_{j\to\infty}\limsup_{n\to\infty} \PP[\max_q c_q/n>b]=0\quad(b>0).$
Also $\sum_qc_q/n\leq21\cdot961$ with high probability. Since $3\sum_q\frac{(c_q)_2}{(n)_2} \leq3\left(\max_q\frac{c_q}{n}\right) \left(\sum_q\frac{c_q}{n}\right)\frac{n}{n-1}.$, truncation at one
converges to zero in probability in the stated order and in expectation
by $\EE Y\leq b+\PP[Y>b]$ for $0\leq Y\leq1$. Marks have not yet been sampled. Finally there are at most $2\delta\Ln+2$ endpoint indices.
Each indexed original face contributes at most three core vertices;
the root endpoints and restored face add at most five.
Thus $|\En(\delta)|\leq6\delta\Ln+11$, as asserted.
\end{proof}

\subsection{Concentration of the three volume marks}

\begin{theorem}\label{thm:macro-collapse}
The construction of Theorem~\ref{thm:actual-atlas} can be
jointly appended by the macro chart $\Macro$ without changing the
grid marginal or squared-count bound. At fixed $\epsilon,j$ its
whole mesh tends to zero and its boundary center polygon approaches
the unit circle with winding one. With probability tending to
one every old vertex of the closed $\Macro$, including its
boundary, is a grid base.

For every $r>0$ and $\eta>0$ there are deterministic
$\delta\in(0,1/4)$ and $\epsilon\in(0,\delta/100)$ such that, for
every fixed $j\geq8$, the following event has limiting lower
probability at least $1-\eta$: the three conditionally
uniform distinct core marks, sampled after the construction,
are interior vertices of $\Macro$ and all their centers in its
packing belong to $B(0,r)$.
\end{theorem}

\begin{proof}

\noindent\emph{Appending the macro.}
Keep the original tuple, grid marks, tolerances and outputs.
Independently sample $R_*\in(2/5,1/2)$ and append the macro search to this same
word and surface, with a separately slow collar and failure flag.
Theorem~\ref{thm:reference-chart-family} and
\eqref{eq:native-atlas-domination} give joint success at fixed $\epsilon,j$,
vanishing whole mesh, boundary convergence with winding one, and
compact comparison to $f/R_*$. Use the maximum collar error $\widehat a_{m_n}$ in
joint estimates, leaving both searches unchanged. On compact subsets
of $\{|f|<R_*\}$,
\begin{equation}\label{eq:native-atlas-macro-centers}
 o_*(x)-f(\zeta(\alpha(x)))/R_*\longrightarrow0
 \quad\hbox{in probability},
\end{equation}
Here $\alpha(x)$ is the physical anchor for old $x$ and the prescribed
least-corner anchor otherwise.

The appended search retains the tuple's unconditional law, hence
the grid marginal and before-mark count expectation. Conditional
uniform sampling of the ordered distinct triple gives
\begin{equation}\label{eq:native-atlas-pair-budget}
 \PP[\text{some grid interior contains two marks}\mid
                       \text{environment}]
 \leq\min\left(1,3\sum_q\frac{(c_q)_2}{(n)_2}\right).
\end{equation}
Its expectation vanishes by Theorem~\ref{thm:actual-atlas}; combine
macro and other errors by an unconditional union bound. \noindent\emph{Closed-macro coverage.}
Every old macro vertex $x$, including boundary vertices, is a corner
of a selected original face with anchor $w$ satisfying $|f(\zeta(w))|<R_*+5\widehat a_{m_n}<0.6$ for
large $n$. Its nearest $h$-grid point $q$ is within $h/\sqrt2$ and lies
in $\Grid$ since $j\geq8$ gives $|q|+16h<0.6+h/\sqrt2+16h<1.$. The common observed face has anchor
within $2h$ of $q$ and eventually $2h<R_q-5\widehat a_{m_n}$. Grid retention keeps
its full corner stars, so $x\in A_n^q$, simultaneously for all old vertices.

\noindent\emph{Collapse of the middle compact.}
Fix $\delta\in(0,1/4)$ and put the root $\rho$ at infinity in a plane coordinate of
the limiting sphere, with area curve $\eta$. The finite compact $K_\delta=\eta([\delta/3,1-\delta/3])$
contains all normalization points $\eta([1/3,2/3])\subset K_\delta$. For fixed $R$, endpoint
continuity makes early and late ranges avoid a neighborhood of $\overline{B(0,R)}$
for small $\epsilon$. Surjectivity puts it in $\eta([2\epsilon,1-2\epsilon])$. With $R$ enclosing
$K_\delta$, its component contains all allowed points. Every $J_i/s_0$ contains
the middle interval, so each selected $V$ eventually contains $B(0,R)$,
uniformly over bins, durations and selection times. For $K_\delta\subset B(0,A)$ and $R>2A$, Cauchy's estimate on radius-$R/2$ disks gives
$|f'(z)|\leq4/R$ for $f:V\to\DD$ on $B(0,A)$. Its normalization point $p$ satisfies $f(p)=0$;
integrating from $p$ to $z\in K_\delta$ gives $\sup_{z\in K_\delta}|f(z)|\leq8A/R.$ Send $R$ to infinity.
For each $b>0$, every allowed $f$ sends $K_\delta$ into $B(0,b)$ with
probability tending to one as $\epsilon\downarrow0$, uniformly in phase and all visits. Choose $b<1/40$ and continuous $\chi_b:[0,\infty)\to[0,1]$ equal to one on $[0,b]$ and zero
on $[2b,\infty)$. Define $F_b(t)=\chi_b(|f(\zeta(t))|)\quad\hbox{if }\zeta(t)\in V, \qquad F_b(t)=0\quad\hbox{otherwise}.$ Compact support and
Theorem~\ref{thm:same-window-reconstruction} make this a continuous
whole-time Borel observable. Apply \eqref{eq:native-atlas-lusin}
to the search-driving proxy and marks. It is one on the limiting
middle compact; continuity of its minimum over $[(\delta/2)s_n,(1-\delta/2)s_n]$ gives
\begin{equation}\label{eq:native-atlas-middle-collapse}
 \lim_{\epsilon\downarrow0}\limsup_{n\to\infty}
 \PP\left[\min_{t\in[(\delta/2)s_n,(1-\delta/2)s_n]}
                      F_b(t)\leq3/4\right]=0.
\end{equation}
Test the minimum on $G_n$; $G_n^c$ adds only $o(1)$ failure. The preceding
subsequence argument and uniform collapse bound prove this for
the full sequence.

\noindent\emph{The core marks.}
Uniform clocks place every middle-index $a/b$ face in the interval
of \eqref{eq:native-atlas-middle-collapse}. Its good event gives $|f(\zeta(w))|<2b$;
for large $n$, $2b<R_*-5\widehat a_{m_n}$ ensures macro retention of the face and all
corner stars. Corner labels differ by at most $\widehat a_{m_n}$. On the fixed
compact $\{|f|\leq1/10\}$, \eqref{eq:native-atlas-macro-centers} gives $|o_*(x)|\leq(2b+\widehat a_{m_n})/R_*+o_{\PP}(1).$
Every vertex outside $\En(\delta)$ is such a corner and is interior because
its full star is retained. For ordered distinct marks $z_1,z_2,z_3$, conditional uniformity gives $\PP[\{z_1,z_2,z_3\}\cap\En(\delta)\ne\varnothing \mid\text{environment}] \leq\min(1,3|\En(\delta)|/n).$
Theorems~\ref{thm:actual-atlas} and \ref{thm:finite-law} bound the
limiting unconditional probability by $3a$ for $a>36\delta$. Given $r,\eta>0$,
choose $\delta$ and $a>36\delta$ with $3a<\eta/3$, then $b<1/40$ with $2b/(2/5)<r/2$, and deterministic
$\epsilon\in(0,\delta/100)$ making middle-collapse failure below $\eta/3$. For fixed $j\geq8$
all remaining search, clock and comparison errors vanish as $n\to\infty$.
Union bounds give probability at least $1-\eta$ for interior marks
with centers in $B(0,r)$. The choices $\delta,\epsilon$ are independent of $j$,
since collapse uses only the common window and central selection.
\end{proof}

\section{The three-mark normalization}\label{sec:08-main}

The atlas of Section~\ref{sec:07-native-atlas} gives two types of
extremal-length barriers. A core vertex in the closed macro chart uses
its grid chart; a vertex outside the macro chart uses annuli inside that
chart. We combine these bounds pointwise, then minimize over the core
vertices and normalize the packing by three uniform marks.

\begin{theorem}\label{thm:main}
For each $n\geq3$, let $\Cn$ be a uniform rooted simple $n$-vertex
sphere triangulation. Given $\Cn$, sample an ordered triple
$(U_{n,1},U_{n,2},U_{n,3})$ of distinct vertices uniformly. Fix $a_1=(1,0,0),\quad a_2=(-1/2,\sqrt3/2,0),\quad a_3=(-1/2,-\sqrt3/2,0).$ There is a measurable choice of positive-radius proper spherical
closed disks $(D_v)_{v\in V(\Cn)}$ with disjoint interiors, tangent
if and only if their vertices are adjacent, and a Möbius
normalization such that $a_i\in\intr D_{U_{n,i}}$ for $i=1,2,3$ and $\max_{v\in V(\Cn)}\diam_{\SSph}(D_v)\longrightarrow0 \quad\text{in probability}.$ \end{theorem}

\begin{proof}

\smallskip\noindent\textbf{Sparse grid interiors.}
Fix auxiliary parameters $\delta,\epsilon,j$ as in
Theorem~\ref{thm:actual-atlas}, and append the macro chart using
Theorem~\ref{thm:macro-collapse}. Write $H_q,A_q$ for the grid charts
and their base sets. Sample the ordered distinct core marks after all
these choices, conditionally uniformly given the full auxiliary
environment, and write $U_n=(U_{n,1},U_{n,2},U_{n,3})$.
This gives the required conditional mark law given $\Cn$. Let $\mathcal S_n$ be the event that no open grid interior contains
two marks. For a nonnegative integer $t$, put $(t)_2=t(t-1)$.
Conditionally on the environment, each prescribed pair of marks lies
in the interior of $H_q$ with probability $(c_q)_2/(n)_2$.
The union bound over the three pairs and all charts gives $\PP(\mathcal S_n^c\mid\text{environment}) \leq \min\left(1,3\sum_q\frac{(c_q)_2}{(n)_2}\right).$ Here the chart counts are formed before sampling the marks and are
zero on construction failure, as in Theorem~\ref{thm:actual-atlas}.
Its squared-count estimate therefore implies, for every fixed
$\epsilon$,
\begin{equation}\label{eq:main-sparse-marks}
 \lim_{j\to\infty}\limsup_{n\to\infty}\PP(\mathcal S_n^c)=0.
\end{equation}
Appending the macro chart preserves this unconditional estimate.

\smallskip\noindent\textbf{Core vertices in the closed macro chart.}
Consider a successful joint construction on which every old vertex
of the closed $\Macro$ is a grid base, all grid depths are at least
$1/2$, and each grid mesh is less than its depth divided by $100$.
For fixed parameters these conditions have probability tending to
one: use Theorems~\ref{thm:actual-atlas}
and~\ref{thm:macro-collapse}. Indeed, $k_{\min}\geq5$ implies
$\epsmesh(H_q)\leq r(H_q,A_q)/128$ in every grid chart.
Assume also $\mathcal S_n$. For any $v\in V(\Cn)$ in the closed $\Macro$, including its boundary,
choose $q$ with $v\in A_q$. At least two marks are outside
$\intr H_q$; choose their indices $i_1,i_2$. This pair is valid since
$v$ is an interior vertex of $H_q$. In particular, if $v$ is itself
a mark, we choose the other two marks. A path to either chosen mark
must reach the grid boundary. A generator loop cannot remain in
the open grid disk, since that disk contains neither puncture and
every loop in it is nullhomotopic in the twice-punctured sphere.
Thus the local exit estimate in Lemma~\ref{lem:local-exit} applies
at this core base and gives
\begin{equation}\label{eq:main-grid-bound}
 \max_{\substack{1\leq i_1<i_2\leq3\\v\notin\{U_{n,i_1},U_{n,i_2}\}}}
 \VEL_{\Cn}(\Fam_{\Cn}(v;i_1,i_2))
 \geq\frac4{405}k(H_q,A_q)
 \geq\frac4{405}k_{\min}(n;\epsilon,j).
\end{equation}

\smallskip\noindent\textbf{Core vertices outside the closed macro chart.}
Fix an integer $K\geq1$ and put $r=2^{-K-5}$.
Suppose the macro mesh is less than $2^{-K-4}$, its carrier contains
$B(0,3/4)$, all its boundary centers have modulus greater than
$3/4$, and all three marked centers belong to $B(0,r/2)$.
The simplicity of $\Bary(\Mn)$ follows from
Proposition~\ref{prop:pointwise-transfer}. We may therefore apply
Lemma~\ref{lem:external-shield} to $\Macro$ in this triangulation.
For every core vertex $v$ outside the closed $\Macro$ and every
valid pair $i_1,i_2$, it yields $\VEL_{\Bary(\Mn)}(\Fam_{\Bary(\Mn)}(v;i_1,i_2)) \geq\frac{2K}{81}.$ The annuli used by this lemma lie inside the macro chart, between
the small disk containing all three marks and the macro boundary.
Every path to a puncture enters that small disk. A generator loop
also enters it, since its complement is a topological disk containing
neither puncture. This is the common crossing requirement for all
external bases.

Apply Proposition~\ref{prop:pointwise-transfer} at this same core
vertex and this same puncture pair. We obtain
\begin{equation}\label{eq:main-outside-bound}
 \VEL_{\Cn}(\Fam_{\Cn}(v;i_1,i_2))
 \geq\frac25
 \VEL_{\Bary(\Mn)}(\Fam_{\Bary(\Mn)}(v;i_1,i_2))
 \geq\frac{4K}{405}.
\end{equation}
Equations~\eqref{eq:main-grid-bound}
and~\eqref{eq:main-outside-bound} control, respectively, all core
vertices in the closed macro chart and all core vertices outside it.
Only now take the minimum over core vertices in
Definition~\ref{def:vel}. On the joint event just specified,
\begin{equation}\label{eq:main-q-bound}
 \Qcrit(\Cn;U_n)\geq
 \frac4{405}\min\{K,k_{\min}(n;\epsilon,j)\}.
\end{equation}

\smallskip\noindent\textbf{Parameter limits.}
Fix $L>0$ and an error tolerance $\tau\in(0,1)$.
First choose $K$ so that $4K/405>L$, and set $r=2^{-K-5}$.
Apply Theorem~\ref{thm:macro-collapse} with radius $r/2$ and error
$\tau/3$ to choose deterministic $\delta$ and then
$\epsilon\in(0,\delta/100)$, before sampling the core marks.
For these choices and every fixed $j$, the event placing all three
marks in the macro interior with centers in $B(0,r/2)$ has limiting
lower probability at least $1-\tau/3$.
Next fix $j\geq8$ large enough that
\eqref{eq:main-sparse-marks} gives
$\limsup_n\PP(\mathcal S_n^c)<\tau/3$.

Now let $n\to\infty$ with these parameters fixed. Joint chart
success, grid depths, and coverage of every old vertex of the
closed macro chart have probability tending to one. Moreover,
$k_{\min}(n;\epsilon,j)\to\infty$ in
probability. The macro mesh tends to zero as well. Its boundary
center polygon approaches the unit circle with winding one.
Consequently, with probability tending to one, its boundary centers
have modulus greater than $3/4$ and its carrier contains
$B(0,3/4)$: the polygon avoids this ball and has winding one
about each of its points, so the ball is in the polygon's bounded
interior, which the carrier fills.
The union bound for these events and \eqref{eq:main-q-bound} now gives $\limsup_{n\to\infty} \PP\bigl(\Qcrit(\Cn;U_n)\leq L\bigr) \leq\frac{2\tau}{3}<\tau.$ Since $\tau$ is arbitrary,
\begin{equation}\label{eq:main-q-divergence}
 \Qcrit(\Cn;U_n)\longrightarrow\infty
 \quad\text{in probability}.
\end{equation}
The quantity on the left is a function only of the core and its
ordered marks. Integrating out the auxiliary parent, clocks,
surfaces and charts proves \eqref{eq:main-q-divergence} under the
required core and mark law, even though the auxiliary choices
depended on $L$ and $\tau$.

\smallskip\noindent\textbf{A measurable normalized core packing.}
For each finite rooted simple sphere triangulation with an ordered
distinct triple, choose once a spherical packing of that
triangulation supplied by Theorem~\ref{thm:packing-existence}.
Choose one interior point $p_i$ in its $i$th marked disk.
There is a unique ordered Möbius transformation sending
$(p_1,p_2,p_3)$ to $(a_1,a_2,a_3)$.
Its disk images have disjoint interiors and preserve tangency
if and only if adjacency. They remain closed round disks with
nonempty interiors and nonempty open complements, hence have
spherical radii strictly between $0$ and $\pi$.
The image of $p_i$ is $a_i$ in the corresponding marked interior. Finite rooted triangulations with ordered vertex triples form a
countable discrete space. The fixed choices of packings, interior
points and their Möbius transformations are therefore measurable
functions of the core and marks alone.
Theorem~\ref{thm:spherical-vel} applies to these choices and gives $\max_{v\in V(\Cn)}\diam_{\SSph}(D_v) \leq\frac{4\pi}{\sqrt{\Qcrit(\Cn;U_n)}}.$ Together with \eqref{eq:main-q-divergence}, this proves the result.
\end{proof}

\section{Face scaling, finite laws and center density}\label{sec:09-face-model}

We retain the face-indexed notation of Setup~\ref{setup:face-model}.
We first compare the three finite map laws, including their exact
rooting biases, and then prove density of the packing centers.
The intrinsic metric input is the following theorem of
\cite[Theorem~1.1 and Section~2.1]{addarioberry2016}.

\subsection{Intrinsic scaling and asymmetry}

\begin{theorem}[Addario-Berry--Albenque]\label{thm:simple-ghp}
For a uniform corner-rooted oriented simple sphere triangulation with
$k$ vertices, graph distance multiplied by $(3/4)^{1/4}k^{-1/4}$ and
uniform vertex probability converge in distribution in the
Gromov--Hausdorff--Prokhorov topology to the standard Brownian sphere.
\end{theorem}

The source uses a corner root and uniform vertex probability. We will
identify its corner convention with our oriented-edge convention before
changing the distance scale. The second input counts every nonidentity
automorphism, including orientation reversal
\cite[Section~2, Theorem~4.1 and Corollary~4.3]{bender1985}.

\begin{theorem}[Bender--Wormald]\label{thm:asymmetry}
Let $s(k)$ count unoriented unrooted simple triangulated spheres with
$k$ vertices and a nontrivial full automorphism, and let $r(k)$ count
oriented corner-rooted simple triangulated spheres with $k$ vertices.
There is $c\in(0,1)$ such that $s(k)/r(k)=o(c^k)$.
\end{theorem}

\subsection{Transfer between the three finite map laws}

\begin{proposition}\label{prop:finite-model-transfer}
Lift either uniform unrooted law of Setup~\ref{setup:face-model} by a
uniform physical corner; for the unoriented law first choose fairly
between its two oriented classes when they are distinct.
The total variation distance of either resulting rooted law from the
uniform rooted law is at most $C e^{-\kappa f}$ for some $C,\kappa>0$.
The estimate persists after any identical measurable output kernel.
All three laws of $(\FaceVertices,\FaceMetric,\FaceMeasure)$ converge
in distribution to the standard Brownian sphere in GHP topology.
If normalized rooted outputs already have a full-sequence coupling to
one continuous function $\Delta$ with the two conclusions of
Theorem~\ref{thm:metric-main}, both unrooted output laws with the same
conditional kernels admit such a coupling with that same $\Delta$;
on an extension their entire outputs agree with the rooted output for
all sufficiently large even $f$, almost surely.
\end{proposition}

\begin{proof}
We count roots and orientations, bound the exceptional symmetric maps,
convert the intrinsic distance scale, and finally couple entire outputs.

\noindent\emph{Exact rooting laws.}
Fix $k\geq4$ vertices. Euler's formula and the count of face-edge
incidences give $E=3k-6$ edges and $2k-4$ faces. Put
$\ell=2E=6k-12$. A \emph{dart} is an edge directed from one of
its endpoints. A \emph{corner} is an ordered pair of consecutive
edges around a vertex in the given orientation. Assign to a dart the
corner on its left at its tail. This is a bijection between the
$\ell$ darts and the $\ell$ physical corners. It identifies our
oriented-edge rooted classes with the corner-rooted classes of
Theorem~\ref{thm:simple-ghp}. Let $\mathcal U_k^+$, $\mathcal U_k^-$ and $\mathcal R_k$ denote the
sets of oriented unrooted, unoriented unrooted and oriented rooted
classes, respectively. Write $u_k^+=|\mathcal U_k^+|$,
$u_k^-=|\mathcal U_k^-|$ and $r_k=|\mathcal R_k|$. Let $P_k$ be
uniform on $\mathcal R_k$, and let $Q_k^+$ and $Q_k^-$ be the two
lifted laws in the proposition. For an oriented class $M$ write
$\mathfrak a(M)$ for the order of its orientation-preserving
automorphism group. For an unoriented class $G$ write
$\mathfrak h(G)$ for the order of its full automorphism group.
These are combinatorial automorphisms of the embedded map.

An orientation-preserving automorphism commutes with dart reversal
and with rotation around vertices. Those two permutations act
transitively on the darts of a connected map: rotations move around
a vertex and reversal crosses an edge. An automorphism fixing one
dart therefore fixes all darts and is the identity. Its action on
physical corners is free. Thus exactly $\ell/\mathfrak a(M)$ rooted
classes lie over $M$, and all their corner orbits have size
$\mathfrak a(M)$. A flag is an incident vertex-edge-face triple; there are $4E=2\ell$.
Direct its edge away from its vertex and orient its face to the left.
Full-automorphism flag orbits then identify oriented rooted classes.
A flag-fixing automorphism preserves that orientation and fixes a dart,
hence is trivial. Thus $G$ has $2\ell/\mathfrak h(G)$ rooted classes. The orientation-sign kernel has order $\mathfrak a(M)$. Trivial image gives two
oriented classes of $G$ with $\mathfrak h(G)=\mathfrak a(M)$; otherwise there is one with $\mathfrak h(G)=2\mathfrak a(M)$.
Uniform physical corners induce uniform root orbits, and a fair
orientation contributes $1/2$ precisely in the two-class case. Thus
rooted $r$ above $M$ and $G$ has masses $Q_k^+(r)=\frac{\mathfrak a(M)}{\ell u_k^+},\qquad Q_k^-(r)=\frac{\mathfrak h(G)}{2\ell u_k^-}.$ Summing root fibers gives
$\EE_{P_k}[\mathfrak a]=\frac{\ell u_k^+}{r_k},\qquad \EE_{P_k}[\mathfrak h]=\frac{2\ell u_k^-}{r_k},\qquad \frac{dQ_k^+}{dP_k}=\frac{\mathfrak a}{\EE_{P_k}[\mathfrak a]},\qquad \frac{dQ_k^-}{dP_k}=\frac{\mathfrak h}{\EE_{P_k}[\mathfrak h]}.$, including the orientation multiplicity.

\noindent\emph{Total variation.}
Let $S_k$ count $G$ with $\mathfrak h(G)>1$ and $\mathcal B_k\subset\mathcal R_k$ their rooted preimage. Each
$G$ has at most $2\ell$ rooted and two oriented classes; moreover $r_k=\sum_{M\in\mathcal U_k^+}\frac{\ell}{\mathfrak a(M)} =\sum_{G\in\mathcal U_k^-}\frac{2\ell}{\mathfrak h(G)} \leq\min\{\ell u_k^+,2\ell u_k^-\}.$
Hence $P_k(\mathcal B_k)\leq\frac{2\ell S_k}{r_k},\qquad Q_k^+(\mathcal B_k)\leq\frac{2S_k}{u_k^+} \leq\frac{2\ell S_k}{r_k},\qquad Q_k^-(\mathcal B_k)=\frac{S_k}{u_k^-} \leq\frac{2\ell S_k}{r_k}.$. On $\mathcal B_k^c$ all group orders equal one, making the three
conditional laws the same uniform law. Their common mass bounds
total variation by the larger exceptional mass; if $\mathcal B_k^c$ is empty,
the bound is already at least one. Thus $\max\{\TV(P_k,Q_k^+),\TV(P_k,Q_k^-)\} \leq\frac{2\ell S_k}{r_k}=o(kc^k)$ for $0<c<1$ by
Theorem~\ref{thm:asymmetry}. Choose $c'$ with $c<c'<1$ to absorb the
polynomial into $(c')^k$. At $k=v(f)=f/2+2$ this is at most $Ce^{-\kappa f}$, enlarging $C$
for small sizes. At $f=2$ the unique two-face $K_3$ rooted class
makes all lifted laws identical. For a measurable output kernel $K$ and a joint input-output event
$A$, the function $r\longmapsto K(r,\{z:(r,z)\in A\})$ takes values in $[0,1]$. Integrating its superlevel indicators bounds
the difference of its expectations by the input total variation.
This proves the claimed bound for the joint laws after the same
kernel, and hence also after forgetting any of their data.

\noindent\emph{Face units in GHP.}
Set $s_f=(3/4)^{1/4}v(f)^{-1/4}$. The dart--corner bijection permits
Theorem~\ref{thm:simple-ghp}; total variation transfers it to both
unrooted laws. The scale ratio is \[
 \frac{\FaceScale}{s_f}
 =\left(\frac{f+4}{f}\right)^{1/4}=:\lambda_f\longrightarrow1.
\] Diameters in $s_f$ units are
tight, since diameter changes by at most twice the GH distance. The identity correspondence
between rescalings has distortion $|\lambda_f-1|\diam(\FaceVertices,s_f d_{\rm gr}^{f}).$ Join matching points by bridges
of half this distortion plus an arbitrarily small positive error.
The induced path metric preserves each original metric and bounds
both Hausdorff distance and, by the diagonal measure coupling,
Prokhorov distance by the bridge length. Thus GHP distance vanishes
at the exact face scale for all three laws. \noindent\emph{One $\Delta$ for complete outputs.}
Keep the rooted coupling and its $\Delta$. For even $f$ let $r_f$ be the
rooted map, $Z_f$ its remaining output, and $K_f$ the conditional law
given $r_f$. Fix finite rooted representatives and retain their indexed
disks and marks. These spaces are standard Borel: maps and marks are
finite, disk parameters finite dimensional. For either lifted law let $p_f$ and $q_f$ be the masses of $P_{v(f)}$
and $Q_{v(f)}^+$ or $Q_{v(f)}^-$, respectively. Set $w_f(r)=\min\{p_f(r),q_f(r)\},\qquad \eta_f=1-\sum_r w_f(r)=\TV(p_f,q_f).$ Conditional on $r_f=r$, retain $r'_f=r$ with probability
$w_f(r)/p_f(r)$, using fresh randomness independent of all old data.
Otherwise sample $r'_f$ with probabilities
$(q_f-w_f)/\eta_f$. If $\eta_f=0$, always retain the original.
The two residual supports are disjoint. Hence this construction
has $\PP(r'_f\ne r_f)=\eta_f$ and marginal law $q_f$.

On equality retain $Z'_f=Z_f$; on a mismatch independently sample
$Z'_f$ from $K_f(r'_f)$. The equality decision depends on the old
output only through its rooted map. Its contribution at $(r,dz)$
to the new joint marginal is $w_f(r)K_f(r,dz)$, and the mismatch
contribution is $(q_f(r)-w_f(r))K_f(r,dz)$. Their sum is exactly $q_f(r)K_f(r,dz).$ Thus the entire new marginal uses the specified kernel, irrespective
of dependencies of the old outputs across sizes or with $\Delta$.
Countably many fresh random variables realize these kernels
simultaneously on an extension of the original space. Since $\sum_{f\text{ even}}\eta_f<\infty$, mismatches after even $F$ have probability at most
$\sum_{f\geq F,\ f\ {\rm even}}\eta_f$, tending to zero; only finitely many occur almost surely.
At matches, disks, centers and graph distances agree. Each density
or distance-error probability is at most its old value plus $\eta_f$,
giving both limits with the same $\Delta$. Independent fresh randomness
and a union bound give eventual agreement for both conventions
simultaneously. Forget auxiliary roots and orientations to obtain
the prescribed uniform unrooted laws.
\end{proof}

\subsection{Interstices and density of the packing centers}

\begin{definition}\label{def:face-model-interstice}
Let $(D_u)$ be a finite packing by proper spherical disks whose
tangency graph is a sphere triangulation. A \emph{disk-supported
contact drawing} chooses a point in each disk interior and joins
it to each incident contact by simple spokes whose interiors lie
in that disk. The spokes at a vertex meet only at its chosen
point, and the paired spokes give a sphere embedding of the graph.
A \emph{facial interstice} is a connected component of the disk
complement contained in a face of this drawing.
\end{definition}

\begin{proposition}\label{prop:center-density}
For each of the three finite map laws there is a measurable normalized
output with $m_f\to0$ and $H_f\to0$ in probability.
Every proper normalized packing with $m_f<\pi/12$ satisfies
$H_f\leq3m_f/2$; its facial interstices lie in the corresponding caps
of radius $3m_f/2$ about incident centers.
The three-mark kernels in Theorem~\ref{thm:main}, their reflected
kernels and the full refinements of Definition~\ref{def:core-fan}
use these disk centers.
\end{proposition}

\begin{proof}

\noindent\emph{Facial interstices.}
Consider any normalized packing with mesh $m_f<\pi/12$.
Write $r_u$ for the spherical radius of its disk $D_u$.
A disk of radius at least $\pi/2$ contains an antipodal pair and
has diameter $\pi$. Thus every $r_u<\pi/2$, its diameter is
$2r_u$, and $r_u\leq m_f/2$. Two such disks with disjoint interiors meet only at a single
external tangency, if at all. Transverse boundary intersections
would force their interiors to overlap. Coincident boundary circles
would give equal or complementary disks, both excluded by the
radii and disjoint interiors. There are no triple contacts: the
inward tangent half-planes of two touching disks must be opposite,
and no third half-plane can be opposite to both. In particular the
contacts on each disk are distinct.

Join centers to contacts by shortest radial geodesics. Spokes stay
in their disks and intersect only at their common center; distinct
disk interiors are disjoint. Paired spokes give a simple sphere
drawing with $E=3v(f)-6$ edges. Each edge lies in a three-cycle, hence is
not a bridge; every face has length at least three. Euler and degree
counting give $\#\{\text{faces}\}=E-v(f)+2=f,\qquad \sum_{\text{faces}}\deg=2E=3f.$, forcing triangular faces. This includes the two
separate faces of $K_3$. Fix a face with incident vertices $u,v,w$. The spokes cut each
incident disk into sectors, one for each pair of consecutive
contacts. A sector's interior avoids the drawing and approaches
its center in its corresponding face corner. Thus precisely the
three corner sectors meet the open face; no other disk sector can
meet it, since that would give another vertex incidence on its
boundary. Any disk boundary point in the open face is also adjacent
to interior points of that disk in the face, so there are no
additional boundary pieces there.

For contacts $t_{uv},t_{vw},t_{wu}$, the face-side arc at $u$ joins $t_{wu}$ to $t_{uv}$.
The three arcs have disjoint relative interiors and form a Jordan
curve $\Gamma$. Cutting off their corner sectors leaves one open Jordan
region $I$ bounded by $\Gamma$; no original face boundary remains since
each side consists of spokes ending at the contact. This is its
disk-free region. Every disk-complement point avoids the drawing,
so these are all complement components. The two faces at degree-two
vertices of $K_3$ use different arcs and remain separate. \noindent\emph{Caps about centers.}
Choose incident $u$ and put $C_u=\{x:\SphDist(x,c_f(u))\leq3m_f/2\}.$. For $y\in D_u$, distance to $c_f(u)$ is at
most $m_f/2$. For $y\in D_v$ the contact gives $\SphDist(c_f(u),y) \leq\SphDist(c_f(u),t_{uv})+\SphDist(t_{uv},y) \leq r_u+\diam(D_v)\leq3m_f/2.$, and likewise for $D_w$.
Thus $\Gamma\subset C_u$. The nonempty connected complement of $C_u$ avoids $\Gamma$
and lies in one component $L$ of $\SSph\setminus\Gamma$. The other component $S$
has closure in $C_u$ and diameter at most $3m_f$. The gap $I$ is $S$ or $L$. If $L$, all marked interior
points $a_i$ lie in $S$, avoiding the disk-free $I$ and circle boundary
$\Gamma$. But then $2\pi/3=\SphDist(a_1,a_2)\leq\diam(\overline S) \leq3m_f<\pi/4,$, a contradiction. Hence $I=S\subset C_u$. Since $u$ was
arbitrary, all cap inclusions hold. Disk points are within $m_f/2$
of their center, and gap points within $3m_f/2$ of an incident center,
giving $H_f\leq3m_f/2$.

\noindent\emph{Measurable outputs for all three laws.}
Theorem~\ref{thm:main}, at $n=v(f)$, supplies a measurable normalized
packing kernel for the rooted face law with $m_f\to0$ in
probability. The change from vertex count to face count changes
neither the map nor its root. Use that kernel's final normalized
disks and take their spherical centers. Centers and radii
are measurable functions of proper round disks. The finite maximum
defining $m_f$ is measurable, as is $H_f$: changing each center by
at most $t$ changes the distance-to-center-set function uniformly
by at most $t$, and hence changes its supremum by at most $t$. Applying the same mark--packing kernel to either unrooted lift
changes event probabilities by at most $Ce^{-\kappa f}$, by
Proposition~\ref{prop:finite-model-transfer}. Thus $m_f\to0$ under both
laws. For $\epsilon>0$ and $\delta=\min\{\pi/24,\epsilon/3\}$ the deterministic bound gives $\PP(H_f>\epsilon)\leq\PP(m_f>\delta)\longrightarrow0.$
Euclidean density follows from $\|x-y\|_{\mathbb R^3}=2\sin(\SphDist(x,y)/2)\leq\SphDist(x,y)$. Fixed vertex-identification tables
transport outputs to unrooted representatives after forgetting root
and orientation; conditional uniformity of the ordered distinct triple
is preserved under each auxiliary choice. The two-face $K_3$ uses
Theorem~\ref{thm:main} at $n=3$; its marks force $2\pi/3\leq2m_f$, making its
small-mesh event empty.

Reflection is a spherical isometry, fixes each $a_i$, and takes
the center of a disk to the center of its image.
Consequently a reflected kernel has exactly the same mesh and
covering-radius bounds. Throughout, the center assigned to any
output disk is its spherical center; the same convention
applies when a finite output includes additional disk indices.
The deterministic argument above applies to every such normalized
triangulation packing. The centers are recomputed from the normalized spherical disks.
\end{proof}

\section{Metric charts that retain the simple core}\label{sec:10-native-metric}

We retain the parent and old-vertex conventions of
Construction~\ref{constr:parent}. We construct packing charts which
preserve the simple core, compare their full ambient distances with one
ordinary Brownian disk, and control every visit to every deep vertex.

\subsection{A refinement preserving core distances and tangencies}

\begin{definition}\label{def:core-fan}
For a loopless triangulated parent $M$, choose one individual edge in
each unordered endpoint class. Keep the chosen edges unsplit,
subdivide every other edge by its own new vertex, and join a new
center of each original face to every vertex of its modified boundary.
Denote the resulting triangulation by $\CoreFan(M)$.
For anchored parent faces the chosen edge minimizes the earlier of its
two incident face anchors over the full ambient endpoint class.
An exterior or restored face without a physical anchor has a separate
label smaller than all physical anchors. Ties between distinct
physical face anchors do not occur.
\end{definition}

\begin{proposition}\label{prop:core-fan}
The graph $\CoreFan(M)$ is simple. If $M$ is an AHS digon-decorated
parent of a simple core $C$, its induced old-core graph is $C$, with
the inherited rotations up to a global reflection, and
$d_{\CoreFan(M)}|_{V(C)^2}=d_C$. Every proper packing of
$\CoreFan(M)$ restricts by its disks to a packing of $C$.
If the restricted normalized core packing has mesh $m<\pi/12$,
the whole refinement has mesh at most $3m$.
For the independently decorated uniform $n$-vertex cores,
$n^{-1/4}\max_w d_{\CoreFan(M)}(w,V(C))\to0$ in probability.
For any loopless parent, all its old vertices are isometric in its full
refinement and every new vertex is within one edge of an old anchor.
\end{proposition}

We refer to the Albenque--Holden--Sun disk comparison as the AHS
comparison. It keeps the simple disk as an embedded submap of its
digon-decorated parent and couples their metric and vertex-measure limits.
The refinement above is applied to this embedded pair.

\subsection{Joint metric limits for disks}

\begin{theorem}[Albenque--Holden--Sun]\label{thm:ordinary-core-parent-input}
Let $S_p$ be a critical simple Boltzmann $p$-gon, and form $M_p$
by the independent oriented critical type-II digon attachments of
Section7.1 of the cited source. Then $M_p$ has the ordinary type-II
Boltzmann law with $S_p$ retained as its simple core. In their common
inclusion, at distance scale $\sqrt{3/2}\,p^{-1/2}$ and interior
vertex masses $3p^{-2}$ on $S_p$, $3p^{-2}/2$ on $M_p$, their
metric--measure spaces and common boundary curves have GHPU distance
tending to zero in probability. Both converge to the perimeter-one
Brownian disk, and the maximum rescaled attachment diameter tends to
zero. For a critical type-II Boltzmann digon $D$,
$x^4\PP[\operatorname{diam}_{\rm gr}(D)>x]\to0$ as $x\to\infty$.
\end{theorem}

We use the common-inclusion comparison and attachment tail in
\cite[Theorem~1.1, Proposition~7.6, Lemma~7.7 and Section~8.3]{albenque2020}.

\begin{proof}[Proof of Proposition~\ref{prop:core-fan}]

\emph{The fan is simple and preserves old distances.}
A modified original face has between three and six distinct boundary
vertices. Coning this cycle triangulates the same closed face disk.
The constructions on its two sides agree along each original edge.
An old--old edge is unique in its endpoint class. A midpoint identifies
one individual original edge, and a face center identifies one original
face. Thus none of the midpoint edges or center spokes is repeated,
and no edge is a loop. This proves simplicity with the original rotations. For each old adjacency, the selected edge in its full endpoint class
is still an edge of the fan. Conversely, map a midpoint to either old
endpoint and a face center to any old corner, fixing all old vertices.
Every edge maps to an old adjacency or a single vertex: all distinct
corners of an original face are adjacent in the parent. Applying this
map to a fan path, and lifting a parent path by selected edges, gives $d_M(u,v)\leq d_{\CoreFan(M)}(u,v)\leq d_M(u,v) \qquad (u,v\in V(M)).$ Every new vertex is adjacent to one of its old anchors. These arguments
use full ambient endpoint classes and apply equally to a triangulated
disk.

\emph{The core is induced with its rotations.}
In the digon construction of Construction~\ref{constr:parent}, an
attachment at a core edge $uv$ meets the core only at $u,v$.
Hence the parent adjacencies between core vertices are exactly the core
adjacencies. Keeping one edge in every full endpoint class preserves
exactly these adjacencies. At a core vertex, all edges in the slot of
one core edge occupy a consecutive block. Choosing any representative
leaves one half-edge in that block. The order of the blocks is the core
rotation, even when the chosen edge is not the originally retained edge.
A parent excursion into a digon either returns to its first endpoint
or reaches the other endpoint. Delete it in the first case and replace
it by the core edge in the second. This shortens every parent path
between core vertices to a core path. Since core paths are available in
the parent, $d_M|_{V(C)^2}=d_C$. The old-vertex isometry just proved gives
the asserted fan isometry.

\emph{The restricted disks realize the core.}
Deleting noncore disks preserves disjoint interiors and preserves
precisely the core tangencies, by the induced-graph assertion. A
contact drawing is obtained by joining an interior point of each disk
to its contacts by disjoint spokes. Contact points on a disk are
distinct: three disks at one contact would have inward tangent
half-planes which cannot all be pairwise opposite, forcing an interior
overlap. The spokes therefore give an embedded copy of the core graph. For a simple sphere triangulation with at least four vertices, a
triangle is facial iff deleting its vertices leaves a nonempty connected
graph. On either nonempty side, dual chains of triangles across interior
edges connect all interior vertices: each such edge has an interior
endpoint, and each triangle an interior vertex unless that side is a
single face. The two open sides have no connecting edge. The contact
drawing is also triangulated by Euler's formula and $|E(C)|=3|V(C)|-6$, so this
characterization gives the same faces. Orienting one face fixes all
rotations across adjacent faces, up to global reversal. For $K_3$, the
Jordan cycle has its two triangular sides, giving the same conclusion.

A noncore disk's interior avoids every closed core disk. If it contained
a point of a core disk boundary, its openness would force intersection
with the core interior. Its connected interior therefore lies in one
facial interstice of the restricted packing. By
Proposition~\ref{prop:center-density}, this interstice lies in a closed
cap of radius $3m/2$ about an incident core center. Taking the closure
places the whole noncore disk in this cap, so its diameter is at most
$3m$. The core disks have diameter at most $m$. This proves the
whole-refinement mesh bound using the spherical disks. \emph{Attachment depths vanish at the core scale.}
Let $D_n$ be the largest intrinsic graph diameter of an attached digon.
A parent old vertex in that digon can reach a core endpoint within
$D_n$ steps. Each parent step lifts to at most two fan steps, and
each new vertex is one step from an old vertex. Thus $\max_w d_{\CoreFan(M)}(w,V(C))\leq 2D_n+1.$ Let $D$ have the critical type-II digon law of
Theorem~\ref{thm:ordinary-core-parent-input}. There are $3n-6$
attachments. For every $\varepsilon>0$, its tail estimate gives $\PP[D_n>\varepsilon n^{1/4}] \leq(3n-6)\PP[\operatorname{diam}_{\rm gr}(D)>\varepsilon n^{1/4}] \longrightarrow0.$ The deterministic depth bound proves the remaining assertion.
\end{proof}

\begin{theorem}[Ang--Gwynne]\label{thm:ordinary-disk-mating-input}
Let $\vartheta\in(0,2)$, and decorate a unit-boundary-length quantum
disk of random area, with one marked boundary point, by an independent
counterclockwise space-filling $\mathrm{SLE}_{16/\vartheta^2}$ loop
parameterized by quantum area. Its left/right boundary process,
started at $(0,1)$, is the quadrant Brownian excursion to $(0,0)$
with covariance convention(1.3) of the cited source. It determines
the entire curve-decorated quantum disk modulo conformal changes of
coordinates preserving the mark.
\end{theorem}

The area is random. The covariance scale in
\cite[Theorem~1.1 and (1.3)]{ang2021} is left unspecified; we identify
our raw units from the finite exploration below.

\begin{theorem}[Gwynne--Holden--Sun]\label{thm:joint-disk-input}
Put $\alpha=(2/3)^{1/4}$, $\beta=3$ and $\chi=(3/2)^{1/2}$.
For ordinary critical type-II Boltzmann triangulations of polygons
with perimeters $p_k/(\chi\sqrt{k})\to\ell>0$, use distance
$\alpha^{-1}k^{-1/4}d_M$, graph mass $\beta^{-1}k^{-1}\mu_M$,
boundary speed $\chi\sqrt{k}$ and exploration speed one unit of
this mass per unit time. Here $\mu_M$ is the graph measure giving
each vertex half its degree, extended over the metric graph as in the
source. With fair interior site percolation and monochromatic boundary,
the metric--measure disk, boundary curve, original space-filling edge
exploration and encoding walk
$\chi^{-1}k^{-1/2}X(\lfloor\beta kt\rfloor)$ converge jointly to
the same Brownian disk of perimeter $\ell$, its canonical curves and
its associated boundary process. Convergence is GHPU for the
decorated metric spaces and uniform for the walk.
\end{theorem}

We use the graph measure and joint geometric statement of
\cite[(3.3)--(3.4), (3.10) and Theorem~3.13]{gwynne2021b}.
The conversion from this area clock to letter time is part of the
proof of Theorem~\ref{thm:native-metric-charts}.

\subsection{Local reconstruction and orientation}

\begin{theorem}[Miller--Sheffield: interior flow lines]
\label{thm:ig-flow-line-source}
Fix $\kappa_0\in(0,4)$ and put $\chi_0=\frac2{\sqrt{\kappa_0}}-\frac{\sqrt{\kappa_0}}2, \qquad \lambda'_0=\frac{\pi\sqrt{\kappa_0}}4.$ Let $H$ be a whole-plane Gaussian free field modulo a global
additive multiple of $2\pi\chi_0$. For each specified starting
point and angle $\theta$, its interior flow line has a unique
field/curve coupling characterized by the conditional field
after each flow-line stopping time: it is a zero-boundary
Gaussian free field on the complement plus the harmonic
function with flow-line boundary data. For the angle-$\theta$
line these are the boundary data of $H+\theta\chi_0$.
They are $-\lambda'_0$ on the left and $+\lambda'_0$ on the
right of a north-going vertical reference segment and change
by $\chi_0$ times the winding, modulo $2\pi\chi_0$.
The flow line is almost surely determined by $H$ modulo that
period. Under a conformal coordinate change $\phi$ from new
coordinates to old coordinates, the imaginary field is $\widetilde H=H\circ\phi-\chi_0\arg\phi'.$ The flow lines are transported by $\phi^{-1}$ with this rule.
\end{theorem}

The conditional-field characterization and coordinate rule are
\cite[(1.2), Theorems~1.1--1.2 and Figures~1.7--1.9]{miller2017}.
They fix the phase when the physical flow-line picture is reflected.

\begin{theorem}[Ang--Gwynne: local wedge determination]
\label{thm:ag-wedge-local-source}
Let $\beta\in(0,2)$, let $\kappa'=16/\beta^2$, and let
$(\mathbb H,h,0,\infty)$ be a $\beta$-quantum wedge. Independently
sample a counterclockwise space-filling $\mathrm{SLE}_{\kappa'}$
from $\infty$ to $\infty$, parameterize it by $\mu_h$-area, and
translate its time parameter so that $\eta'(0)=0$.
Let $Z=(L,R)$ be its quantum boundary-length process, using the
left/right boundary conventions of Figure4 of the cited source.
Then for each finite interval $[a,b]$, its centered restriction
$(Z(t)-Z(a))_{t\in[a,b]}$ almost surely determines the intrinsic
curve-decorated surface $(\eta'([a,b]),h|_{\eta'([a,b])},\eta'|_{[a,b]})$ modulo conformal coordinate changes preserving the curve's time
labels. All open components of the explored surface are retained.
In the source's quantum-area and boundary-length units, the Brownian
covariance matrix is
\[
 a_\beta^2
 \begin{pmatrix}1&-\cos(\pi\beta^2/4)\\
 -\cos(\pi\beta^2/4)&1\end{pmatrix},
\]
where $a_\beta>0$ is the source's unspecified constant in (1.3).
\end{theorem}

This is the local wedge determination of
\cite[Theorem~1.3, proof and Remark~3.4]{ang2021}, with its cone
construction in \cite[Lemma~2.17, proof]{ang2021}.

\begin{lemma}[Ang--Gwynne: cone-to-wedge observations]
\label{lem:ag-cone-wedge-approximation-source}
Let $\beta\in(0,2)$ and $\kappa'=16/\beta^2$. The future of a
$\beta$-quantum cone decorated by an independent whole-plane
space-filling $\mathrm{SLE}_{\kappa'}$, with its inherited field,
curve and quantum measures, has the decorated $3\beta/2$-quantum
wedge law of Theorem~A of the cited source, with the inherited
curve labels and boundary increments.

The local comparison from that future wedge to a $\beta$-quantum
wedge has the following form. For $C\to\infty$, mark a point $y_C$
at cumulative right-boundary quantum distance $C^3$ from the finite
end of the $3\beta/2$ wedge. In the thick case use its strip
embedding with finite-area neighborhoods at $-\infty$ and
infinite-area neighborhoods at $+\infty$. In the thin case use the
corresponding embedding of the bead containing $y_C$, retaining
the ordered wedge and its curve outside this local observation.
After translating $y_C$ to zero, let $D_C$ be the upper half-disk
whose diameter has quantum boundary length $C^2$. Let $S_C,T_C$
be the first curve visits to the boundary points $C$ quantum
length units before and after $y_C$, and let $\tau_C$ be the
visit to $y_C$.

The field restricted to $D_C$, together with the whole curve
segment $[S_C,T_C]$, is at total-variation distance $o_C(1)$
from the corresponding observation of a $\beta$-quantum wedge
with an independent counterclockwise space-filling
$\mathrm{SLE}_{\kappa'}$ loop based at infinity. The fields can
be embedded to agree on $D_C$ in the sense of Definition3.1 of
the cited source, and the retained unparameterized curves can
be coupled to agree there, with failure probability $o_C(1)$.
The probability that this whole segment lies in the
field-observed half-disk tends to one. After recentering the
curve at its visit to the marked point, the retained intervals
exhaust compact time intervals: for every $0<A<\infty$, $\mathbb P\bigl([-A,A]\subset[S_C-\tau_C,T_C-\tau_C]\bigr) \longrightarrow1.$ In the thin case the required boundary points and neighborhood
exist in the marked bead with probability tending to one.

On matched field-and-curve observations, use quantum area for
the clock and quantum length for the frontier arcs on both
sides. The local clocks then differ only by their additive
origins, and the corresponding centered frontier increments
agree. One may apply the same deterministic boundary and area
unit conversions to both observations. The reconstruction version is fixed by the common conditional
kernel in Proposition~\ref{prop:ordinary-window}.
\end{lemma}

This comparison retains the local field, the whole curve segment and
its area clock. We use it in precisely this form from
\cite[Theorem~2.15, Lemma~3.3, Proposition~2.5(b) and proof of Theorem~1.3]{ang2021};
the decoder version is identified in our proof below.

\begin{setup}[Ang--Gwynne bottleneck observations]
\label{setup:ag-bottleneck-source}
Fix $\beta\in(0,2)$ and $\kappa'=16/\beta^2$. Put
$\mathcal S=\mathbb R\times(0,\pi)$ and
$\mathcal S_+=\{z\in\mathcal S:\Re z>0\}$.
Represent a $\beta$-quantum wedge by $(\mathcal S,h,+\infty,-\infty)$,
with finite-area neighborhoods at $+\infty$ and infinite-area
neighborhoods at $-\infty$. Its horizontal translation is chosen so that $\nu_h(\mathbb R_+)+\nu_h(\mathbb R_++i\pi)=\tfrac12.$ For deterministic positive $q_1=q_1(r),q_2=q_2(r)$, choose boundary
points $x_1\in\mathbb R$, $x_2\in\mathbb R+i\pi$ with rightward
boundary-ray lengths $q_1,q_2$, respectively. Independently decorate
the wedge by a counterclockwise space-filling
$\mathrm{SLE}_{\kappa'}$ from $-\infty$ to $-\infty$; use quantum-area
time with $\eta'(0)=x_1$, and let $T>0$ be its visit time to $x_2$.
Set
\begin{gather*}
 U=\eta'([0,T]),\qquad U_1=\eta'(( -\infty,0]),\qquad
 U_2=\eta'([T,\infty)),\\
 l_j=\nu_h(U\cap U_j)\quad(j=1,2).
\end{gather*}
Here interface lengths include all components. For $r,C>0$, put $\delta_{r,C}=e^{-\beta(r+C)/2},\qquad F_{r,C}=\{l_1<\delta_{r,C},\quad l_2-l_1\in[\delta_{r,C},2\delta_{r,C}]\}.$ For a curve $\zeta$ in the strip, $\zeta^{[N]}$ denotes the whole
segment from its first entrance into $\mathcal S_+-N$ through its
last exit from that set, regarded modulo increasing reparameterization.
This segment may leave $\mathcal S_+-N$ between its endpoints.
\end{setup}

The retained observation includes excursions between the entrance and
exit times; it is not just the portion of the curve inside the smaller
strip region \cite[Definition~6.5]{ang2021}.

\begin{lemma}[Ang--Gwynne: disk approximation]
\label{lem:ag-local-disk-approximation-source}
There are deterministic functions $q_1(r),q_2(r)>0$ tending to
$1/2$, selected in Proposition~5.1 of the cited source, for which
the following holds in Setup~\ref{setup:ag-bottleneck-source}.
Let $(\mathcal S,\psi,+\infty,-\infty)$ be a random-area quantum
disk whose two boundary arcs between its marks each have length
$1/2$. Normalize $\psi$ by $\nu_\psi(\mathbb R_+)+\nu_\psi(\mathbb R_++i\pi)=\tfrac12,$ and decorate it by an independent counterclockwise space-filling
$\mathrm{SLE}_{\kappa'}$ loop $\widetilde\eta'$ from $-\infty$ to
$-\infty$. For each fixed sufficiently large $N$, the events
$F_{r,C}$ have positive probability for the parameters under
consideration, and $\lim_{C\to\infty}\limsup_{r\to\infty} d_{\mathrm{TV}}\!\left( \mathop{\rm Law}\nolimits (h|_{\mathcal S_+-2N},\eta'^{[N]}\mid F_{r,C}), \mathop{\rm Law}\nolimits (\psi|_{\mathcal S_+-2N},\widetilde\eta'^{[N]}) \right)=0.$ This statement holds also when $\beta>\sqrt2$. In that regime the
interiors of $U$ and $U_2$ have countably many ordered components;
the decorated surface retains them all.
\end{lemma}

We use \cite[Lemma~6.6 and Section~6.3]{ang2021} on all open components,
including the countably many components in the present parameter range.

\begin{lemma}[Ang--Gwynne: agreement on retained segments]
\label{lem:ag-retained-process-source}
Use Setup~\ref{setup:ag-bottleneck-source} and
Lemma~\ref{lem:ag-local-disk-approximation-source}.
Give the disk loop quantum-area time $[0,\widetilde T]$.
Write $[s_N,t_N]$ and $[\widetilde s_N,\widetilde t_N]$ for the
retained wedge and disk time intervals. Normalize their boundary
processes $Z,\widetilde Z$ to start at $(0,q_1+q_2)$ and $(0,1)$,
respectively, on $[0,T]$ and $[0,\widetilde T]$.
Then couplings can be chosen so that, in the successive limits
$r\to\infty$, $C\to\infty$, $N\to\infty$, with probability
tending to one the fields and the unparameterized retained curves
agree and the whole retained segment lies in $\mathcal S_+-2N$.
On these events,
\begin{gather*}
 t_N-s_N=\widetilde t_N-\widetilde s_N,\\
 Z(s_N+u)-Z(s_N)
 =\widetilde Z(\widetilde s_N+u)-\widetilde Z(\widetilde s_N)
 \quad(0\leq u\leq t_N-s_N).
\end{gather*}
Moreover $s_N,T-t_N,\widetilde s_N,\widetilde T-\widetilde t_N$
tend to zero in probability in these limits.
For each $\varepsilon>0$, on $\{\widetilde T>2\varepsilon\}$ the
centered disk process on
$[\varepsilon,\widetilde T-\varepsilon]$ almost surely determines
the intrinsic decorated surface explored in that interval.
\end{lemma}

The agreement in \cite[proof of Theorem~1.1 following Lemma~6.6]{ang2021}
retains the centered processes, after translating their time origins.

\begin{theorem}[Gwynne--Holden--Sun: finite-map exploration]
\label{thm:ghs-native-finite-source}
Let $M$ be a rooted loopless triangulation of a simple $p$-gon,
$p\geq3$, with $H$ strictly interior vertices. Color its boundary
red and its interior vertices independently fair red/blue. Orient
the boundary root as in Remark2.1 of the cited source and flip
only its head to blue for the encoding. Put $\ell=p-2$ and
$N=|E(M)|=3H+2\ell+1$.
Then Definition2.6 of the cited source gives a bijection
$\lambda:[0,N-1]\cap\mathbb Z\to E(M)$, with $\lambda(0)$ the root.
When peeling splits off a second component, all its edges are
explored before the component containing the target edge; the
new boundary color in that second component is flipped as in
Definition2.3. The associated walk has $N$ increments, one per
edge, starts at $(\ell,0)$, ends at $(-1,-1)$, and stays in
$[0,\infty)^2$ before its endpoint. Its steps are $a=(1,0),\qquad b=(0,1),\qquad c=(-1,-1).$ Its final step is $c$ and is retained.
If $M$ has the critical type-II Boltzmann law, every individual
admissible walk with $H=h$ has probability $\mathcal N_\ell^{-1}3^{-3h},\qquad \mathcal N_\ell=\frac{(2\ell)!}{\ell!(\ell+2)!} \left(\frac94\right)^{\ell+1}.$ \end{theorem}

Every individual edge is retained in the exploration of
\cite[Definition~2.6, Theorem~2.7 and Corollary~2.9]{gwynne2021b};
\cite[Remarks~2.1 and 2.8]{gwynne2021b} fix the boundary and final-letter
conventions.

\subsection{Reflection covariance}

\begin{lemma}\label{lem:native-metric-reflection}
Let $\iota(z)=\overline z$, let $S(x,y)=(y,x)$, and let $\iota_*$ reflect
every component of an intrinsic decorated surface, including its field,
curve and identifications, while retaining all time labels.
Let $\Rec_l$ be the fixed cone reconstruction family used in
Theorem~\ref{thm:same-window-reconstruction}. Then, for every $l>0$, $\iota_*\Rec_l(Sw)=\Rec_l(w)$ for covariance-$\Cov$ Wiener-almost every centered path $w$ of duration
$l$. These identities hold simultaneously on any prescribed countable
family of deterministic cone windows and commute with restriction to
their subintervals whenever the reconstruction identities hold there.
\end{lemma}

\begin{proof}

\emph{Reflected quantum measures.}
Reflection descends to the intrinsic quotient: a conformal equivalence
$f$ becomes $\iota\circ f\circ\iota$. On normalized marked representatives this is a Borel
involution. The reflected field is $h\circ\iota$; its circle averages satisfy
$(h\circ\iota)_\epsilon(z)=h_\epsilon(\iota z)$. Since $\iota$ preserves area and arclength, the defining area and
boundary regularizations give $\mu_{h\circ\iota}=\iota_*\mu_h,\qquad \nu_{h\circ\iota}=\iota_*\nu_h.$. Thus $\iota\circ\eta$ keeps its area-time labels
and zero time. Reflection preserves the cone law, fixing its normalized
radial part and the Dirichlet covariance of the independent angular part.

\emph{Imaginary-field phase.}
Use Theorem~\ref{thm:ig-flow-line-source} with $\kappa_0=\gam^2\in(0,4)$ and constants $\chi_0,\lambda'_0$.
Put $H=h^{\mathrm{IG}}$ and, for $z\in\CC$, $\theta\in\mathbb R$, denote its oriented angle-$\theta$ flow line
from $z$ by $\zeta_z^{H,\theta}$. We first establish pathwise covariance. Reflect by $r(z)=-\overline z$ and set $H^r=-H\circ r$. The angle-$\theta$ field $H+\theta\chi_0$ satisfies $H^r-\theta\chi_0=-(H+\theta\chi_0)\circ r.$.
The old right value $+\lambda'_0$ becomes left value $-\lambda'_0$, and the old left
becomes right value $+\lambda'_0$. Winding reverses, leaving coefficient $\chi_0$
for the new winding. These are the stopped conditional data for
angle $-\theta$ in $H^r$. Sign and reflection preserve Dirichlet covariance,
so uniqueness and field determination after every stopping time give
$r\circ\zeta_z^{H,\theta} =\zeta_{rz}^{H^r,-\theta}\quad\text{almost surely}.$. Rotate by $\pi$ through $\rho(z)=-z$, with inverse $\rho$. The coordinate
rule for $\arg\rho'=\pi$ gives $H^\iota=H^r\circ\rho-\pi\chi_0 =-H\circ\iota+\pi\chi_0 \pmod{2\pi\chi_0}.$. Since $\rho\circ r=\iota$, phases $-\pi\chi_0$ and $+\pi\chi_0$ agree
modulo the period. Relative angles are conformally preserved, hence
$\iota\circ\zeta_z^{H,\theta} =\zeta_{\iota z}^{H^\iota,-\theta} \quad\text{almost surely}.$. The $\pi/2$ and $-\pi/2$ lines exchange simultaneously on a countable
dense set invariant under both isometries. The phase $\pi\chi_0$ belongs
to the imaginary field; the LQG field is $h^\iota=h\circ\iota$ since $\Qfield\log|\rho'|=0$.

\emph{Chronology.}
The imaginary field modulo $2\pi\chi_0$ preserves its law under this transformation:
its unit-circle-average Gaussian representative has reflection-invariant
covariance, and negation and addition of $\pi\chi_0$ preserve its uniform phase.
The LQG field, imaginary field and marked auxiliary system remain
independent. At each defining dense point, the past comprises components left of
the left frontier or right of the right frontier. Angle exchange and
reflection send them to the right of the new right frontier or left
of its left frontier, again the past; the future is preserved too.
The same test in each pocket preserves chronological order. Continuous
extension therefore gives $\iota\circ\eta$ with its original order; the area
pushforward fixes time labels and the root at zero. Thus $(h\circ\iota,\iota\circ\eta)$ has the
original independent cone-field/curve law. By
Notation~\ref{not:src05-frontier-increments}, reflection exchanges
physical sides while preserving exposed/removed signs, so its centered
boundary process is $SB$. This proves the full joint-law identity.

\emph{Decoder equivariance.}
For a deterministic $[u,u+l]$ let $w$ be its centered cone process and $\mathcal V$
its intrinsic restriction. Reconstruction gives $\Rec_l(w)=\mathcal V$. The reflected
cone has the same joint law, hence also $\Rec_l(Sw)=\iota_*\mathcal V$ almost surely. Since
$\iota_*^2$ is the identity, these give the asserted identity for the original
decoder, with $w$ of the prescribed Wiener law. Intersect over the
countable family. Reflection preserves time labels and component
identifications, so commutes with restrictions.
\end{proof}

\subsection{The conditional law on a disk window}

\begin{proposition}\label{prop:ordinary-window}
For the ordinary simple polygon and same digon parent in
Theorem~\ref{thm:ordinary-core-parent-input}, forget inherited colors
and attach fair interior percolation with monochromatic boundary.
After the root-head flip in the original convention, its word includes
the final $c$, starts at $(p-2,0)$ and has the unrestricted uniform
three-step walk law killed on exiting the nonnegative quadrant,
conditioned to exit at $(-1,-1)$.

Let $\lambda_m=2^m$ and $p_m/\sqrt{\lambda_m}\to\ell>0$.
Use independent rate-$\lambda_m$ letter clocks, lifetime $\tau_m$
and a fixed buffered window $0<a<s<t<b$.
The subprobability law of the centered jump-time/letter observation
$Y_m$ on $[s,t]$, restricted to $\{\tau_m>b\}$, is asymptotically
uniformly absolutely continuous with respect to its unrestricted walk
law: for each $\varepsilon>0$ there are $C<\infty$ and $m_0$ with $\PP[\tau_m>b,\ Y_m\in A]\leq C\PP_{\rm free}[Y_m\in A]+\varepsilon \quad(m\geq m_0)$ for every measurable $A$.
The same conditional cone kernel given $Y_m$, including its auxiliary
marks, transfers Borel reconstructed observables jointly with the
original core metric/curve/word limit. The centered raw process has
covariance $\Cov$ in these units. The same cone decoder gives the
 intrinsic decorated ordinary-disk restriction on every rational
preterminal window, coherently on overlaps. It retains the field on
open components, area, relative curve-time labels and beaded topology.
This is one joint restriction identity, not a comparison of marginal
Brownian paths or a resampled reference disk.
\end{proposition}

\begin{proof}
We fix the physical side conventions, identify the finite law, bound
its buffered observation density, transfer the conditional kernel,
and identify its local decoder on the ordinary disk.

\emph{Side conventions.}
In the physical left/right convention of Setup~\ref{setup:src05-sewing},
an $a$-step leaves the attached triangle's right side as the new head
and adds its other side to the left frontier. A $b$-step adds to the
right frontier; a $c$-step removes one edge from each. These agree with
the exposed/removed signs of Notation~\ref{not:src05-frontier-increments}
and Construction~\ref{constr:reference-laws}. Reflection exchanges the
two older-face choices at a $c$-step and preserves their times. In Theorem~\ref{thm:joint-disk-input}, the original monochromatic-red
exploration visits left monochromatic bubbles in forward interface
order and right dichromatic bubbles in reverse order. It follows the
outer left arc from root to antipode and the right arc back, giving
a clockwise boundary order. Its unexplored boundary is on the physical
left and the process starts at $(\ell,0)$. The loop of
Theorem~\ref{thm:ordinary-disk-mating-input} is counterclockwise and
starts at $(0,\ell)$.

Use $\iota,S$ from Lemma~\ref{lem:native-metric-reflection}. Reflect the disk,
field and entire ordered curve with area time retained. At every
exploration node reflection exchanges sides, preserves bubble type
and trace times, and therefore preserves the recursive order
``monochromatic forward, then dichromatic reversed.'' Loewner drivers
change sign and filled bubbles reflect; the boundary target approaches
the root from the opposite side. The resulting loop is counterclockwise
in its original time order, with boundary coordinates exchanged.
Reflection preserves the disk's Dirichlet covariance, normalization
and curve independence. Apply disk mating, then decoder equivariance
to return to the original convention.

\emph{Finite law and killed kernels.}
Theorem~\ref{thm:ordinary-core-parent-input} supplies the ordinary parent
on the retained core; fresh fair colors give its conditional percolation
law. Set $L=p-2$. By Theorem~\ref{thm:ghs-native-finite-source}, a word
with $h$ interior vertices has length $3h+2L+1$ and mass $\mathcal N_L^{-1}3^{-3h}$, whereas its
unrestricted mass is $3^{-3h-2L-1}$. Their constant ratio gives success probability
$\mathcal N_L3^{-2L-1}$ by summing first-exit words, hence the asserted conditioned law.
The letter event preserves independent exponential gaps. For $Q=[0,\infty)^2\cap\mathbb Z^2$ let
$K_v^\lambda(x,y)$ be the rate-$\lambda$ transition kernel killed outside $Q$. For fixed
$v>0$, $\sup_{x,y\in Q}K_v^\lambda(x,y)\leq C_v/\lambda.$: the independent Poisson counts have mean $\lambda v/3$, and
displacement $(d_1,d_2)$ requires $(k+d_1,k+d_2,k)$. Bound the first two masses by $C_v\lambda^{-1/2}$
and sum the third over $k$.

For fixed $v>0$, $0<d<D<\infty$ we also have $\inf_{x,y\in Q\cap[d\sqrt\lambda,D\sqrt\lambda]^2} K_v^\lambda(x,y)\geq c_{v,d,D}/\lambda$ for large $\lambda$. Split $[0,v]$ into
$k_0$ intervals of length $h=v/k_0$, with $h$ small relative to $d^2$. At
intermediate points between $x,y$ allow squares of radius $d\sqrt\lambda/8$,
each with $c_d\lambda$ choices. Successive displacements are $O(\sqrt\lambda)$.
For $k\in[\lambda h/3,\lambda h/3+\sqrt\lambda]$, Stirling bounds the required count-triple probability below
by $c\lambda^{-3/2}$. Given counts, letter times are uniform. For the count $N_n(u)$
of $n$ uniform points on $[0,1]$, $\EE\sup_{u\in[0,1]}|N_n(u)-nu|^2\leq8n.$: apply the maximal inequality
to martingale $(N_n(u)-nu)/(1-u)$ on the first half, then reverse samples for the
second. A bridge deviation above $d\sqrt\lambda/4$ has probability at most $Ch/d^2$.
Choose $h$ to make this below $1/2$; the straight bridges stay inside,
so at least half survive. Summing $k$ gives $c/\lambda$ per interval,
and summing intermediate squares gives $(c/\lambda)^{k_0}(c_d\lambda)^{k_0-1}$.

On $\{\tau_m>b\}$ condition on the exterior of $(a,b)$, including $x=X_m(a)$ and $y=X_m(b)$.
The bridge normalizer is $K_{b-a}^{\lambda_m}(x,y)$; its centered path $w$ on $[s,t]$, $w(s)=0$,
has density \[
 \frac{\displaystyle\sum_{z\in Q}
 K_{s-a}^{\lambda_m}(x,z)
 \mathbf1_{\{z+w\subset Q\}}
 K_{b-t}^{\lambda_m}(z+w(t),y)}
 {K_{b-a}^{\lambda_m}(x,y)}.
\]
against unrestricted marked increments. This is uniformly bounded
for $x,y\in[d\sqrt{\lambda_m},D\sqrt{\lambda_m}]^2$ by the preceding estimates. The disk-limit inputs give finite
limiting lifetime, interior preterminal positions and atomless area.
Poissonization changes time by $o_{\PP}(1)$: with at most $C\lambda_m$ letters,
maximal inequalities bound discrepancy above $u$ by $C/(\lambda_m u^2)$.
The edge count and area convergence make the letter count over $\lambda_m$
tight. On survival, let $d$ decrease and $D$ increase to remove
endpoint-box failures. Integrating the bridge bound proves uniform
absolute continuity.

\emph{The conditional kernel.}
Let $\mathcal K_m$ be the Brownian and marked-auxiliary conditional law given
this physical-axis observation in Construction~\ref{constr:reference-laws}.
Adjoin this same kernel, including its whole auxiliary system.
Integrating conditional event probabilities preserves every observation
density bound. Theorem~\ref{thm:dyadic-coupling} after diffusive scaling
then gives $\|B_m-\lambda_m^{-1/2}Y_m\|_\infty\longrightarrow0$ on the gated simple-core law, with error $O(m2^{-m/2})$ on fixed
windows outside vanishing exceptions. The Brownian marginals are
asymptotically uniformly absolutely continuous with respect to the
fixed covariance-$\Cov$ Wiener law. First realize core metric, curves and word jointly, then attach $\mathcal K_m$.
The approximation identifies $B_m$ with the centered limiting word in
probability. For a Polish-valued Borel observable, Lusin gives compact
Wiener sets of arbitrarily large probability on which it is uniformly
continuous. Uniform absolute continuity controls their complements
for $B_m$. It does so for the centered limit too: disintegrate into
interior killed bridges and integrate entrance and exit densities
before forgetting the initial position. Uniform continuity proves
joint observable convergence with the disk data. Apply Lusin on the
product law for independent selector marks; the attached auxiliary
marks retain their original conditional distribution.

The unrestricted coupling gives covariance-$\Cov$ Brownian motion.
Uniform absolute continuity passes to limiting gated windows, so their
pathwise quadratic covariance is $(v-u)\Cov$ on $[u,v]$. This identifies the
ordinary-disk excursion's raw covariance scale.
\emph{A local decoder test.} Use the jointly Borel $\Rec_l$ of
Theorem~\ref{thm:same-window-reconstruction} in covariance-$\Cov$ units.
For observation $\mathcal V$ let $\mathcal E$ be its boundary process and $\Surf^{\mathcal V}_{[u,v]}$ its
restriction with labels shifted by $-u$. For integer $R$ define \[
 \mathfrak b_R(\mathcal V)=
 \int_{-R}^{R}\!\int_u^R
 \mathbf1_{\left\{
 \Rec_{v-u}\bigl((\mathcal E(u+x)-\mathcal E(u))_{0\leq x\leq v-u}\bigr)
       \ne\Surf^{\mathcal V}_{[u,v]}
 \right\}}\,dv\,du.
\]
Borel restriction and reconstruction make this integral and $\{\mathfrak b_R>1/j\}$
measurable. All integer $R,j$ test nullity of bad pairs. Fixed-interval
cone reconstruction and Fubini give one probability-one event where
every such test vanishes. The local field and unparameterized curve determine quantum time,
ranges, component fields, identifications and relative labels.
Centering frontier lengths cancels old arcs, including boundary arcs,
and retains the exposed/removed pieces. Thus
Lemma~\ref{lem:ag-cone-wedge-approximation-source} matches the input
and output of $\Rec_{v-u}$. The test is locally measurable; time translation
preserves null endpoint sets, duration $v-u$ and all component data.
Apply that lemma at $\beta=\gam$: its first assertion identifies the decorated
$3\gam/2$ future wedge with the cone future, including measures and labels.
The cone's zero-bad-pair event therefore holds on the whole positive-time
domain of the future wedge and persists after selecting boundary marks
and containing beads.

Retain the source selections $y_C,D_C,S_C,T_C,\tau_C$: the point is at right-boundary
length $C^3$, its field neighborhood has boundary length $C^2$, and the
whole curve segment runs between visits at distance $C$ on either
side. In the thin regime observe the bead containing $y_C$ while
retaining the ordered future wedge and its labels. Setup failure
has probability tending to zero. Recenter at $\tau_C$. The almost-everywhere bad-pair assertion holds on
the whole positive-time domain and survives this translation.
On full-segment containment, all tested segments lie in the observed
half-disk. Couple to the decorated $\gam$ wedge by the same source lemma.
Agreement gives equal area clocks after the marked visit, centered
frontier increments and intrinsic restrictions throughout the matched
interval. The prescribed boundary and area conversions put both in
covariance-$\Cov$ units.

For fixed $R,j$, time exhaustion gives $[-R,R]\subset[S_C-\tau_C,T_C-\tau_C]$ with probability tending to
one. Matched fields and curves give the same relative duration, hence
$\PP_{\rm wedge}[\mathfrak b_R>1/j] \leq o_C(1) +\PP\bigl([-R,R]\not\subset[S_C-\tau_C,T_C-\tau_C]\bigr) \longrightarrow0.$. Here $o_C(1)$ includes coupling, full-segment containment and thin-bead
errors. The tested intrinsic wedge law is fixed for every $C$,
so this probability is zero. Intersect over $R,j$ to obtain the
zero-bad-pair property for this specific decoder family $\Rec_l$.
\emph{Passage to the disk.} Condition on the positive-probability
events of Setup~\ref{setup:ag-bottleneck-source}; the pathwise property
persists. Lemmas~\ref{lem:ag-local-disk-approximation-source} and
\ref{lem:ag-retained-process-source} match the field and whole retained
curve. On agreement and containment they give equal clocks, centered
processes and restrictions on every subinterval, hence identical
bad-pair tests after translating clock origins. Fix positive integers $n,j$ and rational $\varepsilon>0$. On $\{\tau\leq n\}$ test whether the
bad-pair measure of $\{(u,v):\varepsilon\leq u<v\leq\tau-\varepsilon\}$ exceeds $1/j$. Vanishing omitted initial and
final areas put this box in the matched interval with probability
tending to one. Its integral is then zero by the conditional wedge
identity. Local field/curve and containment errors vanish in the
source order of limits, so the tested probability is zero.
Intersect over $n,j$ and let $\varepsilon\downarrow0$ through rationals to obtain the
same-decoder identity for almost every interior disk pair, retaining
all countably many components of the source comparison.

\emph{Fixed endpoints.}
For deterministic $[s,t]$ work on $\{\tau>d_0\}$ with $d_0>t$ and choose $0<c_0<s$.
The integrated killed-bridge argument gives Wiener absolute continuity
on $[c_0,d_0]$. Choose independent density endpoints $\sigma\in(c_0,s)$, $\upsilon\in(t,d_0)$. For Wiener
input, restriction of $\Rec_{\upsilon-\sigma}$ to $[s,t]$ equals $\Rec_{t-s}$, since both reconstruct
one cone. Fubini and absolute continuity transfer this consistency
to the disk. For almost every $\sigma,\upsilon$ the first reconstruction already
equals the disk restriction; restricting gives the identity on $[s,t]$.
Let $d_0\downarrow t$ and intersect over rational $s,t$ for simultaneous coherence.

\emph{Original orientation.}
Let $\mathcal D^{\rm nat}_{[s,t]}$ and $w^{\rm nat}$ be the original restriction and centered physical
process. The reflected input is $Sw^{\rm nat}$, so $\Rec_{t-s}(Sw^{\rm nat})=\iota_*\mathcal D^{\rm nat}_{[s,t]}.$. On $\{\tau>t\}$ the original
input has covariance-$\Cov$ Wiener absolute continuity by the buffered
comparison. Lemma~\ref{lem:native-metric-reflection} therefore gives
$\mathcal D^{\rm nat}_{[s,t]} =\iota_*\Rec_{t-s}(Sw^{\rm nat}) =\Rec_{t-s}(w^{\rm nat}) \qquad\text{on }\{\tau>t\}.$. Hence $w\mapsto \iota_*\Rec_{t-s}(Sw)$ agrees with the fixed original decoder on this law.
Intersect over rational windows. Since $\iota_*$ commutes with restrictions
and preserves labels and identifications, coherence returns to the
original orientation. The kernel $\mathcal K_m$ thus transfers the Borel field, component and chart
observables of the original core disk, retaining all discrete letters,
jump times, edge visits and auxiliary marks. The same $\iota$ is applied
and undone on every component and window, so overlap identities
agree. The convention for $SY_m$ occurs only in the decoder comparison;
fan selections, certificates and visit labels are evaluated on the
original finite graph. This proves the observation and joint-kernel
assertions with coherent restrictions of one ordinary disk.
\end{proof}

\subsection{Packing comparison for the refinement}

\begin{proposition}\label{prop:fan-reference-packing}
In the infinite three-step cone coupling of
Construction~\ref{constr:reference-laws}, apply the ambient
face-anchor selector and core-preserving fan to its loopless map $M$.
There are paired legal small and large cell configurations with this
same simple fan graph. They have nested corresponding convex hulls,
unit conductances, the paired same-segment path property and joint
translation ergodicity modulo positive scale and rotation invariance
required by Theorem~\ref{thm:cell-packing-comparison}.
Each family's own geometric origin cell satisfies that theorem's
degree-four mixed moment bound. The fan is circle-packing parabolic;
its normalized plane packing has sublinear disk mesh and sublinear
centroid-to-center discrepancy, up to a global reflection.

On the finite reference windows, the same fan selector on full
ambient endpoint classes admits certified simple disk charts whose
own canonical unit-disk packing centers converge on compact proposed
coordinate subdisks to the proposed conformal coordinates, with
vanishing packing mesh. These charts retain the complete ambient
interior stars and all selected-edge competitors, and use the pruned
complete-star certificates. Both packings realize the same selected refinement graph.
\end{proposition}

\begin{proof}

\emph{The selected cells.}
Retain the paired allocation of Theorem~\ref{thm:actual-reference-packing}:
the $m_v\leq1+2\deg_M(v)$ flag pieces of $A_v$ have equal area and share its boundary
and null spine. Each parallel class is finite, lying in an old star.
Its edges have disjoint incident-face sets because a distinct-corner
triangle contains at most one. Thus face-anchor keys are distinct
and full corner stars determine their unique minimum. The local fan
of Proposition~\ref{prop:core-fan} subdivides closed old faces, preserving
properness and local finiteness of the embedded plane complex.
Old, midpoint and center degrees are respectively $2\deg_M(v)$, $4$ and
between $3$ and $6$.

Let $\pi$ fix retained flag vertices and send deleted midpoints to their
old anchors. The neighbors of a deleted midpoint on $uv$ are $u,v$
and its two face centers, whose images are equal or adjacent in the
fan. All other flag edges survive, so $\pi$ maps edges to edges or
zero steps. Union paired fragments over $\pi$-fibers to form $\Cells_b^R,\LargeCells_b^R$.
A nonold fiber is a singleton; an old fiber consists of that vertex
and its selected-edge midpoints. These lie in one anchor class and
give compact connected positive-interior cells, a locally finite
covering with null overlaps. Restored edge $uv$ is a contact in both
geometries through the former midpoint/opposite-endpoint contact.
Give every fan edge conductance one.

With $k_v$ selected midpoints anchored at $v$, the old cell has area
$(1+k_v)\area(A_v)/m_v$ and other retained cells at $v$ have area $\area(A_v)/m_v$. Each contains $\partial A_v$
and lies in $A_v$, hence has the convex hull and diameter of $A_v$.
This preserves paired hull nesting and sublinear mesh.
\emph{Origin moments.} Each geometry's unique origin flag fragment
maps under $\pi$ to its new origin cell at its own parent origin.
For integer $q\geq0$ set $S_q=\max_{v\in B_M(o,q)}\diam(A_v)^2/\area(A_v)$ and $V_q=\sum_{v\in B_M(o,q)}(1+\deg_M(v))$.
Lemma~\ref{lem:spatial-reference-paired-parents} gives $\EE[S_q^aV_q^b]<\infty$ for every
finite $a,b\geq0$ at each of these roots, using the allocation and full
source-neighborhood bounds retained here.

Fan edges project to parent adjacencies or points, so a radius-$q$
root ball has anchors in the parent radius-$q$ ball. For its analogous
shape maximum and degree sum $S_q^R,V_q^R$, $S_q^R\leq2V_qS_q,\qquad V_q^R\leq14V_q^2.$. Indeed each anchor $v$ has
at most $2(1+\deg_M(v))$ retained vertices, degree plus one at most $7(1+\deg_M(v))$ and cell
area at least $\area(A_v)/m_v$. All mixed moments are finite at both geometric
origins; in particular $(S_0^R)(V_0^R)^4$ bounds the degree-four quantity.

\emph{Paths and symmetries.}
On the probability-one paired-segment event of
Theorem~\ref{thm:actual-reference-packing}, choose constituent fragments
of two new small cells meeting the same allowed segment. Project their
flag path by $\pi$, remove zero steps and erase loops. Every new large
cell contains a former fragment meeting that segment. The original
simultaneous threshold therefore still applies. Cells, rotations,
anchors and edge correspondence are one Borel factor of the marked
input. Rerooting shifts labels by a common constant and transports
block heads, preserving key order and anchor unions under similarities.
Lemma~\ref{lem:spatial-reference-full-input} supplies the joint invariance;
its rotation identity also transports frames while retaining times
and boundary processes.

Theorem~\ref{thm:cell-packing-comparison}, with the hypotheses of
\cite[Definitions~2.1--2.3 and Theorem~2.4]{holden2026a} now verified
for this fan, gives its plane packing and both sublinear comparisons
up to one reflection. Each merged cell lies in its anchor parent and
has the same hull. Thus Lemma~\ref{lem:spatial-reference-cone-resolution}
applies. Area scaling by $2^{-m}$ transports all marks and scales physical
labels by $2^m$, preserving endpoint classes. It gives vanishing cell
mesh, disk mesh and center error on deterministic or fixed random
compacts, also under every fixed weighting of
Lemma~\ref{lem:joint-reference-transfer}.

Use the original-face search and outside witnesses of
Theorem~\ref{thm:reference-chart-family}, with complete corner stars
in the surrounding collar. Its first-passage tests are those of
Lemma~\ref{lem:reference-charts-local-sewing}: at a downstep $x$, past
lows exclude earlier incidences; test whether each candidate closes
at $x$ before completing its other corners. For an incident triangle
retain all corners, both matches of each $c$-block and sealed neighboring
quotient components. The fixed star-extension bound in
Lemma~\ref{lem:src05-sewing-local-bounds} and compact localization
put all these witnesses in the observed window. Thus the pruned
search retains complete ambient stars.

At every old vertex, including boundary vertices, retain its full
ambient star, individual edges and both incident-face labels.
These records contain every competitor in each used endpoint class,
so their minima equal the ambient minima in every compatible completion.
Refining the selected faces with these decisions gives a simple disk
face subcomplex of the ambient fan with complete interior stars.
Any additional ambient edge between retained vertices has both
endpoints on the boundary.

\emph{Finite packing comparison.}
Let $D_0$ be an analytic Jordan disk compactly inside the chosen
component, with distinct bases $p_0,p_1$. At collar width $h$ use the
original-face witness retaining inner anchors, whole corner stars,
boundary winding and bases approaching $p_0,p_1$. Compact localization
gives success for fixed $h$; choose deterministic $h_m\downarrow0$ slowly.
Midpoint labels repeat endpoint labels, so refinement preserves
winding. Plane-center comparison transfers it to the center polygon.
Jordan separation makes the carrier exhaust $D_0$ with boundary
approaching $\partial D_0$.

Compare the fan's plane packing restricted to this disk graph with
its canonical unit-disk packing. Matching sectors, contacts, spokes
and interstices gives oriented carrier homeomorphisms. Translate the
source by a vanishing vector to put its base at $p_0$, mapping to zero.
Its mesh vanishes and boundary disks approach $\partial D_0$; target boundary
disks touch $\partial\DD$ and all target disks lie in $\overline\DD$. Thus
Theorem~\ref{thm:finite-packing-comparison}
\cite[Theorem~4.2(I)--(III)]{holden2026a} gives vanishing target mesh
and conformal subsequential limits. For inverse comparison the source is $\DD$ and target $D_0$, with
zero mapping to $p_0$ in a fixed compact set. The source mesh now
vanishes; both boundary conditions persist and target disks outside
$D_0$ have vanishing mesh by the plane estimate. The theorem gives
conformal inverse limits. Locally uniform convergence makes both
compositions the identity. The two bases select the unique normalized
Riemann map, proving compact comparison for the fan's own packings.

All outputs and errors are measurable in the tuple of
Lemma~\ref{lem:joint-reference-transfer}. For fixed $k$ the variation
error $d_k\to0$ is uniform in $m$. On the weighted cone side plane errors
vanish and successful certificates satisfy deterministic comparison,
giving error upper limit $d_k$; transferring back gives $2d_k$.
Send $k\to\infty$ after $m\to\infty$. Restriction, translation and power-of-two time
dilation handle any bounded window: transport all marks and change
resolution $m$ to $m+j$ for fixed integer $j$, preserving class order.
Append uniform window selectors jointly. The construction applies
to every compact analytic disk with a positive collar.
\end{proof}

\subsection{Measurable charts and their time labels}

\begin{definition}\label{def:native-metric-recipe}
A \emph{core metric recipe} fixes a deterministic time window
$[s,t]$ with deterministic buffer $0<a<s<t<b$, a selector uniform
over the whole open window, and deterministic $z\in\CC$, $r>0$
with $|z|+r<1$. Attach the conditional cone kernel to the core word including its jump times. In the selected component let
$q$ be the conformal map to $\DD$ taking the selected point to zero,
with phase fixed by its first subsequent exit of modulus $1/2$.
The recipe domain is $U=q^{-1}(B(z,r))$, with coordinate
$\psi=(q-z)/r$. Guard recipes use the same window, selector and
component with a larger radius still satisfying $|z|+r^+<1$.
Countable recipe families use rational windows and rational disks.
\end{definition}

The finite certificate must identify the original visits of its labels.
The next lemma records this identification and the collar data used below.

\begin{lemma}\label{lem:native-metric-certified-patches}
Let $\lambda_m=2^m$, let $p_m/\sqrt{\lambda_m}\to\ell>0$, and let
$S_m,M_m$ be the ordinary core and parent of
Theorem~\ref{thm:ordinary-core-parent-input}, with the fair percolation,
core word and exponential clocks of Proposition~\ref{prop:ordinary-window}.
Fix finitely many recipes of Definition~\ref{def:native-metric-recipe}.
Write $q_{m,j}$ for their proposed component coordinates, $z_j,r_j$
for their coordinate disks, and $\eta_m^{\rm prop}$ for the proposed
curve in each component. Then, on their buffer gates, a finite
measurable search succeeds with probability tending to one and returns
original-face disks $A_{m,j}$ and fan disks $H_{m,j}$ with the following
properties. There is deterministic $h_m\downarrow0$ such that every
face anchored within $r_j-5h_m$ of $z_j$ is retained with its corner
stars; all retained face and corner labels lie within $r_j+6h_m$,
and face and corner coordinates differ by less than $h_m$.
Boundary labels lie in the annulus
$r_j-2h_m<|q_{m,j}-z_j|<r_j+2h_m$ and have nonzero winding about $z_j$.
All ambient stars at old chart vertices, including boundary vertices,
and all used endpoint-class competitors are certified.

For every retained vertex $v$, choose its old anchor $\pi_m(v)$
by the least representative time among its old endpoints or corners,
fixing old vertices, and let $\alpha_m(v)$ be that representative time.
It is a original incident-edge visit of $\pi_m(v)$. Put $w_{m,j}(v)= \frac{q_{m,j}(\eta_m^{\rm prop}(\alpha_m(v)))-z_j}{r_j}.$ There are distinct interior old bases with labels tending to $0$ and
$1/2$. In their unit-disk packing, normalized at these bases, mesh tends
to zero and centers satisfy $\sup_{|w_{m,j}(v)|\leq\theta}|o_{m,j}(v)-w_{m,j}(v)|\to0 \quad(\theta<1).$ The labels oscillate by at most $2h_m/r_j$ along each refined edge.
The returned disks and complete interior stars are valid in every
compatible completion of the observed word, with the certified ambient
selector choices.
\end{lemma}

\begin{proof}
Apply Proposition~\ref{prop:fan-reference-packing} to $\{|q-z|<r\}$ with a compact
collar, bases within $h$ of $z,z+r/2$ and all ambient corner stars retained.
Its search gives the required inner-face inclusion, corner localization,
boundary annulus, winding and complete stars. A slow deterministic
$h_m\downarrow0$ preserves success. Proposition~\ref{prop:ordinary-window} transfers
every failure and packing error through the same conditional kernel.
A finite union handles all recipes, sharing marks for repeated ones.

To identify the original disk, set $L=p_m-2$, write $w=vc$ with final $c$
removed in $v$ and cap it by sphere word $a^Lv$. The prefix $a^L$ sews
an $L$-triangle fan along the simple $p_m$-cycle. During $v$, a $c$
matched twice in $v$ uses the usual gluing. A $c$ missing its
$a$-match pops the next prefix edge, older than its matched $b$-face;
cutting off the prefix makes the former head inactive and the opposite
edge the new head. There are $L$ such steps. Reversing recovers
the original simple-boundary disk with its cap and distinct vertices.
This is the edge recursion of Theorem~\ref{thm:ghs-native-finite-source};
the original final $c$ is the extra terminal removal.

A certified star uses internal face anchors, whereas each cap-boundary
vertex has a prefix face in its star. Hence all certified vertices,
including returned boundary vertices, avoid the cap. Removing it
preserves their stars, individual edge classes, minima and rotations
in the ordinary disk and every compatible completion.

At an $a$- or $b$-letter the incoming head remains a side of the
new triangular face, placing every corner within one edge of its
endpoints. In a sealed $c$-block the expanded downstep labels are
the incoming endpoints by Lemma~\ref{lem:src05-sewing-contraction}:
triangles $(u,v,x)$ and $(v,x,y)$ contract $u,v$ to those endpoints. Sealing makes
this exact in every completion. Least-time representatives use these
labels; place the second at the holding interval's midpoint. Both
are incident-edge visits, proving the meaning of every $\alpha_m(v)$, including
midpoint and face-center anchors.

Refine the returned faces by the ambient decisions. Interior old
vertices retain full original stars, midpoints retain both faces and
centers retain their fans. Thus refined interior stars are complete,
and omitted edges between retained vertices have boundary endpoints.
The restricted plane packing is legal for
Theorem~\ref{thm:finite-packing-comparison}. For unit-disk existence,
add an exterior apex, use Theorem~\ref{thm:packing-existence} and map
its disk complement to the unit disk. Center the first base disk
and put the second center on the positive ray. A fixed choice per
labelled graph type is measurable. The proved fan comparison gives
mesh and compact center estimates. Every refined triangle lies in one original triangular face. Its old
corner labels differ from that face label by at most $h_m$ in the
$q$-coordinate. Each new anchor is one of those same corners. Thus the
difference along any refined edge is at most $2h_m/r_j$ after normalizing.
This proves the final assertion and completes the certificate argument.
\end{proof}

\begin{lemma}\label{lem:native-metric-whole-time-fields}
Let $M_m$ have the original ordinary law and clocks of
Proposition~\ref{prop:ordinary-window}. Suppose its scaled edge length
$\delta_m$ tends to zero and its core metric and exploration converge
jointly, in a common metric space, to a compact ordinary disk $(Y,d)$
with a continuous area-parameterized curve $\eta$, with uniform curve
error $Q_m\to0$ and converging lifetimes. Suppose $d$ induces its
closed-disk topology. Fix finitely many buffered windows and attach
their same conditional cone kernels, including their selection marks.
Let $g_j$ be bounded continuous functions compactly supported in selected
open components of their limiting restrictions, obtained by
Borel recipe operations. Let $G_m^j$ be the corresponding proposed
time fields, extended by zero outside their windows. Then, on the
respective buffer gates, $\kappa_m:=\max_j\sup_t|G_m^j(t)-g_j(\eta(t))|\to0.$ Extend each $g_j$ by zero to $Y$, and extend curves constantly after
their lifetimes. If $I_m(v)$ is the union of all original holding
intervals of edges incident to $v$, including their endpoints, and $\omega(u)=\max_j\sup_{d(x,y)\leq u}|g_j(x)-g_j(y)|,$ then for every pair of vertices and all their visits,
\[
 |G_m^j(x)-G_m^j(y)|\leq
 2\kappa_m+\omega\bigl(\delta_m d_{M_m}(v,w)
                           +2(\delta_m+Q_m)\bigr),
 \quad x\in I_m(v),\ y\in I_m(w).
\]
Here $\omega(u)\to0$ almost surely as $u\downarrow0$.
\end{lemma}

This estimate applies to the full list of visits through one common
spatial modulus.

\begin{proof}

For an area-parameterized space-filling curve, interval ranges have
their duration as area and disjoint intervals have null overlap.
A visit to an open range component from outside its open time window,
including an endpoint, would by continuity put a positive-duration
exterior segment inside, contradicting null overlap. Thus all visits
to a compact subset have temporal clearance. A spatial function
supported there extends continuously by zero to the disk, and its
time composition vanishes outside the window. Uniform convergence
on the supported interior time intervals therefore extends to all
times. Atomless lifetime makes the deterministic survival gates agree
asymptotically.

The original interpolation stays on the edge assigned to each holding
interval. Thus every time in $I_m(v)$ is within $\delta_m$ of $v$,
and its limiting point is within $\delta_m+Q_m$ in the common space.
The common-space triangle inequality bounds the distance between
$\eta(x)$ and $\eta(y)$ by the argument of $\omega$ in the statement.
Adding the two time-field errors gives the displayed inequality,
simultaneously for all vertices and all visits. Uniform continuity on
the compact limiting disk gives the asserted limit of $\omega$.
\end{proof}

\begin{lemma}\label{lem:source-compact-inversion}
Let simple disk triangulations be packed in the unit disk, with
boundary disks internally tangent to its boundary, maximum disk
diameter tending to zero and an interior vertex centered at zero.
Give the vertices complex labels whose edge oscillation tends to zero
and whose label at that vertex tends to zero. Assume disk centers
are uniformly close to the labels on each fixed compact label subdisk.
Then the carriers exhaust the unit disk, boundary disks avoid its
compact subsets, and the affine label interpolation on each center
triangle converges locally uniformly to the identity.
In particular every vertex centered in a fixed compact subdisk has
label in a fixed larger compact subdisk eventually. The proof uses label proximity and the convergent packing centers.
\end{lemma}

The conclusion upgrades selection by labels to selection by packing centers.

\begin{proof}
Write $e_m$ for the maximum disk diameter and $K_m$ for the carrier.
A boundary disk of radius $r$ has center of modulus $1-r$ and lies in
$\{|z|\geq1-2r\}$. Therefore boundary disks avoid
$\{|z|<1-e_m\}$. Consecutive boundary centers are at distance at most
$e_m$. Their joining segment has modulus at least $1-3e_m/2$.
The boundary center polygon is the Jordan boundary of the carrier,
with the interior vertex center zero on its bounded side. The ball
$B(0,1-2e_m)$ misses that polygon and contains zero, so it is contained
in the carrier's interior. This proves exhaustion and boundary avoidance.

For affine label interpolation $L_m$ set  $\zeta_m=\max_{uv\in E}|w_m(u)-w_m(v)|$ and $A_m(\beta)=\sup_{|w_m(v)|\leq\beta}|o_m(v)-w_m(v)|.$ , where $w_m(v)$ is the
complex label and $o_m(v)$ its center. We have $\zeta_m\to0$ and $A_m(\beta)\to0$ for $\beta<1$.
Fix $0<\theta<\beta<\beta'<1$. If $|L_m(x)|=\beta$ in a center triangle, its vertex labels lie below
$\beta+\zeta_m<\beta'$ for large $m$, so barycentric interpolation gives $|x-L_m(x)|\leq A_m(\beta').$
The label at zero tends to zero. If $z\in\overline{B(0,\theta)}$ satisfies $|L_m(z)|\geq\beta$, the segment
$[0,z]$ has a first point $x$ satisfying $|L_m(x)|=\beta$; then $\beta\leq\theta+A_m(\beta'),$, impossible
for large $m$. Hence $|L_m|<\beta$ on $\overline{B(0,\theta)}$. Triangles meeting this ball have
labels in $\overline{B(0,\beta')}$ for large $m$, and the same estimate gives $\sup_{|z|\leq\theta}|L_m(z)-z|\leq A_m(\beta')\longrightarrow0.$
At vertex centers this is compact label containment. Only continuity
of $L_m$ along segments was used.
\end{proof}

\subsection{Graph mass and the core vertex measure}

\begin{lemma}\label{lem:native-metric-graph-vertex-measures}
Let $p\geq3$, let $S$ be a finite simple triangulated $p$-gon, and
let $M$ be its AHS digon-decorated parent in the retained inclusion of
Theorem~\ref{thm:ordinary-core-parent-input}. For each $e\in E(S)$,
let $D_e$ be its attached digon, with the degenerate digon collapsed
to one edge, and put $D=\max_e\operatorname{diam}_{\rm gr}(D_e)$.
Let $\delta,\lambda>0$, give every parent edge length $\delta$, and
let $d_{\mathrm P}^{M,\delta}$ denote Prokhorov distance between
finite measures in this metric graph. Let $\mu_M$ be the half-degree
graph measure with its metric-graph extension from
Theorem~\ref{thm:joint-disk-input}. Then $d_{\mathrm P}^{M,\delta}\!\left( \frac{\mu_M}{2\lambda}, \frac3{2\lambda}\sum_{v\in V(M)}\delta_v\right) \leq\delta(D+2)+\frac{p+3}{2\lambda}.$ \end{lemma}

\begin{proof}

\emph{The simple polygon.}
Set $n_S=|V(S)|$ and $\zeta_S=\frac12\sum_{v\in V(S)}\deg_S(v)\delta_v$. For $A\subset V(S)$ let $N_S(A)$ be its closed one-neighborhood.
Edges incident to $A$ lie in $N_S(A)$, and the induced graph on $N_S(A)$
has at most $3|N_S(A)|$ edges, also for sets of size at most two. Thus $\zeta_S(A)\leq |E(S[N_S(A)])|\leq3|N_S(A)|.$,
while Euler gives $\zeta_S(V(S))=|E(S)|=3n_S-p-3.$. For $B=V(S)\setminus N_S(A)$, no edge joins $B$ to $A$,
so $N_S(B)\subset V(S)\setminus A$. Subtraction yields $3|A|\leq\zeta_S(N_S(A))+p+3.$. These are the Prokhorov inequalities
for $\zeta_S/(2\lambda)$ and $3\sum_{V(S)}\delta_v/(2\lambda)$, with spatial error $\delta$ and mass error $(p+3)/(2\lambda)$:
$N_S(A)$ lies in the closed $\delta$-neighborhood of $A$ also in the parent
metric. Strictly enlarge the error and take the infimum for open
neighborhoods. Both inequalities persist after adding a common measure.

\emph{Digon slots.}
If $D_e$ has $k_e$ interior vertices, it has $3k_e+1$ individual edges, including
the degenerate case. Slot edges partition $E(M)$ and interiors partition
$V(M)\setminus V(S)$. At endpoints $u_e,v_e$ of $e$ assign target measure $3\sum_{x\in I(D_e)}\delta_x +\tfrac12\delta_{u_e}+\tfrac12\delta_{v_e}.$, of mass $3k_e+1$
equal to its slot graph measure. Both are supported in $D_e$.
Each metric-edge point is within one edge of an old endpoint, and
old-vertex distances are at most the intrinsic diameter of $D_e$.
Their normalized product therefore couples this mass within $\delta(D+1)$.
The half-degree atomic case has the same coupling without the
edge-interpolation allowance. Summing the slot couplings shows that $\mu_M/(2\lambda)$ is within
this spatial allowance of $\frac{\zeta_S}{2\lambda} +\frac3{2\lambda}\sum_{x\in V(M)\setminus V(S)}\delta_x.$ Apply the simple-polygon comparison to the first term and add the
common second term. The triangle inequality for finite-measure
Prokhorov distance gives exactly the stated bound.
\end{proof}

\subsection{Joint convergence in metric charts}

\begin{theorem}\label{thm:native-metric-charts}
Let $\lambda_m=2^m$ and $p_m/\sqrt{\lambda_m}\to\ell\in(0,\infty)$.
An ordinary critical simple Boltzmann $p_m$-gon, its independent AHS
parent and its fair auxiliary percolation admit the following joint
realization. Give original letters independent exponential waiting
times of rate $\lambda_m$, and use whole-parent metric
$\delta_m d_M$, where $\delta_m=\sqrt{3/2}\lambda_m^{-1/4}$.
The limit is one ordinary Brownian disk $(Y,d_Y,\mu_Y)$ with its
original conformal curves and word. Its raw clock area is $2\mu_Y$;
its raw boundary process has covariance $\Cov$ per unit time and
its Brownian-area-clock process has covariance $2\Cov$.
Old-core vertex weights $3/\lambda_m$ and parent vertex weights
$3/(2\lambda_m)$ converge to the same measure $\mu_Y$.

For any fixed finite family of core metric recipes, on the event
that the lifetime exceeds their buffer endpoints, there are simple face-subcomplex charts of $\CoreFan(M)$ with complete interior
ambient stars and admissible ambient endpoint choices. Their canonical
unit-disk packing centers converge on compact coordinate subdisks to
the recipe coordinates, their mesh tends to zero, and for all old
chart vertices $u,v$ in each such compact subdisk, $\delta_m d_M(u,v)- d_Y\bigl(\psi^{-1}(o_m(u)),\psi^{-1}(o_m(v))\bigr)\longrightarrow0$ uniformly. The distances are whole-parent and whole-disk distances.
The old-core counting measures in these packing coordinates converge
vaguely to $\psi_*(\mu_Y|_U)$. For new chart vertices the metric
comparison uses their old anchors, with additional error at most
$2\delta_m$. All assertions are joint, in probability on the stated
lifetime gate, and hold for arbitrary integer perimeters as above.
\end{theorem}

\begin{proof}
We fix the units of the joint limit, construct the certified
charts, compare full distances on compact sets, and then test the
original counting measure in those same coordinates.

\emph{Joint data and units.}
Apply Theorem~\ref{thm:joint-disk-input} to the parent with its core
and attachments retained. Identify graph and vertex measures by
Lemma~\ref{lem:native-metric-graph-vertex-measures}, then adjoin the
AHS comparison in their common inclusion. Set $\ell_m=p_m/\sqrt{\lambda_m}$ and $k_m=\lfloor2\lambda_m/3\rfloor$. We have
\begin{gather*}
 \alpha^{-1}k_m^{-1/4}
 =\sqrt{3/2}\lambda_m^{-1/4}(1+o(1)),\qquad
 \chi\sqrt{k_m}=\sqrt{\lambda_m}(1+o(1)),\\
 \beta k_m=2\lambda_m(1+o(1)).
\end{gather*}
Thus source perimeter tends to $\ell$ and the metric coefficient is
asymptotic to $\delta_m$; rounding preserves the joint limit. Theorem~\ref{thm:ghs-native-finite-source} gives $N_m=|E(M_m)|=3H_m+2p_m-3,$, where $H_m$
counts parent interior vertices, with one traversal per letter through
the final $c$. Source graph mass is $N_m$, scaled to $N_m/(\beta k_m)$, and the
exploration makes $\beta k_m$ traversals per mass unit. Raw holding times
have mean $1/\lambda_m$, asymptotically twice source time. The uniform clock
law of Proposition~\ref{prop:ordinary-window} applies over the tight
whole word, preserving joint convergence of metric, curves, word
and lifetime.

For the perimeter-one tuple $(d_1,\mu_1,\eta_1,E_1)$, with $\eta_1$ in Brownian-area time,
the limit is \begin{gather*}
 d_Y=\sqrt\ell\,d_1,\qquad \mu_Y=\ell^2\mu_1,\qquad
 \eta(t)=\eta_1(t/(2\ell^2)),\\
 E(t)=\ell E_1(t/(2\ell^2)).
\end{gather*}
Elapsed-time area is $2\ell^2\mu_1=2\mu_Y$. Scaling the AHS measures by $\ell_m^2$ gives $\nu_m^S=\frac3{\lambda_m}\sum_{v\in I(S_m)}\delta_v$
and $\nu_m^M=\frac3{2\lambda_m}\sum_{v\in I(M_m)}\delta_v.$, where $I$ means interior vertices. Set $D_m=\max_{e\in E(S_m)}\operatorname{diam}_{\rm gr}(D_e)$. The AHS input
gives $p_m^{-1/2}D_m\to0$; from $p_m/\sqrt{\lambda_m}\to\ell$ follows $\delta_mD_m\to0$. The graph-to-vertex comparison
in this parent metric gives $d_{\mathrm P}^{M_m,\delta_m}\!\left( \frac{\mu_{M_m}}{2\lambda_m}, \frac3{2\lambda_m}\sum_{v\in V(M_m)}\delta_v\right) \leq\delta_m(D_m+2)+\frac{p_m+3}{2\lambda_m} \longrightarrow0.$. Changing $(\beta k_m)^{-1}$ to $(2\lambda_m)^{-1}$ costs $O(\lambda_m^{-2})$
per mass unit, negligible since $\mu_{M_m}(M_m)=N_m=O_{\PP}(\lambda_m)$. Removing $p_m$ boundary vertices
costs $3p_m/(2\lambda_m)\to0$, hence $\nu_m^M\to\mu_Y$ spatially. The AHS inclusion comparison, with
distances scaled by $\sqrt{\ell_m}$ and masses by $\ell_m^2$, puts $\nu_m^S$ at vanishing
Prokhorov distance from $\nu_m^M$ in the same realization. Thus $\nu_m^S\to\mu_Y$
jointly with the disk data, with tight total masses. Adding the core
boundary costs $3p_m/\lambda_m\to0$. This identifies vertex area separately from
boundary length.

On each buffered raw window Proposition~\ref{prop:ordinary-window}
gives covariance-$\Cov$ Wiener absolute continuity, hence quadratic
covariance $\Cov$ per time unit, simultaneously on rational windows.
Brownian-area time doubles it to $2\Cov$. The decoder and disk therefore
have the same raw area and boundary units, and the proposition
identifies the reconstructed fields with restrictions of this disk.
Apply Lemma~\ref{lem:native-metric-certified-patches} to the recipe
family, with labels $w_{m,j}$ and anchors $\pi_m$. It supplies simple charts,
complete stars, ambient selections, mesh and center comparison through
the original conditional kernel. All errors are joint on the buffer gate.

Realize joint GHPU convergence with isometric copies of $(M_m,\delta_m d_{M_m})$ and $(Y,d_Y)$
in one metric space, and uniform curve error $Q_m$. The limiting
topology is the closed-disk topology. For finitely many scalar and
coordinate cutoffs, Lemma~\ref{lem:native-metric-whole-time-fields}
gives whole-time error $\kappa_m\to0$. Fix $\theta<\theta'<\theta''<\rho_0<1$. In chart $j$ choose $\xi_j$ equal
to one on $\overline{B(z_j,\theta' r_j)}$ and zero outside $B(z_j,\theta''r_j)$. The scalar and complex fields
$\xi_j(q_j(\eta(t))),\qquad \xi_j(q_j(\eta(t)))\psi_j(\eta(t)),$, zero off the component and window, are continuous with compact
support, so the lemma covers all their visits. For $v$ with $|w_{m,j}(v)|\leq\theta$
set $x_v=\eta(\alpha_m(v))$. The proposed scalar is one; its limit is at least $1-\kappa_m$.
Dividing vector by scalar gives $|\psi_j(x_v)-w_{m,j}(v)|\leq4\kappa_m$ when $\kappa_m<1/2$ and puts $x_v$ in
the component. The certificate makes its label an original edge
visit, so $\operatorname{dist}(v,x_v)\leq\delta_m+Q_m$ uniformly over all old vertices and their labels.

\emph{Full distances.}
Let $e_m$ be compact center error and $\Omega_j(u)$ the $d_Y$-modulus of $\psi_j^{-1}$ on
$\overline{B(0,\rho_0)}$. Then $\Omega_j(u)\to0$ as $u\downarrow0$ almost surely. The common-space triangle
inequality gives, for every old pair with $|w_{m,j}|\leq\theta$, \[
 \left|\delta_m d_{M_m}(u,v)
 -d_Y(\psi_j^{-1}(o_{m,j}(u)),\psi_j^{-1}(o_{m,j}(v)))\right|
 \leq2(\delta_m+Q_m)+2\Omega_j(e_m+4\kappa_m).
\]
This uniform bound tends to zero in probability for the full ambient
distances. Apply Lemma~\ref{lem:source-compact-inversion} to $w_{m,j}$:
the first base tends to zero, edge oscillation is at most $2h_m/r_j$,
and the certificate gives mesh and center comparison. Every center
in a compact subdisk therefore has label in a larger compact subdisk.
Apply the bound there to cover all such vertices. For new vertices
use old anchors and Proposition~\ref{prop:core-fan}, which gives
old-vertex isometry and $\left|\delta_m d_{\CoreFan(M_m)}(u,v) -\delta_m d_{M_m}(\pi_m(u),\pi_m(v))\right|\leq2\delta_m.$.

\emph{Core area.}
For $\varphi\in C_c(\DD)$ extend $g=\varphi\circ\psi_j$ by zero to $Y$, continuously with compact support.
Evaluate the proposed time field at any parent incident-edge visit
to obtain $g_m(v)$, zero off its component and window. The whole-time
lemma makes the visit choice irrelevant up to uniform vanishing error.
In a Prokhorov coupling of $\nu_m^S$ and $\mu_Y$, matched integrands differ
by that error and the modulus of $g$; unmatched mass vanishes and
total masses are tight. Thus, jointly, $\int g_m\,d\nu_m^S\longrightarrow\int g\,d\mu_Y.$. For random tests use an
almost surely convergent further realization, where the limiting
test and modulus are fixed.

Compact inversion confines centers in $\operatorname{supp}\varphi$ to a compact label disk,
where $\varphi(o_{m,j}(v))-g_m(v)$ vanishes uniformly whenever either term is nonzero.
Every old core vertex with nonzero $g_m$ is retained: a larger cutoff
and the all-visit bound put an incident face anchor inside $r_j$,
and the certificate retains that face, its full corner star and
the vertex in $A_{m,j}$. Its representative has the same cutoff up to
vanishing error. Boundary centers eventually miss the support.
Multiplying by tight core mass gives $\frac3{\lambda_m}\sum_{v\in V(S_m)\cap V(H_{m,j})} \varphi(o_{m,j}(v)) \longrightarrow\int_{U_j}\varphi(\psi_j(x))\,\mu_Y(dx).$, counting original core
vertices. Finite unions and a countable dense set of tests give joint
vague convergence. The argument holds for every perimeter sequence
with the stated limiting ratio, with convergence on finite unions
of buffer gates.
\end{proof}

\subsection{Covering every vertex in a deep region}

\begin{proposition}\label{prop:all-visit-atlas}
Retain one ordinary disk, percolation and core word, with the joint
realization of Theorem~\ref{thm:native-metric-charts}.
For each fixed finite family of compactly supported spatial cutoff
recipes, extend its time field by zero off its buffered window.
The cutoff oscillation between every incident-edge visit of vertices
at scaled graph distance at most $r$ tends to zero in probability,
first in the mesh limit and then as $r\downarrow0$.
This includes visits outside the window and requires no bound on
degrees, number of visits or their temporal separation.

For any positive boundary depth $s$, outer metric diameter bound
$R$ and failure tolerance $\eta$, finitely many deterministic disk recipes and a deterministic radius $r>0$ may be chosen such that,
with limiting probability at least $1-\eta$, every parent vertex at
boundary depth at least $s$ has one recipe equal above $3/4$ on all
its visits, greater than $1/2$ on all visits of the whole radius-$r$
metric ball, and supported on a vertex set of diameter less than $R$.
The quantifier order is $s,R,\eta$, then recipes and $r$, then mesh.
The underlying countable rational recipes cover every interior point
of the limiting disk. Sealed face anchors and corner/expanded labels
are incident-edge visits in the core, with uniform cutoff errors
tending to zero. The admissible analytic fan charts provide the disk subcomplexes
containing these threshold vertex sets.
These assertions hold for all integer perimeters with their scaled
ratios in a fixed positive compact interval.
\end{proposition}

\begin{proof}
Work in the joint realization of Theorem~\ref{thm:native-metric-charts}.
Let $I_m(v)$ contain all incident-edge visits of $v$, as in
Lemma~\ref{lem:native-metric-whole-time-fields}. Its estimate gives
\[
 \sup_{\substack{\delta_m d_{M_m}(u,v)\leq r\\
                 x\in I_m(u),\ y\in I_m(v)}}
 |G_m^j(x)-G_m^j(y)|
 \leq2\kappa_m+\omega(r+2(\delta_m+Q_m)).
\]
First send $m\to\infty$ and then $r\downarrow0$.
For each tolerance the random modulus can be made small outside an
event of arbitrarily small probability by choosing a deterministic
$r$. This proves the first assertion, including exterior visits and
the case $u=v$, without counting visits or vertices.

\emph{A countable cover of every interior point.}
Enumerate rational buffered windows and, on each active window, countably
many independent uniform selector marks in its whole open interval.
Normalize each selected component by the coordinate $q$ of
Definition~\ref{def:native-metric-recipe}. Enumerate rational $z,h$
with $h>0$ and $|z|+2h<1$. On that component use the spatial cutoff
\[
 g(x)=\chi(|q(x)-z|/h),\qquad
 \chi(u)=
 \begin{cases}1,&u\leq1,\\2-u,&1<u<2,\\0,&u\geq2,
 \end{cases}
\]
and extend it by zero elsewhere. All operations depend only on the
centered window and its marks. On a failed lifetime gate use the zero
field. Choose also a rational chart radius between $2h$ and $1-|z|$,
and a larger guard radius; the same selector and component are used.

Fix any interior point $x$ of the limiting closed disk. Choose a
neighborhood with compact closure in the interior. By continuity at
the common boundary root, sufficiently short initial and terminal curve
pieces avoid this closure. Surjectivity then puts that neighborhood
inside the range of some rational interior window with rational buffers.
It is contained in one open component of that range. Every such
component has positive area and thus a positive-measure time preimage.
Countably many independent whole-window uniform marks hit every
component almost surely. There are only countably many components and
windows, so this holds on one event for all of them. Every interior
point is therefore covered, including multiple-visit and seam points. For each sampled component coordinate, rational disks can have an open
plateau containing any prescribed point and closed supports shrinking
to it. Since the limiting metric induces the disk topology, their
metric diameters tend to zero. Thus for every $R>0$ the open plateaus
of this countable list with support diameter less than $R/2$ cover
all interior points.

\emph{Finite extraction and all deep vertices.}
Fix the boundary depth $s>0$, diameter bound $R>0$ and tolerance $\eta$.
The set of limiting points of boundary depth at least $s/2$ is compact.
A finite subcover by the preceding small-support plateaus exists almost
surely. Hence a deterministic initial list of $N$ recipes provides such
a subcover with probability at least $1-\eta/3$, for large enough $N$.
This uses the limiting metric only to prove the high-probability event;
it does not feed that metric or event into the conditional kernels. Let $a_m$ be the common-space Hausdorff error for the disk and $b_m$
that for its boundary. Both tend to zero. Any parent vertex of scaled
boundary depth at least $s$ has a nearby limiting point of depth at
least $s-a_m-b_m-o(1)$, and hence at least $s/2$ eventually.
Some selected plateau is one there. The uniform field error and the
common spatial modulus then imply that this recipe is greater than
$15/16$ at every visit to that vertex, simultaneously for all such
vertices. Choose deterministic $r>0$ by the first displayed all-visit
estimate, with error probability below $\eta/3$, so that every visit
to every vertex of its entire radius-$r$ ball has value greater than
$7/8$ in this same recipe.

To make the support statement literal, replace each proposed field by
$\Theta(G_m^j)$, where $\Theta(u)=(4u-1)_+/3$ on $[0,1]$.
This is still a compactly supported continuous cutoff recipe. Its
vertex support is $O_m^j=\{v:\sup_{I_m(v)}G_m^j>1/4\}.$ The two preceding lower bounds become $11/12$ and $5/6$, respectively,
and therefore imply the required $3/4$ and $1/2$ bounds for all visits.
If $\kappa_m<1/8$, every vertex of $O_m^j$ has a visit whose limiting
point lies in $\{g_j\geq1/8\}$. This set lies in the compact support
of $g_j$. The common-space estimate gives $\diam_{\delta_m d_{M_m}}(O_m^j) \leq\diam_{d_Y}\{g_j\geq1/8\}+2(\delta_m+Q_m).$ The needed subcover uses supports of diameter below $R/2$, so these
indices survive the finite test discarding $\diam(O_m^j)\geq R$.
Their clipped fields are supported on sets of diameter below $R$.
Allocate the remaining $\eta/3$ to the vanishing finite-list errors.
This proves the prescribed order of quantifiers and covers every
finite deep vertex, rather than only area-typical vertices.

\emph{All corner and expanded labels.}
Lemma~\ref{lem:native-metric-certified-patches} identifies every sealed
representative as a visit of its old anchor. At an original face anchor
the exploration is on one of that triangular face's sides, within two
scaled edges of any corner. If $y$ is any incident-edge visit of that
corner, the common-space limiting positions are at distance at most
$3\delta_m+2Q_m$. Thus their cutoff values differ by at most $2\kappa_m+\omega(3\delta_m+2Q_m)\longrightarrow0,$ uniformly over all faces, corners and visits. This also controls the
midpoint convention in an expanded $c$-block. The complete-star and
ambient-class certificates of the same lemma supply genuine analytic
fan disks; no threshold vertex set was used as a disk subcomplex.
For the whole small ball, positive cutoff values at all its visits
put the anchors of all its incident faces in the chart's inner collar.
The all-anchor inclusion therefore retains every such face and its
corner stars, simultaneously throughout that ball.

Finally these conclusions are uniform over perimeter ratios in a fixed
positive compact interval. The list of recipes is fixed independently
of the ratio, and the success events increase as $N$ increases and
$r$ decreases. If no uniform $N,r$ existed, choose $N=j,r=1/j$ and
increasing indices $m_j$ with failure probability greater than $\eta$.
Extract a subsequence of positive convergent perimeter ratios and fill
unused indices by nearest-integer perimeters with that limit. The
already proved sequence assertion with tolerance $\eta/2$ supplies
fixed $N_*,r_*$, contradicting monotonicity for large $j$. This proves
the all-perimeter assertion with the same joint disk data and kernels.
\end{proof}

\subsection{Protected collars and ambient distances}

\begin{proposition}\label{prop:completion-germs}
Fix finitely many core metric recipes and $\theta<1$, and add
guard recipes. For every tolerance $\eta>0$ there is a deterministic
$c>0$ such that, outside an event of limiting gated probability at
most $\eta$, all old chart vertices with proposed coordinate modulus
at most $\theta$ have scaled boundary depth at least $8c$.
For every compatible exterior completion preserving the labelled
original face disk and the complete stars of its interior vertices,
its radius-$c$ balls about these vertices are the same labelled balls
as in the ordinary parent, with the same full distances on each ball.
For every pair of these vertices the full distances truncated at
$16c$ coincide with the parent's. The corresponding metric limit
comparison is uniform over all such completions. It is untruncated
for pairs whose limiting disk distance is at most $8c$.
The assertion also holds for the full refinements, with old anchors
and error $2\delta_m$ for new vertices. The exterior may be chosen
adaptively after observing the entire joint disk data.
\end{proposition}

\begin{proof}

\emph{The guard gives a source collar.}
Fix a recipe with radius $r_j$ and guard radius $r_j^+$. Both read
one sampled component coordinate $q_j$, rather than independent
proposals. Write $K_{m,j}$ for its old vertices whose proposed
coordinate modulus is at most $\theta$. For $0\leq\theta<1$, put $\theta_1=(1+\theta)/2,\quad \theta_2=(3+\theta)/4, \quad R_j=(r_j+r_j^+)/2.$ If $\theta<0$ the relevant sets are empty. The compact sets
\begin{gather*}
 L_j=q_j^{-1}(\overline{B(z_j,\theta_1r_j)}),\\
 Q_j=q_j^{-1}\{w:\theta_2r_j\leq|w-z_j|\leq R_j\}
\end{gather*}
are disjoint inside the selected limiting component. The limiting disk
metric induces its topology, so $k_j=\operatorname{dist}_{d_Y}(L_j,Q_j)>0$. Use a guard equal to one on $B(z_j,R_j)$ and supported in $B(z_j,r_j^+)$.
Lemma~\ref{lem:native-metric-whole-time-fields}, applied to the scalar
and coordinate fields, identifies plateau labels uniformly after
division by the cutoff. Certified-patch collars put boundary labels
at distance $r_j+o(1)$ from $z_j$. The strict margins of $L_j,Q_j$ place limiting
$K_{m,j}$ visits in $L_j$ and old boundary visits in $Q_j$. For every such
old pair $u,v$, the original-visit metric bound is $\delta_m d_{M_m}(u,v)\geq k_j-2(\delta_m+Q_m).$
For the finite active list $k=\min_j k_j>0$ almost surely. Given $\eta>0$ choose
deterministic $c>0$ with gated probability of $k\leq32c$ below $\eta$,
reserving the vanishing errors. The bound gives old-boundary depth
at least $8c$ outside that exceptional event.

\emph{The deterministic no-exit identity.}
Let $A$ be a labelled original-face disk with old boundary $Z$.
Any path in a completion preserving every interior star can leave $A$
only after reaching $Z$. In particular distance to $Z$ is the same
as intrinsic distance to $Z$ inside $A$, in every such completion.
If $u,v$ each have that distance at least $t_0$, any path between
them which leaves $A$ has length at least $2t_0$: its prefix to the
first boundary visit and suffix from the last boundary visit have
length at least $t_0$ each. Thus, for every completion $C$ and the
original parent $M$, $\min\{d_C(u,v),2t_0\} =\min\{d_A(u,v),2t_0\} =\min\{d_M(u,v),2t_0\}.$ This permits new boundary-to-boundary edges; they can be used only
after a first boundary visit. Apply the identity with scaled edge
length $\delta_m$ and $t_0=8c$ to obtain the exact equality truncated
at $16c$ for every pair in $K_{m,j}$, in every completion at once.

A path of length at most $c$ from such a vertex cannot reach the
boundary. Its radius-$c$ ball is consequently the same labelled
intrinsic ball in every completion. Each point of this ball has
boundary depth at least $7c$. Any two points in it have a path
through the center of length at most $2c$. The same no-exit identity
with $t_0=7c$ shows that their full ambient distances coincide. \emph{Metric limits and adaptive completions.}
Truncation at $16c$ is a $1$-Lipschitz operation. The exact identities
just proved therefore bound the uniform completion error by the one
source error in Theorem~\ref{thm:native-metric-charts}. That error
tends to zero in probability on the buffer gate. For pairs with
limiting disk distance at most $8c$, take the source error below $4c$.
Their source distance is then below $12c<16c$, so the truncated
identity forces equality of the untruncated completion distances.
This proves the asserted untruncated comparison too.

Proposition~\ref{prop:core-fan} gives the same old distances in every
full refinement, for any ambient one-edge-per-class selector. For new
vertices with the relevant old anchors, two anchor errors add at most
$2\delta_m$, also after truncation. The admissible chart choices are
retained wherever its refined labels are compared. Every bound is
pointwise for all compatible completions on the same good source
event, with no probability law imposed on the exterior. It therefore
continues to hold for an exterior selected adaptively after the entire
tuple and all auxiliary marks have been observed.
\end{proof}

\section{Packing rigidity and metric compactness on the sphere}\label{sec:11-sphere-topology}

We retain the original graph metrics and the packing centers.
We first prove rigidity for a single chart with an unknown target.
We then construct two deep disk inclusions on the finite sphere. Their
ordinary marginals supply a common annular weight for every small graph
ball and, after compactness, a chart about every limiting point.

\subsection{Circle indices and local rigidity}

\begin{lemma}[He--Schramm]\label{lem:circle-index-schwarz}
An orientation-preserving homeomorphism between two positively
oriented Euclidean circles with no fixed points has nonnegative
fixed-point index. If an orientation-preserving homeomorphism between
two Jordan packing regions is conformal off their finitely many entire
closed disks, takes outer boundary to outer boundary, and has an
interstitial point $p$ with $B(p,r)$ in the source region and the
target region in $B(h(p),R)$, then $|h'(p)|\leq R/r$.
\end{lemma}

\begin{lemma}\label{lem:sphere-topology-source-patches}
Let finite simple disk triangulations have Euclidean circle packings
whose carriers exhaust a planar domain $U$, whose disk and interstice
mesh vanishes locally, and whose boundary disks avoid compact subsets.
Fix $B(p,2r)\Subset U$. For all sufficiently fine packings there is a
Jordan patch containing $B(p,r)$, made of entire packing disks and
their enclosed triangular interstices, with boundary contained in
$\{r\leq |z-p|\leq r+C\epsilon\}$, where $\epsilon$ is the local mesh
and $C$ is an absolute constant. All its disks have complete stars.
\end{lemma}

The patch is chosen entirely in the source; its image need not have a
positive inscribed radius.

\begin{proof}
Include the disks meeting $\overline B(p,r+3\epsilon)$ and their
neighbors, and include the triangular gaps bounded by included disks.
The resulting finite closed set contains $B(p,r+\epsilon)$: each gap
meeting this ball has all three incident disks within the enlarged
ball. It lies in $B(p,r+C\epsilon)$ for an absolute $C$, by the disk
and gap diameter bounds. Fill its bounded complementary components.
This filling does not leave the latter ball.

Its outer boundary is a finite collection of packing-circle arcs.
At a repeated contact split the boundary walk into its simple closed
contours. A contour enclosing $B(p,r)$ exists: that ball is connected,
lies in the interior of the set, and the outer boundary has winding
one about it. Choose the outer such contour and retain its enclosed
disks and gaps. Splitting at contacts never crosses a disk interior;
every retained disk is entire. This gives a Jordan boundary with the
claimed containment. All disks used lie in a fixed compact subset of
$U$, so boundary avoidance and vanishing mesh give their complete stars.
\end{proof}

\begin{theorem}\label{thm:unknown-target-rigidity}
Let finite simple oriented disk triangulations have source circle
packings whose carriers exhaust a connected planar domain $U$,
whose disk and interstice mesh tends locally to zero, and whose
boundary disks eventually avoid each compact subset of $U$.
Let their target packings be restrictions to face subcomplexes of
proper simple sphere packings, with complete ambient stars at every
interior vertex and global target disk and facial mesh tending to zero.
Extra restriction tangencies may occur only between boundary vertices.
Suppose orientation-preserving carrier homeomorphisms send corresponding
disk portions and disk centers to one another and converge locally
uniformly to a continuous $g:U\to\SSph$.
Then $g$ is constant or a conformal embedding. Reversing orientation
throughout gives the anticonformal conclusion. The hypotheses control the source packing and the local limit of
the corresponding center maps.
\end{theorem}

\begin{proof}

\emph{Interstitial maps with the same limit.}
On each triangular gap use the orientation-preserving M\"obius map
matching its three contacts. This map also matches the three adjacent
disks: sending one contact to infinity reduces this assertion to two
parallel tangent lines and the circle tangent to both. The maps agree
at contacts. Extend their circle-arc traces over disk sectors, matching
the prescribed disk centers and the center spokes. These extensions
give carrier homeomorphisms $g_j^*$ with the same center matching.
Both the original and modified image of a point belong to the same
target disk or gap. Their spherical distance is at most the target
disk and facial mesh. Thus $g_j^*$ has the same locally uniform limit
$g$. Complete interior stars ensure that every disk used locally is
entire on both sides. Boundary-only extra contacts have no effect here.

Near a fixed source point, continuity of $g$ puts its image in a small
spherical ball. Uniform convergence and target mesh put all corresponding
disks and gaps in a compact subset of one stereographic chart. Write
$h_j$ and $h$ for the planar expressions. The $h_j$ are uniformly bounded
there and are conformal on the gaps. Their target center labels are the
stereographic images of spherical centers; no Euclidean-center identity
is being asserted. \emph{A one-sided bound.}
Inside two buffered source balls,
Lemma~\ref{lem:sphere-topology-source-patches} gives each small-ball
gap a patch containing a radius-$r_0>0$ ball. Its Jordan image has diameter
at most $M$. Lemma~\ref{lem:circle-index-schwarz}
\cite[Lemma~3.3]{he1996} gives $|h_j'(z)|\leq 2M/r_0$ on gaps, also on their circle
arcs by the explicit M\"obius maps. Replacing line portions inside
disks by shorter boundary arcs costs at most a factor $\pi$ and stays
in the buffer. Thus $h_j$ is uniformly Lipschitz on the closed
interstitial set. This set becomes dense, so local uniform convergence
makes $h$ locally Lipschitz.

\emph{A nonnegative index.}
For a source patch $\Omega_j$ with positive boundary $\Gamma_j$ and $\lambda,c\in\CC$, choose
$c$ so $h_j(z)-\lambda z-c$ never vanishes on its full circles. Such choices are dense,
since finitely many real-analytic traces have zero area. For $\lambda\ne0$,
apply Lemma~\ref{lem:circle-index-schwarz}
\cite[Lemma~3.1]{he1996} to $(h_j-c)/\lambda$; for $\lambda=0$, each target circle winds
zero or one around $c$. Full-circle indices are nonnegative, as are
gap indices by the argument principle for $h_j-\lambda z-c$. Summing cancels
internal arcs and gives
\begin{equation}\label{eq:sphere-topology-index}
 \operatorname{wind}(h_j(z)-\lambda z-c;\Gamma_j,0)\geq0.
\end{equation}
Disks meeting the outer contour contribute their full circles. \emph{The antiholomorphic differential vanishes.}
At a differentiability point $p$ of $h$, write $h(p+w)=h(p)+\alpha w+\beta\overline w+o(|w|).$ If $\beta\ne0$, choose
fixed $r>0$ with error at most $|\beta||w|/4$ on $|w|\leq2r$. A source patch about $B(p,r)$
has boundary in $r\leq |z-p|\leq r+C\epsilon_j$. Uniform convergence and an arbitrarily small
admissible perturbation $c_j$ of $h(p)-\alpha p$ make $h_j(z)-\alpha z-c_j$ homotopic through
nonzero values to $\beta\overline{z-p}$, of winding $-1$. This contradicts
\eqref{eq:sphere-topology-index}; hence $\beta=0$ almost everywhere.
The weak $\overline\partial$ derivative of $h$ vanishes. Convolution on smaller
balls gives holomorphic approximations converging uniformly to $h$,
so $h$ is holomorphic in each local target chart.

\emph{A nonconstant limit is injective.}
If two distinct points had the same image, choose disjoint small source
disks about them whose boundaries avoid that image. The nonconstant
holomorphic map has positive degree on both boundaries. Local uniform
convergence gives the same two positive degrees for $h_j$. Each would
place the target point inside the image of its source disk, contradicting
injectivity of the finite carrier homeomorphism. The same argument
excludes local multiplicity greater than one. Thus a nonconstant $g$
is a conformal embedding. A fixed target reflection proves the reversed
orientation version.
\end{proof}

\subsection{Hull decompositions and disk observations}

\begin{setup}\label{setup:facial-hull-skeleton}
For a rooted simple triangulated sphere with center $z$ and target
$w$ at distance greater than an integer $r$, its \emph{facial hull}
is the union of all closed faces incident to vertices at distance
less than $r$ from $z$, with all complementary components except
the one containing $w$ filled. In the infinite map fill the bounded
components instead. Retain the hull boundary.

A simple triangulated cylinder of height $h$, lower perimeter $p$
and upper perimeter $q$ has the source's admissible layer skeleton:
a plane forest with $q$ upper roots and $p$ vertices at generation
$h$. Every layer has at least three edges; one forest vertex cannot
parent the whole next generation. A vertex with $c\geq1$ children
has an arbitrary simple $(c+2)$-gon filling, rooted at its prescribed
vertical edge. A vertex with no children has a placeholder edge.
There are no further constraints on the polygon fillings.
\end{setup}

\begin{setup}[Stufler's rooted skeleton and slot conventions]
\label{setup:stu-rooted-skeleton-source}
A simple triangulated cylinder of height $h\geq1$ has simple bottom
and top cycles of lengths $p,q\geq3$. Its root is on the bottom
cycle, with the bottom face on its right. Every top-cycle vertex
has distance $h$ from the bottom, and every top edge is incident to
a downward triangle whose third vertex has distance $h-1$.
Use the downward-triangle forest of Section4.2 of the cited source.
It has $q$ ordered upper roots, $p$ vertices at generation $h$,
height at most $h$, and at least three vertices in each generation.
The bottom root edge specifies a distinguished generation-$h$ leaf
in its first tree. The geometric admissibility excludes a single
parent carrying an entire next layer. For each vertex $v$ below
height $h$, write $c_v$ for its number of children. Its slot is a
simple $(c_v+2)$-gon if $c_v>0$, rooted on the prescribed vertical
edge pointing from the lower layer to the upper layer; for $c_v=0$
it is a placeholder edge with zero interior area.
There are no additional restrictions on these polygon fillings.

Let $\mathbb T_{j,p}$ be the source's boundary-rooted simple
$p$-gons with $j$ strictly interior vertices. Set
\begin{gather*}
 \zeta=\frac{256}{27},\qquad A=\frac{64}{9},\qquad Z(2)=1,\\
 Z(p)=\sum_{j\geq0}\#\mathbb T_{j,p}\zeta^{-j}
     =\frac{81(2p-4)!}{128(p-2)!p!}(16/9)^p\quad(p\geq3),
\end{gather*}
and
\begin{gather*}
 C(p)=\frac{(2p-3)!}{3\sqrt{6\pi}(p-3)!(p-1)!}(16/9)^{p-2},\\
 \theta(k)=\zeta^{-1}A^{-k+1}Z(k+2)\quad(k\geq0).
\end{gather*}
Here the $2$-gon in the slot convention is only the placeholder.
\end{setup}

\begin{lemma}[Stufler: skeleton and filling probabilities]
\label{lem:stu-slot-factorization-source}
Use Setup~\ref{setup:stu-rooted-skeleton-source}. Let $F$ be a
source-admissible skeleton with bottom perimeter $p$, top perimeter
$q$ and height $h$, and write $F^*$ for its vertices below height
$h$. For the simple UIPT of the $p$-gon, the probability of $F$
and specified slot fillings $(D_v)_{v\in F^*}$ is $\frac{A^{-q}C(q)}{A^{-p}C(p)} \prod_{v\in F^*}\theta(c_v) \frac{\zeta^{-\operatorname{Inn}(D_v)}}{Z(c_v+2)}.$ Thus conditional on $F$ the non-placeholder slots are independent
critical simple Boltzmann polygons with strictly interior-vertex
weight $\zeta^{-1}=27/256$.
The critical offspring law satisfies
\[
 g_\theta^{(j)}(z)=1-\left(j+\frac1{\sqrt{1-z}}\right)^{-2}
 \quad(j\geq1),\qquad
 \theta(k)\sim\frac{3}{2\sqrt\pi}k^{-5/2}.
\]
\end{lemma}

\begin{lemma}[Stufler: the finite target-marked completion count]
\label{lem:stu-target-completion-source}
Let $\mathcal T_m$ be a uniform rooted simple sphere triangulation
with $m+1$ vertices, and independently mark a uniform non-root vertex.
For an admissible facial radius-$r$ hull $\tau$, let $q$ be its outer
perimeter and $N(\tau)$ its number of non-root vertices. Let
$\mathbb T^{\rm sph}_{m+1}$ denote the set from which
$\mathcal T_m$ is sampled. If $m>N(\tau)$, then
\[
 \PP[B_r^\bullet(\overline{\mathcal T}_m)=\tau]
 =\frac{\#\mathbb T_{m-N(\tau),q}}
        {\#\mathbb T^{\rm sph}_{m+1}}
       \left(1-\frac{N(\tau)}m\right).
\]
If the marked target has distance at most $r$ from the root,
the hull observation is a cemetery value.
Conditional on a specified valid hull, the exterior is a uniform
simple $q$-gon with $m-N(\tau)$ strictly interior vertices and a
uniform target among those interior vertices.
For a fixed admissible skeleton with some slot fillings specified,
leave its other slots and exterior unrevealed and retain only that
the target belongs to the exterior. An exterior filling with $j$
strictly interior vertices then has target-marking weight $j$;
the other slots have no such factor. With all skeleton vertices
counted once, its finite completion law is the product of the
critical slot weights and this exterior target-marking factor,
conditioned on the total interior-vertex count.
\end{lemma}

\begin{theorem}[Stufler]\label{thm:skeleton-slot-input}
For the simple UIPT, conditional on an admissible layer skeleton,
its slots are independent critical simple Boltzmann polygons in the
convention of Setup~\ref{setup:facial-hull-skeleton}.
Its critical skeleton offspring distribution $\theta$ has
\[
 \sum_{j\geq0}\theta(j)z^j
  =1-\left(1+\frac1{\sqrt{1-z}}\right)^{-2},\qquad
 \theta(j)\sim\frac{3}{2\sqrt\pi}j^{-5/2}.
\]
For the finite uniform sphere explored toward a uniform non-root
target, the outside filling is an arbitrary simple polygon, weighted
by its number of strictly interior vertices. Counting each skeleton
vertex once, the independent critical filling laws conditioned on
the total remaining interior area give the uniform completion law
with that outside target marking.
\end{theorem}

\begin{theorem}[Stufler]\label{thm:skeleton-estimates-input}
Let $L_j$ be the perimeter of the radius-$j$ facial hull of the
simple UIPT. For an absolute $C_0$, $\sup_q\PP[L_j=q]\leq C_0j^{-2},\qquad \PP[L_j>xj^2]\leq C_0 e^{-x/5}\quad(j\geq1,x\geq0).$ Fix $\alpha\in(0,1)$, let
$I_r=\{\lfloor\alpha r^2\rfloor+1,\ldots,
\lfloor\alpha^{-1}r^2\rfloor\}$ and let $M_r$ be uniform on $I_r$.
For all sufficiently large $r$, every admissible annular forest $F$
between radii $r$ and $2r$ whose two perimeters lie in $I_r$ obeys $\PP[\mathcal F_r=F]\leq C_\alpha\, \PP[(\tau_1,\ldots,\tau_{M_r})|_{\text{height }r}=F].$ Here $\mathcal F_r$ is the unmarked annular forest after a
uniform cyclic rotation, and the $\tau_i$ are independent
Galton--Watson trees with offspring law $\theta$.
This is an unconditional comparison on that perimeter range.
\end{theorem}

\begin{lemma}[Stufler]\label{lem:finite-hull-comparison-input}
Let $\overline{\mathcal T}_m$ be the uniform simple rooted
$(m+1)$-vertex sphere with a uniform non-root target, and let
$\mathcal T_\infty^{(0)}$ be its infinite rooted counterpart.
For an admissible radius-$r$ cylinder hull $\tau$ in the source's
class $\mathbb C_{0,r}$, let $N(\tau)$ count its non-root vertices.
There is an absolute $C<\infty$ such that, for $r\geq1$ and
$m>N(\tau)$,
\[
 \PP[B_r^\bullet(\overline{\mathcal T}_m)=\tau]
 \leq C\left(\frac{m}{m-N(\tau)}\right)^{3/2}
       \PP[B_r^\bullet(\mathcal T_\infty^{(0)})=\tau].
\]
\end{lemma}

\subsection{Volume marks and the two-disk cover}

\begin{proposition}\label{prop:dart-volume-marks}
For a simple $k$-vertex sphere triangulation, give its graph edges
length $a>0$. Its uniform vertex probability and its uniform-dart-tail
probability have Prokhorov distance at most $a+2/(k-2)$ on the same
finite metric space.
For the uniform rooted law, any fixed number of independently
uniform darts, conditional on the unrooted embedded map, reroot that
same map with the exact original rooted marginal law. At the standard
scale their tails, jointly with any fixed number of independent
uniform vertex marks, converge in marked GHP law to conditionally
independent volume points of the same Brownian sphere. Its volume is
diffuse; distinct sampled points have positive limiting separation.
Fresh root-conditioned colorings and the original ordered distinct
uniform triple may be retained, without a joint-word claim.
\end{proposition}

\begin{proof}
Write $\mu$ for uniform vertex probability and $\xi$ for dart-tail
probability. For a vertex set $F$, let $N(F)$ be its closed graph
one-neighborhood. Every edge incident to $F$ has both endpoints in
$N(F)$. The induced simple planar graph has at most $3|N(F)|$ edges,
including when this set has fewer than three vertices. Euler's formula
therefore gives $\xi(F)\leq\frac{6|N(F)|}{6k-12} \leq\mu(N(F))+\frac2{k-2}.$ Apply this to $V\setminus N(F)$, whose one-neighborhood avoids $F$,
to obtain $\mu(F)\leq\xi(N(F))+\frac2k.$ For every $\varepsilon>a+2/(k-2)$ these are the two Prokhorov
inequalities, since $N(F)$ lies in the open $\varepsilon$-neighborhood
of $F$. Taking the infimum proves the deterministic assertion.

Fix the unrooted oriented embedded map. Its orientation-preserving
automorphism group acts freely on darts: fixing a dart fixes its
incident flags and their rotations, then propagates across the connected
map. Thus all dart orbits have the same cardinality. A physical uniform
dart gives precisely the original conditional uniform rooted class.
This proves exact rerooting on the same map, even with automorphisms. At the standard scale the deterministic Prokhorov bound tends to zero.
Take independent copies of a coupling of $\xi$ and $\mu$ conditional
on this map. A fixed number of dart tails can thereby be replaced by
independent uniform vertices with error tending to zero. In a common
GHP embedding, couple these vertices and any additional uniform marks
to independent volume points of the Brownian sphere, using
Theorem~\ref{thm:simple-ghp}. Sampling an ordered distinct triple
instead changes the law by at most $3/k$. The Brownian sphere volume
is diffuse, so finitely many limiting samples are distinct almost
surely and have positive minimum pairwise distance. Applying the
prescribed root-coloring kernel after rerooting preserves each marginal.
Proposition~\ref{prop:finite-model-transfer} gives the same intrinsic
conclusions for the lifted unrooted laws.
\end{proof}

\begin{definition}\label{def:ordinary-observation-reference}
For $p\geq3$ let $\mathsf Q_p$ be the following marked ordinary
critical simple Boltzmann polygon law. A polygon with $A$ strictly
interior vertices has weight $(27/256)^A/Z(p)$.
For $A<3$ return a cemetery value. Otherwise choose independently a
uniform directed edge with strictly interior tail and an ordered
uniform triple of distinct strictly interior vertices. Color its
dart tail white, head black and all other vertices independently
fair, including its boundary. Retain the directed polygon-boundary
root in addition to its marked interior-tail dart.
\end{definition}

\begin{lemma}\label{lem:sphere-topology-area}
Let $P_p(h)$ be the probability of $h$ strictly interior vertices in
an ordinary critical simple Boltzmann $p$-gon, $p\geq3$. There is an
absolute $C$ with $\sup_hP_p(h)\leq C/p^2$. For fixed positive compact
ranges $p/\sqrt N\in[a,b]$ and $h/N\in[u,v]$, there is $c>0$ such
that $P_p(h)\geq c/N$ for all sufficiently large $N$, uniformly in
the indicated integers.
\end{lemma}

\begin{proof}
Set $l=2p-3$ and $M=4h+l$. Theorem~\ref{thm:simple-enumeration} and
Setup~\ref{setup:stu-rooted-skeleton-source} give 
\[
P_p(h)=\frac{4p(p-2)(2p-3)}{3M(M-1)} \PP[\operatorname{Bin}(M,1/4)=h].
\]

For $h\geq p$, $h/M$ lies in $[1/6,1/4]$, and Stirling gives
\begin{gather*}
 cM^{-1/2}e^{-MI(h/M)}
 \leq\PP[\operatorname{Bin}(M,1/4)=h]
 \leq CM^{-1/2}e^{-MI(h/M)},\\
 I(x)=x\log(4x)+(1-x)\log\frac{4(1-x)}3.
\end{gather*}
Since $I(1/4)=I'(1/4)=0$ and $4\leq I''(x)=1/(x(1-x))\leq C$ on this interval, $P_p(h)\leq Cp^3h^{-5/2}\exp[-p^2/(48h)]\leq Cp^{-2}.$ For $h<p$, we have $M\leq6p$
and $M/4-h=l/4\geq p/4$. Exponential tilting gives tail $e^{-2z^2/M}$ at deviation $z$,
because the tilted Bernoulli variance is at most $1/4$. This bounds
that part of $P_p(h)$ by $Cp e^{-p/48}\leq Cp^{-2}$. In compact macroscopic ranges, eventually
$h\geq p$ and $MI(h/M)\leq Cp^2/h$ is bounded; lower Stirling gives $P_p(h)\geq cp^3h^{-5/2}\geq c/N$.
\end{proof}

\begin{lemma}\label{lem:sphere-topology-small-hulls}
Let finite connected graphs with metrics $d_j=b_jd_{\rm gr}$,
$b_j\to0$, converge in GH to a compact geodesic space $X$ such that
$X\setminus\{x\}$ is connected for every $x$. For a closed vertex
ball of radius $u$, define the depth of a complementary graph
component as its maximum distance from the ball. Let $\Delta_j(u)$
be the maximum, over all centers and distinct complementary components,
of the smaller of their two depths, with value zero when there are
fewer than two components. Then $\Delta_j(u_j)\to0$ for every
$u_j\downarrow0$.
\end{lemma}

This controls all centers simultaneously.

\begin{proof}
Otherwise two components have depths at least $\varepsilon>0$ along
a subsequence. Split the complement of the selected ball into one
such component and all the others. No edge joins the two parts.
In a common compact realization take Hausdorff limits of each part
with the ball adjoined. The ball converges to a point $x$. The two
limits cover $X$ and each has a point at distance at least $\varepsilon$
from $x$. They intersect only at $x$: if vertices in different parts
converged to the same other point, a shortest graph path of vanishing
scaled length between them would have to cross the ball, a contradiction.
Deleting $x$ therefore disconnects $X$.
\end{proof}

\begin{theorem}\label{thm:actual-two-disk-cover}
On a uniform rooted simple $k$-vertex sphere, sample two auxiliary
uniform darts independently of the root dart and of the ordered
uniform normalization triple, and use the root tail as target.
For every $\eta>0$ there are deterministic $t,s>0$, $0<a<b<\infty$
and $K<\infty$ such that the facial hulls at radius
$2\lfloor t k^{1/4}\rfloor$ around the two auxiliary dart tails,
toward that target, have exterior original-face disks $X_i$ with the
following assertions outside an event of limiting probability at most
$\eta$. The disks are simple-boundary submaps of the same sphere;
their union covers every face, edge and vertex; and every vertex is
strictly inside at least one $X_i$ with boundary depth at least
$s k^{1/4}$. The root endpoints, designated root face and normalization
triple lie in both disks.

For each disk there is a companion annular slot selected from its
layer skeleton alone, and an observation retaining the fully filled
inner hull, annular skeleton and every other slot. It retains only
the facts that the unobserved root tail and triple lie strictly
inside $X_i$; their positions, $X_i$, the companion filling
and the other auxiliary dart remain hidden. On its OWN measurable
good event the two unobserved perimeters lie in
$[a\sqrt{k},b\sqrt{k}]$, at least $(k-1)/2$ vertices remain unobserved,
and the conditional law of the fully marked, inherited-colored $X_i$
is dominated by $K\mathsf Q_{p_i}$.
Use cemetery observations on failure. Each disk is compared under its own observation law in the joint
sphere construction. Fresh monochromatic auxiliary percolation may be attached
only after forgetting inherited colors, by the same ordinary kernel.
\end{theorem}

\begin{proof}

\emph{A large companion without observing its filling.}
Use the genuine simple cylinder of
Setups~\ref{setup:facial-hull-skeleton} and
\ref{setup:stu-rooted-skeleton-source}. Its positive-child slots are
ordinary simple polygons without further constraints. Their product
law is Lemma~\ref{lem:stu-slot-factorization-source}, from
\cite[Corollary~4.12 and (4.21)]{stufler2022}. In the infinite map, Theorem~\ref{thm:skeleton-estimates-input}, or
\cite[Lemma~4.13]{stufler2022}, puts both perimeters at radii $r,2r$
in $I_r$ with arbitrarily small error if $\alpha$ is small. Indeed
the lower-tail bounds follow by summing the atom bounds over the
first $\alpha r^2$ integers, and the upper tails are bounded by
$C_0e^{-1/(5\alpha)}$ and $C_0e^{-1/(20\alpha)}$. For integer $L$ put $g_L(z)=\sum_{h=0}^L\theta(h)z^h$ and $x_j=1-g_L^{(j)}(1)$. For $q$ trees, the chance
all offspring through generation $r$ are at most $L$ is $(1-x_r)^q$.
The tail gives $\sum_{h=L+1}^{2L}\theta(h)\geq cL^{-3/2}$. For fixed small $\beta>0$ and $0\leq x\leq\beta/L$,
Theorem~\ref{thm:skeleton-slot-input} gives $1-g_L(1-x)\geq x-2x^{3/2}+cL^{-3/2}/4 \geq x+cL^{-3/2}/8.$ Increasing iterates
$x_j$ thus satisfy $x_j\geq\beta/L$ for $j\geq C\sqrt L$. Take $L=\lfloor\delta r^2\rfloor$ with $\delta$ small and
$q\geq\alpha r^2$ to bound that chance by $\exp(-\beta\alpha/\delta)$. Conversely, expected population
through these generations is $qr$; for $q\leq\alpha^{-1}r^2$, the chance of offspring
above $Dr^2$ is at most $C\alpha^{-1}D^{-3/2}$.

Both events are rotation invariant. Apply the unconditional rotated
forest comparison in Theorem~\ref{thm:skeleton-estimates-input},
namely \cite[Proposition~4.14]{stufler2022}, to both bounds on the
compact perimeter range. Choosing $\delta$ small and $D$ large after
$\alpha$, we obtain a skeleton event $J_r$ of arbitrarily high
probability on which both perimeters and the largest slot perimeter
are between positive fixed multiples of $r^2$. Select the first slot
above the lower threshold in the canonical rooted forest order. This
selection observes no filling. We have not conditioned the forest
comparison on its two perimeters. \emph{The finite dart-target comparison.}
For a full hull $\tau$ set $h=k-1-N(\tau)$ and exterior perimeter $p$. For a polygon
$M$ write $W(M)=\sum_{v\text{ strictly interior}}\deg_M(v)$. Counting exterior target darts gives the exact ratio
to uniform-nonroot-vertex targeting as $\frac{(k-1)\EE_{h,p}W(M)}{(6k-12)h}.$ Euler gives $W(M)\leq6h+4p-6$; on $N(\tau)\leq(k-1)/2$,
$h\geq(k-1)/2$ and $p\leq N(\tau)$ bound the ratio by three. Combine exact rerooting
(Proposition~\ref{prop:dart-volume-marks}) with
Lemma~\ref{lem:finite-hull-comparison-input}
\cite[Lemma~9.1]{stufler2022}. The truncated full-hull law, including
half-area hulls whose skeleton fails $J_r$, is bounded by a constant
times the infinite law before the companion is hidden.

\emph{Small disjoint hulls give an all-vertex deep cover.}
Temporarily use $d_k=k^{-1/4}d_{\rm gr}$. The Brownian sphere is a
compact geodesic sphere with diffuse volume. GHP convergence and
Lemma~\ref{lem:sphere-topology-small-hulls} imply, for $h,z>0$,
\[
 \lim_{t\downarrow0}\limsup_k\PP[\Delta_k(2t)>h]=0,
 \qquad
 \lim_{u\downarrow0}\limsup_k
 \PP[\max_v\mu_k(B_{d_k}(v,u))>z]=0.
\]
For the first claim, a failing sequence of radii and sizes contradicts
the deterministic lemma on an almost surely convergent GHP realization.
For the second, shrinking balls with mass bounded below would, by
compactness of their centers, give an atom in the limit. Prokhorov
inequalities in common embeddings transfer this assertion, enlarging
radii by the embedding errors.

Put $R=2r$. Facial-ball vertices have distance at most $R$. Paths
outside the closed radius-$R$ ball cannot cross it: a triangle next
to an outside edge has third-corner distance at least $R$, whereas
an included face has a corner below $R$. A filled vertex outside
the ball therefore lies in a component different from the target's.
For target distance above $k^{-1/4}R+\Delta_k(k^{-1/4}R)$, that component has depth above $\Delta_k$
and the others depth at most $\Delta_k$, giving $V(H_R)\subset B_{d_k}(o_i,k^{-1/4}R+\Delta_k(k^{-1/4}R)).$
By Proposition~\ref{prop:dart-volume-marks}, choose $h>0$ with all three
dart tails separated by more than $h$ at high limiting probability,
then take $t$ small. Both hulls have radius below $h/8$ and mass
below any prescribed $z>0$, are disjoint and separated by $3h/4$.
The root tail stays far from them; its head and designated face are
within one edge. Normalization marks hit the hulls with probability
at most $6z$, also without replacement.

The two exteriors cover every original face, edge and vertex. For any
vertex, its distance from one of the hulls is at least $3h/8$.
It is strictly inside that exterior with at least this ambient boundary
depth, and therefore at least this intrinsic depth. Take $s=h/4$ to
absorb rounding and the root-face error. Taking $z<1/3$ ensures both
full hulls have at most half the vertices. The preceding finite
comparison makes the two additional skeleton failures small. Allocate
the finitely many errors to have total at most $\eta$.

\emph{The own-observation density.}
Erase the companion $Y_i$ and exterior $X_i$. Keep the filled inner
hull, annular skeleton and all other slots. Record only that the root
tail and normalization triple lie strictly inside $X_i$; hide their
positions and the other auxiliary dart. If $B_i$ is the number of
observed vertices counted once, the remaining areas satisfy $\operatorname{Inn}(X_i)+\operatorname{Inn}(Y_i)=N_i=k-B_i.$ The own good event requires $N_i\geq(k-1)/2$ and the skeleton
perimeter bounds. It does not retain the realized companion area
or impose the full-hull half-area event on this coarser observation.
Both perimeters are in $[a\sqrt k,b\sqrt k]$, since
$r=\lfloor tk^{1/4}\rfloor$. The target count of Lemma~\ref{lem:stu-target-completion-source}
\cite[(9.2)]{stufler2022} acquires factor $W(M)(\mathfrak a(M))_3$ for the root dart and
ordered triple, where $\mathfrak a(M)=\operatorname{Inn}(M)$ and $(h)_3=h(h-1)(h-2)$. Fixed sphere dart and triple
denominators cancel under the recorded memberships. For independent
ordinary polygons $X,Y$ of the two perimeters and $N=N_i$, the exterior
density against ordinary $X$ is
\begin{equation}\label{eq:sphere-topology-own-density}
 \frac{W(M)(\mathfrak a(M))_3\PP[\mathfrak a(Y)=N-\mathfrak a(M)]}
 {\EE[W(X)(\mathfrak a(X))_3\mathbf1_{\{\mathfrak a(X)+\mathfrak a(Y)=N\}}]}.
\end{equation}
It vanishes off $3\leq \mathfrak a(M)\leq N$. On that support, $W(M)\leq6N+4p_i-6$, $(\mathfrak a(M))_3\leq N^3$ and the area-atom
bound for $Y$ by $C/N$ give numerator at most $CN^3$. In the denominator,
sum over $N/3\leq h\leq N/2$: at least $N/12$ integers, each with two area probabilities
at least $c/N$ and factors $W(X)\geq h$, $(h)_3\geq cN^3$. The denominator is at least
$cN^3$, proving the uniform bound $K$ on
\eqref{eq:sphere-topology-own-density}.

Given the polygon, the dart and triple are independent uniform choices
as in Definition~\ref{def:ordinary-observation-reference}. The inherited
colors use the same conditional fair-color kernel, with root endpoints
fixed. Applying these kernels gives $K\mathsf Q_{p_i}$ domination.
All failures use cemetery observations. After forgetting inherited
colors, a common fresh monochromatic kernel also preserves the bound.
Each calculation uses the observation law of the disk being
compared, and the two estimates combine by a union bound.
\end{proof}

\subsection{Normalization and annular estimates}

\begin{lemma}\label{lem:sphere-topology-normalization}
Two proper sphere packings of a finite simple sphere triangulation
realizing the same orientation differ by a M\"obius transformation.
Consequently, under any of the three finite map laws, every measurable
normalized output has $m_f\to0$ and $H_f\to0$ in probability.
\end{lemma}

\begin{proof}
Normalize a facial triple in each packing to the same mutually tangent
plane disks, with all others in their bounded gap. Send one contact
to infinity, match the parallel lines and third circle, then undo the
map. At a vertex of maximal radius ratio, all neighbor-to-central
ratios can only decrease. The angle formula
$\sin^2(\vartheta/2) =\frac{r_1r_2}{(r+r_1)(r+r_2)}.$
is strictly increasing in both ratios. Since both angle sums are $2\pi$,
every neighbor attains the same maximum; propagation to the fixed
boundary excludes a maximum above one. Reverse the comparison to
exclude a minimum below one. Radii agree, and oriented center triangles
then agree by their side lengths.

Use a measurable normalized packing from Proposition~\ref{prop:center-density}
as reference, with mesh tending to zero. A second normalized packing
is its M\"obius image, possibly followed by a reflection. The preimages
of the three fixed $a_i$ belong to the three reference marked disks,
so their distances from $a_i$ are at most the reference mesh. The
M\"obius map determined by these preimages and $a_i$ converges uniformly
to the identity as this mesh tends to zero. This follows, for example,
from the explicit fractional-linear map determined by three distinct
points; their limiting triple has no collisions. Reflections preserve
mesh. Thus the second mesh also tends to zero. The deterministic
cap bound in Proposition~\ref{prop:center-density} gives $H_f\to0$.
\end{proof}

\begin{definition}\label{def:sphere-topology-union-family}
For a nonempty vertex set $F$ avoiding $z_i,z_j$, put $\Fam_T(F;i,j)=\bigcup_{v\in F}\Fam_T(v;i,j).$ Its extremal length uses one weight and one infimum over this entire
union, with vertex-set lengths as in Definition~\ref{def:vel}.
\end{definition}

\begin{lemma}\label{lem:sphere-topology-set-capacity}
For a normalized sphere packing and a nonempty graph-connected set
$F$ avoiding $z_i,z_j$, there is a universal function $\omega$ with
$\omega(q)\to0$ as $q\to\infty$ such that $\diam\{c_f(v):v\in F\} \leq\omega\bigl(\VEL_T(\Fam_T(F;i,j))\bigr).$ \end{lemma}

\begin{proof}
Put $K_F=\bigcup_{v\in F}D_v$. For distinct
$x,y\in\SSph$, there is a round circle strictly separating both
$a_i,a_j$ and $x,y$. To verify this, one of the chord pairings
$([a_i,x],[a_j,y])$, $([a_i,y],[a_j,x])$ consists of disjoint compact
segments. For four distinct coplanar points only the diagonal pairing
of the cyclic quadrilateral intersects; for noncoplanar points neither
does. Coincidences are handled by placing identical points on the
same side, using strict convexity of the unit sphere. A strictly
separating plane between the disjoint segments gives the circle.

For a circle center $o$, take the overlap of the radial intervals
between $a_i,a_j$ and between $x,y$. Its length is a continuous function
of $o,x,y$. Maximizing over $o$ and minimizing over
$\SphDist(x,y)\geq\varepsilon$ gives a positive number
$\delta(\varepsilon)$ by compactness and the preceding separation.
It can be chosen nondecreasing in $\varepsilon$. If
$\diam K_F\geq\varepsilon$, connectedness of $K_F$ implies that
every circle in an interval of levels of length at least
$\delta(\varepsilon)$ both meets $K_F$ and separates $a_i,a_j$. At every regular level, read the packing disks visited by that circle.
Successive different visited disks are adjacent across a triangular
gap, hence tangent. Starting at a visited $F$-disk gives either a
path to a puncture disk or a closed generator walk avoiding both
punctures: deform the circle through the visited disks and gaps,
keeping the puncture points in their unvisited disk interiors.
Its vertex set is contained in the visited disks. The finitely many
tangent or contact levels can be discarded. For any weight $m$ with squared mass $E$ and infimal union length
$L$, integration over these circles gives
\[
 \delta(\varepsilon)L\leq2\sum_v m(v)r_v
 \leq2\sqrt E\Bigl(\sum_vr_v^2\Bigr)^{1/2}\leq2\pi\sqrt E.
\]
The last inequality follows from
$\area(D_v)=4\pi\sin^2(r_v/2)\geq4r_v^2/\pi$ and disjoint
interiors. Thus the union VEL is at most
$4\pi^2/\delta(\varepsilon)^2$. Its contrapositive supplies
$\omega(q)\to0$ and bounds the disk centers, which lie in $K_F$.
\end{proof}

\begin{lemma}\label{lem:sphere-topology-native-annuli}
Fix a compact positive range of scaled ordinary-disk perimeters.
Given depth $s>0$, outer radius $D>0$, integer $h\geq1$ and tolerance
$\varepsilon>0$, finitely many deterministic disk recipes and a
deterministic $r>0$ can be chosen so that, with limiting failure
probability at most $\varepsilon$, every parent vertex of depth at
least $s$ has a certified analytic fan chart containing its entire
radius-$r$ metric ball with complete stars. All these ball vertices
have chart centers of modulus less than $2^{-h-6}$. All old chart
vertices lie within distance $D$ of the center vertex. The chart
carrier contains $B(0,3/4)$, its boundary centers have modulus greater
than $3/4$, and its mesh is less than $2^{-h-4}$.
There is one weight, extended by zero off the chart, of squared mass
at most $81/(2h)$ and length at least one on every walk from any
vertex of this ball to the chart boundary. All bounds are uniform
on the stated perimeter range.
\end{lemma}

This is the whole-ball annulus needed on the sphere.

\begin{proof}
In a selected component with coordinate $q$ of
Definition~\ref{def:native-metric-recipe}, enumerate rational disks
$B(z,R)$ with $|z|+4R<1$. Put $\epsilon=2^{-h-12}$, and use inner
and outer cutoffs which are one on $B(z,\epsilon R)$ and $B(z,2R)$,
respectively, and vanish outside $B(z,2\epsilon R)$ and $B(z,4R)$.
Extend them by zero off their buffered window. Use the same component
selector and guards for each recipe.

Rational windows and independent selectors cover every interior point.
A compact interior neighborhood avoids the loop's initial and final
pieces for a suitable rational buffer and lies in an open range
component. Each component has positive area, so independent whole-window
selectors hit all of the countably many components almost surely.
The metric induces the disk topology; rational coordinate disks
therefore have arbitrarily small metric diameter. Inner plateaus
with outer-support diameter below $D/8$ cover the entire interior,
including seams and multiple-visit points.

Depth-$s/2$ compactness and deterministic quantiles give a finite prefix
with failure at most $\varepsilon/4$. Proposition~\ref{prop:all-visit-atlas} supplies
$r>0$, with failure at most $\varepsilon/4$, controlling all visits in radius-$r$
balls. Use the face search and metric charts with slow collar $a_m$:
retain anchors in $B(z,R-5a_m)$ and their corner stars, bound selected anchors
and corners in $B(z,R+6a_m)$ with error $a_m$, and require winding near $\partial B(z,R)$.
A fixed analytic collar separates the inner disk from its outside
witness before $a_m$ decreases, giving joint success under reference
transfer. The all-visit bound retains every incident face and complete
star of each ball, with representative label in $B(z,2\epsilon R+o(1))$ and center
inside $2\epsilon+o(1)<2^{-h-6}$.

The guard records all chart vertices, incident faces, corners and
endpoint competitors on the same window, within $B(z,R+o(1))$ where its cutoff
is one. Uniform convergence and the all-visit bound put them in
diameter below $D/4$ with high probability. Discard charts failing the
finite star, label or diameter tests. Covering indices survive,
and their old vertices lie within $D$ of their chosen ball centers.
Mesh and boundary-circle convergence give the $3/4$ carrier tests,
also by Lemma~\ref{lem:source-compact-inversion}. These tests use
the same joint disk realization and conditional kernel.

For $j=1,\ldots,h$ set $s_j=2^{-j-1}$ and assign $w_j(v)=\diam(D_v)/s_j$ to disks meeting $s_j\leq|z|\leq2s_j$, zero otherwise.
Every exiting center-edge walk covers this radial interval, as do
its distinct disks, since tangency segments stay in their endpoint
disks. Its vertex-set $w_j$-length is at least one. Disjoint interiors
and $e<s_j/4$ give $E_j=\sum_vw_j(v)^2\leq4(2+e/s_j)^2\leq81/4.$. Same-parity annuli have disjoint supports.
Choose parity $P$ maximizing $L=\sum_{j\in P}E_j^{-1}$; then $L\geq2h/81$, and $w=L^{-1}\sum_{j\in P}w_j/E_j$ has squared
mass $L^{-1}\leq81/(2h)$ and length at least one for every exit from every base. The finite-list theorem and all-visit convergence prove this for
every convergent positive perimeter ratio. Uniformity on compact
ratio ranges follows by contradiction: failing longer prefixes and
smaller radii select a perimeter sequence with a convergent ratio
subsequence, contradicting its fixed successful prefix and radius
by monotonicity. Set $m(p)=\lfloor2\log_2p\rfloor$ to cover every integer perimeter with ratio
in $[1,\sqrt2]$. Converting between original and perimeter units changes
only $s,D,r$ by bounded factors.
\end{proof}

\subsection{Compactness of the metric and packing data}

\begin{lemma}\label{lem:sphere-topology-decorated-compactness}
Suppose the vertex metric probability spaces converge in GHP
to the Brownian sphere, $m_f\to0$ in probability, and $B_f$ converges
as a modulus. Then the spaces with their packing-center maps and any
fixed number of retained marks are tight. Every subsequential limit
has a genuine Brownian-sphere metric $d$ and a continuous surjection
$\Phi$ to $\SSph$, and the original graph distances and center maps
converge uniformly along common correspondences. Every fiber of
$\Phi$ is connected. If every such limit is injective almost surely,
then $A_f$ converges as a modulus.
\end{lemma}

\begin{proof}
Equip the vertices with $D_f(u,v)=\FaceMetric(u,v)+\SphDist(c_f(u),c_f(v)).$; the center map is $1$-Lipschitz for
$D_f$. On $B_f(s)\leq r/2$ with $s<r/2$, a radius-$s$ net for $\FaceMetric$ is a radius-$r$
net for $D_f$. Intrinsic GHP tightness and the probability modulus
therefore give tight $D_f$ covering numbers; diameters are bounded
by intrinsic diameter plus $\pi$. Choose net bounds at countably
many radii with summable errors. Diagonal limits of finite nets,
masses and compact-target images give decorated compactness;
Lipschitz continuity extends the limiting map uniformly along
correspondences. Gluing common embeddings with summable errors
gives a complete separable realization and an almost sure joint
limit $(K,D,\nu,\Phi)$, retaining $m_f\to0$, outputs and finite marks.

Set $d(x,y)=D(x,y)-\SphDist(\Phi(x),\Phi(y)).$; the axioms of a continuous pseudometric pass from $\FaceMetric$
along the common correspondences. For $s,e>0$ the existence of a pair
with $d(x,y)<s$ and $\SphDist(\Phi(x),\Phi(y))>e$ is open; Portmanteau bounds its probability by $\liminf_f\PP[B_f(s)>e]$.
A distinct pair with $d=0$ has $\SphDist(\Phi(x),\Phi(y))=D(x,y)>0$. Send $s\downarrow0$, then take rational
$e>0$ to exclude all such pairs. Thus $d$ is a metric. Since $d\leq D$,
the compact-to-Hausdorff identity identifies the $d$ and $D$
topologies. Correspondences preserve original distances uniformly
and measures converge for $d$. The intrinsic limit identifies $(K,d,\nu)$
as the Brownian sphere; center density makes $\Phi$ onto. To prove fiber connectedness, replace contact spokes by radial
geodesics. For $m_f<\pi/12$ this preserves the triangulation, with face
diameters at most $3m_f$ by Proposition~\ref{prop:center-density}.
A perturbed path in a radius-$r+m_f$ cap between centers in its
radius-$r$ subcap crosses adjacent faces, giving a graph path with
centers within $r+4m_f$. Approximate two points in one limiting fiber
and let $r\to0$ with their center errors. Hausdorff limits of these paths
stay in the fiber and contain both points. Their $D_f$ steps are at
most $\FaceScale+m_f\to0$, so a positive-gap compact separation is impossible.
Fibers are connected. Closedness then makes inverse images of
connected target sets connected, including complements of fibers.

Finally, failure of $A_f$ selects $t_j\downarrow0$, $f_j\to\infty$
and a measurable pair whose center distance is at most $t_j$ and
whose graph distance is greater than a fixed $e>0$, on events of
probability at least a fixed $q>0$. Retain the pair and the event
indicator in the compactness extraction. On its limiting event the
pair has the same image but distance at least $e$. This contradicts
almost sure injectivity of every decorated limit.
\end{proof}

\begin{lemma}\label{lem:sphere-topology-deep-inclusions}
Let original-face simple disk submaps $S_j$ of graph spheres $C_j$
carry the same vanishing edge scale. Suppose their independently
decorated ordinary parents, their boundaries, and the spheres converge
jointly in compact metric realizations, and the maximum parent distance
to the retained disk core tends to zero. Then the common old-vertex
inclusions have limiting $1$-Lipschitz maps $I:Y\to K$. For every
$y\in Y$ of boundary depth $t>0$, $I$ is an isometry on its
radius-$t/10$ disk ball, the image of that ball is open, and the
image contains the radius-$t/20$ sphere ball about $I(y)$.
\end{lemma}

The conclusion concerns short distances; an exterior may shorten
long distances between points of the disk.

\begin{proof}
Every parent attachment meets the core in the two endpoints of an
old edge. Project its internal vertices to the nearer endpoint,
breaking ties in a fixed order. Each parent edge then maps to an old
edge or a point, and old vertices are fixed. Indeed an edge with two
new endpoints stays in one attachment, while an edge to the core
meets one of its endpoints. The projection is graph nonexpanding;
its displacement tends to zero by the attachment-diameter assumption.
The old disk distances are unchanged in the parent: replace each
attachment excursion by its retained old edge or a constant walk.
Composition with the sphere inclusion is $1$-Lipschitz, and finite-net
extraction gives a limit $I$ on the compact disk.

Boundary distance for old disk vertices agrees intrinsically and
ambiently, since every exiting path first hits the boundary; these
depths converge with the boundary. Points in $B_Y(y,t/10)$ have separation
below $t/5$, while approximants have depth above $9t/10-o(1)$, so an ambient
shortest path cannot exit. Distances agree in the limit. For $x\in B_K(I(y),t/20)$,
approximate by sphere vertices and $y$ by old disk vertices. Their
short paths remain inside, giving a convergent disk subsequence and
a preimage in $B_Y(y,t/10)$. Repeat on smaller balls at each point to obtain
openness.
\end{proof}

\begin{lemma}\label{lem:sphere-topology-limit-charts}
Let $(K,d,\nu,\Phi)$ be a decorated subsequential limit supplied by
Lemma~\ref{lem:sphere-topology-decorated-compactness}. For every
$\eta>0$ its law extends by two observed disks and their own joint disk data so that, with probability at least $1-\eta$, countably many
open local length-isometry charts cover every point of $K$.
Each chart comes from an interior original coordinate in one of these
disks. Its same finite packing carrier maps converge locally uniformly
to $\Phi\circ I\circ\psi^{-1}$, which is constant or a conformal
embedding, with the reversed-orientation alternative as appropriate.
The good disk marginals, with perimeter retained, are absolutely
continuous with respect to their own ordinary simple-core laws. The chart
inclusions have the finite no-exit and ball inclusions of
Lemma~\ref{lem:sphere-topology-deep-inclusions}.
\end{lemma}

At this stage $\Phi$ is the continuous coordinate map obtained
from decorated compactness.

\begin{proof}

\emph{Extraction over the fixed base law.}
Apply Theorem~\ref{thm:actual-two-disk-cover} along the specified
decorated subsequence. For each disk, forget inherited colors and
the interior dart; append independent AHS digons, fresh original
monochromatic-boundary percolation, clocks, selectors and the prescribed
conditional cone kernels. Identical kernels preserve its own
conditional domination. Set $k=v(f)$, $m=\lfloor\log_2 k\rfloor$, $\lambda_m=2^m$, $\delta_m=\sqrt{3/2}\lambda_m^{-1/4}$. Each good disk's
perimeter over $\sqrt{\lambda_m}$ lies in a positive compact range. Pass to a
subsequence with $\FaceScale/\delta_m\to\vartheta>0$. Ordinary joint disk and boundary tightness
is uniform there: otherwise a deterministic perimeter sequence with
convergent ratio contradicts the disk inputs. The AHS attachment
tail \cite[Proposition~7.6, Lemma~7.7 and Section~8.3]{albenque2020}
also makes the maximum scaled parent-to-core displacement vanish,
transferring through each disk's own marginal bound.

The good-disk law with perimeter is bounded by $K$ times the ordinary
mixture with the same perimeter marginal. Nonnegative bounded
continuous tests pass this to limits; deterministic convergent
perimeter sequences identify the ordinary conditional limit in each
mixture. Absolute continuity transfers probability-one conclusions.
Joint extraction retains both disks, the fixed sphere, cemetery
values, good and cover indicators, common vertices and boundaries.
Deep coverage has probability at least $1-\eta$. Scale core metrics by
$\vartheta$ and area by $\vartheta^4$. Lemma~\ref{lem:sphere-topology-deep-inclusions}
gives $I_i:Y_i\to K$. On coverage, every $x\in K$ is $I_i(y)$ for $y$ of uniformly
positive depth: approximate $x$ by vertices, choose a deep disk and
extract a fixed disk index. Compact disk/boundary convergence makes
this pathwise for all $x$. The all-point recipes give open local
isometries and shrunken ball inclusions. A separable-space diagonal
extraction retains the countable data and rational-tolerance errors.

\emph{Sphere refinements.}
For each observed disk insert its AHS digons in interior-side strips
and restore the original exterior, retaining the boundary-side edge
as old. This gives a loopless sphere with the same embedded simple
core. Apply Definition~\ref{def:core-fan} with the prescribed smaller
exterior labels. In every interior admissible chart, the window
already contains all competing edges and face anchors, so it gives
the same fan chart and complete ambient stars. Each disk uses its
own exterior completion. Pack the refined sphere by Theorem~\ref{thm:packing-existence}.
Proposition~\ref{prop:core-fan} restricts it to the original sphere;
Lemma~\ref{lem:sphere-topology-normalization} supplies one M\"obius
map and possible reflection making its core disks exactly the output
disks. Recompute centers. Refinement mesh is at most $3m_f$; the
three supported marks and cap argument of Proposition~\ref{prop:center-density}
also give vanishing gap mesh. Complete stars confine additional
restricted tangencies to boundary vertices. Short radial spokes
give the spherical center carrier.

Source canonical mesh vanishes and boundary disks touch the unit
circle. For recipe radius $R>0$ and corner error $h_m\to0$, every refined
edge has old anchors in one face, with normalized-label difference
at most $2h_m/R$. The centered old base has label modulus at most $h_m/R$.
Together with compact center comparison, these verify
Lemma~\ref{lem:source-compact-inversion}, giving carrier exhaustion,
boundary avoidance and compact label containment. Thus the source
hypotheses of Theorem~\ref{thm:unknown-target-rigidity} hold.

\emph{Identification of the center maps.}
For vertex $v$ let $v^\circ$ be its certified parent anchor and $v^*$ its
projected core endpoint. Their scaled metric separation vanishes,
with one extra edge for new fan vertices. Their centers coalesce
too: each off-core component lies in a core facial interstice with
corner $v^*$, and the face-cap estimate bounds its distance to that
corner center by a constant times $m_f$.

Retain all labels and visits. Guarded coordinates and the all-visit
estimate identify $v^\circ$ uniformly on compact coordinate disks:
representative visits are within one scaled edge plus curve error
of $v^\circ$, and inverse coordinates are uniformly continuous on a larger
compact. The limiting $I_i$ are exactly the retained $v^*$ inclusions.
Thus for $w(v)$ and $\beta<1$, $\sup_{|w(v)|\leq\beta} \SphDist\bigl(c_{\CoreFan}(v), \Phi(I_i(\psi^{-1}(w(v))))\bigr)\longrightarrow0.$.
Compact inversion, uniform label/center agreement and vanishing target
faces extend this to carriers. Match sectors, centers and contacts
and fill gaps to obtain homeomorphisms with limit $\Phi\circ I_i\circ\psi^{-1}$.
Apply Theorem~\ref{thm:unknown-target-rigidity} on each connected chart.
The sphere comparison uses common old vertices and finite no-exit
neighborhoods; Proposition~\ref{prop:completion-germs} retains uniform
truncated distances for every compatible exterior, including new-vertex
anchor errors. Ordinary probability laws are assigned to the observed
disks through their own marginals.
\end{proof}

\subsection{The two uniform moduli}

\begin{theorem}\label{thm:sphere-moduli}
For any measurable normalized outputs under each of the three finite
map laws, both $A_f$ and $B_f$ converge as moduli in
Definition~\ref{def:two-moduli}. Decorated subsequences retaining
the intrinsic spaces, their vertex probability, their three marks
and their packing-center maps are tight. Every such limit is
$(K,d,\nu,\Phi)$, where $(K,d,\nu)$ is the standard Brownian sphere
and $\Phi:K\to\SSph$ is a homeomorphism. The retained center maps
converge uniformly along the metric correspondences, and the marked
points $x_i$ satisfy $\Phi(x_i)=a_i$.
\end{theorem}

\begin{proof}

\emph{The forward modulus.}
Use the rooted law, $\sigma_k=k^{-1/4}$ and $k=v(f)$. For tolerance $\beta>0$, marked GHP
convergence gives $d_0>0$ such that minimum mark separation in $\sigma_k$
units exceeds $d_0$ except with limiting probability $\beta$.
The two-disk cover has depth $s_0$ everywhere and a positive compact
perimeter range, with failure at most $\beta$. Adjoin fresh ordinary
kernels to each disk; its own domination constant is $K$.
For perimeter units $b_p=\sqrt{3/2}\,p^{-1/2}$, ratios $b_p/\sigma_k$ lie between $c_->0$ and $c_+<\infty$.
Fix integer $h$. Apply Lemma~\ref{lem:sphere-topology-native-annuli}
at depth $c_-s_0$, outer radius $D$ with $2D/c_-<d_0$ and tolerance $\beta/(2K)$.
It gives deterministic $r_{\rm disk}>0$ uniformly over observed perimeters.
Apply each marginal domination to its own failure, then take their
union, of limiting probability at most $\beta$.

Choose $r_0<\min(s_0/4,r_{\rm disk}/c_+)$. For any $x$ select a disk of depth $s_0$. Ambient paths
of $\sigma_k$-length at most $r_0$ stay inside, so $F_x=B_{\sigma_kd_{\rm gr}}(x,r_0)$ is its intrinsic
disk ball, retained with every star in the chart. All old chart
vertices are within $D/c_-$ of $x$. By the choice of $D$ and mark
separation, the closed chart contains at most one mark; use the
other two as punctures. In the legal sphere fan, the old sphere is the unsubdivided subgraph
on selected endpoint-class edges. One weight from
Lemma~\ref{lem:sphere-topology-native-annuli} works for every base
in $F_x$: paths to punctures exit, and generator loops exit because
the chart disk is puncture-free. Hence $\VEL_{\CoreFan}(\Fam_{\CoreFan}(F_x;i,j))\geq2h/81.$. Restrict the weight
to the core; walk lengths are preserved and mass decreases.
Its mass is positive, since a core path to a puncture has length
at least one. Proposition~\ref{prop:pointwise-transfer} therefore
gives $\VEL_{\FaceMap}(\Fam_{\FaceMap}(F_x;i,j))\geq2h/81$ simultaneously for every $x$.

Set capacity bounds the center diameter of $F_x$ by $\omega(2h/81)$. Choose
$h$ to make it below a prescribed error. For all $r\leq r_0$ it holds
at every center with limiting failure at most $3\beta$; let $\beta$ vanish.
Since $\frac{\FaceScale}{\sigma_k} =(3/2)^{1/4}(k/f)^{1/4}\longrightarrow(3/4)^{1/4},$, a fixed radius change gives $B_f$ at face scale.
Normalization gives vanishing mesh for every measurable output;
identical kernels and Proposition~\ref{prop:finite-model-transfer}
transfer the bounds to both unrooted laws.
\emph{Local noncollapse.} Decorated compactness gives tightness and
a continuous surjection $\Phi$ from every limiting Brownian sphere.
Fix its law and $\eta>0$. The chart lemma extends this same law to
probability at least $1-\eta$ with a connected open cover everywhere.
On each chart $\Phi$ is constant or an open embedding into $\SSph$.

A constant chart forces every overlapping chart to be constant with
the same value, since an open overlap has at least two points.
The overlap graph is connected, or its component unions would
separate the sphere. Thus a constant chart would make $\Phi$ globally
constant, contradicting surjectivity. Every chart is an embedding,
so $\Phi$ is a local homeomorphism. Fibers are compact discrete sets,
hence finite. Choose disjoint inverse neighborhoods over a point;
the compact complement's image avoids it. Shrinking the target
neighborhood therefore makes it evenly covered. A connected covering
of the simply connected sphere has one sheet by path and homotopy
lifting. Hence $\Phi$ is a homeomorphism on this event. The fixed
base law gives noninjectivity probability at most $\eta$ for every
$\eta>0$, thus zero.

\emph{The inverse modulus and marks.}
Every decorated limit is injective. The last assertion of
Lemma~\ref{lem:sphere-topology-decorated-compactness} proves $A_f$,
and that lemma retains both graph distances and maps on the same
correspondences. Finally
$\SphDist(c_f(U_{f,i}),a_i)\leq m_f\to0$, since the marked disk
contains $a_i$. Retaining the marks gives $\Phi(x_i)=a_i$.
\end{proof}

\begin{proposition}\label{prop:actual-local-atlas}
Fix a decorated limit in Theorem~\ref{thm:sphere-moduli} and
$\eta>0$. Its law has an extension by observed disks and
their own original decorations, with an event of probability at least
$1-\eta$ on which a measurable countable family of charts covers
every point of $K$. A chart is a local length-isometry homeomorphism
$e:W\to O\subset K$, with $W$ open in the interior of a original
Brownian disk in sphere metric units and $O$ open in $K$.
Each good disk marginal, conditional on its retained perimeter, is
absolutely continuous with respect to its OWN ordinary core disk
law. The charts are considered under the joint disk law just described.

The inclusions retain common old vertices and finite neighborhoods
with positive scaled disk-boundary depth. If a disk point has depth
$t>0$, one can shrink its chart so that it is an isometry on its
radius-$t/10$ disk ball and its open image contains the radius-$t/20$
sphere ball. The same finite packing carriers converge locally
uniformly to $\Phi\circ e\circ\psi^{-1}$ in original coordinates.
All statements retain their joint joint disk data and finite labels.
The extension may depend on $\eta$, while the original decorated
limit marginal remains fixed.
\end{proposition}

\begin{proof}
Apply Lemma~\ref{lem:sphere-topology-limit-charts} over the specified
limit law; Theorem~\ref{thm:sphere-moduli} makes $\Phi$ a homeomorphism.
On the cover event, of probability at least $1-\eta$, every point has a positive-depth
disk preimage. Deep inclusions are local length-isometries throughout
disk interiors. From a countable topological base retain sets whose
closures lie in isometric metric balls. Their restrictions are open
homeomorphisms and form a measurable countable cover, with rational
coordinate subdisks and guards.

At depth $t$ the radius-$t/10$ disk ball maps isometrically onto an
open set containing the radius-$t/20$ sphere ball. Choose it as the
chart and retain smaller coordinate subcharts for carrier convergence.
Finite no-exit neighborhoods, common vertices, guards and
Proposition~\ref{prop:completion-germs} preserve all comparisons and
labels. Carrier convergence is $\Phi\circ e\circ\psi^{-1}$ on those subcharts.
The extraction retains each ordinary conditional marginal and the
joint disk data, extending the original decorated law throughout.
The extension and cover event depend on $\eta$.
\end{proof}

\section{Local conformal structure from the metric and area}\label{sec:12-local-recovery}

We retain $\gam=\sqrt{8/3}$ and the consistent metric--area
normalization of Setup~\ref{setup:face-model}. We prove that a given
area-preserving local length isometry preserves the conformal structure,
even when the surfaces and the map are arbitrarily correlated.
The approximation we use is conditional on each entire Poisson
environment.

For a locally finite set $\mathcal P$ in a metric surface $(X,d)$,
the closed Voronoi cell of a nucleus $p\in\mathcal P$ is $H_p=\{x\in X:d(x,p)\leq d(x,q)\text{ for every }q\in\mathcal P\}.$ All cells and adjacency lists below refer to the diagram in the entire
surface. Curves are viewed modulo increasing time reparameterization;
their order and endpoints are retained.

\subsection{Poisson--Voronoi approximation}

\begin{theorem}[Gwynne--Miller--Sheffield]\label{thm:voronoi-input}
In canonical conformal coordinates, take a standard
$\sqrt{8/3}$-LQG sphere, disk of fixed boundary length or fixed
boundary length and area, an $\alpha$-quantum cone or wedge with
$\alpha<\Qfield$. Put Poisson nuclei of intensity $\lambda\mu$
in its canonical area, and join two nuclei when their closed metric
Voronoi cells intersect along their boundaries.
Conditional on the field AND the nuclei, the embedded simple random
walk converges in probability, as $\lambda\to\infty$, to planar
Brownian motion modulo time parameterization, uniformly over starting
points in every compact subset. Walks in disks and wedges are stopped
at the physical boundary. Linear interpolation may be replaced by
metric geodesics. The complete cells meeting a fixed interior compact
set have vanishing metric and Euclidean mesh; each is geodesically
star shaped about its nucleus.
\end{theorem}

The conditional law here fixes both the field and the nuclei.
The uniformity in the starting point is part of
\cite[Theorem~3.3]{gwynne2020b}. The paragraph following that
theorem permits geodesic interpolation, and
\cite[Lemmas~A.2--A.3]{gwynne2020b} give the complete-cell assertions.
Adjacency includes a contact at a single boundary point.

We first record why this approximation can be compared on an open
overlap without identifying distances through its exterior.

\begin{lemma}\label{lem:local-recovery-full-neighbors}
Let $(X_i,d_i)$, $i=1,2$, be proper geodesic surfaces whose
metrics induce their surface topologies. Let
$\varphi:U_1\to U_2$ be a homeomorphism between open interior sets,
preserving internal length metrics on a neighborhood of each point.
For each positive integer $j$, let $\mathcal P_{i,j}$ be nonempty locally finite
nucleus sets whose restrictions to $U_i$ correspond under $\varphi$.
Assume that, on each surface, the maximum diameter of the complete
Voronoi cells meeting any compact interior set tends to zero as
$j\to\infty$.
Then for each compact $K\subset U_1$, for all sufficiently large $j$,
every cell with nucleus in $K$, its entire neighbor list, and its
neighbors' cells correspond under $\varphi$ to those on $X_2$.
\end{lemma}

The assertion compares the transition probabilities of simple random
walk, since its degree uses the entire neighbor list.

\begin{proof}

\emph{Short ambient distances.}
The map preserves lengths of compact paths in its domain. Indeed,
subdivide a path using a finite cover by neighborhoods on which the
internal metrics agree. Length computed in an open neighborhood is
the ambient length: for a rectifiable path the internal distance
between successive points is at most the intervening path length,
while it is at least the ambient distance. Taking partition suprema
proves equality. This also holds for nonrectifiable paths by the
partition definition of length. Additivity under subdivision and
the same argument for $\varphi^{-1}$ prove the claim. Consequently
internal length metrics agree on corresponding open subsets. Choose relatively compact open neighborhoods with $K\subset\intr A\subset A\subset W,\qquad \overline W\subset U_1,$ where $A$ is compact. The distances from $A$ to $X_1\setminus W$
and from $\varphi(A)$ to $X_2\setminus\varphi(W)$ are positive.
A geodesic starting in either compact set and shorter than its
buffer cannot leave the corresponding open neighborhood. Its
ambient distance equals the internal distance there. Path-length
preservation therefore identifies sufficiently short ambient
distances and metric balls in these compact neighborhoods. We may
insert further compact neighborhoods between $K$, $A$ and $W$.

\emph{Complete cells and contacts.}
Let $\delta_j$ be the larger of the cell meshes on $A$ and
$\varphi(A)$. It tends to zero. A cell rooted in $K$ has its whole
diameter bounded by $\delta_j$, so is contained in $\intr A$ for
large $j$. Any cell adjacent to it meets $A$ and also has diameter
at most $\delta_j$. Thus its nucleus and its whole cell remain in
the buffered neighborhood. The same holds on the second surface. At a point of $A$, its nearest-nucleus distance is at most
$\delta_j$: its cell meets $A$ and contains its own nucleus.
A nucleus outside $W$ has distance at least the buffer and cannot
compete. Every nucleus that can compete has distance at most
$\delta_j$; the short ambient distances just identified are
therefore the corresponding internal distances. Applying this
reasoning in both directions shows that the nearest-nucleus
inequalities agree in the buffered region. Hence the closed cells
and their boundaries there correspond under $\varphi$. There are no additional contacts outside that region: every cell
rooted in $K$ and every cell adjacent to it is wholly contained
there. This proves equality of the complete neighbor lists and of
the neighboring cells.
\end{proof}

\subsection{Recovering local conformal coordinates}

\begin{theorem}\label{thm:local-conformal-recovery}
Take any joint coupling of a countable family of standard Brownian/LQG
spheres, ordinary fixed-perimeter random-area disks, cones and
weight-two wedges, with their canonical metrics and areas in one
consistent normalization. Individually absolutely continuous laws
conditional on retained parameters, parameter mixtures and arbitrary
correlated finite positive constant rescalings $(d,\mu)\mapsto
(cd,c^4\mu)$ are allowed.
For any specified measurable countable family of homeomorphisms
between random open interior sets, if each map preserves area and
is a local isometry of internal length metrics, then almost surely
each is conformal on its orientation-preserving components and
anticonformal on its orientation-reversing components.
The assertion applies to this joint law with correlated surfaces
and random open domains.
\end{theorem}

\begin{proof}
We fix one selected map $\varphi:U_1\to U_2$ between two of the
surfaces. We first extend the Poisson approximation to the allowed
marginal laws and scales. We then couple its nuclei on the overlap,
identify the stopped walk kernels, and use their exit laws to test
harmonic functions.

\emph{Random scales and the quenched approximation.}
For an unscaled surface $X$ in canonical coordinates and a
deterministic compact coordinate set $K$, let
$E_K(\lambda;X,\mathcal P)\in[0,1]$ denote the truncated supremum
of the quenched Prokhorov errors in
Theorem~\ref{thm:voronoi-input}. We also use this argument for
either truncated complete-cell mesh error. A countable compact
coordinate exhaustion suffices. In a sphere chart it omits the
chart pole, which is treated at the end of the proof. For $s\in\mathbb R$, define $A_{X,K}(s)=\EE\bigl[E_K(e^s;X,\mathcal P)\mid X\bigr],$ where the expectation samples the correct conditional Poisson
process. Theorem~\ref{thm:voronoi-input} gives
$\EE[A_{X,K}(s)]\to0$ as $s\to\infty$. These bounded-error conclusions persist under an absolutely
continuous change of the surface law. Indeed, let $R$ be its
Radon--Nikodym density and let $\varepsilon_s\in[0,1]$ satisfy
$\EE[\varepsilon_s]\to0$ under the reference law. For $M>0$, $\EE[R\varepsilon_s]\leq M\EE[\varepsilon_s]+\EE[R\mathbf1_{\{R>M\}}].$ First let $s\to\infty$ and then $M\to\infty$.
The joint surface--Poisson law has the same density $R(X)$,
because its conditional Poisson kernel is unchanged. Apply this
argument conditional on retained parameters and then bounded
convergence to obtain the assertion for their mixtures and the
allowed conditional tilts.

For a possibly correlated metric multiplier, we average the
logarithmic intensity. For $t>0$, sample $S_t$ uniformly on
$[t,2t]$, independently of all original data, and put
$\Lambda_t=e^{S_t}$. Use the same intensity on both surfaces.
The unscaled averaged error satisfies $\EE\left[\frac1t\int_t^{2t}A_{X,K}(s)\,ds\right]\longrightarrow0.$ If the metric and area of $X$ are multiplied by $c$ and $c^4$,
respectively, its diagram, embedding and walk kernel at intensity
$e^s$ are those of the unscaled surface at intensity
$e^{s+4\log c}$. Multiplying distances by $c$ preserves all
nearest-nucleus comparisons. The limiting Brownian curve law
modulo time is unchanged. For any measurable
$A:\mathbb R\to[0,1]$,
\begin{equation}\label{eq:local-recovery-log-average}
 \left|\frac1t\int_t^{2t}A(s+4\log c)\,ds
       -\frac1t\int_t^{2t}A(s)\,ds\right|
 \leq \min\left\{2,\frac{8|\log c|}{t}\right\}.
\end{equation}
The integration intervals differ only at their endpoints.
This bound holds for each original realization, even if $c$
depends on all original data. Its right hand side tends to zero
almost surely and in expectation. Applied to $A_{X,K}$, it
proves the quenched-error and Euclidean-mesh conclusions at
$\Lambda_t$ for every allowed rescaled marginal. It also proves
vanishing of the unscaled metric mesh at the shifted intensity.
Multiplication by the finite random $c$ preserves convergence in
probability: on $\{c\leq M\}$ the scaled mesh is at most $M$
times that mesh, and $\PP[c>M]\to0$ as $M\to\infty$.
This proves the needed approximation without selecting a
field-dependent intensity from a deterministic-intensity limit.

\emph{Poisson marginals on the given overlap.}
Let $\mathcal A$ be the sigma field of all original data,
including the surfaces, fields, retained parameters,
multipliers, domains and $\varphi$. Write $(d_i,\mu_i)$ for
the final metrics and areas. Conditional on
$(\mathcal A,\Lambda_t)$, sample $\mathcal P_{1,t}$ with
intensity $\Lambda_t\mu_1$. Transport
$\mathcal P_{1,t}\cap U_1$ by $\varphi$, and complete it on
$X_2\setminus U_2$ by a conditionally independent Poisson
process with intensity $\Lambda_t\mu_2$ there. Call the result
$\mathcal P_{2,t}$. Area preservation gives, for every
nonnegative compactly supported measurable $g$ on $X_2$, $\EE\left[\exp\left\{-\sum_{p\in\mathcal P_{2,t}}g(p)\right\} \middle|\mathcal A,\Lambda_t\right] =\exp\left\{-\Lambda_t\int_{X_2}(1-e^{-g})\,d\mu_2\right\}.$ The transported part gives the exponential with the integral
over $U_2$, and the independent completion gives its integral
over the complement. Thus both processes have exactly their
prescribed conditional Poisson laws given all original data
and the intensity. The Poisson construction is conditional on the joint original
surfaces and domains. Transport independent continuous labels on
overlap nuclei if a compatible tie convention is needed.

The marginal error estimates apply to both processes. Choose
a deterministic sequence $t_j\to\infty$ along which all quenched
errors and both cell meshes tend to zero almost surely on
countable deterministic compact coordinate exhaustions of both
surfaces. This follows by a summable-probability diagonal
extraction. The event that a finite-area surface has no nucleus
has probability tending to zero and can be included among these
errors, assigning it an arbitrary placeholder walk. Fix a
realization on the resulting probability-one event. Its random
buffered compact sets lie in members of the deterministic
exhaustions, so the same conclusions hold on them.

\emph{Identical stopped walk kernels.}
Choose a Euclidean coordinate disk $\mathcal D$ with rational center and
radius, with $\overline{\mathcal D}\subset U_1$, small enough that
$\varphi(\overline{\mathcal D})$ lies in a bounded target coordinate
chart. Choose a larger buffered neighborhood with compact
closure in $U_1$. Lemma~\ref{lem:local-recovery-full-neighbors}
identifies the complete cells and full neighbor lists used by
a walk before leaving $\mathcal D$, including its exit step, for all
large $j$. There is room for that step because the complete
cells and their neighbors have vanishing mesh in the larger
neighborhood. Equality of full degrees makes the simple random
walk transition probabilities equal. For a starting point $z\in \mathcal D$, the cell containing $z$ has a
nucleus tending to $z$. Nearest-nucleus comparisons and the tie
convention identify it with the nucleus selected at $\varphi(z)$.
Couple the graph walks by identical neighbor choices. Interpolate
a step by a $d_1$-geodesic and its $\varphi$-image. An adjacent
pair has distance at most the sum of its cell diameters, so the
geodesics stay in the buffered neighborhood. The short-distance
equality in the lemma shows that their images are
$d_2$-minimizing. Consequently the stopped interpolated paths
are exact $\varphi$-images up to exit from $\mathcal D$ and $\varphi(\mathcal D)$.
Theorem~\ref{thm:voronoi-input} applies to these geodesic
interpolations. Their distance from linear interpolations also
tends to zero by the vanishing edge mesh, as in the paragraph
following \cite[Theorem~3.3]{gwynne2020b}.

\emph{Stopped Brownian laws.}
We justify stopping in the image domain after fixing the
realization. A planar Brownian path started inside a bounded
Jordan domain exits in finite time. Both sides of a Jordan
boundary are regular for planar Brownian motion: at each
boundary point the complementary side contains a connected
set reaching each sufficiently small surrounding circle, so
the planar boundary regularity criterion applies. Hence,
after its first boundary hit, the path has points outside the
closed domain arbitrarily soon, almost surely. These facts
apply to $\mathcal D$ and to the Jordan domain $\varphi(\mathcal D)$. They imply continuity of first-exit stopping at almost every
Brownian path. Every compact segment strictly before exit has
positive distance from the complement, bounding approximating
exit times from below. A point outside the closed domain just
after exit bounds those times from above. Uniform convergence
on compact path segments then gives convergence of the stopped
paths and their endpoints. This argument also works after
increasing reparameterizations and therefore in the curve
topology used here. One can first restrict paths to a larger
coordinate neighborhood, since the closed domains are compactly
contained in their charts.

The extracted quenched convergence is uniform over all starts
in each exhaustion compact. It covers $z$, its corresponding
nuclei, and the correlated point $\varphi(z)$ in the random
image compact. After the environment has been fixed, the walk's
only remaining randomness is its transition choices;
conditioning on additional original data does not change its
graph kernel. Let $\beta$ and $\widetilde\beta$ denote planar
Brownian motions in the two coordinates, and let $\tau_O$ be the
first exit time from a domain $O$. The stopping continuity just
proved, together with the continuous map on compact paths induced
by $\varphi$, gives
\begin{equation}\label{eq:local-recovery-stopped-law}
 \varphi_*\Law_z\bigl(\beta_{\cdot\wedge\tau_{\mathcal D}}\bigr)
 =\Law_{\varphi(z)}\bigl(\widetilde\beta_{\cdot\wedge\tau_{\varphi(\mathcal D)}}\bigr),
\end{equation}
This is equality
of ordered curve laws modulo time parameterization; in particular
the exit-point laws agree. It suffices to retain rational starts
$z$ in the rational disks under consideration. All quenched
estimates already hold on one probability-one event. Whether a
disk belongs to $U_1$ is decided on the fixed realization, and
its image-domain stopping argument is then deterministic.
There is no probabilistic intersection over uncountably many
random domains.

\emph{Harmonic tests at every point.}
Let $\chi$ be any of the four target harmonic polynomials $\operatorname{Re}w$, $\operatorname{Im}w$, $\operatorname{Re}(w^2)$, $\operatorname{Im}(w^2).$ Optional stopping on the bounded image Jordan domain and
\eqref{eq:local-recovery-stopped-law} give, for every rational
$z\in \mathcal D$, $\chi(\varphi(z))=\EE_z[\chi(\varphi(\beta_{\tau_{\mathcal D}}))].$ The right hand side is the harmonic Poisson extension in $\mathcal D$
of the continuous boundary function $\chi\circ\varphi$.
Both sides are continuous in $z$, so equality holds on all of
$\mathcal D$. Write $\varphi=\xi+i\zeta$ in these coordinates. The tests
show that $\xi,\quad\zeta,\quad\xi^2-\zeta^2,\quad2\xi\zeta \quad\text{are harmonic on }\mathcal D.$ In particular $\xi$ and $\zeta$ are smooth. Taking Laplacians
of the last two functions gives $|\nabla\xi|^2=|\nabla\zeta|^2,\qquad \nabla\xi\cdot\nabla\zeta=0.$ As $\mathcal D$ is simply connected and the components are harmonic,
write $\varphi=\varphi_++\overline{\varphi_-}$ with
$\varphi_+,\varphi_-$ holomorphic. The two identities imply
$\varphi_+'\varphi_-'=0$. If one derivative is not identically
zero, it is nonzero on an open set, forcing the other derivative
to vanish there and hence identically by the identity theorem.
They cannot both vanish identically, since $\varphi$ is
injective. Thus $\varphi$ is holomorphic or antiholomorphic on
$\mathcal D$. An injective holomorphic map has nonzero derivative, by
its local power series and local multiplicity; the same holds
after conjugation in the other case. The orientation of the
homeomorphism selects the alternative.

These rational disks cover every source point whose source and
image coordinates avoid chart poles. Any omitted pole or its
preimage is an isolated point. In local charts continuity and
the removable singularity theorem extend the holomorphic or
antiholomorphic map across it. The conclusion therefore holds
at every interior point. Orientation is constant on a connected
component, so the local conclusions agree throughout it. This conclusion concerns only the original surfaces and the
selected map. Its probability one on the auxiliary Poisson
extension implies probability one under the original coupling.
Repeat for each specified map and intersect countably many
such events to prove the theorem.
\end{proof}

\subsection{The unit-area Brownian sphere}

\begin{theorem}[Miller--Sheffield]\label{thm:lqg-brownian-sphere}
The continuously extended canonical QLE metric of a unit-area
$\sqrt{8/3}$-LQG sphere is a genuine metric inducing its conformal
topology. With its quantum area probability its metric--measure law
is the standard unit-area Brownian sphere.
\end{theorem}

This is \cite[Theorems~1.2 and~1.4, Section~8.4]{miller2021}.
The identification includes the area measure and conditions the
total area to be one. It provides the reference metric--measure
sphere for Section~\ref{sec:13-metric-limit}. Naturality for the
local maps is supplied by
Theorem~\ref{thm:local-conformal-recovery} above.

\section{The full sequence in packing coordinates}\label{sec:13-metric-limit}

We retain the face scaling and normalized outputs of
Setup~\ref{setup:face-model} and Definition~\ref{def:normalized-output}.
We first turn the finite distances into continuous functions.
We then identify their subsequential laws by matching local area and
conformal coordinates, and couple the entire sequence to one metric.

\subsection{Continuous interpolation of finite distances}

\begin{definition}\label{def:distance-interpolant}
For a fixed normalized finite-output kernel put $r_f=2H_f+1/f$ and
\[
 w_{f,u}(x)=\frac{(r_f-\SphDist(x,c_f(u)))_+}
 {\sum_{v\in\FaceVertices}(r_f-\SphDist(x,c_f(v)))_+},\qquad
 \DistanceInterpolant(x,y)=\sum_{u,v\in\FaceVertices}
 w_{f,u}(x)w_{f,v}(y)\FaceMetric(u,v).
\]
The denominator is positive, and the interpolant is continuous.
\end{definition}

For every $x$, some center is at distance at most $H_f<r_f$ from $x$.
Thus the weights are continuous, nonnegative and sum to one. The
interpolant averages the original graph distances at nearby centers. It is a measurable random continuous function: $H_f$ is the
supremum of its defining continuous function over any fixed countable
dense set, and evaluations of the interpolant on a countable dense set
are measurable and generate the Borel sigma field of the function space.

\begin{proposition}\label{prop:function-space-coupling}
The interpolants are tight in $C((\SSph\times\SSph),\mathbb R)$ and $\max_{u,v\in\FaceVertices}|\DistanceInterpolant(c_f(u),c_f(v)) -\FaceMetric(u,v)|\longrightarrow0$ in probability. Every weak subsequential limit is supported on
continuous genuine metrics, and on a convergent decorated realization
it is $d(\Phi^{-1}(\cdot),\Phi^{-1}(\cdot))$.
For these fixed entire finite-output laws, weak convergence of
$\DistanceInterpolant$ along the full even sequence is equivalent to
the existence of one coupling of those finite maps and
packings to one continuous $\Delta$, positive at every off-diagonal
pair, with the density and uniform distance approximation in
Theorem~\ref{thm:metric-main}. Under this equivalence $\Delta$ can
be chosen a genuine continuous metric and has the limiting function law.
\end{proposition}

\begin{proof}

\noindent\emph{Interpolation error.}
Theorem~\ref{thm:sphere-moduli} gives $A_f$ as a modulus.
Also $H_f\to0$ in probability. For the kernels of
Proposition~\ref{prop:center-density} this is its density assertion;
more generally it follows from the decorated tightness in
Theorem~\ref{thm:sphere-moduli}: on each convergent realization the
uniform limit of the center maps is onto, and the finite vertex sets
approximate its compact domain. A finite net in that domain therefore
has center images forming an arbitrarily fine spherical net eventually.
The subsequence criterion gives the asserted convergence of $H_f$.
Consequently $r_f\to0$ in probability and, for every $t,\epsilon>0$, $\PP[A_f(r_f)>\epsilon] \leq\PP[r_f>t]+\PP[A_f(t)>\epsilon].$ Taking the limit superior in $f$ and then decreasing $t$ to zero gives
$A_f(r_f)\to0$ in probability. A positive weight at $c_f(u)$ only involves centers within $r_f$ of
$c_f(u)$. The triangle inequality for $\FaceMetric$ thus gives
\begin{equation}\label{eq:metric-limit-interpolation-error}
 E_f:=\max_{u,v\in\FaceVertices}
 |\DistanceInterpolant(c_f(u),c_f(v))-\FaceMetric(u,v)|
 \leq2A_f(r_f).
\end{equation}
For later use, if $\SphDist(x,x'),\SphDist(y,y')\leq t$, averaging against all
four weight vectors gives $|\DistanceInterpolant(x,y)-\DistanceInterpolant(x',y')| \leq2A_f(t+2r_f),\qquad \|\DistanceInterpolant\|_\infty\leq\diam(\FaceVertices,\FaceMetric).$ Indeed corresponding contributing centers are within $t+2r_f$,
and the difference of two graph distances is bounded by the sum of
the distances between their respective endpoints.

\noindent\emph{Limits of the interpolants.}
From any even sequence extract the almost surely convergent decorated
realization of Theorem~\ref{thm:sphere-moduli}, with limit $(K,d,\nu,\Phi)$ and
$\Delta_\Phi(x,y)=d(\Phi^{-1}(x),\Phi^{-1}(y)).$ Uniform center convergence and uniform continuity of $\Phi^{-1}$ give
$\varepsilon_f:=\max_{u,v\in\FaceVertices} |\FaceMetric(u,v)-\Delta_\Phi(c_f(u),c_f(v))|\longrightarrow0$: corresponding points in $K$ approximate the distances of $u,v$,
their $\Phi$ images approximate $c_f(u),c_f(v)$, and $\Phi^{-1}$ transfers the comparison.
The finite-net argument also gives $r_f\to0$. For continuous $G$ on $\SSph\times\SSph$
put
\[
 \omega_G(t)=\sup_{\substack{\SphDist(x,x')\leq t\\\SphDist(y,y')\leq t}}
                  |G(x,y)-G(x',y')|.
\]
Averaging at centers gives
\begin{equation}\label{eq:metric-limit-averaging}
 \|\DistanceInterpolant-\Delta_\Phi\|_\infty
 \leq\varepsilon_f+\omega_{\Delta_\Phi}(r_f)\longrightarrow0.
\end{equation}
Every sequence therefore has a further weakly convergent subsequence,
proving tightness in the separable Banach space. Applying this to an
already convergent subsequence identifies its limit with $\Delta_\Phi$, a
continuous genuine metric since $\Phi$ is a homeomorphism. This support
set is Borel: test metric axioms on a countable dense set and off-diagonal
positivity by $\min_{\SphDist(x,y)\geq1/j}G(x,y)>0\qquad(j\geq1)$ for nonempty indexing sets.

\noindent\emph{Recovering finite outputs.}
If full interpolant laws converge to $\mathcal L$, Skorokhod gives $P'_f$ and
one $\Delta$ with $P'_f\to\Delta$ uniformly almost surely and $\Law(\Delta)=\mathcal L$. The support result
makes $\Delta$ a genuine metric. The complete finite output $\mathcal X_f$ has a
standard Borel state space: finitely many maps and mark triples with
finite-dimensional disk data, retaining orientation, root and reflection
bit. Sample its conditional law given $\DistanceInterpolant$ at $P'_f$. The resulting $\mathcal X_f$
has its original marginal and interpolant $P'_f$ almost surely, since
interpolation is measurable. The product of these countably many
kernels gives one extension. Both $H_f\to0$ and $E_f\to0$ from
\eqref{eq:metric-limit-interpolation-error} persist in probability because the
finite-output marginals are unchanged. On this extension, $\max_{u,v\in\FaceVertices} |\FaceMetric(u,v)-\Delta(c_f(u),c_f(v))| \leq E_f+\|P'_f-\Delta\|_\infty\longrightarrow0$ in probability. The same $\Delta$ occurs for every $f$. Conversely, suppose the prescribed outputs are coupled to one
continuous $\Delta$ with the asserted density and distance error.
Chordal density implies spherical density, since the two distances
satisfy $\SphDist(x,y)=2\arcsin(\|x-y\|_{\mathbb R^3}/2)$, so $r_f\to0$ in
probability. If $\varepsilon_f$ denotes this coupling's distance error,
the argument of \eqref{eq:metric-limit-averaging} gives $\|\DistanceInterpolant-\Delta\|_\infty \leq\varepsilon_f+\omega_\Delta(r_f).$ The second term vanishes under this joint coupling: for $t>0$, $\PP[\omega_\Delta(r_f)>\epsilon] \leq\PP[r_f>t]+\PP[\omega_\Delta(t)>\epsilon],$ and almost sure uniform continuity allows $t\downarrow0$ after the
limit superior in $f$. Thus the full interpolant laws converge to
$\Law(\Delta)$, which by the support statement is a genuine metric law.
\end{proof}

\subsection{Identification of area in the same coordinates}

\begin{proposition}\label{prop:actual-area-identification}
In the joint atlas of Proposition~\ref{prop:actual-local-atlas},
retain the original sphere vertex probability and all common old
vertices. For an ordinary disk use the dyadic rate
$L_f=2^{\lfloor\log_2 v(f)\rfloor}$ and put
\[
 b_f=\frac{\FaceScale}{\sqrt{3/2}L_f^{-1/4}},\qquad
 b_f^4=\frac{2L_f}{3f},\qquad
 \kappa_f=\frac{L_f}{3v(f)}=b_f^4\frac{f}{f+4}.
\]
Along a retained subsequence with $b_f\to b>0$, each local inclusion
$e:W\to O$ has metric $b d_Y$ and satisfies
$e_*(b^4\mu_Y|_W)=\nu|_O$.
For every compact subset of a sufficiently small such $O$, all finite
sphere vertices over it eventually lie in the same original disk,
and their disk preimages stay in a compact subset of $W$.
Both directions of the common old-vertex inclusions converge there.
These are local restrictions of the original area, without normalizing
the disk area to one or using its raw exploration-clock measure.
\end{proposition}

\begin{proof}

\noindent\emph{All vertices in a local inclusion.}
Retain the disk extensions and common old-vertex inclusions of
Proposition~\ref{prop:actual-local-atlas}, with their joint joint disk data. Work on their good events. Use sphere metric units on a whole
disk, and denote the limiting inclusion by $I$. Let $y$ have positive
boundary depth $t$. That proposition permits shrinking around $y$ so
that $I$ is an isometry on $B_Y(y,t/10)$ in these units and its open
image contains $B_K(I(y),t/20)$. Here and below ball radii in $Y$
refer to its sphere-unit metric $b d_Y$. Shrink further inside a analytic disk chart and take $O$ to be a sufficiently small sphere ball about
$I(y)$, of radius at most $t/200$, with $W$ its preimage in this branch.
Write $e=I|_W$.

Choose common old disk vertices tending to $y$. Their finite intrinsic
boundary depths tend to $t$. Every sphere vertex converging to a point
of a compact subset of $O$ is eventually at sphere distance less than
$t/100$ from these vertices. A shortest sphere path of this length
cannot reach the boundary of the original disk: its initial segment up
to a first boundary hit would be an intrinsic disk path, whose length
is at least $t+o(1)$. The vertex and that shortest path therefore belong
to the same original disk. Its intrinsic distance from the chosen old
vertex is less than $t/100$. In particular all disk subsequential
limits lie in a compact ball strictly inside $B_Y(y,t/10)$, where $I$
is injective, and equal the unique preimage under $e$ of the sphere
limit. After shrinking $O$ around any prescribed compact subset, these
preimages lie in a compact subset of $W$.

This statement is uniform over all such vertices. Otherwise choose a
failing sequence; compactness of the disk ball supplies a subsequential
limit and the preceding uniqueness gives a contradiction. It also
excludes a second disk branch: any old disk vertex with sphere image
in this neighborhood is reached by the same short path inside the
disk. In the reverse direction, convergence of the retained inclusion
maps sends all disk vertices approximating a compact subset of $W$
to their corresponding sphere points. This proves both directions of
local common-vertex convergence and the required compact containment.
Countably many smaller neighborhoods suffice for the atlas. \noindent\emph{Restricted area from common counts.}
The exact coefficients are
\[
 b_f^4=\frac{(3/2)f^{-1}}{(3/2)^2L_f^{-1}}
       =\frac{2L_f}{3f},\qquad
 \frac{\kappa_f}{b_f^4}=\frac{f}{2v(f)}=\frac{f}{f+4}.
\]
Since $v(f)/2<L_f\leq v(f)$, $b_f$ stay bounded and bounded away from zero as $f\to\infty$.
In the same inclusion realization,
Theorem~\ref{thm:native-metric-charts} gives $\frac{3}{L_f}\sum_{u\text{ original old-core vertex}}\delta_u \ \longrightarrow\ \mu_Y.$, including vague
packing-coordinate convergence. Boundary mass $3p_f/L_f\to0$ vanishes on compact
positive perimeter ranges. Each disk's own absolute continuity in
Proposition~\ref{prop:actual-local-atlas} transfers these identities
jointly. For random perimeters or compact mixtures, extract a convergent
scaled-perimeter subsequence and use the theorem's arbitrary integer
perimeter formulation.

For $g\in C_c(O)$ extended by zero to $K$, choose uniformly approximating
tests $g_f$ along sphere correspondences. Nested compact neighborhoods
and the all-vertex assertion make them vanish off the disk with
supports in one compact subset of $W$. Common old vertices give
\begin{equation}\label{eq:metric-limit-common-counts}
 \frac1{v(f)}\sum_{u\in\FaceVertices}g_f(u)
 =\kappa_f\frac3{L_f}
   \sum_{u\text{ original old vertex of the disk}}g_f(u).
\end{equation}
The two sides tend to $\int_O g\,d\nu$ and $b^4\int_W g\circ e\,d\mu_Y$. For random tests, use Prokhorov
couplings on the common realization: matched-point errors are bounded
by uniform test error and the modulus of $g\circ e$; unmatched mass vanishes
and disk masses are tight. Thus $\int_O g\,d\nu=b^4\int_W g\circ e\,d\mu_Y.$. Compact tests determine locally
finite measures; neighborhood exhaustion gives $e_*(b^4\mu_Y|_W)=\nu|_O$ on the atlas. The metric is $b d_Y$ because the finite coefficient changes by $b_f$.
Its canonical area is consequently $b^4\mu_Y$, exactly as the counts
give. The measure in this identity is the unnormalized disk area
$\mu_Y$. The exploration clock has measure $2\mu_Y$ by
Theorem~\ref{thm:native-metric-charts}.
\end{proof}

\subsection{Uniqueness of the coordinate-metric law}

\begin{theorem}\label{thm:canonical-coordinate-law}
Fix a measurable three-mark packing kernel supplied by
Proposition~\ref{prop:center-density} for the rooted maps, and fairly
reflect its outputs. On an independent standard unit-area LQG sphere,
sample three iid area points and apply the holomorphic M\"obius map
taking them to $a_1,a_2,a_3$. Let $D$ be its metric in these coordinates.
Then the interpolants converge weakly along the full even
face sequence to $\tfrac12\Law(D)+\tfrac12\Law(\ReflectionAction D) \quad\hbox{in }C((\SSph\times\SSph),\mathbb R).$ For every decorated subsequential limit there is a coupling with
this same fixed reference marginal and a measure-preserving isometry
$H:(K,d,\nu)\to(\SSph,D,\mu)$ taking its three marked points to
$a_i$, such that $\Phi\circ H^{-1}$ is the identity or $\Reflection$
almost surely. The joint law of the orientation sign and the metric is determined
by the reflection identity in the proof.
\end{theorem}

\begin{proof}

\noindent\emph{Finite reflection symmetry.}
For each even $f$ append independent fair reflection to the prescribed
kernel. Reflection fixes $a_i$, preserves tangencies and containment,
and reflects the recomputed final centers. Spherical distance and
$H_f$ are $\Reflection$-invariant, so weights at $x$ become those at $\Reflection x$ and
the interpolant becomes $\ReflectionAction\DistanceInterpolant$. For bounded Borel $g$,
\begin{equation}\label{eq:metric-limit-finite-symmetry}
 \EE g(\DistanceInterpolant)
       =\EE g(\ReflectionAction\DistanceInterpolant).
\end{equation}
This also retains unchanged intrinsic marked data. Both limits $m_f,H_f\to0$
from Proposition~\ref{prop:center-density} are reflection invariant. \noindent\emph{Lifting a fixed reference through the distance array.}
Write a decorated subsequential limit as $(K,d,\nu,\Phi,x_1,x_2,x_3).$
Theorem~\ref{thm:sphere-moduli} gives homeomorphism $\Phi$ and $\Phi(x_i)=a_i$;
Proposition~\ref{prop:function-space-coupling} identifies the function
limit as $\Delta_\Phi$. Conditional on intrinsic $(K,d,\nu)$, its marks are iid $\nu$:
forget packing, compare three independent uniform finite vertices with
the distinct triple at total variation cost $3/v(f)$, and use three
conditionally independent Prokhorov sample couplings to obtain iid
$\nu$ samples. Retaining $\Phi$ preserves this intrinsic marked marginal.
Diffuse full-support Brownian volume, identified with quantum area by
Theorem~\ref{thm:lqg-brownian-sphere}, makes the marks distinct.
Finite marked centers are within $m_f$ of $a_i$, giving their limiting
coordinate identities. Adjoin $x_4,x_5,\ldots$ conditionally iid with law $\nu$ given the
entire displayed decorated tuple. After forgetting $\Phi$, the full
sequence is iid conditional on $(K,d,\nu)$: integrate the conditional
product law of the tail against the intrinsic iid law of the first
three points. The tail is dense almost surely and its empirical
measures converge to $\nu$.

Define the reference marginal separately. Sample a standard unit-area
LQG sphere and a countable iid sequence of its area points. Apply the
unique holomorphic M\"obius map sending the first three points to
$a_1,a_2,a_3$, and push forward its metric, area and sampled points.
Denote the resulting tuple by $(D,\mu,(z_j)_{j\geq1})$, retaining its
field as well, with $z_i=a_i$ for $i\leq3$. This is a coordinate choice
for the same quantum surface: the field transforms by the usual
$\Qfield\log$ derivative rule of Definition~\ref{def:intrinsic-surface}.
Theorem~\ref{thm:lqg-brownian-sphere} implies equality in law of the
infinite arrays
\[
 \mathcal A=(d(x_i,x_j))_{i,j\geq1},\qquad
 \mathcal A^{\rm ref}=(D(z_i,z_j))_{i,j\geq1}.
\]
These are arrays of the same iid-sampled intrinsic measured sphere,
since point normalization changes no intrinsic distances.

Disintegrate the entire reference tuple given $\mathcal A^{\rm ref}$,
and attach this conditional kernel at the $\mathcal A$.
Equality of array laws implies that the attached reference tuple has
exactly its prescribed reference marginal, including its field and area.
Its array equals $\mathcal A$ almost surely. All these disintegrations
are in standard Borel spaces: the decorated sphere may be coded
by its continuous metric and measure on the fixed sphere using $\Phi$,
and the reference by its distribution-valued field, continuous metric,
measure and countable point sequence. The map $x_j\mapsto z_j$ is an isometry of dense subsets of compact
metric spheres, and extends uniquely to a surjective isometry $H:(K,d)\longrightarrow(\SSph,D),\qquad H(x_i)=a_i\quad(i\leq3).$ It preserves measure. Indeed the empirical tail measures converge to
$\nu$ in the marginal and to $\mu$ in the reference marginal;
pushforward under the continuous $H$ equates these limits.
Measurability follows by approximating each point with the first
sampled point within distance $1/j$ and taking its image limit;
finite sampled nets give uniform approximation. Thus this construction
selects the isometry through samples, without selecting an intrinsic
orientation.

Fix this enlarged base law now, including $H$, the reference field,
$D$ and $\mu$. For every tolerance $\eta>0$, lift the disk extension of
Proposition~\ref{prop:actual-local-atlas} to this base by its conditional
law given the original decorated tuple (and retain the already sampled
tail). Equivalently attach the same array-conditional reference kernel
to that disk extension. In either construction the marginal of the
enlarged base is the one just fixed, for every $\eta$.

\noindent\emph{Local conformal compatibility.}
Use Proposition~\ref{prop:actual-area-identification} on the disk
extension for a fixed $\eta$. For its specified countable maps $H\circ e:(W,b d_Y,b^4\mu_Y)\longrightarrow(H(O),D,\mu),$ area preservation follows from that proposition and $H_*\nu=\mu$.
They are local isometries of internal length metrics: on sufficiently
small balls the full distances agree, so partition sums give equality
of path lengths there; subdividing paths proves the corresponding
local internal metric assertion. On each disk's own good event, its marginal conditional on retained
perimeter is absolutely continuous with respect to its ordinary Brownian/LQG disk law. If this event has positive probability, condition
on it to apply Theorem~\ref{thm:local-conformal-recovery}. The reference
sphere marginal after conditioning is absolutely continuous with
respect to the fixed standard sphere marginal, and the disk marginal
has the asserted individual absolute continuity. That theorem allows
this arbitrary correlation, random domains and the correlated positive
rescalings $(d_Y,\mu_Y)\mapsto(b d_Y,b^4\mu_Y)$. Consequently every
specified $H\circ e$ is conformal or anticonformal on its connected
charts. The countably many charts and disk good events have a null
union of exceptional sets; maps outside their good events are unused.

In holomorphic disk coordinates $\psi:W\to\psi(W)$, the packing limit is $\Phi\circ e\circ\psi^{-1}$
by Proposition~\ref{prop:actual-local-atlas}. To apply
Theorem~\ref{thm:unknown-target-rigidity}, use source mesh and packing
convergence from Theorem~\ref{thm:native-metric-charts}, synchronized
all-visit labels from Proposition~\ref{prop:all-visit-atlas}, and
compact inversion for exhaustion and boundary avoidance. Complete
ambient stars and simple disk faces are retained. Target carriers
restrict proper sphere extensions with the prescribed old disks;
Proposition~\ref{prop:core-fan} bounds refinement mesh by $3m_f$, and
Proposition~\ref{prop:center-density} gives vanishing facial mesh.
Carrier maps match disk portions and centers. Extract their single
orientation sign on each of the countably many connected charts.
Rigidity makes $\Phi\circ e\circ\psi^{-1}$ conformal, anticonformal or constant; injectivity
of $\Phi\circ e$ excludes the last case. It follows by composing the two local maps that the sphere
homeomorphism $G=\Phi\circ H^{-1}$ is conformal or anticonformal on each connected $H(O)$. On the covering
event, of probability at least $1-\eta$, these open sets cover the
sphere. On a nonempty overlap the two descriptions concern the same
homeomorphism $G$, and their local orientation signs agree. The overlap
graph of a connected open cover of a connected sphere is connected:
distinct graph components would have disjoint open unions separating
the sphere. The sign is therefore constant over the cover, so $G$ is
a global conformal or anticonformal automorphism on that event.
This conclusion permits both signs in the input charts.

\noindent\emph{Removing the tolerance on the fixed base.}
The event that $G$ fails to be globally conformal or anticonformal
belongs to the fixed enlarged base, not to the disk extension. It is
measurable: continuity together with vanishing integrals over rational
triangles in a countable coordinate basis tests holomorphicity, and
conjugation tests antiholomorphicity. For each $\eta$ its probability
is at most $\eta$ by the preceding cover argument, with exactly the
same base marginal. Letting $\eta\downarrow0$ proves that $G$ is globally
conformal or anticonformal almost surely. The limit is taken on the fixed enlarged base law. Both $H(x_i)$ and $\Phi(x_i)$ equal $a_i$, so $G$ fixes the three
distinct equatorial points. A holomorphic sphere automorphism is
M\"obius, and fixing three points makes it the identity: conjugating
them to $0,1,\infty$ fixes its fractional-linear coefficients up to a
common scalar. If $G$ is antiholomorphic, $\Reflection\circ G$ is
holomorphic and fixes the same points, so $G=\Reflection$. Thus, in
this fixed reference coupling,
\begin{equation}\label{eq:metric-limit-reference-orbit}
 \Delta_\Phi=D\quad\hbox{or}\quad
 \Delta_\Phi=\ReflectionAction D
 \qquad\hbox{almost surely}.
\end{equation}

\noindent\emph{One law for the full sequence.}
For any subsequential law $\mathcal L$,
Proposition~\ref{prop:function-space-coupling} gives a further
decorated extraction with $\mathcal L=\Law(\Delta_\Phi)$ and the fixed-reference coupling.
Supremum-norm continuity of $\ReflectionAction$ transfers finite reflection symmetry
to $\mathcal L$. For bounded continuous $g$ put $g_{\rm sym}(Q)=\tfrac12\bigl(g(Q)+g(\ReflectionAction Q)\bigr).$ The orbit identity gives
$g_{\rm sym}(\Delta_\Phi)=g_{\rm sym}(D)$ pointwise, hence
\begin{equation}\label{eq:metric-limit-law-test}
 \int g\,d\mathcal L
 =\EE g_{\rm sym}(\Delta_\Phi)
 =\tfrac12\EE g(D)+\tfrac12\EE g(\ReflectionAction D).
\end{equation}
The right side uses one fixed reference marginal, independently of
subsequence and under the joint sign--geometry law. Tightness and
uniqueness of subsequential laws imply full-sequence convergence:
any subsequence outside a neighborhood would have a contradictory
further weak limit.
\end{proof}

\subsection{Proof of the main theorem}

\begin{theorem}\label{thm:metric-main}
Conjecture~\ref{conj:introduction-legall} holds for each of the three
map laws in Setup~\ref{setup:face-model}, with a continuous genuine
metric $\Delta$ of the symmetric three-volume-marked law in
Theorem~\ref{thm:canonical-coordinate-law}.
\end{theorem}

\begin{proof}
For rooted maps, Theorem~\ref{thm:canonical-coordinate-law} gives
full-sequence convergence of fairly reflected interpolant laws.
Proposition~\ref{prop:function-space-coupling} lifts this to the
complete finite maps, disks and marks and one genuine metric $\Delta$,
preserving their prescribed marginals, with $H_f\longrightarrow0,\qquad \max_{u,v\in\FaceVertices} |\FaceMetric(u,v)-\Delta(c_f(u),c_f(v))|\longrightarrow0$ in probability.
The retained disk configurations give the required embeddings.
Chordal covering radius is at most $H_f$ because $\|x-y\|_{\mathbb R^3}\leq\SphDist(x,y)$; the second
limit is the required distance comparison since $\FaceMetric=(3/2)^{1/4}f^{-1/4}d_{\rm gr}^{f}$.

For either uniform unrooted convention use
Proposition~\ref{prop:finite-model-transfer} with this same entire
conditional output kernel. On an extension the unrooted outputs
retain their exact marginals and agree with the rooted outputs for
all sufficiently large even $f$ almost surely. Both conclusions
therefore hold with the same $\Delta$. Forget the auxiliary roots,
orientations, marks and reflection bits to obtain the asserted laws.
The two-face $K_3$ is a single harmless initial map, with any admissible
proper marked packing. Finally the symmetric reference law is supported
on genuine continuous metrics, so positivity holds almost surely at
every off-diagonal pair simultaneously.
\end{proof}

\clearpage
\bibliographystyle{plain}
\bibliography{references}

\end{document}